\documentclass[11pt, oneside]{mnthesis}

\usepackage{cancel}
\usepackage{amsfonts}
\usepackage{mathtools}

\usepackage{customCommands}  
 
\let\savedegree\degree
\let\degree\relax
\usepackage{mathabx} 
\let\degree\savedegree

\usepackage[scr=esstix]{mathalpha}
\usepackage{upgreek}
\usepackage{bm}

\usepackage{amsthm}
\usepackage{amsmath}

\usepackage{xcolor}

\usepackage{graphicx}
\usepackage{float}
\usepackage{subcaption}
\usepackage{tikz}
\usetikzlibrary{shapes,matrix,arrows,calc,positioning,fit,bayesnet,angles,patterns}

\usepackage[numbers, sort&compress]{natbib} 

\usepackage{hyperref}
\hypersetup{colorlinks,
	linkcolor=blue,
	citecolor=blue,
	urlcolor=blue,
	linktocpage,
	plainpages=false}

\theoremstyle{definition}

\newtheorem{theorem}{Theorem}[chapter]
\newtheorem{proposition}{Proposition}[chapter]

\newtheorem{corollary}{Corollary}[chapter]
\newtheorem{lemma}{Lemma}[chapter]
\newtheorem{assumption}{Assumption}[chapter]
\newtheorem{remark}{Remark}[chapter]
\newtheorem{example}{Example}[chapter]
\newtheorem{claim}{Claim}[chapter]
\usepackage{enumitem}

\newcommand{\QED}{\hfill\ensuremath{\blacksquare}} 

\newlist{CustomList}{enumerate}{1} 
\setlist[CustomList,1]{label={A\arabic*}),ref={A\arabic*}} 

\newcounter{constnum}
\newcommand{\const}[1]{\refstepcounter{constnum}\label{#1}}

\usepackage{amssymb} 
\usepackage{dsfont}
\usepackage{booktabs}
\usepackage{multirow}
\usepackage[toc]{appendix} 

\usepackage[normalem]{ulem} 

\begin{document}


\title{\bf Non-Asymptotic Convergence Under Mixing Data: \\ 
Variants of Stochastic Gradient Descent and \\
Methods in Time Series Analysis}
\author{Yuping Zheng}
\campus{University of Minnesota} 
\program{Electrical and Computer Engineering} 
\degree{DOCTOR OF PHILOSOPHY}
\director{Andrew Lamperski, Advisor} 

\submissionmonth{October} 
\submissionyear{2026} 


\copyrightpage 
\acknowledgements{First and foremost, my deepest gratitude goes to my advisor, Prof. Andrew Lamperski, for his support and guidance throughout my PhD. I am grateful to have a great advisor who gave me the best graduate school experience. I am thankful to Andy for giving me the opportunities to learn and grow as a young researcher and for introducing me to the deeper end of the fascinating mathematical world. Week in and week out, Andy is always there for me, teaching me new tricks in math, improving my writing and presentation skills, talking about his academic experience, cheering for my baby steps to success, and encouraging me when I really need it. Andy’s passion for and attitude toward research will forever be a source of inspiration for me in my career. I will miss the frequent research meetings with Andy where I get to see his thought processes, as well as attending workshops and conferences together. 

I am also grateful to have known the kind and intelligent colleagues in Andy’s group, past and present. Thanks to Bolei for picking me up from the airport when I first landed in Minnesota and for other fun times hanging out together. Thanks to Jianjun and Venkat for being friendly to me when I reached out to them at the beginning of my graduate school journey. Thanks to Tyler for sharing the lab space and giving me advice and feedback as a senior group member. Thanks to the new member, Dongbeen, for all the great conversations and having fun together during the conference in Busan. 

I want to thank my committee members for preliminary exams and final defense: Prof. Nicola Elia, Prof. Murti Salapaka, Prof. Donatello Materassi, and Prof. Galin Jones for being on my committee and providing me feedback.

I am grateful for the opportunity to be part of the Data Science in Multi-Messenger Astrophysics (DSMMA) program, where I met many cool peers outside of the ECE department. My special thanks go to Cheryl Alementi and Prof. Vuk Mandic, who welcomed me to the program and provided endless administrative support over the two-year period. I want to thank Prof. Lucy Fortson and her group members, Kameswara, Ramana, Anjana, and Deivid, for being great collaborators and teaching me the physics of gamma/hadron separation.

I want to thank my mentors during my internship at 3M: David Reginger, Jennifer Schumacher, and Maryam Nikpasand. I also want to thank my mentors at Los Alamos National Lab: Andrey Lokhov and Marc Vuffray. I enjoy working with them and discussing research together.

I would like to thank my dear Minnesota friends: my roommates throughout the years, Sarah H., Sarah E., Lexie, Alex G., Ian, Anna, Saffy, Baloo, and Luna, who have been very kind to me. Ian, thanks for teaching me so many techniques and terminology in the kitchen; your passion for cooking, baking, and teaching is very inspiring. Ian and Anna, thanks for taking me out for my first birthday in the US and inviting me to your family gatherings during the holidays, where I experienced the warmth and hospitality of your kind family and made many fond memories. Thanks to Nicole for inviting me to her family gatherings, where I had a lot of great conversations about culture and science. Thanks to Darya for being a friend and a sister from far away since the third day of my life in America. I am lucky to know you, to connect with you, and to stay friends with you to this day. Thanks to Juan for introducing me to many of my climbing friends, many of whom became my close friends. Thanks to Juan and Sam for hosting me during my past few visits back to the Twin Cities. It has always been fun to join the tea parties at your place. Thanks to Risako, Ville, Petros, Joe, Jenna, Alex R., Claire, Taylor P., JB, Zach, Jason, Laura, Richard, and many other friends who I met mainly through climbing and who brought me great joy. I cannot imagine how I would have gotten through graduate school without those fun nights at climbing gyms. Some of you even managed to convince me to play board games---you made them more fun than they are.

I also want to thank the friends I met in the past year while living in Los Alamos: Mathilda, Riley, Devon, Valerie, Ryan, and other climbing friends at the Santa Fe Climbing Center. It was hard to make friends after moving to a new state. Thanks for welcoming me and being kind to me.

I would like to thank my family for their love and support. Thanks to my parents for loving me, always being proud of me, and giving me the freedom to choose my own path. Thanks to my siblings for their constant love and support, especially during my early adulthood. 
Thanks to Lori and Klaus for their love and for giving me wonderful holiday experiences in the past few years. Thanks to Sabine and Dawson for the great music and company. Your passion for music is truly inspiring. Thanks to John and Taylor for all the fun we had at the Thanksgiving parties and for being the best cheerleaders for my first-ever marathon. Thanks to my dear furry friend, Charlotte, for reminding me of bedtime and keeping me in bed as long as possible. Your cute existence always makes the busy and stressful days more bearable. Last but certainly not least, I want to thank my amazing partner, Axel, my best climbing and hiking buddy, for supporting and encouraging me to do crazy things, for believing that I can do anything I set my mind to, and for all your love and care. Thanks for being there for me on the good and bad days. I enjoy all the adventures with you in the mountains, deserts, and many places to come in the future. 
}
\dedication{

To my teachers in all forms, who gave me the knowledge and perspective to explore the world.
}
\abstract{\noindent

Statistical learning has achieved remarkable empirical success in the era of data-driven applications; however, the underlying mathematical theory under realistic, finite-sample assumptions remains incomplete. This thesis establishes non-asymptotic convergence guarantees for several widely applied algorithms and methods for learning from time-correlated data under generalized,  more realistic conditions.

The first part of the thesis focuses on the analysis of variants of stochastic gradient descent (SGD). We begin by proposing a new convergence criterion for general projected SGD in non-convex learning. This criterion utilizes the distance from the negative gradient to the Goldstein subdifferential generated by constraints and maps directly to the standard convergence measure in unconstrained problems. We provide the first non-asymptotic high-probability bounds for projected SGD in non-convex settings without requiring variance reduction. Then, we analyze the non-asymptotic convergence of constrained Langevin algorithms under $L$-mixing dependent data streams. We prove that the algorithm achieves a convergent deviation in $1$-Wasserstein distance, establishing bounds that match the unconstrained case up to a logarithmic factor and improve upon existing results for constrained problems with independent and identically distributed (IID) data.

The second part investigates finite-sample statistical properties of two specific methods in time series analysis. For spectral estimation, we derive non-asymptotic error bounds for both Bartlett and Welch spectrum estimators under $L$-mixing time-series data, with and without zero-mean assumptions. These bounds improve upon the existing literature under identical assumptions. Finally, we establish non-asymptotic error bounds for causally conditioned directed information (CCDI) rates of real-valued Gaussian vector sequences. We derive an explicit formula for the CCDI rate based on optimal prediction, introduce an estimator leveraging this formulation, and provide its corresponding quantitative error bound.

}
\words{771}    

\beforepreface 

\figurespage

\afterpreface            


\chapter{Introduction}
\label{chap:intro}

Driven by the increasing availability of data and advances in computational power, statistical learning has become a cornerstone of modern data-driven science and engineering. Its applications span diverse domains, including healthcare, finance, communication, transportation, natural sciences, and artificial intelligence. Fundamentally, statistical learning is the science of learning from data \cite{friedman2001elements}; however, extracting reliable information from complex real-world data presents a significant challenge.
Despite the empirical success of statistical learning methods, a rigorous theoretical understanding under realistic assumptions, including temporal dependencies and finite-sample constraints, remains incomplete. 
To bridge this gap between theory and practice, 
this thesis establishes non-asymptotic convergence guarantees for widely used algorithms in statistical learning tasks, focusing on several optimization algorithms and estimation methods for time-series data in complex, real-world environments characterized by mixing data. 
Specifically, we analyze two variants of stochastic gradient descent(SGD) alongside two estimation methods in time series analysis. While SGD and its variants are the most popular algorithms in stochastic optimization \citep{robbins1951stochastic,bottou2018optimization}, time series analysis provides the mathematical foundation for learning from dependent data \citep{pena2021statistical}, including spectral and directed information estimation. Ultimately, this thesis aim to demystify these empirically successful algorithms by investigating their mathematical foundations, providing quantitative non-asymptotic convergence results. 
The non-asymptotic theory developed in this thesis offers valuable insights for algorithm design and implementation 
by characterizing algorithmic performance explicitly in terms of the iteration number (or sample size), hyperparameters, and other system parameters. 

In the rest of this chapter, we first provide more details on the algorithms we studied and on some keywords highlighting the main contributions in Section \ref{sec:intro_motivation}. In Section~\ref{sec:intro_contributions}, we outline the thesis and the contributions of each chapter, and we collect the common notation in Section~\ref{sec:intro_notation}. 

\section{Motivation} \label{sec:intro_motivation}

\paragraph{Stochastic Optimization and Stochastic Gradient Descent.}

Many learning problems can be formulated as the stochastic optimization problem:
\begin{align*}
\min_{x \in \cX} \bbE_\bz[f(x, \bz)]  = \min_{x \in \cX} \bar{f}(x),
\end{align*}
where $x$ are the parameters of the prediction model we aim to learn, $f$ is the objective function, and $\cX$ is the constraint of the parameters. $\bz$ is an external random variable, and in a machine learning (ML) setup, $\bz$ represents the training data whose underlying distribution is usually unknown. $\bbE_\bz$ denotes the expectation over the data distribution of $\bz$.

More concretely, if the loss function is the least squares error, we can express the objective function as $f(x, (\bz^{\textrm{in}}, \bz^{\textrm{out}}))= \frac{1}{2} \|h(x,\bz
^{\textrm{in}}) - \bz^{\textrm{out}}\|^2$.  Here, the prediction model can be simply a linear model like $h(x,\bz
^{\textrm{in}}) = x^\top \bz^{\textrm{in}}$ or a highly complex deep neural network (DNN). Beyond this supervised learning example, unsupervised learning tasks can also be formulated as stochastic optimization problems.

We  highlight that in modern learning problems, the objective function is typically non-convex, especially when using the neural network (NN) framework. The non-convexity of the optimization problem prevents us from directly applying well-developed convex optimization techniques (see, e.g., \citep{boyd2004convex}). Tackling the challenges of non-convex stochastic optimization is one of the main motivations of this thesis.

Stochastic optimization is a fundamental tool in statistical learning. Among all stochastic optimization algorithms, the simplest and most elegant algorithm is SGD, which can be dated to the pioneering work on stochastic approximation by \citep{robbins1951stochastic}. SGD is suitable for large-scale training data and complex training models, which are common in artificial intelligence applications. Many deep learning packages like PyTorch and TensorFlow use SGD and its variants as their fundamental optimization algorithms.  The general projected SGD has the following form:
 \begin{align} \label{eq:intro_projectedSGD_alg}
    \bx_{k+1} = \Pi_{\cX} \left( \bx_k -  \eta_k \nabla f(\bx_k, \bz_k)\right)
 \end{align}
where $\eta_k$ is the step size, which can be constant or variable, and $\Pi_{\cX}(y)$ is the projection of $y$ onto the convex set $\cX$ (i.e., $\Pi_{\cX}(y) = \argmin_{x \in \cX} \|y -x\|$). The analysis of projected SGD is the main focus of Chapter \ref{chap:projected_SGD}. 

Constrained Langevin algorithms and iterative spectrum estimators are closely related to the general form of projected SGD. Such relationships are shown below. To keep this chapter less technical, we have avoided diving into notational details of these algorithms.


The constrained Langevin algorithm has the following form:
\begin{align} \label{eq:intro_Langevin_alg}
    \bx_{k+1} = \Pi_{\cX} \left( \bx_k - \eta \nabla f(\bx_k, \bz_k) +\sqrt{\frac{2\eta}{\beta}}\bw_k \right)
\end{align}
where the step size $\eta$ is constant and $\beta>0$ is the inverse temperature parameter which controls the amount of noise injected. We can directly observe that \eqref{eq:intro_Langevin_alg} is simply projected SGD \eqref{eq:intro_projectedSGD_alg} with constant step size and additive Gaussian noise scaled by $\sqrt{\frac{2 \eta}{\beta}}$.

The online algorithm for the classical spectrum estimators is 
\begin{subequations} \label{eq:intro_spectrun_alg}
\begin{align}
\hat{\bmu}_{k+1} &= \hat{\bmu}_k + \eta_k \left(\bar{\by}_k - \hat{\bmu}_k \right) \label{eq:intro_spectrum_alg_mu}\\
\hat{\bPhi}_{k+1}(s) &= \hat{\bPhi}_k(s) + \eta_k \left( \left(\hat{\by}_k(s) - h(s) \hat{\bmu}_k \right)\left(\hat{\by}_k(s) - h(s) \hat{\bmu}_k \right)^\star - \hat{\bPhi}_k(s) \right). \label{eq:intro_spectrum_alg_phi}
\end{align}
\end{subequations}

The algorithm \eqref{eq:intro_spectrun_alg} is closely related to projected SGD. We introduce training data, and augmented training data as follows:
 $$  \bz_k =  \begin{bmatrix}
  \bar{\by}_k \\
  \hat{\by}_k(s)
    \end{bmatrix},  \quad \tilde{\bz}_k = \begin{bmatrix} \bz_k \\ \hat{\bmu}_k\end{bmatrix}.$$

We can see that \eqref{eq:intro_spectrum_alg_mu} is a standard SGD that updates $\hat{\bmu}$ independently:
$$
\hat{\bmu}_{k+1} = \hat{\bmu}_k - \eta_k \nabla_{\hat{\bmu}_k} f_1(\hat{\bmu}_k, \bz_k)
$$
where $f_1(\hat{\bmu}_k, \bz_k) = \frac{1}{2} \|\hat{\bmu}_k - \bar{\by}_k\|^2$.

And \eqref{eq:intro_spectrum_alg_phi} is SGD with augmented training data $\tilde{\bz}_k$:
$$
\hat{\bPhi}_{k+1}(s) = \hat{\bPhi}_k(s) - \eta_k \nabla_{\textrm{vec}(\hat{\bPhi}_k(s))} f_2(\hat{\bPhi}_k(s), \tilde{\bz}_k) 
$$
where 
$f_2(\hat{\bPhi}_k, \tilde{\bz}_k) =  \frac{1}{2} \|\hat{\bPhi}_k(s) - \left(\hat{\by}_k(s) - h(s) \hat{\bmu}_k \right)\left(\hat{\by}_k(s) - h(s) \hat{\bmu}_k \right)^\star\|_F^2$.

%
Note that $\textrm{vec}(\cdot)$ is a vectorization notation and for matrix $A$, $\|A\|_F = \|\vec{(A)}\|_2$. 

If we look into details of the algorithm formulation, both $ \bar{\by}_k $ and $\hat{\by}_k(s)$ can be calculated using a data segment of length $M$:
 $$\begin{bmatrix}\by[kK]^\top & \by[kK+1]^\top & \cdots & \by[kK+M-1]^\top  \end{bmatrix}^\top.$$
 Consequently, without loss of generality, we can compactly set
\begin{align*}
\bz_k =  \begin{bmatrix}\by[kK]^\top & \by[kK+1]^\top & \cdots &\by[kK+M-1]^\top  \end{bmatrix}^\top.
\end{align*}

More details on constrained Langevin algorithms and iterative spectrum estimators are shown in Chapter \ref{chap:constrained_Langevin} and Chapter~\ref{chap:spectrum_estimator} respectively.

\paragraph{Methods in Time Series Analysis.}

Spectral estimation and causally conditioned directed information (CCDI) estimation are well-established methods in time series analysis. As discussed above, iterative spectrum estimators studied in this thesis are closely related to SGD, representing a specific application of gradient-based algorithms within time series analysis. While spectral estimation extracts useful information from frequency-domain data, the CCDI rate uncovers the directed information flow and causal relationships between distinct stochastic processes. The primary focus in this thesis is to provide non-asymptotic performance analysis of these statistical methods given a finite data record.

Thus far, we have given the overview of the algorithms studied in this thesis.  To fully motivate the scope of this thesis, we introduce three recurring concepts central to our analysis: convex projection, mixing data, and non-asymptotic convergence analysis. Incorporating these elements into our theory forms the core contributions of this thesis.

\paragraph{Convex Projection.} In practical scenarios,  constraints on parameters are frequently imposed during the training process to maintain the stability of the algorithm and introduce proper regularization to the optimization procedure \citep{goodfellow2016deep, oymak2018learning}. The most straightforward method to enforce these constraints is via convex projection. In applied machine learning, beyond the highly intuitive terms ``weight clipping'' or ``weight clamping'' used in the context of neural networks \citep{arjovsky2017wasserstein}, the projection step appears under various names. These include ``reprojection'' in \citep{goodfellow2016deep} and ``max-norm regularization'' in \citep{srivastava2014dropout}. While other methods to handle more sophisticated constraints exist (for instance, Riemannian optimization, proximal mirror descent \citep{ghadimi2016mini}, and penalty methods \citep{lin2022complexity,alacaoglu2024complexity}), this thesis focuses exclusively on convex projection operations whenever constraints are present in the algorithms. 

\paragraph{Mixing Data.} The independent and identically distributed (IID) data assumption has enabled researchers to understand the statistical properties of SGD to a substantial level. However, in real-world applications, the data samples available for learning problems are frequently non-IID and often inherently time-dependent. 
For example, data streams from stock market \cite{onalan2009financial} and  weather forecasting are strongly time-correlated. 
Therefore, establishing theoretical convergence guarantees for algorithms trained on time-correlated data is of significant practical and theoretical importance.
%
%
To describe how dependencies between observations weaken over time, a variety of mixing data frameworks have been established, including $\alpha$-, $\beta$-, and $\phi$-mixing data (see, e.g., \cite{yu1994rates,zou2009generalization, mohri2010stability}). For a comprehensive review of the finite-time convergence of various stochastic optimization algorithms with dependent samples, see \citep{ma2022data}. 


This thesis specifically uses the class of $L$-mixing processes originally introduced by Gerencs\'er \citep{gerencser1989class}, which also quantifies how fast the dependencies between data decay over time. The $L$-mixing framework encompasses a wide variety of processes including measurements of uniformly geometrically ergodic Markov chains, autoregressive processes, and many other complex processes with time dependencies. 
We postpone the formal mathematical definition of the $L$-mixing data sequence, along with illustrative examples, to Chapter \ref{chap:relatedwork}.

\paragraph{Non-Asymptotic Convergence Analysis}
In this thesis, non-asymptotic convergence analysis is presented to provide quantitative upper bounds (or convergence rates) on the errors of algorithms or estimators. Such an error bound is typically formulated as a function of the total number of iterations of the algorithms or the number of data samples, as well as various system parameters. These parameters include the Lipschitz constant of the objective function in optimization problems, the dimension of the system, constants characterizing the properties of the enforced constraints, and constants reflecting the mixing properties of the data. 


Throughout the thesis, the terms ``non-asymptotic bound'' and ``non-asymptotic error bound'' are used interchangeably. Additionally, it is common to use the term ``convergence rate'' without specifying the non-asymptotic context. We note that sample complexity is a dual concept to the non-asymptotic convergence rate, meaning that results under these two frameworks can generally be converted to one another. More concretely:
\begin{itemize}
\item Sample complexity is a notion in finite-sample analysis, seeking to answer the question:\\
 \textit{How many data samples are required to guarantee that the system identification or ML error is small?} 
\item Non-asymptotic convergence analysis, conversely, answers the question: \\
 \textit{ How does the estimation error decay with respect to time or number of samples, and how does the error depend on the underlying properties of the system?}  
\end{itemize}

Non-asymptotic convergence analysis has received increased interest over the past decade, driven primarily by recent advancements in high-dimensional statistics. In the modern ``big data'' era, the dimensions of the data can be much larger than the number of available samples, under which traditional asymptotic theory fails to describe the convergence of the algorithms. For more details about non-asymptotic analysis within  high-dimensional statistics, see \citep{vershynin2018high,wainwright2019high}. For a review of finite-sample analysis from a control-theoretic perspective, see \citep{tsiamis2023statistical, ziemann2023tutorial}. 

Our objective is to derive non-asymptotic error bounds for practical algorithms in statistical learning. This provides rigorous safety guarantees when deploying algorithms in safety-critical systems or computationally expensive environments. In these real-world scenarios, having an infinite amount of implementation time or data samples is fundamentally unrealistic.

\section{Thesis Outline and Contributions} \label{sec:intro_contributions}

In this section, we outline the thesis and summarize the contributions of each chapter.

\noindent
\textbf{Chapter \ref{chap:relatedwork}}

The chapter presents the background of the class of $L$-mixing processes with its formal definition and a few illustrative examples. 

\noindent
\textbf{Chapter \ref{chap:projected_SGD}}

In this chapter, we present an analysis of projected SGD for non-convex losses over compact convex sets. Convergence is measured via the distance of the gradient to the Goldstein subdifferential generated by the constraints. Our proposed convergence criterion directly reduces to commonly used criteria for SGD in the unconstrained case, and we obtain convergence without requiring variance reduction.  
We obtain results for data that are IID or satisfy mixing conditions ($L$-mixing). In these cases, we derive asymptotic convergence and $O(N^{-1/3})$ non-asymptotic bounds in expectation, where $N$ is the number of steps. In the case of IID sub-Gaussian data, we obtain almost-sure asymptotic convergence and high-probability $\tilde O(N^{-1/5})$ non-asymptotic  bounds. In particular, these are the first non-asymptotic high-probability bounds for projected SGD with non-convex losses.

The chapter is based on the publication \cite{zheng2026quantitative}.


\noindent
\textbf{Chapter \ref{chap:constrained_Langevin}}

Langevin algorithms are gradient descent methods augmented with additive noise, and are widely used in Markov Chain Monte Carlo (MCMC) sampling, optimization, and ML. 
In recent years, the non-asymptotic analysis of Langevin algorithms for non-convex learning
has been extensively explored. For constrained problems with non-convex losses over a compact convex domain with IID data variables, the projected Langevin algorithm achieves a deviation of $O(T^{-1/4} (\log T)^{1/2})$ from its target distribution \cite{lamperski2021projected} in $1$-Wasserstein distance. 

In this chapter, we obtain a deviation of $O(T^{-1/2} \log T)$ in $1$-Wasserstein distance for non-convex losses with $L$-mixing data variables and polyhedral constraints (which are not necessarily bounded). This improves on the previous bound for constrained problems and matches the best-known bound for unconstrained problems.

The chapter is based on the publication \citep{zheng2022constrained}.


\noindent
\textbf{Chapter \ref{chap:spectrum_estimator}}

Spectral estimation is an important tool in time series analysis, with applications including economics, astronomy, and climatology. The asymptotic theory for non-parametric estimation is well-known but the development of non-asymptotic theory is still ongoing. 
The recent work \citep{lamperski2023nonasymptotic} obtained the first non-asymptotic error bounds on the Bartlett and Welch methods with restrictive assumptions. In this chapter, we derive non-asymptotic error bounds for both Bartlett and Welch estimators for $L$-mixing time-series data with unknown means, and the results cover the special case with known zero means. 
The class of $L$-mixing processes contains common models in time series analysis, including autoregressive processes and measurements of geometrically ergodic Markov chains. Our new error bounds are of $O(\frac{1}{\sqrt{k}})$, where $k$ is the number of data segments used in the algorithm. Such bounds are the tightest among the existing work on non-asymptotic analysis of classical spectrum estimators with or without zero-mean assumptions.

The covered material is based on the contributions \citep{zheng2025non} and \citep{zheng2025nonasymptotic}.

\noindent
\textbf{Chapter \ref{chap:directed_information}}

In this chapter, we study the non-asymptotic error bounds for CCDI rates of Gaussian Sequence.
Directed information and its causally conditioned variations are often used to measure causal influences between random processes. In practice, these quantities must be measured from data. Non-asymptotic error bounds for these estimates are known for sequences over finite alphabets, but less is known for real-valued data. This chapter examines the case in which the data are sequences of Gaussian vectors. 
We provide an explicit formula for CCDI rate based on optimal prediction and define an estimator based on this formula. We show that our estimator gives an error of order $O\left(N^{-1/2}\log(N)\right)$ with high probability, where $N$  is the total sample size.

The covered material is based on the contribution \citep{zheng2025non-b}.

\noindent
\textbf{Chapter \ref{chap:conclusion}}

The chapter summarizes the thesis and gives some future research directions.

\section{Notation}\label{sec:intro_notation}

This subsection establishes the standard notation throughout this thesis. Any special cases and additional notation will be introduced in their respective contexts as needed.

$\bbN$, $\bbZ$, $\bbR$, $\bbC$ denote the sets of non-negative integers,  integers, real numbers, and complex numbers respectively. Random variables are denoted in bold. If $\bx$ is random variable, then $\bbE[\bx]$ denotes its expected value and $\cL(\bx)$ denotes its probability law. $\|x\|$ denotes the Euclidean norm over $\bbR^n$. The probabilistic indicator function is denoted by $\indic$. (The indicator function from variational / convex analysis will be denoted by $\cI_{\cX}$.) $\bbP$ denotes probability measure. If $\cF$ and $\cG$ are $\sigma$-algebras, then $\cF \lor \cG$ denotes the $\sigma$-algebra generated by the union of $\cF$ and $\cG$.

$\Pi_{\cX}(y)$ denotes the projection of $y$ onto a convex set $\cX$, i.e., $\Pi_{\cX}(y) = \argmin_{x \in \cX} \|y -x\|$. We denote the Euclidean norm over $\bbR^n$ by $\|\cdot \|$ here. Note that throughout this thesis, there are several different notational conventions denoting the Euclidean norm, please refer to the notation defined in each chapter.

The boundary of $\cX$ is denoted as $ \partial\cX$, the normal cone of $\cX$ at a point $x$ is denoted by $N_{\cX}(x)$, the tangent cone of $\cX$ at a point $x$ is denoted by $T_{\cX}(x)$. $N_{\cX}(x) = \{ \phi \vert \phi^\top x \ge \phi^\top z, \; \forall z \in \cX \}$. $T_{\cX}(x) = \{ t(y-x)\vert  y \in \cX, \; t \ge 0\}$.




IID stands for independent, identically distributed. We denote the floor function of $x \in \bbR$ by $\floor{x} \coloneqq \max\{n \in \bbZ \vert n \le x\}$.

We define the asymptotic notations as below:
\begin{itemize}
\item $f(n) = O(g(n))$ if there exist positive constants $c$ and $n_0$ such that $0 \le f(n) \le c g(n)$ for all $n \ge n_0$.  $\tilde{O}(\cdot)$ is a variant of $O(\cdot)$ that ignores logarithmic factors.
\item $f(n) = \Theta(g(n))$ if there exist positive constants $c_1$, $c_2$ and $n_0$ such that $0 \le c_1 g(n) \le f(n) \le c_2 g(n)$ for all $n \ge n_0$. In this case, we say $f(n)$ is of order $g(n)$.
\item $f(n) = \Omega(g(n))$ if there exist positive constants $c$ and $n_0$ such that $0 \le c g(n) \le f(n)$ for all $n \ge n_0$.
\end{itemize}

\chapter{Background and  Related Work} \label{chap:relatedwork}
In this chapter, we give the background on the class of $L$-mixing processes and then provide an overview of related work for the topics discussed in the later chapters.

\section{Background of the Class of $L$-mixing Processes} \label{sec:intro_Lmixing}

In the thesis, one of the main contribution is considering the training data to be the class of $L$-mixing processes in the convergence analysis. In this section, we introduce the class of $L$-mixing processes with generality and present some relevant background. We defer some specific details on the relevant $L$-mixing properties to Chapter~\ref{chap:spectrum_estimator}. 

The class of $L$-mixing processes was introduced in \cite{gerencser1989class} and gives a means to quantitatively measure how the dependencies between data decay over time. It has been used to quantify the time-correlation in stochastic optimization in recent years (see \cite{barkhagen2021stochastic,chau2021stochastic}). It contains a wide variety of processes, including measurements of geometrically ergodic Markov chains \cite{gerencser2002new}, which are suitable to model various types of stable nonlinear stochastic systems. Furthermore, the class of $L$-mixing processes is closed under a variety of operations. In particular, $L$-mixing random variables result in another $L$-mixing sequence after passing through a stable, causal linear filter (see Chapter \ref{chap:spectrum_estimator}). Therefore, the class of $L$-mixing processes contains a wide variety of data streams from system identification and time series analysis.

In this thesis, Chapter \ref{chap:projected_SGD} and Chapter \ref{chap:constrained_Langevin} use discrete-time $L$-mixing random variables directly, while Chapter \ref{chap:spectrum_estimator} defines the discrete $L$-mixing data by changing from its definition in continuous time. In this section, we will only introduce the discrete-time definition. The continuous-time definition and how it changes to the discrete-time definition will be shown in Chapter~\ref{chap:spectrum_estimator}.

We define the discrete-time $L$-mixing processes below.
Let $\cF = (\cF_k)_{k \ge 0}$ be an increasing family of $\sigma$-algebras and let $\cF^+ = (\cF_k^+)_{k \ge 0}$ be a decreasing family of $\sigma$-algebras such that $\cF_k$ and $\cF^+_k$ are independent for all $k \ge 0$. 
A discrete-time stochastic process $\bz_k$ is called $L$-mixing with respect to $(\cF, \cF^+)$ if 
\begin{enumerate}[label={C\thechapter.\arabic*)}, ref={C\thechapter.\arabic*}]
  \item $\bz_k$ is $\cF_k$-measurable for all integers $k \ge 0$,
  \item $\cM_m(\bz) \coloneqq \sup_{k \ge 0 } \bbE^{1/m} \left[\|\bz_k\|^m\right] < \infty$ for all $m\ge 1$, \label{condition:Mbounded}
  \item $\Psi_m(\bz) \coloneqq \sum_{\tau = 0}^\infty \psi_m(\tau, \bz) < \infty$ for all integers $k \ge 1$ and all $m\ge 1$,\\
  where $\psi_m(\tau, \bz) = \sup_{k \ge \tau} \bbE^{1/m}\left[\left\| \bz_k - \bbE[\bz_k \vert \cF^+_{k -\tau}]\right\|^m \right]$. \label{condition:mixing}
\end{enumerate}

The value of $\Psi_m(\bz)$ measures how fast the time-dependence between data decays. Additionally, the definition above can be extended to parameter dependent processes naturally. See details in \citep{gerencser2002new}.

\begin{figure}[htbp]
    \centering
    \begin{subfigure}[t]{0.27\textwidth} 
        \includegraphics[width= \linewidth]{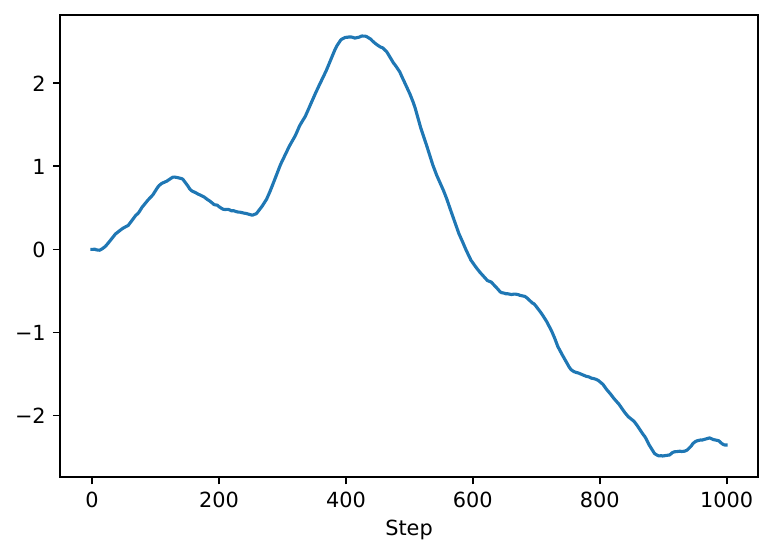} 
        \caption{\small Original}
        \label{fig:subfigA}
    \end{subfigure}
    \hspace{10pt}
    \begin{subfigure}[t]{0.27\textwidth}
        \includegraphics[width= \linewidth]{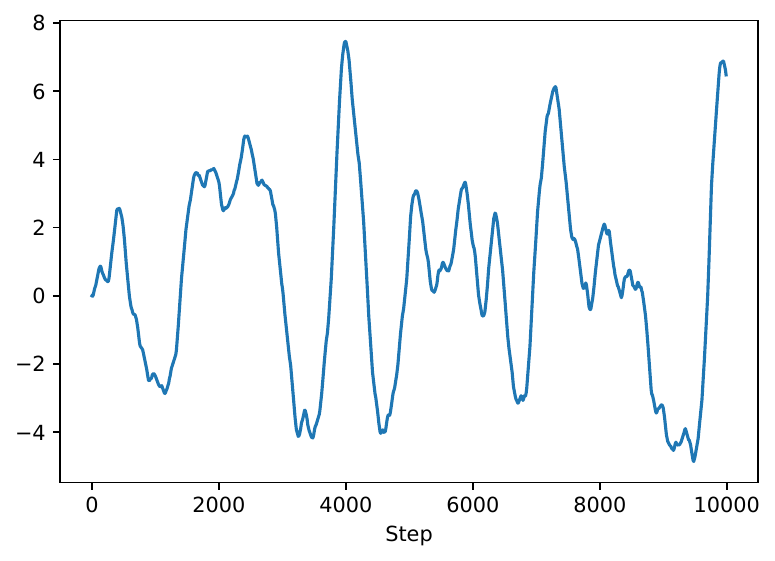}
        \caption{\small Downsampled by 10}
        \label{fig:subfigB}
    \end{subfigure}
    \hspace{10pt}
    \begin{subfigure}[t]{0.27\textwidth}
        \includegraphics[width= \linewidth]{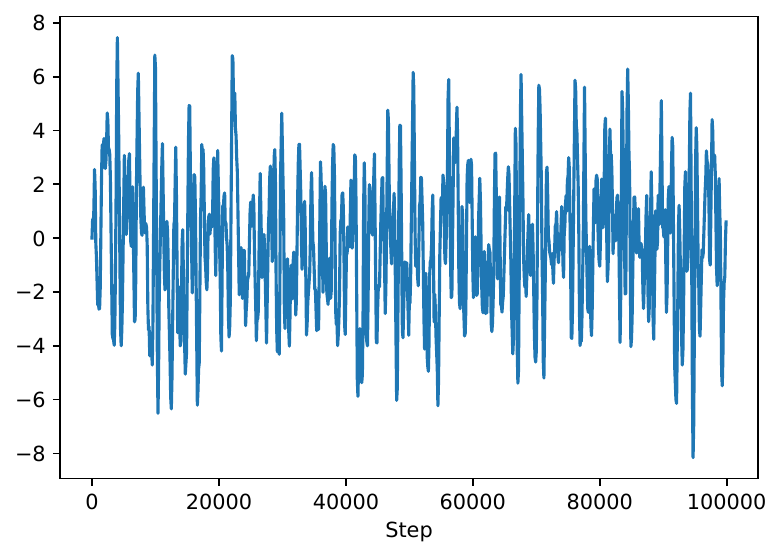}
        
        \caption{\small Downsampled by 100}
        \label{fig:subfigC}
    \end{subfigure}
    \caption{Illustration of samples from a simple harmonic oscillator with noise.}
    \label{fig:oscillator}
\end{figure}

Next, we show some intuition behind $L$-mixing processes. In Figure \ref{fig:oscillator}, we plot the samples simulated from a simple harmonic oscillator with Gaussian noise, which can be shown to be $L$-mixing.
 All plots show 1000 data points but cover different ranges of time. The data looks more and more like white noise (uncorrelated) when we look at data across a longer time duration, which illustrates the decay of the time correlation between data over time. 

Further, we show another example of the $L$-mixing process in the following.
\begin{example}
The measurements from the stable order-1 autoregressive (AR(1)) model \eqref{eq:ARmodel1} is $L$-mixing.
\begin{align}
\label{eq:ARmodel1}
    \bz_{k+1} = \alpha \bz_{k} + \boldsymbol{\xi}_{k+1}
\end{align}
where $\alpha$ is a constant with $\left| \alpha \right|<1$ and for all  $k\in \bbZ$, $\boldsymbol{\xi}_k$ are IID standard Gaussian random variables and $\bz_k \in \cZ$, where $\cZ=\bbR$ in this case. It can be observed from \eqref{eq:ARmodel1} that 
\begin{align}
\label{eq:ARmodel2}
    \bz_k = \sum_{j=0}^\infty \alpha^j \boldsymbol{\xi}_{k-j}.
\end{align}

Then, if we specify $\cF_k = \sigma \{ \bxi_i: i\le k\}$ and $\cF_k^+ = \sigma \{ \bxi_i: i> k\}$, it can be verified that $\bz_k$ satisfies \ref{condition:Mbounded} and \ref{condition:mixing}, and is therefore an $L$-mixing process.
\end{example}

Note in \cite{gerencser1989class}, several random processes are shown to be $L$-mixing. Interested readers can refer to the original paper. 


\section{Related Work}

\subsection{Projected Stochastic Gradient Descent}

Stochastic gradient descent and its variants have a plethora of applications in machine learning. See e.g. \citep{bottou2018optimization,mcmahan2013ad,koren2009matrix,koren2021advances,zinkevich2010parallelized, zinkevich2003online,goodfellow2016deep}. Projected SGD is commonly employed for stabilization and regularization in  machine learning and neural networks, \citep{goodfellow2016deep, oymak2018learning}, though often under different names. For example,  the projection scheme is called ``reprojection" in \citep{goodfellow2016deep} and a specific variant is called ``max-norm regularization" in \citep{srivastava2014dropout}. 

Due to its practical significance, a large body of literature has examined projected SGD and generalized families of algorithms that include projected SGD. We review work on asymptotic convergence and non-asymptotic bounds for non-convex problems next.  

Asymptotic convergence for projected SGD with non-convex objectives has a long history, with proofs dating back to at least \citep{ermol1998stochastic,ermoliev2003solution}. More recent work on asymptotic properties of projected SGD and its generalizations, such as proximal gradients, includes \citep{davis2020stochastic,bianchi2022convergence,majewski2018analysis,nguyen2023stochastic,josz2024proximal,duchi2018stochastic,asi2019stochastic,asi2019importance,li2022unified}. These works, and Chapter~\ref{chap:projected_SGD} of this thesis, are largely based on continuous-time approximation methods described in \citep{kushner2003stochastic,borkar2023stochastic,benaim2006dynamics}.

Non-asymptotic bounds in expectation, measured with respect to Moreau envelopes and related measures, are given for IID data, $\bz_k$, in \citep{davis2019stochastic,deng2021minibatch,zhu2023unified,gao2024stochastic,alacaoglu2020convergence,davis2025stochastic,fatkhullin2025can} and dependent data under mixing conditions in \citep{alacaoglu2023convergence}. Non-asymptotic bounds in expectation, measured special variants of the proximal gradient mapping are given in \citep{ghadimi2016mini,lan2024projected} with similar measures used in \citep{he2025non,xie2025tackling}.

We will show in Section~\ref{sec:convergence_criterion_sgd} that the Moreau envelope measure from \citep{davis2019stochastic} and subsequent works do not reduce to the gradient norm, $\|\nabla \bar{f}(x)\|$, in the unconstrained case, which is arguably the most common measure for non-convex unconstrained problems. In contrast, we will show that measures from \citep{ghadimi2016mini} and related works do reduce to $\|\nabla \bar{f}(x)\|$, but result in a non-shrinking term that can only be mitigated by variance reduction methods, such as mini-batching. 

For convex losses, the convergence theory for projected SGD is more mature, with overviews given in \citep{hazan2016introduction,shalev2014understanding}. 

Beyond projected SGD and generalizations, a variety of alternative methods for enforcing constraints in stochastic optimization have been proposed. These include penalty methods \citep{lin2022complexity,alacaoglu2024complexity}, Frank-Wolfe methods \citep{reddi2016stochastic,lacoste2016convergence}, and Lagrangian methods \citep{papadimitriou2025stochastic}.

\subsection{Langevin Algorithms}


Langevin algorithms can be viewed as the simulation of Langevin dynamics  from statistical physics \citep{coffey2012langevin}. They  have been widely studied for Markov Chain Monte Carlo (MCMC) sampling \citep{roberts1996exponential}, non-convex optimization \citep{gelfand1991recursive,borkar1999strong} and machine learning \citep{welling2011bayesian}. In the statistical community, Langevin methods are used to resolve the difficulty of exact sampling from a high dimensional distribution. For non-convex optimization, the additive noise assists the algorithms to escape from local minima and saddles. Since many modern technical challenges can be cast as sampling and optimization problems, Langevin algorithms are a potential choice for the areas of adaptive control, deep neural networks, reinforcement learning, time series analysis, image processing and so on \citep{lekang2021wasserstein_accepted,barkhagen2021stochastic, chau2019stochastic}.  

In recent years, the non-asymptotic analysis of Langevin algorithms has been extensively studied. The discussion below reviews theoretical studies of Langevin algorithms for MCMC sampling, optimization, and learning.

The non-asymptotic analysis of Langevin algorithms for approximate sampling \\(Langevin Monte Carlo, or LMC) began with \citep{dalalyan2012sparse,dalalyan2017theoretical}, with more recent relevant work given in \citep{durmus2017nonasymptotic,barkhagen2021stochastic,chau2019stochastic,ma2019sampling,majka2018non, wang2020fast, zou2021faster, li2021sqrt, erdogdu2022convergence, balasubramanian2022towards, nguyen2021unadjusted,lehec2021langevin, chewi2021analysis}. Most works on LMC consider log-concave target distributions, though there exists some work relaxing log-concavity \citep{majka2018non,chau2019stochastic,wang2020fast,nguyen2021unadjusted,chewi2021analysis} and smoothness of the target distribution \citep{nguyen2021unadjusted,lehec2021langevin, chewi2021analysis}. Most LMC work focuses on the unconstrained case.

Constrained problems are less studied, but a variety of works have begun to address constraints in recent years. 
The work \citep{bubeck2015finite,bubeck2018sampling} analyzes the case of log-concave distributions with samples constrained to a convex, compact set. 
Other methods derived from optimization have been introduced to handle constraints, such as  mirror descent \citep{ahn2020efficient,hsieh2018mirrored,zhang2020wasserstein,krichene2017acceleration} and proximal methods \citep{brosse2017sampling}.

Pioneering work on non-asymptotic analysis of Langevin algorithms for unconstrained non-convex optimization with IID external data variables was given in \citep{raginsky2017non}, which was motivated by machine learning applications \citep{welling2011bayesian}. Since then, numerous improvements and variations on unconstrained Langevin algorithms for non-convex optimization have been reported \citep{chau2019stochastic, xu2018global,erdogdu2018global,cheng2018sharp,chen2020stationary}. 

The work \cite{vempala2019rapid} examines the Unadjusted Langevin Algorithms without convexity assumption of the objective function and achieves a convergence guarantee in Kullback-Leibler (KL) divergence assuming that the target distribution satisfies a log-Sobolev inequality. However, KL divergence is infinite with a deterministic initialization. To mitigate this pitfall, our work measures the convergence bound in 1-Wasserstein distance, which allows the initial condition to be deterministic.

The first  analysis of Langevin algorithms for non-convex optimization with IID external variables constrained to compact convex sets is given in \citep{lamperski2021projected}, and builds upon \citep{bubeck2015finite, bubeck2018sampling}.
However, the convergence rate derived in \citep{lamperski2021projected} is rather slow since it uses a loose result on Skorokhod problems in \citep{tanaka1979stochastic}. Recent work of \citep{sato2022convergence} obtains  $\epsilon$-suboptimality guarantees in $\tilde O(\epsilon^{-1/3})$. However, some extra work would be required to give a direct comparison with the current work, as the results in \citep{sato2022convergence} depend additionally on the spectral gap, which is not computed here.

Most convergence analyses for constrained non-convex optimization require no constraints or bounded constraint sets and IID external random variables or no external variables. In practice, the boundedness of constraint sets and the dependence of external variables do not always hold. The work \citep{chau2019stochastic} gives non-asymptotic bounds with $L$-mixing external variables and non-convex losses, which achieves tight performance guarantees in the unconstrained case. 
In contrast, Chapter~\ref{chap:constrained_Langevin} of this thesis gets a tight convergence bound (up to logarithmic factors) with $L$-mixing data streams and applies to arbitrary polyhedral constraints, which may be unbounded.

\subsection{Classical Spectrum Estimators}

Spectral estimation is widely used in signal processing and control systems. The central objective of spectrum estimation is to estimate the power spectral density of a signal, given a finite data record. Spectrum estimators can be primarily classified into parametric (modern) and non-parametric (classical) methods \cite{stoica2005spectral}.
Parametric methods include ARMA and state space models. Fitting parametric model requires knowledge or  assumptions about the process,  such as autoregressive order.
Non-parametric methods include periodograms, the Blackman-Tukey method, the Bartlett method, and the Welch method. Non-parametric approaches can be more robust when little is known about the target system, since only the definition of power spectral density is used \citep{stoica2005spectral}.

The asymptotic analysis of spectral estimation, in which the length of the time series goes to infinity, has reached a substantial level of maturity (see, e.g. \cite{brockwell1991time, brillinger2001time, stoica2005spectral, liu2010asymptotics, zhang2021convergence}). 
Non-asymptotic theory aims to remove the assumption of asymptotically many data samples, but is less developed. For parametric estimators,
non-asymptotic analysis has been widely studied. In particular, the non-asymptotic results for autoregressive models have been established since the early 2000s \cite{goldenshluger2001nonasymptotic}. In addition, in dynamic system identification, non-asymptotic error bounds are presented in \cite{hardt2018gradient,sarkar2019finite,oymak2019non,tsiamis2019finite,lee2020non}. In contrast, non-asymptotic analysis for non-parametric estimators is less developed. Existing non-asymptotic analysis of non-parametric spectral estimators includes the work \cite{fiecas2019spectral} on smoothed periodograms, variations on Blackman-Tukey estimators in \cite{zhang2021convergence,veedu2021topology}, and \cite{doddi2022efficient} on Wiener filters. The most closely related work is \cite{lamperski2023nonasymptotic}, which gives a framework for deriving error bounds for a family of estimators including Bartlett, Welch, and Blackman-Tukey estimators, albeit under rather restrictive assumptions including zero-mean assumption.

\subsection{Causally Conditioned Directed Information Rates}

Directed information (DI) measures the direction of the information flow in  coupled dynamical systems. 
Over the years, directed information has been widely used for diverse areas including networked control systems \citep{tanaka2017lqg,tanaka2017directed}, econometrics \citep{permuter2011interpretations,etesami2017econometric}, neuroscience \citep{quinn2011estimating,tsur2023neural}, genetics \citep{rao2007using,rao2007motif}, and social sciences \citep{ver2012information}.

The idea of directed information originated from the work of \citep{marko1973bidirectional} in the context of bidirectional communication theory. Based on these ideas, \citep{massey1990causality} introduced the definition of directed information for a communication channel with feedback. 
Causally conditioned directed information was introduced in \citep{kramer1998directed}, and can be viewed as generalization of directed information.

Another information measure closely related to DI, and commonly studied in physics, is transfer entropy \citep{geweke1982measurement, schreiber2000measuring,barnett2009granger, hempel2024simple}. 


The review \citep{amblard2012relation} points out that tools from directed information theory can be naturally used to measure  Granger causality \citep{granger1969investigating}. In particular,  it is shown in \citep{amblard2011directed} that  DI theory can be used to study Granger causality graphs of time series. In particular, linear Granger causality and DI are equivalent for jointly Gaussian processes \citep{quinn2015directed,hempel2024simple,amblard2012relation}. 

There have been extensive studies on using directed information to determine the structure of networked stochastic dynamic systems \citep{quinn2011equivalence,quinn2015directed,quinn2017bounded,young2021inferring,subramanian2021effects,etesami2014directed,etesami2017econometric,wang2018relationship,divernois2024analysis,etesami2023modeling,hempel2024simple}.  




For sequences over finite alphabets, non-asymptotic error bounds for directed information and causally conditioned variants were given in \cite{jiao2013universal,quinn2015directed}. However, no non-asymptotic bounds are known for data from infinite sets. 


\chapter{A New Convergence Criterion for Projected Stochastic Gradient Descent}
\label{chap:projected_SGD}

In this chapter, we present an analysis of projected SGD with performance measured by distance of $-\nabla \bar{f}(x)$ to the Goldstein subdifferential, \citep{goldstein1977optimization}, associated with the constraints. Unlike Moreau envelope measures, our measure reduces to $\|\nabla \bar{f}(x)\|$ in the unconstrained case, and unlike the proximal gradient mapping measures from \citep{ghadimi2016mini}, we can show convergence without variance reduction / mini-batching. 

For IID and $L$-mixing data, $\bz_k$, we show that our proposed measure converges asymptotically to $0$ in expectation under stochastic approximation step size conditions. For fixed step sizes, we give a non-asymptotic bound in expectation of $O(N^{-1/3})$, where $N$ is the number of steps. Currently, our bound is weaker than the $O(N^{-1/2})$ bound obtained with respect to the Moreau envelope in \citep{davis2019stochastic}. More work is required to determine if this is due to a fundamental difference in the measures, or a limitation of the current analysis.

For IID sub-Gaussian data, we show that our measure converges asymptotically to $0$ with probability $1$ under stochastic approximation step size conditions. For fixed step sizes, we give a non-asymptotic bound of $\tilde O(N^{-1/5})$, which holds with high probability. In particular, these are the first non-asymptotic high probability bounds for projected SGD with non-convex losses.  

The rest of the chapter is organized as follows. In Section \ref{sec:setup_projectedSGD}, we present preliminaries to define the problem. Section~\ref{sec:main_results_sgd} describes the continuous-time approximation technique and gives the main results. 
The discussion on existing convergence criteria is presented in Section~\ref{sec:convergence_criterion_sgd}.
Conclusion is given in Section~\ref{sec:conclusion_sgd}. The content of this chapter is largely based on the publication \cite{zheng2026quantitative}.

\section{Problem Setup} \label{sec:setup_projectedSGD}

\subsection{Notation and Terminology}

In addition to the notation defined in Section~\ref{sec:intro_notation}, we define the following notation.

The Euclidean distance of $y$ to the set $\cX$ is denoted by $\dist(y,\cX)$. 
Let $osc(\bar{f})$ denote the oscillation of a bounded function $\bar{f}$, which is defined by $osc(\bar{f}) = \sup_{x, x' \in \cX} |\bar{f}(x) - \bar{f}(x')|$.


\subsection{Projected SGD}

Assume that the initial value of $\bx_0 \in \cX$ is independent of $\bz_i$ for all $i \in \bbN$. Projected SGD is the algorithm: 
\begin{align} \label{eq:projected_SGD}
   \bx_{k+1} = \Pi_{\cX} \left(\bx_k  - \alpha_k \nabla_x f(\bx_k, \bz_k)  \right)
\end{align}
where $\alpha_k$ is the step size. Our main result holds for any deterministic step size sequence with $0<\alpha_k\le \frac{1}{2}$. We also describe special cases of constant step size, $\alpha_k=\alpha$, and standard stochastic approximation conditions:
\begin{equation}
  \sum_{k=0}^\infty \alpha_k =\infty , \hspace{30pt} \sum_{k=0}^\infty \alpha_k^2 < \infty.
\end{equation}

\subsection{Approximate Stationarity via the Goldstein Subdifferential}
The Goldstein subdifferential is a relaxed version of the Clarke subdifferential and is widely used in nonsmooth optimization. It was first introduced in \citep{goldstein1977optimization} and has been used for measuring the stationarity for optimization algorithms, e.g. \citep{davis2022gradient,zhang2020complexity}.

Let $\cX$ denote a closed convex set. If $\cI_{\cX}$ is the corresponding convex indicator function:
$$
\cI_{\cX}(x)=\begin{cases}
  0 & x\in \cX \\
  +\infty & x\notin \cX,
\end{cases}
$$
then the Clarke subdifferential reduces to the standard convex subdifferential, and corresponds to the normal cone:
$$
\overline{\partial} \cI_{\cX}(x)=\partial\cI_{\cX}(x)=N_{\cX}(x).
$$

See \cite{rockafellar2009variational} for details on these definitions. 

For $\epsilon >0$, the Goldstein subdifferential is defined in terms of the Clarke subdifferential by:
$$
\overline{\partial}_{\epsilon}g(x)=\mathrm{conv}\left(\bigcup_{\|y-x\|\le \epsilon} \overline{\partial}g(y) \right).
$$
Thus, in the simple case that $g=\cI_{\cX}$, we have 
$$
\overline{\partial}_{\epsilon}\cI_{\cX}(x)= \mathrm{conv}\left(\bigcup_{\|y-x\|\le \epsilon} N_{\cX}(y) \right).
$$

The standard first-order necessary optimality conditions give that if $x$ is a local minimizer of $\bar{f}$ then $-\nabla \bar f(x)\in N_{\cX}(x)$. This occurs if and only if $\dist(-\nabla \bar{f}(x),\overline{\partial}\cI_{\cX}(x))=0.$ In this work, we will bound the relaxed stationarity measure, $\dist(-\nabla\bar f(x),\overline{\partial}_{\epsilon}\cI_{\cX}(x))$. 

\subsection{Assumptions}

\paragraph{General Assumptions.}

For the rest of the chapter, $\cX$ denotes a compact convex subset of $\bbR^n$ of diameter $D$ which contains a ball of radius $r>0$ around the origin. 
Assume that for each $z$, $\nabla_x f(x,z)$ is $\ell$-Lipschitz in both $x$ and $z$, i.e. $\|\nabla_x f(x_1, z) - \nabla_x f(x_2, z)\| \le \ell \|x_1 - x_2\|$ and $\|\nabla_x f(x, z_1) - \nabla_x f(x, z_2)\| \le \ell \|z_1 - z_2\|$. This implies that $\| \nabla \bar{f}(x_1) - \nabla \bar{f}(x_2) \| \le \ell \|x_1 - x_2\|$, $\|\nabla \bar{f}(x)\| \le u $ where $u \le \|\nabla \bar{f}(0)\| + \ell D$ as well as $osc(\bar{f}) \le  D u$.

Note that without further specification in this chapter, we simply use $\nabla f(x,z)$ to indicate $\nabla_x f(x,z)$.

\noindent
\paragraph{Assumptions on the external random variables $\bz_k$.}

In this work, we present the convergence bound under different assumptions on the external random variables $\bz_k \in \cZ$:

\begin{enumerate}[label={A\thechapter.\arabic*)}, ref={A\thechapter.\arabic*}]
  \item $\nabla f(x, \bz_k)=\nabla \bar{f}(x)+\bz_k$,  where $\bz_k$ are IID zero mean sub-Gaussian random vectors, independent of the initial state, $\bx_0$. Specifically,  there exists a number $\hat{\sigma} > 0$ such that for all $v \in \bbR^n$, the following bound holds: \label{assumption:sub-Gaussian} 
  \begin{align} \label{eq:sub-Gaussian}
    \bbE\left[e^{v^\top \bz}\right] \le e^{\frac{1}{2} \hat{\sigma}^2 \|v\|^2}.
  \end{align}    
  \item $\bbE\left[\|\nabla f(x, \bz_k) - \nabla \bar{f}(x)\|^2\right] \le \sigma^2$ \label{assumption:bounded_var} and $\bz_k$ are independent for all $k \in \bbN$.
  \item $\bz_k$ is $L$-mixing processes with respect to $(\cF, \cF^+)$, independent of the initial state, $\bx_0$. Recall that the discrete-time definition of $L$-mixing processes was shown in Section~\ref{sec:intro_Lmixing}. \label{assumption:L-mixing} 
\end{enumerate}

Note that \ref{assumption:sub-Gaussian} is a special case of both \ref{assumption:bounded_var} and  \ref{assumption:L-mixing}. Indeed, using that $\bbE[(e_i^\top \bz)^2]\le \hat\sigma^2$ for each standard basis vector, $e_i$, gives that $\bbE[\|\bz\|^2]\le n \hat\sigma^2$. To see that \ref{assumption:L-mixing} holds,  we can set $\cF_k = \sigma\left(\{\bz_0,\ldots,\bz_k\}\right)$ and $\cF_k^+=\sigma\left(\{\bz_{k+1},\bz_{k+2},\ldots\}\right)$. Then we can bound the moments via bounds on the moment generating function, noting that for all $m\ge 1$: $\Psi_m(\bz)=\psi_m(0,\bz)$. In particular, $\Psi_2(\bz)\le \sqrt{n}\hat \sigma$. 

\section{Approximation and Main Results} \label{sec:main_results_sgd}

In this section, we present the continuous-time approximation of the algorithm via ordinary differential equations (ODEs).
Then, we present the main results under our proposed convergence criterion. More discussion on convergence criteria is shown in Section \ref{sec:convergence_criterion_sgd}.

\subsection{Continuous-Time Approximation} \label{sub:preliminaries}
The following lemma is the key to the application of ODE method to approximate the discrete-time processes with continuous-time processes. Recall that $T_{\cX}(x)$ in the lemma below is the tangent cone of $\cX$ at a point $x$ (i.e., $T_{\cX}(x) = \{t(y-x) \vert  y \in\cX, t \ge0\}$).

\begin{lemma} \label{lem:proj_tangent_cone}
{\it  For  all $x \in \cX$, $g \in \bbR^n$, the following holds:
  \begin{align*}
    \lim_{\alpha \downarrow 0} \frac{\Pi_{\cX}(x +\alpha g) - x}{\alpha} = \Pi_{T_{\cX}(x)} (g)
  \end{align*} 
}
\end{lemma} 
This result appears in \citep{calamai1987projected, mccormick1972gradient} and the corresponding proof can be found in Proposition 2 of \citep{mccormick1972gradient}. 

Lemma \ref{lem:proj_tangent_cone} implies that projected SGD can be viewed as a constrained stochastic Euler approximation to the following ODE:
\begin{align} \label{eq:x_C}
  \frac{d}{dt} \bx_t^C = \Pi_{T_{\cX}(\bx_t^C)}(- \nabla \bar{f}(\bx_t^C)).
\end{align}
Note $\bx^C$ is called the \textit{continuous} process in the rest of the chapter.

Let $\tau_k = \sum_{j=0}^{k-1}\alpha_j$, which measures the total amount of continuous time that has been simulated prior to the computation of $\bx_k$. 
To analyze projected SGD in terms of continuous-time processes, we let $\bx_t^A$ denote the iterates of \eqref{eq:projected_SGD} embedded into continuous-time as:
$$
\bx_{t}^A = \bx_k \quad \textrm{if } t\in [\tau_k,\tau_{k+1}).
$$

\begin{figure}[ht]
\centering
\begin{minipage}[b]{.45\textwidth}
  \centering
\includegraphics[width=\textwidth]{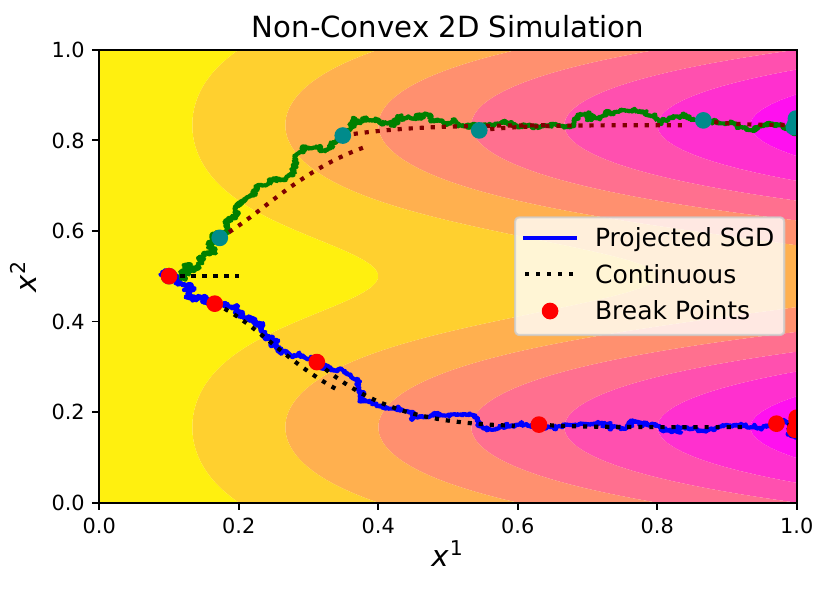}
\end{minipage}
\begin{minipage}[b]{.45\textwidth}
  \centering
\includegraphics[width=.95\textwidth]{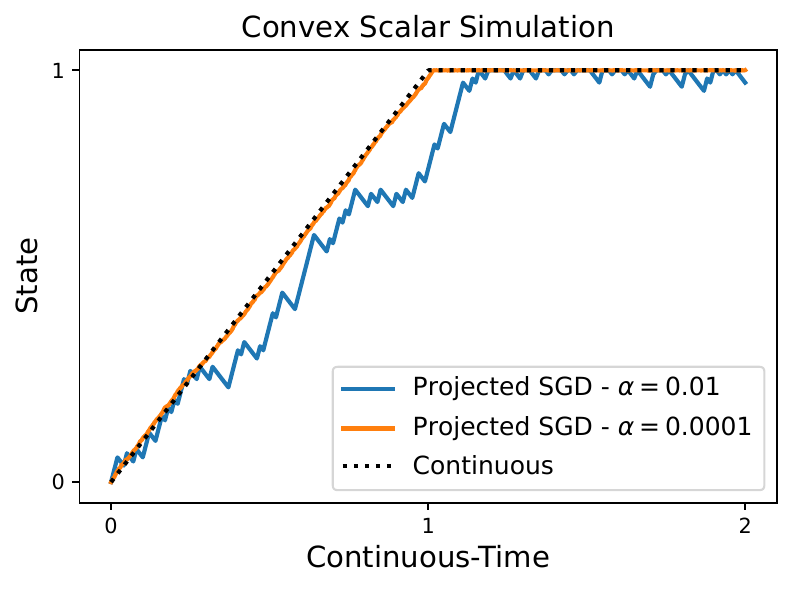}
\end{minipage}
\caption{\label{fig:simulations} {\bf Simulations.} The left shows two runs of projected SGD for a non-convex system from the same starting point. The combination of stochasticity and non-convexity implies that two trajectories with the same starting point can diverge over time. Here, the solid lines show the result of projected SGD, the dotted lines show the continuous-time approximations, and the filled circles indicate the break points. The right shows two runs of projected SGD on a convex scalar problem. With small step size, $\alpha=0.0001$, the trajectory converges to a small region near the optimal solution. However, some common convergence measures for constrained problems amplify the small fluctuations. } 
\end{figure} 

As seen in Fig.~\ref{fig:simulations}, projected SGD and its continuous-time approximation can drift apart due to instabilities. So, for our convergence analysis, we will construct a sequence of restarted continuous-time processes, defined as follows.

For a fixed number of iterates, $N$, define break points by:
\begin{align*}
  s_0 &= 0 \\
  s_{i+1}&=  \max\{\tau_j \vert \tau_j - s_i \le 1, 0 \le \tau_j \le \tau_N \} \textrm{ if } s_i<\tau_N.
\end{align*}

Then, for 
 $t \in [s_i, s_{i+1}]$, set:
\begin{align*}
  \frac{d}{dt} \bx_t^{C_i} &= \Pi_{T_{\cX}(\bx_t^{C_i})}(- \nabla \bar{f}(\bx_t^{C_i}))\\
  \bx_{s_i}^{C_i} &= \bx_{s_i}^A.
\end{align*}

For compact notation, define $\bx_t^J$ to be the process that jumps between the continuous processes: $\bx_t^J=\bx_t^{C_{i}}$ when $t\in [s_i,s_{i+1})$.

For $k\ge 0$, let 
$$
\boldb_k = \sup_{t\in [\tau_k,\tau_{k+1})}\|\bx_t^J-\bx_{\tau_k}^A\|.
$$

Denote $\chi(N) = \max\{ i \vert  s_i < \tau_N \}$ so that  $s_{\chi(N)+1} =\tau_N$.  Then the total number of subintervals partitioning the interval $[0,\tau_N]$ is $\chi(N)+1$. Let $\cK(i)$ denote the value of $j$  such that $ \tau_j = s_i$, and let $\zeta(j)$ denote the value of $i$ such that $\cK(i)\le j<\cK(i+1)$.

Assume that $\alpha_k \le \frac{1}{2}$ for all $k \in [0,N-1]$. Then for any $i \in [0, \chi(N)-1]$, there exists $j \in [0, N-1]$ s.t. $s_{i+1} =\tau_j \le s_i +1 \le \tau_{j+1} = \tau_j + \alpha_j \le \tau_j + \frac{1}{2}$, which implies that $s_i + \frac{1}{2} \le s_{i+1} \le s_i +1 $, i.e. $\frac{1}{2} \le s_{i+1}- s_i \le 1$. The last interval is $[s_{\chi(N)}, s_{\chi(N)+1}]$ whose length is at most $1$, but is  not necessarily greater than $\frac{1}{2}$. 

\begin{figure}[ht]
  \centering

  \begin{minipage}{0.9\textwidth}
      \centering
      \includegraphics[width=\linewidth]{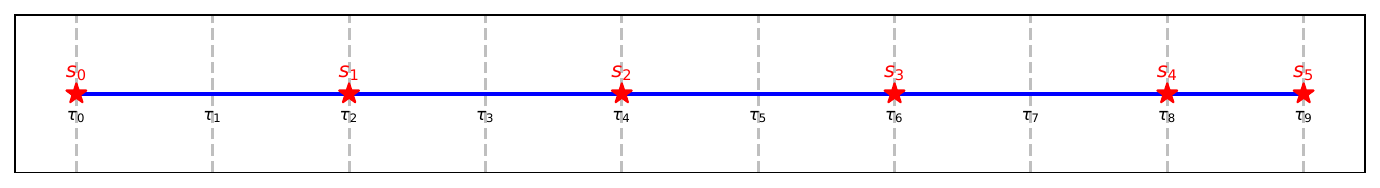}
      \par{(a) Constant Step Size}
  \end{minipage}

  \vspace{0.3cm} 

  \begin{minipage}{0.9\textwidth}
      \centering
      \includegraphics[width=\linewidth]{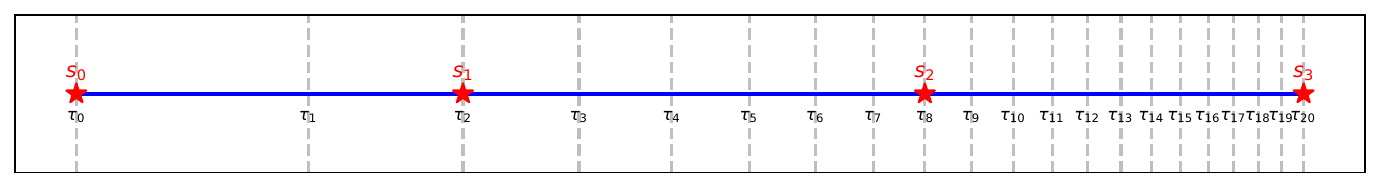}
      \par{(b) Diminishing Step Size}
  \end{minipage}

  \caption{Demonstration of the construction of subintervals $[s_i, s_{i+1}]$.}
  \label{fig:main}
\end{figure}

Figure~\ref{fig:main}  shows the partitions of the interval $[0,\tau_N]$ for constant step size and diminishing step size according to the construction rules above. For constant step size, set $\alpha = \frac{3}{8}$ and $N=9$, the interval $[0,\tau_N]$ is partitioned into 5 subintervals. For diminishing step size, set $\alpha_k = \frac{1}{k+2}$ and $N=20$, the interval $[0,\tau_N]$ is partitioned into 3 subintervals.

In the results below, we will use the following constants:
\const{const_sum_sq}
\const{const_max_sq_root}

\const{const_sum_sq_high_prob}
\const{const_max_high_prob_1}
\const{const_max_high_prob_2}
\const{const_general_1}
\const{const_general_2}
\begin{subequations}
  \label{eq:constants}
\begin{align}
  c_{\ref{const_sum_sq}}&=\begin{cases}
    e^{\ell} \sqrt{n} \hat\sigma & \textrm{Under Assumption }\ref{assumption:sub-Gaussian} \\
    e^{\ell} \sigma & \textrm{Under Assumption }\ref{assumption:bounded_var} \\
    2 \ell e^{\ell} \Psi_2(\bz) & \textrm{Under Assumption } \ref{assumption:L-mixing}
  \end{cases} \\
    c_{\ref{const_max_sq_root}}&= \left( u + \sqrt{2 r^{-1}u (Du+D^2)} \right)e^{\ell} \\
    c_{\ref{const_sum_sq_high_prob}}&= 2\sqrt{2}e^{2\ell} \hat\sigma D  \\
    c_{\ref{const_max_high_prob_1}}&= 4e^{2\ell}\hat\sigma^2 \\
    c_{\ref{const_max_high_prob_2}}&=e^{2\ell}(n+1) \hat \sigma^2 
\end{align}
\end{subequations}

\begin{align*}
\end{align*}

The following lemma gives bounds in expectation and with high probability on the deviations of the algorithm from the jumping continuous process $\|\bx_t^A-\bx_t^J\|$. It is proved in Appendix~\ref{app:supporting_lemmas}.

\begin{lemma} \label{lem:x_A2C_b}
  {\it
  Assume that $0 < \alpha_k \le \frac{1}{2}$ for all $k\in \bbN$. 
  Let $\cK(i)$ be the sequence of integers defined in Section~\ref{sub:preliminaries}. The following hold:

  \begin{enumerate}[label=(\roman*)]
    \item If assumption \ref{assumption:sub-Gaussian}, \ref{assumption:bounded_var}, or \ref{assumption:L-mixing} holds, then for all integers $k\in [\cK(i),\cK(i+1))$:
  \begin{align*}
   &\bbE\left[ \boldb_k \right] \le c_{\ref{const_sum_sq}}\sqrt{\sum_{j={\cK(i)}}^{k-1} \alpha_j^2}  
   + c_{\ref{const_max_sq_root}}\max_{j \in [\cK(i),k]} \sqrt{ \alpha_j}. 
  \end{align*}
\item If Assumption \ref{assumption:sub-Gaussian} holds and $\delta\in (0,1)$, then with probability at least $1-  \delta$, 
  \begin{align*}
    &\max_{k\in [\cK(i),\cK(i+1))}\boldb_k \le 
    h_i(\delta),
  \end{align*}
  where 
  \begin{align*}
    & h_i(\delta) = \left( c_{\ref{const_sum_sq_high_prob}} \sqrt{\log(2\delta^{-1})}\sqrt{ \sum_{j=\cK(i)}^{\cK(i+1)-1} \alpha_j^2}  + \left( c_{\ref{const_max_high_prob_1}} \log(2\delta^{-1}) + c_{\ref{const_max_high_prob_2}}\right)  \sum_{j=\cK(i)}^{\cK(i+1)-1} \alpha_j^2 \right)^{1/2}  \\
  & \hspace{60pt} 
   +c_{\ref{const_max_sq_root}}\max_{j \in [\cK(i),\cK(i+1))} \sqrt{ \alpha_j}.
  \end{align*}
  \end{enumerate}
  }
\end{lemma}

The next result shows that in the decaying step size case, the algorithm, $\bx_t^A$ converges to the jumping continuous process, $\bx_t^J$, asymptotically. Note that $\max_{k\in [\cK(i),\cK(i+1))}\boldb_k = \sup_{t\in [s_i,s_{i+1})}\|\bx_t^A-\bx_t^J\|$. 

\begin{proposition}
  \label{prop:convergence}
  {\it
  Assume that $0<\alpha_k \le \frac{1}{2}$, $\sum_{k=0}^{\infty}\alpha_k=\infty$, and $\sum_{k=0}^{\infty}\alpha_k^2 <\infty$. 
  Let $h_i$ be the bounding function defined in Lemma~\ref{lem:x_A2C_b}. Set $\delta_i = \frac{\sum_{j=\cK(i)}^{\cK(i+1)-1}\alpha_j^2}{\sum_{k=0}^{\infty}\alpha_k^2}$. Then, if Assumption~\ref{assumption:sub-Gaussian} holds, $\lim_{i\to\infty} h_i(\delta_i)=0$, and with probability $1$, the event
$$
\sup_{t\in [s_i,s_{i+1})}\|\bx_t^A-\bx_t^{J}\|> h_i(\delta_i)
$$
occurs at most finitely many times. In particular, $\lim_{t\to\infty}\|\bx_t^A-\bx_t^J\|=0$ with probability $1$.
  }
\end{proposition}

\subsection{Main Results}

Here we present the main results of the chapter. All the results in this section are proved in Appendix \ref{app:main_results}.

Theorem 4 below presents general error bounds under our proposed measure which hold for any sequence of step sizes satisfying $0< \alpha_k\le \frac{1}{2}$. More explicit versions for step size sequences following stochastic approximation conditions and constant step sizes are shown in Corollary~\ref{cor:convergence_Robbin_Monro} and Corollary~\ref{cor:convergence_constant_step}, respectively.
\begin{theorem} \label{thm:convergence_general}
  {\it 
  Assume that $0 <\alpha_k \le \frac{1}{2}$ for all integers $k\in [0,N-1]$. Let $\chi(N)$ and $\cK(i)$ be the integers defined in Section~\ref{sub:preliminaries}.
  \begin{itemize}
    \item  If Assumption~\ref{assumption:sub-Gaussian}, \ref{assumption:bounded_var}, or \ref{assumption:L-mixing} holds, then
  \begin{equation*} \label{eq:general_bound}
  \begin{aligned}
    &\frac{1}{\tau_N} \sum_{k =0}^{N-1} \alpha_k \bbE\left[\dist\left(-\nabla \bar{f}(\bx_k),\overline{\partial}_{\boldb_k} \cI_{\cX}(\bx_k) \right)^2\right] \\ 
    &\le 
    \frac{1}{\tau_N} \sum_{i=0}^{\chi(N)} \left( c_{\ref{const_general_1}} \sqrt{\sum_{j=\cK(i)}^{\cK(i+1)-1} \alpha_j^2} + c_{\ref{const_general_2}} \max_{ j \in [\cK(i),\cK(i+1)) } \sqrt{\alpha_j}\right) + \frac{Du}{\tau_N},
  \end{aligned}
\end{equation*}
where
$$
c_{\ref{const_general_1}}=(u+2u\ell)c_{\ref{const_sum_sq}}  \quad\textrm{and}\quad
    c_{\ref{const_general_2}}=(u +2 u \ell) c_{\ref{const_max_sq_root}}.
$$
  \item If Assumption~\ref{assumption:sub-Gaussian} holds, then for any collection of numbers $\delta_0,\ldots,\delta_{\chi(N)}$ such that $0 < \delta_i$ and $\sum_{i=0}^{\chi(N)}\delta_i < 1$, with probability at least $1-\sum_{i=0}^{\chi(N)}\delta_i$, the following bound holds:
    \begin{equation*} \label{eq:general_bound_hp}
  \begin{aligned}
    &\frac{1}{\tau_N} \sum_{k=0}^{N-1} \alpha_k \dist\left(-\nabla \bar{f}(\bx_k),\overline{\partial}_{h_{\zeta(k)}(\delta_{\zeta(k)})} \cI_{\cX}(\bx_k) \right)^2 
    \le \frac{u+2\ell u}{\tau_N} \sum_{i=0}^{\chi(N)}h_i(\delta_i)
+ \frac{Du}{\tau_N}.
    \end{aligned}
    \end{equation*}
\end{itemize}
  }
\end{theorem}

\begin{remark} \label{rem:unconstrained_generalization}
  The convergence criterion in Theorem~\ref{thm:convergence_general} generalizes the common sum of norm square convergence criterion for unconstrained SGD. 
  In the unconstrained case, $\overline{\partial}_{\boldb_k}\cI_{\cX}(\bx_k)=\{0\}$, 
 which gives
\begin{equation} \label{eq:sum_of_squares}
\begin{aligned}[b]
  \frac{1}{\tau_N} \sum_{k=0}^{N-1}
\alpha_k \bbE\left[\dist\left(-\nabla \bar{f}(\bx_k),\overline{\partial}_{\boldb_k} \cI_{\cX}(\bx_k) \right)^2\right]  & = \frac{1}{\tau_N} \sum_{k=0}^{N-1} \alpha_k \bbE\left[\| \nabla \bar{f}(\bx_{\tau_k}^A) \|^2\right].
\end{aligned}
\end{equation}
In particular, when $\alpha_k \equiv \alpha $, then
$\eqref{eq:sum_of_squares} = \frac{1}{N}\sum_{k=0}^{N-1} \bbE\left[\| \nabla \bar{f}(\bx_{\tau_k}^A) \|^2\right]. $ In both the  variable or constant step size cases, \eqref{eq:sum_of_squares} matches convergence criteria for non-convex functions in \citep{bottou2018optimization}.

\end{remark}

\begin{corollary} \label{cor:convergence_Robbin_Monro}
  {\it
  Assume that $0<\alpha_k \le \frac{1}{2} $ for all integers $k \ge 0$, $\sum_{k=0}^{\infty} \alpha_k = \infty$ and $\sum_{k=0}^\infty \alpha_k^2 <\infty$.
  \begin{itemize}
    \item If Assumption~\ref{assumption:sub-Gaussian}, \ref{assumption:bounded_var}, or \ref{assumption:L-mixing} holds, then
  \begin{align*} \label{eq:convergence_asymptotic}
        \lim_{N \rightarrow \infty} \frac{1}{\tau_N} 
        \sum_{k=0}^{N-1}\alpha_k\bbE\left[\dist\left(-\nabla \bar{f}(\bx_k),\overline{\partial}_{\boldb_k} \cI_{\cX}(\bx_k) \right)^2\right] 
        =0 \quad\textrm{and}\quad \lim_{k\to\infty}\bbE[\boldb_k]=0.
  \end{align*}
\item If Assumption~\ref{assumption:sub-Gaussian} holds, then with probability $1$
  $$
 \lim_{N \rightarrow \infty} \frac{1}{\tau_N} 
        \sum_{k=0}^{N-1}\alpha_k\dist\left(-\nabla \bar{f}(\bx_k),\overline{\partial}_{\boldb_k} \cI_{\cX}(\bx_k) \right)^2
        =0 \quad \textrm{and} \quad \lim_{k\to\infty}\boldb_k = 0.
  $$
\end{itemize}
  }
\end{corollary}

\const{const_const_step_1}
\const{const_const_step_2}
\begin{corollary} \label{cor:convergence_constant_step}
  {\it
  Assume that $0<\alpha_k=\alpha \le \frac{1}{2} $ for all integers $k \in[0,N-1]$. 
  \begin{itemize}
    \item If Assumption~\ref{assumption:sub-Gaussian}, \ref{assumption:bounded_var}, or \ref{assumption:L-mixing} holds, then
  \begin{equation}\label{eq:convergence_constant}
    \hspace{-30pt}
    \frac{1}{\tau_N}
\sum_{k=0}^{N-1}\alpha_k\bbE\left[\dist\left(-\nabla \bar{f}(\bx_k),\overline{\partial}_{\boldb_k} \cI_{\cX}(\bx_k) \right)^2\right] 
\le c_{\ref{const_const_step_1}} \sqrt{\alpha} + \frac{ c_{\ref{const_const_step_2}}}{N} \alpha^{-1} \:\textrm{ and }\:\bbE[\boldb_k]\le (c_{\ref{const_sum_sq}}+c_{\ref{const_max_sq_root}})\sqrt{\alpha},
  \end{equation} 
where the constants are given by
  \begin{equation*}
    c_{\ref{const_const_step_1}} = 2(c_{\ref{const_general_1}}+c_{\ref{const_general_2}}) \quad  
    \textrm{and}\quad c_{\ref{const_const_step_2}} = Du + c_{\ref{const_general_1}}+c_{\ref{const_general_2}} . 
  \end{equation*}
  In particular, if $\alpha = O(N^{-2/3})$ then both bounds in \eqref{eq:convergence_constant} are of $O(N^{-1/3})$.
%
\item If Assumption~\ref{assumption:sub-Gaussian} holds, then for any $\delta \in (0,1)$, with probability at least $1-\delta$:
  \begin{align}
    \label{eq:convergence_constant_hp}
    \hspace{-20pt}
\frac{1}{N}\sum_{k=0}^{N-1} \dist\left(-\nabla \bar{f}(\bx_k),\overline{\partial}_{q\left(\frac{\delta}{2\alpha N+1}\right)\alpha^{1/4}} \cI_{\cX}(\bx_k) \right)^2
\le   2 q\left(\frac{\delta}{2\alpha N+1}\right)\alpha^{1/4}+ \frac{q\left(\frac{\delta}{2\alpha N+1}\right)+Du}{\alpha N},
               \end{align}
               where
               $$
  q(\hat \delta)= (u +2 u \ell) \left( c_{\ref{const_sum_sq_high_prob}} \sqrt{ \log(2\hat\delta^{-1})}  + \left( c_{\ref{const_max_high_prob_1}} \log(2\hat \delta^{-1}) + c_{\ref{const_max_high_prob_2}}\right)   \right)^{1/2}
                 + (u +2 u \ell)c_{\ref{const_general_2}}.
               $$
               In particular if $\alpha = O(N^{-4/5})$, then the bound in \eqref{eq:convergence_constant_hp} is of $O\left(N^{-1/5}\sqrt{\log\left( N^{1/5}\delta^{-1}\right)}\right)$.
             \end{itemize}
  }
            \end{corollary}

\section{Discussion on Convergence Criteria} \label{sec:convergence_criterion_sgd}
In this section, we review various convergence criteria used for analyzing gradient-descent algorithms under different hypotheses.


For GD and projected GD algorithms with convex objectives, we can use $\bar{f}(x_k) - \bar{f}(x^*)$ to measure the convergence rate since all critical points, $x^*$, are actually global minima \citep{boyd2004convex, bubeck2015convex,nesterov2018lectures}. In the strongly convex case, $\|x_k - x^*\|^2$ is often used to measure the convergence \citep{nesterov2018lectures}, since minimizers are unique. A stochastic variation $\bbE[\bar{f}(\bx_k) - \bar{f}(x^*)]$ is used under the conditions that $\bar{f}$ is non-strongly convex and global minimum exists (not necessarily unique) \citep{moulines2011non} or if $\bar{f}$ satisfies the Polyak-Lojasiewicz condition \citep{khaled2020better, gower2021sgd}. The stochastic version $\bbE[\|\bx_k - x^*\|^2]$ is used when $\bar{f}$ is strongly convex for both unconstrained and projected SGD \citep{moulines2011non}.

For non-convex problems, algorithms may converge to critical points which are not necessarily global minima. In general, there could be multiple critical points. So, measures based on $\bar{f}(x)-\bar{f}(x^*)$ or $\|x-x^*\|$ with fixed critical points, $x^*$, will not be suitable. In asymptotic analysis, it is common to measure convergence of the algorithms to the set of critical points \citep{bianchi2022convergence,ermol1998stochastic,ermoliev2003solution}. 

For non-asymptotic bounds for non-convex problems, most analyses utilize variations on the size $\|\nabla \bar{f}(x)\|$ to measure stationarity.
For example, in unconstrained deterministic problems, \citep{nesterov2018lectures} uses $\min_{0 \le k < N } \|\nabla \bar{f}(x_k)\|$. For stochastic problems, $\min_{0 \le k <N}\bbE[ \|\nabla \bar{f}(\bx_k)\|]$ is used in \citep{khaled2020better,yuan2022general,lei2019stochastic, wu2020finite}, $\frac{1}{N} \bbE[\sum_{k=0}^{N-1} \|\nabla \bar{f}(\bx_k)\|^2]$ is used for constant step sizes in \citep{bottou2018optimization, zhang2020global, chen2023finite}, and $ \bbE[\frac{1}{\tau_N}\sum_{k=0}^{N-1} \alpha_k \|\nabla \bar{f}(\bx_k)\|^2]$ is used for diminishing step sizes in \citep{bottou2018optimization}. 
For a more thorough review of unconstrained SGD, see 
\citep{garrigos2023handbook}.

The most common measure for non-asymptotic analysis of projected SGD and its generalizations is based on Moreau envelopes. See \citep{davis2019stochastic,deng2021minibatch,zhu2023unified,gao2024stochastic,alacaoglu2020convergence,davis2025stochastic,fatkhullin2025can}. For $\lambda > 0$, the Moreau envelope and proximal map of a function $\psi:\bbR^n\to\bbR\cup\{+\infty\}$ is defined respectively by:
$$
\psi_{\lambda}(x)=\min_{y\in \bbR^n} \left(\psi(y)+\frac{1}{2\lambda}\|x-y\|^2 \right) \quad\textrm{and}\quad \mathrm{prox}_{\lambda \psi}(x)=
\argmin_{y\in \bbR^n} \left(\psi(y)+\frac{1}{2\lambda}\|x-y\|^2 \right).
$$

For projected SGD, the function $\psi=\bar{f}+\cI_{\cX}$ is used in Moreau envelope analysis. 

The gradient of the Moreau envelope is given by $\nabla \psi_{\lambda}(x)=\frac{1}{\lambda}\left(x-\mathrm{prox}_{\lambda \psi}(x) \right)$.
In \citep{davis2019stochastic} and subsequent work, convergence of projected SGD is measured via
$$
\frac{1}{\tau_N}\sum_{k=0}^{N-1}\alpha_k \bbE\left[\|\nabla \psi_{\lambda}(\bx_k) \|^2 \right],
$$
where $\lambda > 0$ is a fixed number with bounds scaling with $\lambda^{-1}$. 

While the Moreau envelope measure resembles the common sum-of-squared norms measure from unconstrained SGD, it does not reduce to the  value in the unconstrained case. Indeed, if 
$$
\psi(x)=\bar{f}(x)=\frac{1}{2}x^\top Px + q^\top x,
$$
with positive definite $P$, 
then $\nabla \bar{f}(x)=Px+q$ and 
$\nabla \psi_{\lambda}(x)=(\lambda P+I)^{-1}(P x + q)$. For more complex objectives, the relationship between $\nabla \bar{f}$ and $\nabla \psi_{\lambda}$ will be more complex. These differences make direct comparison of Moreau envelope results with work on unconstrained SGD challenging.


An alternative measure, proposed in \citep{ghadimi2016mini} and used later in \citep{lan2024projected} is 
$$
\bbE \left[ \frac{1}{\alpha_\br^2} \left\|\bx_{\br} - \Pi_\cX\left(\bx_{\br} -  \alpha_k \frac{1}{m_{\br}} \sum_{i=1}^{m_{\br}}\nabla f(\bx_{\br}, \bz_{\br,i})\right)\right\|^2\right]
$$
where $\br$ is a randomly drawn iteration and $\{\bz_{\br,1},\ldots,\bz_{\br,m_{\br}}\}$ is a minibatch of noise variables. (Note that the convex projection here is a special case covered by their theory.)

The convergence measures in \citep{ghadimi2016mini,lan2024projected} are modifications of the reduced gradient described in \citep{nesterov2018lectures}. Related measures are commonly used in deterministic settings. In projected GD, the measure $\frac{1}{\alpha_k} \|x_k - \Pi_\cX(x_k -  \alpha_k \nabla \bar{f}(x_k))\|$ ($\alpha_k=1$) is used in \citep{royer2024full},  the measure $\text{dist}\left(- \nabla \bar{f}(x_k), \cN_{\cX}(x_k)\right)$ is used in \citep{olikier2025projected}, while $\|T_{\cX(x_k)}(-\nabla \bar{f}(x_k))\|$ is used in \citep{di2024stationarity,calamai1987projected, balashov2022error}.

The example below shows that it is impossible to achieve low error with respect to the measure from \citep{ghadimi2016mini} and related measures, unless the variance of the randomness is reduced. As a result, to achieve low error, \citep{ghadimi2016mini,lan2024projected} propose large  mini-batches. 
Similar limitations appear  in the work of \citep{he2025non,xie2025tackling}.

\begin{example} \label{example}
Let $f(x,z) = -x+xz$ so that $\nabla_x f(x,z)=-1 + z$. Set the constraint to be $\cX = [-1,1]$. Let $\bz_k$ follows the scaled binary Rademacher distribution such that $\bbP(\bz_k = 2) = 0.5$ and $\bbP(\bz_k = -2) = 0.5$.

The normal cone of $\cX$ is given by:
\begin{align*}
  \cN_{\cX}(x) = \begin{cases}
  0 & x \in (-1,1) \\
  (-\infty, 0] & x = -1 \\
  [0, \infty) & x= 1.
  \end{cases}
\end{align*}

Projected SGD becomes
\begin{align*}
  \bx_{k+1} = \Pi_{\cX} \left( \bx_k + \alpha_k (1 -\bz_k)\right).
\end{align*}

Note that $\nabla \bar{f}(x)=-1$ for all $x$. Furthermore, for all $y\in\cX$, 
\begin{equation}
  \label{eq:discontinuousDistance}
\dist(-\nabla\bar{f}(x),\cN_{\cX}(y))=\begin{cases}
  1 & y\in [-1,1) \\
  0 & y=1.
\end{cases}
\end{equation}

Say that $0<\alpha_k \le \frac{3}{8}$ and $\alpha_{k+1}\le \alpha_k$. Then for any $\bx_k \in \cX$,  we  have $\bx_{k+1} \in (-1, 1-\alpha_{k+1}]$ with probability at least $\frac{1}{2}$.  Thus, for all $k\ge 0$, with probability at least $\frac{1}{2}$, we have 
\begin{equation*}
  \frac{1}{\alpha_k}\left\|\bx_k-\Pi_{\cX}\left(\bx_k-\alpha_k\nabla f(\bx_k,\bz_k)\right) \right\|= |1-\bz_k| \ge 1 
\end{equation*}
and 
\begin{gather*}
  \frac{1}{\alpha_{k+1}}\left\|\bx_{k+1}-\Pi_{\cX}(\bx_{k+1}-\alpha_{k+1}\nabla\bar{f}(\bx_{k+1})) \right\| = \\
  \dist(-\nabla \bar{f}(\bx_{k+1}),\cN_{\cX}(\bx_{k+1})) \!= \!\|\Pi_{T_{\cX}(\bx_{k+1})}(-\nabla \bar{f}(\bx_{k+1}))\|
  =1.
\end{gather*}
So, the average of any of these criteria will be at least $\frac{1}{2}$.
\end{example}

While these common convergence metrics remain bounded away from zero, on average, Fig.~\ref{fig:simulations} (along with the theory in this chapter) shows that the projected SGD solutions closely follow the continuous-time trajectory, $\bx_t^C$, when the step size is small. The issue is that these measures amplify small random  fluctuations near the boundary. 


\section{Conclusion and Future Work} \label{sec:conclusion_sgd}

In this chapter, we gave a new convergence analysis of projected SGD where stationarity is measured by the distance of the gradient from the Goldstein subdifferential generated by the constraints. This proposed convergence measure allows direct comparison with results on unconstrained problems and does not require variance reduction techniques to achieve convergence. Our results hold in expectation for both IID and mixing data sequences, giving both asymptotic convergence and non-asymptotic bounds. In the special case of IID data sequences, we obtain asymptotic convergence almost surely and give the first non-asymptotic high probability bounds.    

Future work is needed to clarify the relation of our results and prior work. In particular, faster bounds are achieved with respect to the Moreau envelope in \citep{davis2019stochastic}, and it would be useful to understand if this is due to fundamental differences in the measure or limitations of our analytic technique. 
Extensions of the work include the analysis of adaptive step size rules, as commonly arise in applications, or 
incorporation into more complex algorithmic schemes, such as policy gradient algorithms within actor-critic reinforcement learning algorithms. 




\chapter{Constrained Langevin Algorithms with $L$-mixing External Random Variables}
\label{chap:constrained_Langevin}

This chapter focuses on the non-asymptotic analysis of constrained Langevin algorithms for a non-convex problem with $L$-mixing external random variables and polyhedral constraints.
We show the algorithm can achieve a deviation of $O(T^{-1/2} \log T)$ from its target distribution in 1-Wasserstein distance in the polyhedral constraint and with dependent variables. The result from \cite{chau2019stochastic} on unconstrained Langevin algorithms with $L$-mixing external random variables gives a deviation of $O(T^{-1/2} (\log T)^{1/2})$, and so we see that our results match, up to a factor of $(\log T)^{1/2}$. For constrained problems, our general polyhedral assumption
is not directly comparable to related work of \cite{lamperski2021projected}, which examines compact convex constraints, and \cite{sato2022convergence}, which examines bounded non-convex constraints. In the cases where the domains and random variable assumptions match (i.e. bounded polyhedra with IID external random variables or no external random variables), our result gives the tightest bounds. In particular, this improves on the bound from \cite{lamperski2021projected}, which gives a deviation of $O(T^{-1/4} (\log T)^{1/2})$ with respect to $1$-Wasserstein distance.
%

A key enabling result in this chapter is a new quantitative bound on the deviation between Skorokhod problem solutions over polyhedra, which gives a more explicit variation of an earlier non-constructive result from \citep{dupuis1991lipschitz}.


The rest of the chapter is organized as follows. In Section~\ref{sec:setup_Langevin}, we introduce some preliminaries to set up the problem. Section~\ref{sec:results_Langevin} presents the main results and the auxiliary processes which enable the proofs. In Section~\ref{sec:SkorokhodTightBounnd}, we present the quantitative bounds on Skorokhod solutions over polyhedra. The limitations and conclusion of this Chapter are shown in Section~\ref{sec:limitations_Langevin} and Section~\ref{sec:conclusion_Langevin} respectively. The content of this chapter is largely from the publication \cite{zheng2022constrained}.

\section{Problem Setup} \label{sec:setup_Langevin}
\subsection{Notation and Terminology}

In addition to the notation defined in Section \ref{sec:intro_notation}, we further define the following notation and terminology. 

If $P$ and $Q$ are two probability measures over $\bbR^n$, then the $1$-Wasserstein distance between them with respect to the Euclidean norm   is denoted by $W_1(P,Q)$. 

The $1$-Wasserstein distance is defined as:
\begin{equation}
\nonumber
 W_{1}(P,Q) = \inf_{\Gamma \in \mathfrak{C}(P,Q)}  \int_{\cK \times \cK} \|x-y \| d \Gamma(x,y)
\end{equation}   
where $\mathfrak{C}$ is the couplings between $P$ and $Q$.

The Euclidean norm over $\bbR^n$ is denoted by $\|\cdot\|$.

Let $\cK$ be a convex set. (In this chapter, we will assume that $\cK$ is polyhedral with $0$ in its interior.)
 The boundary of $\cK$ is denoted by $\partial \cK$. The normal cone of $\cK$ at a point $x$ is denoted by $N_{\cK}(x)$. The convex projection onto $\cK$ is denoted by $\Pi_{\cK}$. 
Let $\cZ$ denote the domain of the external random variables $\bz_k$. 


\subsection{Constrained Langevin Algorithm}

For integers $k$, let  $\hat \bw_k \sim\cN(0,I)$ be IID Gaussian random variables and let $\bz_k$ be an L-mixing process whose properties will be described later (and more details are in Section~\ref{sec:intro_Lmixing}). Assume that $\bz_i$ is independent of $\hat \bw_j$ for all $i,j\in\bbN$.

Assume that the initial value of $\bx_0\in\cK$ is independent of $\bz_i$ and $\hat \bw_j$. 
Then
the constrained Langevin algorithm has the form:
\begin{equation}
  \label{eq:projectedLangevin}
\bx_{k+1} = \Pi_{\cK}\left(\bx_k -\eta \nabla_x f(\bx_k,\bz_k) +
  \sqrt{\frac{2\eta}{\beta}} \hat\bw_{k}\right),
\end{equation}
with $k$ an integer. Here $\eta>0$ is the step size parameter and $\beta >0$ is the inverse temperature parameter. In the learning context, $f(\bx,\bz)$ is the objective function where $\bx$ are the parameters we aim to learn and $\bz$ is a training data point.

\subsection{$L$-mixing Processes}
\label{ss:L-mixingAssumption}
In this chapter, we assume that $\bz_k$ is a sequence of external data variables.
%
%
Formally, $L$-mixing requires two components: 1) M-boundedness, which specifies a global bound on the moments and 2) a measure of the decay of influence over time.

Recall that the definition of discrete-time $L$-mixing processes were introduced in Section~\ref{sec:intro_Lmixing}.

\subsection{Assumptions}
\label{ss:assumptions}

We assume that  $\nabla_x f(x,z)$ is $\ell$-Lipschitz in both $x$ and $z$. In particular, this implies that $\|\nabla_x f(x_1,z)-\nabla_x f(x_2,z)\|\le \ell \|x_1-x_2\|$ and $\|\nabla_x f(x,z_1)-\nabla f(x,z_2)\|\le \ell \|z_1-z_2\|$. 

We assume that $\bz_t$ is a stationary $L$-mixing process, and let $\bar{f}(x)=\bbE[f(x,\bz_t)]$ denote the function which averages $f(x,\bz_t)$ with respect to $\bz_t$.

Further, we assume that $\bar{f}(x)$ is $\mu$-strongly convex outside a ball of radius $R>0$, i.e. $(x_1 - x_2)^\top\left( \nabla \bar{f}(x_1) - \nabla \bar{f}(x_2)\right) \ge \mu \left\| x_1 -x_2\right\|^2$ for all $ x_1,x_2 \in \cK$ such that $\| x_1-x_2\| \ge R$.

We assume that the initial second moment is bounded above as $\bbE[\|\bx_0\|^2]\le \varsigma < \infty$. 

Throughout the chapter, $\cK$ will denote a polyhedral subset of $\bbR^n$ with $0$ in its interior.



\section{Main Results}
\label{sec:results_Langevin}

\subsection{Convergence of the Law of the Iterates}

For $\bar f$ defined above, the associated Gibbs measure is defined by:

\begin{equation}
  \label{eq:gibbs}
  \pi_{\beta \bar f}(A) = \frac{\int_{A\cap \cK} e^{-\beta \bar f(x)} dx}{\int_{\cK} e^{-\beta \bar f(x)} dx}.
\end{equation}

The main result of this chapter is stated next:

\const{contraction_const1}
\newcommand{\contractionConstOneVal}{2\varphi(R)^{-1} \sqrt{   \frac{2}{\mu} c_{\ref{LyapunovConst}}}}
\const{contraction_const2}
\newcommand{\contractionConstTwoVal}{ 4\varphi(R)^{-1}}
\const{error_polyhedron1}
\newcommand{\errorPolyhedronOneVal}{\left(c_{\ref{AtoC1}}+c_{\ref{BoundCtoD2}}\sqrt{c_{\ref{AlgBound}}}+ \sqrt{2} c_{\ref{BoundCtoD3}} \right) e^{\ell}\left( 1+  \frac{2\varphi(R)^{-1}}{1-e^{-{a}/2}}\right) }
\const{error_polyhedron2}
\newcommand{\errorPolyhedronTwoVal}{ c_{\ref{BoundCtoD2}} e^{\ell}\left( 1+  \frac{2\varphi(R)^{-1}}{1-e^{-{a}/2}}\right)}

\begin{theorem}
  \label{thm:nonconvexLangevin}
  {\it
  Assume that $\eta \le \min\left\{\frac{1}{4},\frac{\mu}{4\ell^2}\right\}$, $\cK$ is a polyhedron with $0$ in its interior, $\bx_0\in\cK$,  and $\bbE[\|\bx_0\|^2]\le \varsigma$.
  There are constants $a$, $c_{\ref{contraction_const1}}$, $c_{\ref{contraction_const2}}$,  $c_{\ref{error_polyhedron1}}$, and $c_{\ref{error_polyhedron2}}$ such that
 the following bound holds for all integers $k\ge 4$:
\begin{equation*}
  \label{eq:mainBound}
  W_1(\cL(\bx_k), \pi_{\beta \bar{f}}) \le
  (c_{\ref{contraction_const1}} + c_{\ref{contraction_const2}} \sqrt{\varsigma}) e^{-\eta a k}
  +
   (c_{\ref{error_polyhedron1}} + c_{\ref{error_polyhedron2}}\sqrt{\varsigma})\sqrt{\eta\log(\eta^{-1})}.
\end{equation*}
In particular, if $\eta = \frac{\log T}{2aT}$, $T\ge 4$ and $T \ge e^{2a}$, then
\begin{equation*}
  \label{eq:mainBound2}
  W_1(\cL(\bx_T), \pi_{\beta \bar{f}}) \le
  \left( c_{\ref{contraction_const1}} + c_{\ref{contraction_const2}} \sqrt{\varsigma} + \frac{c_{\ref{error_polyhedron1}} + c_{\ref{error_polyhedron2}}\sqrt{\varsigma}}{(2a)^{1/2}} \right)  T^{-1/2} \log T.
\end{equation*}
Furthermore, the constants, $c_{\ref{contraction_const1}}, c_{\ref{contraction_const2}}, c_{\ref{error_polyhedron1}}$, and $c_{\ref{error_polyhedron2}}$ are $O(n)$ with respect to the dimension of $\bx_k$, and $O(e^{\ell \beta R^2/2})$ with respect to the inverse temperature, $\beta$. And for all $\beta>0$, $a \ge \frac{2}{\frac{\beta R^2}{2}+\frac{16}{\mu}}  e^{-\frac{\beta \ell R^2}{4}}$.
  }
\end{theorem}

The constants depend on  the dimension of $\bx_k$, $n$, the noise parameter, $\beta$, the Lipschitz constant, $\ell$, the strong convexity constant, $\mu$, the variance bound of the initial states, $\varsigma$, and some geometric properties of the polyhedron, $\cK$. 

The constants shown in Theorem~\ref{thm:nonconvexLangevin} are described  explicitly in Appendix~\ref{app:constants}. 
\subsection{Auxiliary Processes for Convergence Analysis}
\label{ss:processes}

Similar to the previous analyses of Langevin methods, e.g. \citep{raginsky2017non, bubeck2018sampling,chau2019stochastic,lamperski2021projected}, the proof of Theorem~\ref{thm:nonconvexLangevin} uses a collection of auxiliary processes fitting between the algorithms iterates from (\ref{eq:projectedLangevin}) and a stationary distribution given by (\ref{eq:gibbs}).

The algorithm and a variation in which the $\bz_t$ variables are averaged out are respectively given by:
\begin{subequations}
  \begin{align}
    \label{eq:algorithmA}
    \bx_{t+1}^A &= \Pi_{\cK}\left(\bx_t^A-\eta \nabla_x f(\bx_t^A,\bz_t)+\sqrt{\frac{2\eta}{\beta}} \hat \bw_t  \right) \\
    \label{eq:averagedM}
    \bx_{t+1}^M&=  \Pi_{\cK}\left(\bx_t^M-\eta \nabla_x \bar f(\bx_t^M)+\sqrt{\frac{2\eta}{\beta}} \hat \bw_t  \right).  
    \end{align}
\end{subequations}


Here $\bx_t^A$ represents the \underline{A}lgorithm, while $\bx_t^M$ represents a corresponding \underline{M}ean process. 

We embed the mean process in continuous time by setting $\bx_t^M = \bx_{\floor{t}}^M$, where $\floor{t}$ indicates floor function. The Gaussian noise $\hat \bw_k$ can be realized as $\hat \bw_k = \bw_{k+1} - \bw_{k}$ where $\bw_t$ is a Brownian motion.

Let $\bx_t^C$ denote a \underline{C}ontinuous-time approximation of $\bx_t^M$ defined by
the following reflected stochastic differential equation (RSDE):
\begin{equation}
  \label{eq:AvecontinuousProjectedLangevin}
  d\bx^C_t = -\eta \nabla_x \bar{f} (\bx^C_t) dt +
  \sqrt{\frac{2\eta}{\beta}} d\bw_t - \bv_t^C d\bmu^C(t).
\end{equation}

Here $-\int_0^t \bv_s^Cd\bmu^C(s)$ is a bounded variation reflection process that ensures that $\bx_t^C\in\cK$ for all $t\ge 0$, as long as $\bx_0^C\in\cK$.  In particular, the measure $\bmu^C$ is such that $\bmu^C([0,t])$ is finite,  $\bmu^C$ supported on $\{s|\bx_s^C\in\partial \cK\}$, and $\bv_s^C\in N_{\cK}(\bx_s^C)$ where $N_{\cK}(x)$ is the normal cone of $\cK$ at $x$. Lemma~\ref{lem:skorokhodExistence} in Appendix~\ref{app:skorokhod} shows that the reflection process is uniquely defined and $\bx^C$ is the unique solution to the Skorokhod problem for the process defined by:
\begin{equation}
  \label{eq:AveContinuousY}
  \by^C_t = \bx_0^C + \sqrt{\frac{2\eta}{\beta}} \bw_t - \eta \int_0^t \nabla_x
  \bar{f}(\bx^C_s) ds.
\end{equation}
See Appendix~\ref{app:skorokhod} for some key results on the Skorokhod problem. (More general background on the Skorokhod problem was introduced in Appendix~\ref{SGD-app:skorokhod}.)

For compact notation, we denote the Skorokhod solution for a given trajectory, $\by$, by 
$\cS(\by)$. So, the fact that $\bx^C$ is the solution to the Skorokhod
problem for $\by^C$ will be denoted succinctly by $\bx^C=\cS(\by^C)$.

The basic idea behind the proof is to utilize the triangle inequality:
\begin{align}
  W_1(\cL(\bx_k^A),\pi_{\beta f})
  \label{eq:wassersteinTriangl1} \le 
  W_1(\cL(\bx_k^A),\cL(\bx_k^C))+W_1(\cL(\bx_k^C),\pi_{\beta \bar f}) 
\end{align}
and then bound each of the terms separately.

The second term is bounded by the following lemma:
\begin{lemma}
  \label{lem:convergeToStationary}
  {\it
   Assume that $\bx_0\in\cK$ and $\bbE[\|\bx_0^C\|^2] \le \varsigma$. There are positive constants $a$, $c_{\ref{contraction_const1}}$ and $c_{\ref{contraction_const2}}$ such that for all $t \ge 0$
   \begin{equation*}
     W_1(\cL(\bx_t^{C}),\pi_{\beta \bar f})\le \left( c_{\ref{contraction_const1}}   + c_{\ref{contraction_const2}}  \sqrt{\varsigma} \right) e^{-\eta a t}. 
   \end{equation*}
  } 
\end{lemma}
 This result is based on an extension of the contraction results from Corollary~2 of \citep{eberle2016reflection} for SDEs to the case of the reflected SDEs. Appendix~\ref{sec:contraction} steps through the methodology from \citep{eberle2016reflection} in order to derive  $a$, $c_{\ref{contraction_const1}}$ and $c_{\ref{contraction_const2}}$ for our particular problem.

 Most of the novel work in the chapter focuses on deriving the following bound on $W_1(\cL(\bx_k^A),\cL(\bx_k^C))$:
 \begin{lemma}
   \label{lem:AtoC}
  {\it
   Assume that $\bx_0^A=\bx_0^C\in\cK$, $\bbE[\|\bx_0^C\|^2]\le \varsigma$, and $\eta \le \min\left\{\frac{1}{4},\frac{\mu}{8\ell^2}\right\}$. Then there are positive constants $c_{\ref{error_polyhedron1}}$ and $c_{\ref{error_polyhedron2}}$ such that for all integers $k\ge 0$:
   $$
   W_1(\cL(\bx_k^A),\cL(\bx_k^C))\le 
  \left( c_{\ref{error_polyhedron1}} + c_{\ref{error_polyhedron2}} \sqrt{\varsigma} \right) \sqrt{\eta\log(\eta^{-1})}. 
   $$
  } 
  \end{lemma}

 \paragraph*{Proof of Theorem~\ref{thm:nonconvexLangevin}}
 Plugging the results of Lemmas~\ref{lem:convergeToStationary} and \ref{lem:AtoC} into the triangle inequality bound from (\ref{eq:wassersteinTriangl1}) proves the first result of the theorem. Specifically, let $\eta = \frac{\log T}{2aT}$, then 
\begin{align*}
 W_1(\cL(\bx_T), \pi_{\beta \bar{f}}) &\le (c_{\ref{contraction_const1}} + c_{\ref{contraction_const2}} \sqrt{\varsigma}) T^{-1/2}
  +
   (c_{\ref{error_polyhedron1}} + c_{\ref{error_polyhedron2}}\sqrt{\varsigma})\sqrt{\frac{\log T}{2aT}\log( \frac{2aT}{\log T})}\\
   & \le (c_{\ref{contraction_const1}} + c_{\ref{contraction_const2}} \sqrt{\varsigma}) T^{-1/2} \log T
    + \frac{c_{\ref{error_polyhedron1}} +   c_{\ref{error_polyhedron2}}\sqrt{\varsigma}}{(2a)^{1/2}} T^{-1/2}\log T
     .
\end{align*} 
This gives the specific bound in the theorem.
The last inequality utilizes the fact that $\log T > 1$ for all $T \ge 4$ and $\frac{2aT}{\log T} \le T$ when $T \ge e^{2a}$.

Furthermore, we examine the bounds of the constants $c_{\ref{contraction_const1}}$, $c_{\ref{contraction_const2}}$,  $c_{\ref{error_polyhedron1}}$, $c_{\ref{error_polyhedron2}}$ and $a$ in Appendix~\ref{app:constants}, where the dependencies of the convergence guarantee on state dimension $n$ and the inverse temperature parameter, $\beta$ can be observed directly.
 \hfill$\blacksquare$

 The rest of the chapter focuses on proving Lemma~\ref{lem:AtoC}. 

\subsection{Proof Overview for Lemma~\ref{lem:AtoC}}
\label{ss:proofOverviewofLemmaAtoC}
This subsection describes the main ideas in the proof of Lemma~\ref{lem:AtoC}. The results highlighted here, and proved in the appendix, cover the main novel aspects of the current work. The first novelty, captured in Lemmas~\ref{lem:MeanBetween1} and \ref{lem:MeanBetween2}, is a new way to bound stochastic gradient Langevin schemes with $L$-mixing data from a Langevin method with the data variables averaged out. The key idea is a method for examining a collection of partially averaged processes. The second novelty is a tight quantitative bound on the deviation of discretized Langevin algorithms from their continuous-time counterparts when constrained to a polyhedron. This result is based on a new quantitative bound on Skorokhod solutions over polyhedra.

First, for $W_1(\cL(\bx_k^A),\cL(\bx_k^C))$,   we derive time-dependent bounds (i.e. bounds that depend on $k$). This is achieved by introducing a collection of intermediate processes and bounding their differences. Time-uniform bounds are then achieved by exploiting contractivity properties of $\bx_t^C$.

To bound $W_1(\cL(\bx_k^A),\cL(\bx_k^C))$, we first use the triangle inequality: 
\begin{align}
  \label{eq:AtoCTriangle}
  W_1(\cL(\bx_k^A),\cL(\bx_k^C))\le 
  W_1(\cL(\bx_k^A),\cL(\bx_k^M)) + W_1(\cL(\bx_k^M),\cL(\bx_k^C)).
\end{align}

We bound $W_1(\cL(\bx_k^A),\cL(\bx_k^M))$  via a collection of auxiliary processes in which the effect of $\bz_k$ is partially averaged out. We bound $W_1(\cL(\bx_k^M),\cL(\bx_k^C))$ via a specialized discrete-time approximation of $\bx_t^C$. 

Now we construct the collection of partially averaged processes. 
Recall that $\bz_k\in\cZ$ is a stationary $L$-mixing process with respect to the $\sigma$-algebras $\cF_k$ and $\cF_k^+$.
For $k<0$, we set $\cF_k=\{\emptyset,\cZ\}$, i.e. the trivial $\sigma$-algebra.
Let $\hat{\cG}_t$ be the filtration generated by the Brownian motion, $\bw_t$, and $\check{\cG}_0$ be the filtration generated by the initial state, $\bx_0$. Set $\cG_t = \hat{\cG}_t \vee \check{\cG}_0$.

Recall that for $k\in\bbN$, we set $\hat\bw_k = \bw_{k+1}-\bw_k$. Define the following discrete-time processes:
\begin{subequations}
\begin{align}
  \label{eq:averagedIntermediate}    
    \bx_{k+1}^{M,s}&=
       \Pi_{\cK}\left(\bx_k^{M,s}-\eta \bbE[ \nabla_x f(\bx_k^{M,s},\bz_k) | \cF_{k-s}\lor \cG_k ]+\sqrt{\frac{2\eta}{\beta}} \hat\bw_k  \right)             
 \\
 \label{eq:averagedBetween}
     \bx_{k+1}^{B,s} &=   
  \Pi_{\cK}\left(\bx_k^{B,s}-\eta \bbE[ \nabla_x f(\bx_k^{M,s},\bz_k) | \cF_{k-s-1} \lor \cG_k ]   +\sqrt{\frac{2\eta}{\beta}} \hat\bw_k  \right).      
\end{align}
\end{subequations}
Assume that all initial conditions are equal. In other words, $\bx_0^A=\bx_0^M=\bx_0^{M,s}=\bx_0^{B,s}$, for all $s\ge 0$.
The iterations from (\ref{eq:averagedIntermediate}) define a family of algorithms in which the data variables are partially averaged, while $\bx_k^{B,s}$ from (\ref{eq:averagedBetween}) corresponds to an auxiliary process that fits between $\bx_k^{M,s}$ and $\bx_k^{M,s+1}$. 
(Here ``A'' stands for algorithm, ``M'' stands for mean, and ``B'' stands for between.)

Note for $s=0$, we have that $\bx_k^{M,0}=\bx_k^A$ and for $s>k$, we  have that $\bx_k^{M,s}=\bx_k^M$. So, in order to bound $W_1(\cL(\bx_k^A),\cL(\bx_k^M))$,
  it suffices to bound $W_1(\cL(\bx_k^{M,s}),\cL(\bx_k^{B,s}))$ and $W_1(\cL(\bx_k^{B,s}),\cL(\bx_k^{M,s+1}))$ for all $s\ge 0$. These bounds are achieved in the following lemmas, which are proved in Appendix~\ref{app:aveLemmas}.

\begin{lemma}
  \label{lem:MeanBetween1}
  {\it
  For all $s\ge 0$ and all $k\ge 0$, the following bound holds:
  \begin{equation*}
          \nonumber
          W_1\left(\cL(\bx_k^{M,s}),\cL(\bx_k^{B,s}) \right)
          \le \bbE[\|\bx_k^{M,s}-\bx_k^{B,s}\|] 
    \le   2\ell \psi_2(s,\bz)\eta \sqrt{k} .
  \end{equation*}
  }
\end{lemma}

\begin{lemma}
\label{lem:MeanBetween2}
{\it
For all $s\ge 0$ and all $k\ge 0$, the following bound holds
\begin{multline}
 \nonumber
  W_1\left(\cL(\bx_k^{B,s}),\cL(\bx_k^{M,s+1})\right) \le \bbE[\|\bx_k^{B,s}-\bx_k^{M,s+1}\|]  
  \le
  2\ell \psi_2(s,\bz)\eta \sqrt{k} \left( e^{\eta k \ell}-1\right).
\end{multline}
}
\end{lemma}

Now we define the discretized approximation of $\bx_t^C$. For any initial $\bx_0^D \in \cK$, we define the following iteration on the integers:
\begin{align*}
	\bx_{k+1}^D = \Pi_{\cK} (\bx_k^D + \by_{k+1}^C - \by_k^C) 
	= \Pi_{\cK} \left(\bx_k^D +  \int_{k}^{k+1} \nabla \bar{f} (\bx_{s}^C) ds + \sqrt{\frac{2 \eta}{\beta}} \hat\bw_{k}\right).
\end{align*}
Recall that the process $\by^C$ is defined by \eqref{eq:AveContinuousY}.

Provided that $\bx_0^D = \bx_0^C$, we have that $\bx^D = \cS(\by^D) = \cS(\cD(\by^C))$, where $\cD$ is the discretization operator that sets $\cD(x)_t = x_{\floor{t}}$ for any continuous-time trajectory $x_t$. Recall that $\cS$ is the Skorokhod solution operator.

The approximation, $\bx^D$, was utilized in \citep{bubeck2018sampling,lamperski2021projected} to bound discretization errors. 
The next lemmas show how to bound $W_1(\cL(\bx_k^C),\cL(\bx_k^D))$ and $W_1(\cL(\bx_k^M),\cL(\bx_k^D))$, respectively. In particular, Lemma~\ref{lem:C2D} is analogous to Propositions 2.4 and 3.6 of \citep{bubeck2018sampling} and Lemma 9 of \citep{lamperski2021projected}. These earlier works end up with bounds of $O(\eta^{3/4}k^{1/2}+\sqrt{\eta \log k})$. It is shown in \cite{lamperski2021projected} that such bounds can be translated into time-uniform bounds of the form $\tilde O(\eta^{1/4})$. The bound from Lemma~\ref{lem:C2D} is of the form $O(\eta k^{1/2}+\sqrt{\eta \log k})$, and we will see in the next subsection that this leads to a time-uniform bound of the form $\tilde O(\eta^{1/2})$. 

  \const{BoundCtoD1}
 \newcommand{\BoundCtoDOneVal}{(c_{\ref{diamBound}}+1)\sqrt{\frac{2}{\mu}\ell^2 c_{\ref{LyapunovConst}}  + 2 \| \nabla_x \bar{f}(0)\|^2}} 
  \const{BoundCtoD2}
  \newcommand{\BoundCtoDTwoVal}{(c_{\ref{diamBound}}+1) \sqrt{2 \ell^2}}
  \const{BoundCtoD3}
  \newcommand{\BoundCtoDThreeVal}{ (c_{\ref{diamBound}}+1) n\sqrt{\frac{8}{\beta}} }

\begin{lemma}\label{lem:C2D}
  {\it
  Assume that $\cK$ is a polyhedron with $0$ in its interior.
  Assume that  $\bx_0^C = \bx_0^D \in \cK$ and that $\bbE[\|\bx_0^C\|] \le \varsigma$. There are constants, $c_{\ref{BoundCtoD1}}$, $c_{\ref{BoundCtoD2}}$ and $c_{\ref{BoundCtoD3}}$ such that for all integers $k\ge 0$, the following bound holds:
\begin{align*}
  W_1\left(\cL(\bx_k^C),\cL(\bx_k^D) \right)\le \bbE\left[\|\bx_k^C - \bx_k^D \| \right] 
  \le  \left( c_{\ref{BoundCtoD1}} + c_{\ref{BoundCtoD2}} \sqrt{\varsigma}\right)  \eta \sqrt{k} + c_{\ref{BoundCtoD3}} \sqrt{\eta \log(4k)}  .
\end{align*}

  }
\end{lemma}

\begin{lemma}
\label{lem:M2D}
{\it
  Assume that $\cK$ is a polyhedron with $0$ in its interior.
Assume that  $\bx_0^C = \bx_0^D=\bx_0^M \in \cK$ and that $\bbE[\|\bx_0^C\|] \le \varsigma$. Then for all integers $k\ge0$, the following bound holds
\begin{align*}
  W_1\left(\cL(\bx_k^M),\cL(\bx_k^D) \right) \le \bbE\left[\|\bx_k^M - \bx_k^D \| \right]  
   \le \left(\left( c_{\ref{BoundCtoD1}} + c_{\ref{BoundCtoD2}} \sqrt{\varsigma}\right)  \eta \sqrt{k} + c_{\ref{BoundCtoD3}} \sqrt{\eta \log(4k)}  \right) \left( e^{\eta\ell k} -1 \right).
\end{align*}
}
\end{lemma}

We highlight that Lemma~\ref{lem:C2D} utilizes the rather tight bounds on solutions to Skorokhod problems over a polyhedral domain shown in Theorem~\ref{thm:skorokhodConst}. The derivation of such tight bounds is one of the novelties of our work. More details will be discussed in Section \ref{sec:SkorokhodTightBounnd} and Appendix {\ref{app:skorokhod}.

With all the auxiliary processes defined and their differences, we have the following lemma, which gives a time-dependent bound on $W_1(\cL(\bx_k^A),\cL(\bx_k^C))$:
\const{AtoC1}
\newcommand{\AtoCOneVal}{c_{\ref{BoundCtoD1}}+2\ell \Psi_2(\bz) }
\begin{lemma}
  \label{lem:AtoCdependent}
  {\it
  Assume that $\cK$ is a polyhedron with $0$ in its interior.
  Assume that  $\bx_0^A=\bx_0^C \in \cK$ and that $\bbE[\|\bx_0^A\|] \le \varsigma$. There are constants, $c_{\ref{BoundCtoD2}}$, $c_{\ref{BoundCtoD3}}$ and $c_{\ref{AtoC1}}$, such that for all $k\ge 0$, the following bound holds:
  \begin{align*}
  W_1(\cL(\bx_k^A),\cL(\bx_k^C)) \le \left(
    \left( c_{\ref{AtoC1}} + c_{\ref{BoundCtoD2}} \sqrt{\varsigma}\right)  \eta \sqrt{k} + c_{\ref{BoundCtoD3}} \sqrt{\eta \log(4k)}
    \right)e^{\eta \ell k}.
  \end{align*}
  }
\end{lemma}

\paragraph{Proof of Lemma~\ref{lem:AtoCdependent}}
  Recalling that $\bx_k^{M,0}=\bx_k^A$ and $\bx_k^{M,k+1}=\bx_k^M$ and using the triangle  inequality gives:
  \begin{align}
    \nonumber
    \MoveEqLeft[0]
    W_1(\cL(\bx_k^A),\cL(\bx_k^M))
    \\
    \nonumber
    &\le
      \sum_{s=0}^{k} W_1(\cL(\bx_k^{M,s}),\cL(\bx_k^{M,s+1}))\\
    \nonumber
    &\le \
      \sum_{s=0}^{k} \left(W_1(\cL(\bx_k^{M,s}),\cL(\bx_k^{B,s})) +
      W_1(\cL(\bx_k^{B,s}),\cL(\bx_k^{M,s+1}))\right)\\
    \nonumber
    &\overset{\textrm{Lemmas~\ref{lem:MeanBetween1}~\& ~\ref{lem:MeanBetween2}}}{\le}
      \sum_{s=0}^{k}2\ell\psi_2(s,\bz)\eta \sqrt{k}e^{\eta\ell k}
    \\
    \label{eq:AtoMdependent}
    &\le 2\ell \Psi_2(\bz) \eta \sqrt{k}e^{\eta \ell k}.
  \end{align}
  Here $\psi_2(s,\bz)$ and $\Psi_2(\bz)$ are the terms that bound the decay of probabilistic dependence between the $\bz_k$ variables, as defined in \ref{condition:mixing}.

  Similarly, we bound
  \begin{align}
    \nonumber
    \MoveEqLeft[0]
    W_1(\cL(\bx_k^M),\cL(\bx_k^C))\\
    \nonumber
    &\le W_1(\cL(\bx_k^M),\cL(\bx_k^D))+W_1(\cL(\bx_k^D),\cL(\bx_k^C))
    \\
    \label{eq:MtoCdependent}
    &\overset{\textrm{Lemmas}~\ref{lem:C2D}~\&~\ref{lem:M2D}}{\le}
       \left( (c_{\ref{BoundCtoD1}} + c_{\ref{BoundCtoD2}} \sqrt{\varsigma}) \eta \sqrt{k} + c_{\ref{BoundCtoD3}} \sqrt{\eta \log(4k)} \right) e^{\eta\ell k}.
  \end{align}
  
  Plugging the bounds from (\ref{eq:AtoMdependent}) and (\ref{eq:MtoCdependent}) into (\ref{eq:AtoCTriangle}) proves the lemma, with $c_{\ref{AtoC1}} = \AtoCOneVal $.
  \hfill$\blacksquare$


The proof of Lemma~\ref{lem:AtoC} is completed by showing how the time-dependent bound from Lemma~\ref{lem:AtoCdependent} can be turned into a bound that is independent of $k$. The technique used for this step is based on ideas from \citep{chau2019stochastic}, and is shown in Appendix~\ref{app:switching}.

\section{Quantitative Bounds on Skorokhod Solutions over Polyhedra} \label{sec:SkorokhodTightBounnd}

In this section, we present a result that enables our new bound between the continuous-time process $\bx_t^C$ and the discretized process $\bx_t^M$ when constrained to the set $\cK$ defined by:
\begin{equation}
\label{eq:halfspaceRep}
\cK = \{x | a_i^\top x \le b_i \textrm{ for } i=1,\ldots,m\},
\end{equation}
where $a_i$ are unit vectors.

As discussed in Section \ref{ss:proofOverviewofLemmaAtoC}, the bound in Lemma~\ref{lem:C2D} improves upon the corresponding results in earlier works \cite{bubeck2018sampling,lamperski2021projected}. The improvement arises from the use of Theorem~\ref{thm:skorokhodConst} below, which utilizes the explicit polyhedral structure of $\cK$ to achieve a tighter bound than could be obtained for general convex constraint sets. It is a variation on an earlier result from \cite{dupuis1991lipschitz}. The main distinction is that the proof in \cite{dupuis1991lipschitz} is non-constructive, and so there is no way to calculate the constants, whereas the proof in Appendix~\ref{app:skorokhod} is fully constructive and the constants can be computed explicitly.


\begin{theorem}
  \label{thm:skorokhodConst}
  {\it
  There are constants $c_{\ref{diamBound}}$ and $\alpha \in (0, 1/2]$ such that 
  if $x = \cS(y)$ and $x'=\cS(y')$ are Skorokhod solutions on the polyhedral set $\cK$ defined by (\ref{eq:halfspaceRep}), then for all $t\ge 0$, the following bound holds:
 $$
\sup_{0\le s \le t} \|x_s-x_s'\| \le (c_{\ref{diamBound}}+1) \sup_{0\le s\le t} \|y_s-y'_s\|.
$$
Here
 $$
  c_{\ref{diamBound}} = 6 \left(\frac{1}{\alpha}\right)^{\rank(A)/2}
  $$
and $A = \begin{bmatrix} a_1 & \cdots a_m\end{bmatrix}^\top$ whose rows are the $a_i^\top$ vectors.
  }
\end{theorem}

\section{Limitations}
\label{sec:limitations_Langevin}

Our current work is restricted to polyhedral sets. In particular, Theorem~\ref{thm:skorokhodConst} requires the polyhedral assumption, and it is unclear if Skorokhod problems satisfy similar bounds on any more general classes of constraint sets. As a result, it is unclear if our main results on projected Langevin algorithms can be extended beyond polyhedra. We also only considered constant step sizes, but in many cases decreasing or adaptive step sizes are used in practice. 
Finally, the dependence of the external data variables is limited to the class of $L$-mixing processes, which does not include all the real-world dependent data streams. Furthermore, it can be  difficult to check that a data stream is $L$-mixing without requiring strong assumptions or knowledge about how it is generated.


\section{Conclusion and Future Work} \label{sec:conclusion_Langevin}
In this chapter, we derived non-asymptotic bounds in 1-Wasserstein distance for a constrained Langevin algorithm applied to non-convex functions with dependent data streams satisfying $L$-mixing assumptions. Our convergence bounds match the best known bounds of the unconstrained case up to logarithmic factors, and improve on all existing bounds from the constrained case. 
The tighter bounds are enabled by a constructive and explicit bound on Skorokhod solutions, which builds upon an earlier non-constructive bound from
\citep{dupuis1991lipschitz}.
The analysis of $L$-mixing variables followed by a comparatively simple averaging method. 
Future work will examine extensions beyond polyhedral domains, higher-order Langevin algorithms, alternative approaches to handling constraints, such as mirror descent,  and more sophisticated step size rules.
More specifically, future work will examine whether the projection step, and thus Skorkhod problems, can be circumvented by utilizing different algorithms, such as those based on proximal LMC \citep{brosse2017sampling}.
Additionally, applications to real-world problems such as time series analysis and adaptive control will be studied. 

\chapter{Classical Spectrum Estimators with $L$-Mixing Data}
\label{chap:spectrum_estimator}

In this chapter, we obtain non-asymptotic error bounds for the Bartlett and Welch estimators for $L$-mixing time-series data with unknown means for both batch and online algorithms. We also provide tighter error bounds for the special case when the mean is known and zero.
%
Our error bounds are tighter than the bounds in \cite{lamperski2023nonasymptotic}. In particular, these are the tightest error bounds for the Bartlett and Welch algorithms, whether the mean is known or unknown.
As is standard \cite{stoica2005spectral}, the batch method centers the data using the sample mean.
The online method iteratively uses segments of data to estimate the mean and the power spectral density, and is suitable for both streaming data and large data sets.
This work represents a stepping stone for the non-asymptotic analysis of non-parametric spectral estimation for other less ideal time-dependent data.


 

Despite making progress in developing non-asymptotic error bounds for spectrum estimators, the works \cite{fiecas2019spectral, lamperski2023nonasymptotic} are all limited to zero-mean data.  
Although the zero-mean assumption is widely adopted since the data can be demeaned \cite{stoica2005spectral, brillinger1981time}, subtracting an incorrect mean (which would arise when using the sample mean) will lead to estimation errors. The work \cite{dudek2023spectral} uses a subsampling method to avoid data demeaning and handle non-stationary data, but only covers the asymptotic analysis for almost periodically correlated time series. While it would be interesting to generalize our theory to non-stationary data, this is beyond the scope of this thesis.

The chapter is organized as follows. In Section \ref{sec:Setup_spectrum}, we describe the problem and algorithms, give background on the class of $L$-mixing processes. Section \ref{sec:convergence_analysis} presents the main results on spectral estimation error analysis. Section~\ref{sec:extension_Lmixing} shows the extensions of classical $L$-mixing results and the detailed proofs. In Sections \ref{sec:proofs_supporting} and \ref{sec:proofs_main}, the proofs of supporting lemmas and the main results are shown, respectively. In Section  \ref{sec:sim}, we verify our theory through simulations of a finite-state Markov chain. Conclusion is given in Section~\ref{sec:conclusion_spectrum}.
\section{Problem Setup} \label{sec:Setup_spectrum}

\subsection{Notation}
In addition to the notation defined in Section~\ref{sec:intro_notation}, we further define the following notation. 

For a vector, $x$, $\|x\|_2$ denotes the Euclidean norm.
For a matrix, $A$, $\|A\|_F$ denotes the Frobenius norm.
$A^\star$ denotes the conjugate transpose of $A$.

Let $\cY$ be a finite-dimensional vector space with inner product $\langle \cdot,\cdot\rangle$ and corresponding norm $\|\cdot \|$. For a random variable, $\by\in\cY$, and $q\ge 1$ let $\|\by\|_{L_q}=\left(\bbE[\|\by\|^q]\right)^{1/q}$, which is the corresponding $L_q$ norm. Function $f_t \in L_p[0,T]$ implies that $(\int_0^T |f_t|^p dt)^{\frac{1}{p}} < \infty$.

%
%

\subsection{Problem and Algorithm}

Given a stationary discrete-time stochastic process $\by[k] \in \bbR^n$, the mean, autocovariance sequence, and power spectral density are
\begin{align*}
\mu &= \bbE[\by[i]] \\
R[k] &= \bbE[(\by[i+k] - \mu) (\by[i] - \mu)^\top] \\
\Phi(s) &= \sum_{k = -\infty }^{\infty} e^{-j 2 \pi s k} R[k]
\end{align*}
where $s \in [-1/2, 1/2]$. 

Assuming the true mean $\mu$ is unknown, we want to analyze two non-parametric spectrum estimators, the Bartlett and the Welch estimators. Both methods rely on decomposing the data into segments of $M$ data points and working with Fourier transform estimates. For streamlined notation, the sample mean and Fourier transform estimates for the $i$th data segment are denoted by:
\begin{align*}
\bar{\by}_i &= \frac{1}{M} \sum_{k=0}^{M-1} \by[iK+k]\\
              \hat{\by}_i(s) &= \sum_{k=0}^{M-1} w_k(s) \by[iK +k].
\end{align*}

The Bartlett method has $K=M$ and $w_k(s)=\frac{1}{\sqrt{M}}e^{-j2\pi ks}$, while the Welch method has $K \le M$ and uses $w_k(s)=\frac{v_k}{\|v\|_2}e^{-j2\pi ks}$ for some window vector $0\ne v\in\bbR^M$. Note that when $K<M$, as in the Welch method, the data segments overlap. In both the Bartlett and Welch estimators, $w(s)$ is a Euclidean unit vector for all $s$: $\sum_{k=0}^{M-1}|w_k(s)|^2=1$. In general, we will assume that $K\le M$. (If $K>M$, then the estimators will lose data.)

The running average of the data segment sample means is given by:
$$\hat{\bmu}_k = \frac{1}{k} \sum_{i=0}^{k-1} \bar{\by}_i.$$

Note that
$\bbE[\hat\by_i(s)]=\sum_{i=0}^{M-1}h(s)\mu$, where
$h(s) = \sum_{k=0}^{M-1} w_k(s).$


Set $
\Delta \hat{\by}_k(s) = \hat{\by}_k - h(s) \hat{\bmu}_k.
$
 The proposed algorithms are the following:
\begin{itemize}
\item \textit{Batch Algorithm:}
\begin{equation}  \label{eq:alg_batch}
\begin{aligned}
\hat \bPhi_k(s)&=\frac{1}{k}\sum_{i=0}^{k-1}  \left(\hat \by_i(s) - h(s) \hat{\bmu}_k \right) \left(\hat \by_i(s) - h(s) \hat{\bmu}_k \right)^\star,
\end{aligned}
\end{equation}
\item \textit{Online Algorithm:} 
\begin{equation} \label{eq:alg_online}
\begin{aligned}
\hat{\bmu}_{k+1} &= \hat{\bmu}_k + \alpha_k \left(\bar{\by}_k - \hat{\bmu}_k \right) \\
\hat{\bPhi}_{k+1}(s) & = \hat{\bPhi}_{k}(s) + \alpha_k \left( \Delta \hat \by_k(s) \Delta \hat \by_k(s)^\star - \hat{\bPhi}_k(s)\right),
\end{aligned}
\end{equation}
\end{itemize}
where $\alpha_k=\frac{1}{k+1}$.

The batch algorithm, in particular, reduces to the standard presentations of the Bartlett and Welch algorithms from \cite{stoica2005spectral}, after subtracting the mean from the data. Also, when the mean is known and zero, the batch and online algorithms reduce to
\begin{itemize}
\item \textit{Batch Algorithm with Zero Mean:}
\begin{equation*} 
\begin{aligned}
\hat \bPhi_k(s)&=\frac{1}{k}\sum_{i=0}^{k-1}  \hat{\by}_i(s) \hat{\by}_i(s)^\star,
\end{aligned}
\end{equation*}
\item \textit{Online Algorithm with Zero Mean:} 
\begin{equation*} 
\begin{aligned}
\hat{\bPhi}_{k+1}(s) & = \hat{\bPhi}_{k}(s) + \alpha_k \left( \hat \by_k(s) \hat \by_k(s)^\star - \hat{\bPhi}_k(s)\right),
\end{aligned}
\end{equation*}
\end{itemize}

Our convergence results cover the general cases that dataset has both unknown mean and known mean and the special case of zero-mean dataset.
When the mean is known, it is equivalent to say that the perfect mean estimate exists. 
Then we can always subtract such known mean value from the data to obtain a zero-mean dataset. This is the main motivation that many existing works simply assume the data is zero-mean (See, e.g., \cite{lamperski2023nonasymptotic}).

\subsection{Background on the Class of $L$-mixing Processes} \label{subsec:L-mixing_intro}

In this chapter, we assume that $\by[k]$ is an $L$-mixing data sequence. In this subsection, we present some background on the class of $L$-mixing processes. We start with the classical definitions in continuous
time and describe how they change for discrete time. This change from continuous time to discrete time allows generalization of some results from \cite{gerencser1989class}.

 Let $\cF=(\cF_t)_{t\ge 0}$ be an increasing family of $\sigma$-algebras.
 Let $\cF^+=(\cF_t^+)_{t\ge 0}$ be a decreasing family of $\sigma$-algebras such that for all $t\ge 0$, $\cF_t$ and $\cF_t^+$ are independent,
$\cF_t^+=\cF_0^+$ for all $t\le 0$,
and $\cF_t^+=\sigma\left\{\bigcup_{\epsilon >0} \cF_{t+\epsilon} \right\}$. 
A continuous-time stochastic process $\by_t\in\cY$ is called \emph{$L$-mixing} with respect to $(\cF,\cF^+)$ if 
\begin{itemize}
\item $\by_t$ is measurable with respect to $\cF_t$ for all $t\ge 0$
\item $M_q(\by):=\sup_{t\ge 0}\|\by_t\|_{L_q}<\infty$ for all $q\ge 1$
\item $\Gamma_q(\by):=\int_0^{\infty}\gamma_q(\tau,\by)d\tau<\infty$ for all $q\ge 1$, where $\gamma_q(\tau,\by)=\sup_{t\ge \tau}\|\by_t-\bbE[\by_t|\cF_{t-\tau}^+]\|_{L_q}$. 
\end{itemize}
The number, $\Gamma_q(\by)$ characterizes the speed at which dependencies decay over time.

Now, we introduce the definition of discrete-time $L$-mixing process with some mild modification from the continuous-time definition. Let $\cF = (\cF_k)_{k \ge 0}$ and $ \cF^+ =(\cF_k^+)_{k \ge 0}$ be monotone increasing and decreasing sequences of $\sigma$-algebras, respectively, such that $\cF_k$ and $\cF_k^+$ are independent for all $k \ge 0$. 
%
%
Then the discrete-time process $\by_k$ is $L$-mixing with respect to $(\cF, \cF^+)$ if the continuous-time process defined by $\by_t = \by_{\floor{t}}$ is $L$-mixing with respect to the continuous-time $\sigma$-algebras defined by $\cF_t = \cF_{\floor{t}}$ and $\cF_t^+ = \cF_{\floor{t}}^+$.

The moment bounds remains the same as in continuous time, but the discrete-time counterpart of $\Gamma_q(\by)$ is defined by $\Gamma_{d,q}(\by) = \sum_{k=0}^\infty \gamma_q(k,\by)$. 
Some floor function arithmetic shows the following claim.
\begin{claim} \label{claim:discrete_def2_continuous}
$\gamma_{q}(\tau,\by)=\max\{\gamma_q(\floor{\tau},\by),\gamma_q(\floor{\tau}+1,\by)\}$, which implies that
$
\Gamma_{d,q}(\by)\le \Gamma_q(\by)\le 2\Gamma_{d,q}(\by).
$
\end{claim}
In particular, from this claim, we have $\Gamma_{d,q}(\by)$ is finite  if and only if $\Gamma_q(\by)$ is finite. 

The proof of the claim is postponed to Appendix \ref{app:proofofclaim}.


\begin{remark}
$L$-mixing processes can be defined in both continuous time and discrete time. For the results presented in this chapter, we examine discrete-time $L$-mixing processes. 
In particular, Corollary~\ref{thm:L_mixing_sum} in Section~\ref{sec:extension_Lmixing} is a discrete-time, multidimensional variation of Theorem 1.1 in \cite{gerencser1989class}, for scalar continuous-time processes.
\end{remark} 

\subsection{Comparison with Assumptions from \cite{lamperski2023nonasymptotic}}
\label{ss:comparison}
In this subsection, we show how the $L$-mixing assumption compared with the assumptions from \cite{lamperski2023nonasymptotic}, which requires that at least one of following two assumptions hold:
\begin{enumerate}[label={A\thechapter.\arabic*)}, ref={A\thechapter.\arabic*}]
\item
  \label{a:gaussian}
  $\by[k]$ is Gaussian
\item
  \label{a:subgaussian}
  There is an impulse  response sequence $h[k]\in\bbR^{n\times m}$ such that
  $\by[k] = \sum_{\ell=-\infty}^{\infty} h[k-\ell]\bzeta[\ell]$, where $\bzeta[k]=\begin{bmatrix}\bzeta_1[k] & \cdots & \bzeta_m[k]\end{bmatrix}^\top$ such that for $i=1,\ldots,m$ and for $k\in \bbZ$, $\bzeta_i[k]$ are independent $\sigma$-sub-Gaussian random variables.
\end{enumerate}


The class of $L$-mixing processes contains a wide variety of processes that cannot be modeled by the assumptions from \cite{lamperski2023nonasymptotic}, including measurements of geometrically ergodic Markov chains, \cite{gerencser2002new}, which can be used to model a wide variety of stable nonlinear stochastic systems. 
\footnote{The work in \cite{gerencser2002new} only proves the $L$-mixing property for measurements of uniformly geometrically ergodic Markov chains satisfying a $1$-step Doeblin condition. We hypothesize that measurements of irreducible, $V$-uniformly ergodic Markov chains are also $L$-mixing. The class of irreducible, $V$-uniformly ergodic Markov chains is broad, and covers nonlinear stochastic dynamical systems which satisfy a stochastic Lyapunov stability condition. See~\cite{meyn2012markov,douc2018markov}.} 
In particular, measurements of an ergodic Markov chain on a finite state space are $L$-mixing, but do not fit the assumptions from \cite{lamperski2023nonasymptotic}.  On the other hand, in many cases, the processes satisfying the assumptions from \cite{lamperski2023nonasymptotic} are also $L$-mixing. 
%
%
%

Furthermore, the class of $L$-mixing processes remains $L$-mixing under a variety of operations. In particular, 
if $\bzeta[k]$ is $L$-mixing, passing $\bzeta[k]$ through a stable, causal linear filter results in another $L$-mixing sequence. 
(Specific conditions on the filter are discussed in the result below.)
 If $f$ is Lipschitz, then $f(\bzeta[k])$ is $L$-mixing. The product of two $L$-mixing sequences is also $L$-mixing. As a result, rather complex processes can be shown to be $L$-mixing. 

The next result shows under suitable hypotheses on the filter $h$, data satisfying assumption \ref{a:subgaussian} are also $L$-mixing. It is proved in Appendix~\ref{app:proof_comparison}.

\begin{proposition}
  \label{prop:comparison}
  {\it
    If $\by[k]$ satisfies \ref{a:subgaussian} and $h$ is causal with $\sum_{\ell=0}^{\infty}\|h[\ell]\|_2(\ell+1)<\infty$, then $\by[k]$ is $L$-mixing with
    \begin{align*}
      M_q(\by)&\le 8m\sigma \sqrt{q}\sum_{\ell=0}^{\infty} \|h[\ell]\|_{2}\\
\Gamma_{d,q}(\by)&\le 8m\sigma \sqrt{q}\sum_{\ell=0}^{\infty} \|h[\ell]\|_{2}(\ell+1).
    \end{align*}
}
\end{proposition}

\begin{remark}
In the case that $\by[k]$ is Gaussian, under the conditions that $\Phi(s)$ admits a spectral factorization (see \cite{wiener1957prediction}), $\by[k]$ also satisfies \ref{a:subgaussian} with a causal filter $h$, $m=n$, and $\bzeta[k]$ Gaussian. In particular, when $\by[k]$ is generated by a stable linear Gaussian state space system, $h$ can be computed from the Kalman filter, and the hypotheses of Proposition~\ref{prop:comparison} hold. However, finding more general conditions to ensure that $h$ satisfies the requirements of Proposition~\ref{prop:comparison} is out of the scope of this thesis.
\end{remark}

\subsection{$L$-mixing Properties of Transformed Data}

For the sake of notation simplicity, we set $\tilde{\by}(s) = \hat{\by}(s) - h(s) \mu$ throughout this chapter. Since the error bounds do not depend on $s$, we drop $s$ in the corresponding proofs for compact notation.

The following lemma describes how $L$-mixing properties of the original data sequence induce $L$-mixing properties  
on the vectors and matrices used in the spectral estimation algorithms. 
\const{c_M_y}
\const{c_Gamma_y}
\begin{lemma} \label{lem:L-mixing_constant_collection}
\it{
If $\by[k]$ is $L$-mixing with respect to $(\cF, \cF^+)$, then for all $s \in \bbR$, $\tilde{\by}(s)$ and $\tilde{\by}(s) \tilde{\by}^\star(s)$ are $L$-mixing with respect to $(\cG, \cG^+)$ where $\cG_i = \cF_{iK+M-1}$ for all $i \in \bbN$. Furthermore, for all $q \ge 1$, the following bounds hold:
\begin{align*}
&M_{2q}(\tilde{\by}(s)) \le  4 \sqrt{(2q-1) M_{2q}(\by) \Gamma_{d,2q}(\by)} \coloneqq c_{\ref{c_M_y},q} \\
&\Gamma_{d,2q}(\tilde{\by}(s)) \le  2 (\floor{\frac{M-1}{K}} + 1)  c_{\ref{c_M_y},q} +  (\floor{\frac{M-1}{K}} + 1) \Gamma_{d,2q}(\by)
 \coloneqq c_{\ref{c_Gamma_y},q}\\
&M_{2q}(\tilde{\by}(s) \tilde{\by}(s)^\star) \le c_{\ref{c_M_y},2q}^2 \\
&\Gamma_{d,2q}(\tilde{\by}(s) \tilde{\by}(s)^\star) \le 6 c_{\ref{c_M_y},2q} c_{\ref{c_Gamma_y},2q}.
\end{align*}
In particular, if $\mu$ is known and $\mu=0$, then we obtain tighter bounds:
\begin{align*}
&M_{2q}(\tilde{\by}(s)) \le  2 \sqrt{2(2q-1) M_{2q}(\by) \Gamma_{d,2q}(\by)} \coloneqq \tilde{c}_{\ref{c_M_y},q} \\
&\Gamma_{d,2q}(\tilde{\by}(s)) \le  2 (\floor{\frac{M-1}{K}} + 1)  \tilde{c}_{\ref{c_M_y},q} +  (\floor{\frac{M-1}{K}} + 1) \Gamma_{d,2q}(\by)
 \coloneqq \tilde{c}_{\ref{c_Gamma_y},q}\\
&M_{2q}(\tilde{\by}(s) \tilde{\by}(s)^\star) \le \tilde{c}_{\ref{c_M_y},2q}^2 \\
&\Gamma_{d,2q}(\tilde{\by}(s) \tilde{\by}(s)^\star) \le 6 \tilde{c}_{\ref{c_M_y},2q} \tilde{c}_{\ref{c_Gamma_y},2q}.
\end{align*}
}
\end{lemma}

\section{Convergence Analysis} \label{sec:convergence_analysis}

Let $\bar{\Phi}(s) = \bbE[(\hat{\by}_i(s) - h(s) \mu ) (\hat{\by}_i(s) - h(s) \mu)^\star]$ where $\mu = \bbE[\by[i]] = \bbE[\bar{\by}_i] = \bbE[\hat{\bmu}_k]  $ due to the stationary assumption. 

In this section, we present a supporting result followed by the main results. 

\subsection{Convergence of Mean Estimates}

The following lemma quantifies the deviation between $\hat{\bmu}_k$ and $\mu$ in expectation, which helps to obtain the explicit error bounds in the main results. Note that $\hat{\bmu}$ is an unbiased estimator.

\begin{lemma} \label{lem:mean_estimate_error}
\it{
Let $\by[k]$ be an $L$-mixing sequence. Assume $\hat{\bmu}_0 = 0 $, $\alpha_j= \frac{1}{j+1}$ for all integers $j\in [0,k-1]$, then for all integers $k \ge 1$ and all $q\ge 1$: 
$$
\|\hat{\bmu}_k - \mu \|_{L_{2q}} \le  c_{q} \frac{ 1 }{\sqrt{M}} \frac{1}{\sqrt{k}} 
$$
where $c_{q} \hspace{-2pt}=\hspace{-2pt}c_{\ref{c_M_y},q} \left( \floor{\frac{M-1}{K}} + 1 \right)$ and $c_{\ref{c_M_y},q}$ is defined in Lemma~\ref{lem:L-mixing_constant_collection}.
}
\end{lemma}

\subsection{Main Results}
The following theorems show the concentration of the estimates around their expected value for both batch and online algorithms.

\begin{theorem} \label{theorem_main_batch}
  {\it
    Let $\by[k]$ be an $L$-mixing sequence. For the batch algorithm \eqref{eq:alg_batch}
    with total number of iterations, $ k \ge 1$, and all $q\ge 1$:
\begin{align*}
\MoveEqLeft[0]
\left\|\hat{\bPhi}_k(s) - \bar{\Phi}(s)] \right\|_{L_{q}}  \le \left(  4 \sqrt{6 (2q-1) c_{\ref{c_M_y},2q}^3 c_{\ref{c_Gamma_y},2q}} + 2 c_{\ref{c_M_y},2q} c_{2q}   + c_{2q}^2  \right) \frac{1}{\sqrt{k}}
\end{align*}
where $c_{\ref{c_M_y},2q}$, $c_{\ref{c_Gamma_y},2q}$, and $c_{2q}$ are defined in Lemma~\ref{lem:L-mixing_constant_collection} and Lemma~\ref{lem:mean_estimate_error}.
}
\end{theorem}

\begin{theorem} \label{theorem_main_online}
  {\it
    Let $\by[k]$ be an $L$-mixing sequence. For the online algorithm \eqref{eq:alg_online}, assume that $\hat{\bmu}_0=0$, $\alpha_j = \frac{1}{j+1}$, $\forall j \in \bbN $ and $j \in [0, k-1]$, 
    then for all integers $ k \ge 2$ and all $q\ge 1$:
\begin{align*}
\MoveEqLeft[0]
\left\|\hat{\bPhi}_k(s) - \bar{\Phi}(s)] \right\|_{L_{q}}  \le b_{q} \frac{1}{\sqrt{k}} +  (M_{4q}(\by)^2  + 2 c_{\ref{c_M_y},2q}  M_{4q}(\by) ) \frac{M}{k}   
\end{align*}
where 
$
b_q =  4 \sqrt{6 (2q-1) c_{\ref{c_M_y},2q}^3 c_{\ref{c_Gamma_y},2q}}  + 6c_{\ref{c_M_y},2q} c_{2q} + 2  c_{2q}^2 
$
and $c_{\ref{c_M_y},2q}$, $c_{\ref{c_Gamma_y},2q}$, and $c_{2q}$ are defined in Lemma~\ref{lem:L-mixing_constant_collection} and Lemma~\ref{lem:mean_estimate_error}.
}
\end{theorem}


The following Corollary presents a tighter bound when the mean of the dataset is known.
\begin{corollary} \label{cor:known_mean}{\it
Let $\by[k]$ be an $L$-mixing sequence with known mean and $\alpha_j = \frac{1}{j+1}$, $\forall j \in \bbN$ and $j \in [0,k-1]$.  For both the batch and online algorithms, for all integers $k \ge 1$ and all $q \ge 1$:
\begin{align*}
\MoveEqLeft[0]
\left\|\hat{\bPhi}_k(s) - \bar{\Phi}(s) \right\|_{L_{q}} \le  4 \sqrt{6 (2q-1) c_{\ref{c_M_y},2q}^3 c_{\ref{c_Gamma_y},2q}} \frac{1}{\sqrt{k}}.
\end{align*}
In particular, when $\mu=0$, we obtain a tighter bound:
\begin{align*}
\MoveEqLeft[0]
\left\|\hat{\bPhi}_k(s) - \bar{\Phi}(s) \right\|_{L_{q}} \le  4 \sqrt{6 (2q-1) \tilde{c}_{\ref{c_M_y},2q}^3 \tilde{c}_{\ref{c_Gamma_y},2q}} \frac{1}{\sqrt{k}}
\end{align*}
where $c_{\ref{c_M_y},2q}$, $c_{\ref{c_Gamma_y},2q}$, $\tilde{c}_{\ref{c_M_y},2q}$, $\tilde{c}_{\ref{c_Gamma_y},2q}$ are defined in Lemma~\ref{lem:L-mixing_constant_collection}. 
}
\end{corollary}

If the factors from Theorem~\ref{theorem_main_batch}, Theorem~\ref{theorem_main_online}, and Corollary~\ref{cor:known_mean} grow polynomially in $q$, then error bounds with high probability can be implied. The Markov chain we use in Section \ref{sec:sim} and the example in Proposition~\ref{prop:comparison} both satisfy the polynomial growth assumption and thus have the bound in Theorem~\ref{thm:highProb} below. Furthermore, to complete the error bound analysis, the bounds on bias are also given in Proposition~\ref{prop:bias}.  

The proofs of the following theorem and proposition are shown in Appendix~\ref{app:proof_highProb} and Appendix~\ref{app:proof_prop:bias}, respectively.

The bounds from Theorem~\ref{theorem_main_batch},  Theorem~\ref{theorem_main_online}, and Corollary~\ref{cor:known_mean} share a unified form, $f_k g_q= \left(a_1 \frac{1}{\sqrt{k}} + a_2 \frac{M}{k} \right) g_q$. Here, we can choose proper constants $a_1$ and $a_2$ and a  function of $q$, $g_q$, in the three scenarios respectively. The next result shows that if $g_q$ is a polynomial, then high-probability bounds can be obtained. 
\begin{theorem}
  \label{thm:highProb}
  {\it
  If error bounds from Theorem~\ref{theorem_main_batch},  Theorem~\ref{theorem_main_online}, and Corollary~\ref{cor:known_mean} can be bounded above by $f_k q^r$ for all $q \ge 1$ and $r >0$, then for all $\nu\in (0,1)$ and all $k \ge 2$:
    \begin{align*}
      \bbP \left(
        \|\hat{\bPhi}_k(s)-\bar{\Phi}(s)\|_F> f_k e^r\max\left\{1,\frac{(\ln \nu^{-1})^{r}}{r^r}\right\}
      \right)
      \le \nu.
    \end{align*}
  }
\end{theorem}

\begin{remark}
For Bartlett and Welch methods, typically, we have $\frac{K}{M} \le 1$ and the total number of data is $N = (k-1)K+ M$, which imply $k \le \frac{N}{K}$. In practice, a commonly used value is $\frac{M}{K} = 2$ for the Welch estimator. Therefore, when the mean is unknown, Theorem~\ref{thm:highProb} gives a bound of $O(\sqrt{\frac{K}{N}})$ for the batch algorithm and a bound of $O(\sqrt{\frac{K}{N}})$ when $k \gg M$ for the online algorithm. When the mean is known, Theorem~\ref{thm:highProb} gives a bound of $O(\sqrt{\frac{K}{N}})$ for both batch and online algorithms. These results are tighter than those in \cite{lamperski2023nonasymptotic}.
\end{remark}

\begin{proposition} \label{prop:bias}
  {\it
  If $\by[k]$ is $L$-mixing then:
    \begin{itemize}
  \item The bias of the Bartlett estimator is bounded by
  \begin{align*}
    \|\Phi(s)-\bar{\Phi}(s)\|_2\le 2 M_2(\by )\sum_{|k|\ge M}\gamma_2(|k|,\by)+ 
    \frac{ 2 M_2(\by )}{M}\sum_{|k|<M} |k| \gamma_2(|k|,\by).
  \end{align*}
  \item The bias of the Welch estimator is bounded by
  \begin{align*}
    \|\Phi(s)-\bar{\Phi}(s)\|_2\le  2 M_2(\by) \sum_{|k|\ge M}\gamma_2(|k|,\by)+
    2 M_2(\by )\sum_{|k|<M}\gamma_2(|k|,\by)\left( 1- \sum_{i=|k|}^{M-1}\frac{v_{i-|k|}v_i}{\|v\|_2^2}\right).
  \end{align*}
  \end{itemize}
  }
\end{proposition}

\begin{remark}
If we further assume that the mean of $\by[k]$ is known and zero, the bounds above are of factor 2 tighter. 
\end{remark}

  \begin{remark}
    Combined the bounds on the deviation of the spectral estimate to its expectation with the bounds on the bias in Proposition~\ref{prop:bias} above, we can see the trade-off between bias and variance. In particular, bounds in Theorem~\ref{theorem_main_online} increases monotonically with $M$, while the bound from Proposition~\ref{prop:bias} decreases monotonically with $M$. 
  \end{remark}


\section{Variations on Classical $L$-mixing Results} \label{sec:extension_Lmixing}

Extensions of classical $L$-mixing results to the case of stochastic processes with values in an arbitrary finite-dimensional inner product space are presented here. The key result, Corollary~\ref{thm:L_mixing_sum}, is crucial to prove Lemma~\ref{lem:L-mixing_constant_collection}, Lemma~\ref{lem:mean_estimate_error}, Theorem~\ref{theorem_main_batch}, Theorem~\ref{theorem_main_online}, and Corollary~\ref{cor:known_mean}.

The following generalizes Lemma 2.3 of \cite{gerencser1989class}.

\begin{lemma}
  {\it
    \label{lem:innerProd}
  If $\by_t\in\cY$ is a zero-mean $L$-mixing process with respect to $(\cF,\cF^+)$ and $\bz\in\cY$ is $\cF_s$-measurable  with $s\le t$, then for any $p\ge 1$ and $q\ge 1$ with $\frac{1}{p}+\frac{1}{q}$, we have
  $$
  \left|\bbE\left[\langle \by_t,\bz\rangle\right] \right|\le 2\gamma_p(t-s,\by)\|\bz\|_{L_q}.
  $$
  }
\end{lemma}
\paragraph*{Proof} 

  We follow the same steps as the proof  in \cite{gerencser1989class}, but replace multiplication with
 an inner product. The details are given below:

 Let $\by_{t,s}^+ =\bbE\left[\by_t \vert \cF_s^+ \right]$. 
 Decompose as following:
 \begin{align*}
    \bbE\left[\langle \by_t, \bz \rangle\right] &= \bbE\left[ \langle \by_{t,s}^+ + \left( \by_t -  \by_{t,s}^+\right), \bz \rangle  \right] \\
    & = \bbE\left[ \langle \by_{t,s}^+ , \bz \rangle  \right] + \bbE\left[ \langle  \by_t -  \by_{t,s}^+, \bz \rangle  \right] \\
    & = \langle \bbE\left[ \by_{t,s}^+ \right], \bbE\left[ \bz\right]   \rangle + \bbE\left[ \langle   \by_t -  \by_{t,s}^+ , \bz \rangle  \right]
 \end{align*}
where the third equality uses the fact that $\by_{t,s}^+$ is independent of $\cF_s$. Additionally, since $\bbE[\by_t] = 0$, we have
$
\bbE\left[\by_{t,s}^+ \right] = - \bbE\left[ \by_t -  \by_{t,s}^+ \right]. 
$

Therefore, taking the absolute value and applying the Cauchy–Schwarz inequality and Jensen's inequality, we obtain 
\begin{align*}
\left|  \bbE\left[\langle \by_t, \bz \rangle\right] \right| &\le \left\| \bbE\left[ \by_t -  \by_{t,s}^+ \right]\right\| \left\|  \bbE\left[ \bz\right] \right\| + \bbE\left[ \left| \langle  \by_t -  \by_{t,s}^+ , \bz \rangle  \right| \right] \\
& \le\| \by_t -  \by_{t,s}^+ \|_{L_p} \|\bz\|_{L_q}   +  \|\by_t -  \by_{t,s}^+\|_{L_p} \|\bz\|_{L_q}
\end{align*}
where for the second inequality the first term uses the monotonicity of $L_p$ norm and the second term uses H\"{o}lder's inequality. Therefore, using the definitions of $\gamma_p(t-s,\by)$ completes the proof.
\QED

The following supporting lemma is used to prove Lemma~\ref{lem:integral}, and it is the same as Lemma 2.5 in \cite{gerencser1989class}. The proof is also presented in \cite{gerencser1989class}, so we omit the proof here.
\begin{lemma} \label{lem:support_innerProd}
\it{ 
  Let $g_t, k_t$ be nonnegative measurable functions in $[0,T]$ such that $g_t$ is bounded and for all $0 \le t \le T$ and $m \ge 1$,
$$
g_t \le \int_0^t g_s^{1-\frac{1}{m}} k_s ds.
$$
Then, the following holds 
$$
g_t \le \left( \frac{1}{m} \int_0^t k_s ds \right)^m.           
$$
}
\end{lemma}

The following is the generalization of Theorem 1.1 in \cite{gerencser1989class}.

\begin{lemma}
  \label{lem:integral}
  {\it
    Let $\bu_t\in\cY$ be a zero-mean $L$-mixing process and let $f_t\in \bbC$ and $f_t \in L_2[0,T]$. For all $m\ge 1$ and all $T\ge 0$:
    \begin{align*}
      \left\|\int_0^Tf_t \bu_t dt\right\|_{L_{2m}} \hspace{-18pt} \le 
      2\left((2m-1)M_{2m}(\bu)\Gamma_{2m}(\bu)\hspace{-3pt}\int_0^T \hspace{-3pt} |f_t|^2 dt\right)^{\frac{1}{2}}\hspace{-5pt}.
    \end{align*}    
  }
\end{lemma}
\paragraph*{Proof} 


Let $\bx_t = \int_0^t f_s \bu_s ds$ and $g_t = \bbE\left[ \|\bx_t\|^{2m}\right]$.
Note that $\frac{d}{dt} \bx_t = f_t \bu_t$.

Then, the chain rule gives the following
\begin{equation} \label{eq:derivative_one}
\begin{aligned}
\frac{d}{dt} \|\bx_t\|^{2m} &= m \|\bx_t\|^{2(m-1)} \frac{d}{dt} \langle \bx_t,\bx_t \rangle \\
& = 2m \|\bx_t\|^{2(m-1)} \Re \langle \bx_t, \frac{d}{dt}\bx_t \rangle \\
& = 2m \|\bx_t\|^{2(m-1)} \Re \langle \bx_t, f_t \bu_t  \rangle
\end{aligned}
\end{equation}
and 
\begin{equation} \label{eq:derivative_two}
\begin{aligned}
&\frac{d}{dt} \left( \|\bx_t\|^{2(m-1)} \bx_t \right) \\
& = \|\bx_t\|^{2(m-1)} \frac{d}{dt} \bx_t + (m-1) \|\bx_t\|^{2(m-2)}\frac{d}{dt} \|\bx_t\|^2 \bx_t \\
& = \|\bx_t\|^{2(m-1)}  f_t \bu_t +2 (m-1) \|\bx_t\|^{2(m-2)} \Re \langle \bx_t, f_t \bu_t \rangle \bx_t.
\end{aligned}
\end{equation}

Integrating \eqref{eq:derivative_one}, we obtain
\begin{equation} \label{eq:xT2m}
\begin{aligned}
\|\bx_T\|^{2m} &= \int_0^T 2m \|\bx_t\|^{2(m-1)} \Re \langle \bx_t, f_t \bu_t   \rangle dt \\
& = \int_0^T 2m  \Re \left \langle \int_0^t \frac{d}{d s} \left( \|\bx_s\|^{2(m-1)} \bx_s \right) ds, f_t \bu_t \right \rangle dt    \\
& = 2m \int_0^T   \Re \left \langle \int_0^t   \|\bx_s\|^{2(m-1)}  f_s \bu_s d s, f_t \bu_t \right \rangle dt \\
& \quad + 2m \int_0^T \Re \left\langle \int_0^t 2 (m-1) \|\bx_s\|^{2(m-2)}
 \Re \langle \bx_s, f_s \bu_s \rangle \bx_s ds, f_t \bu_t \right\rangle dt.
\end{aligned}
\end{equation}
Since $\|\bx_T\|^{2m}$ is a non-negative scalar, $g_T = |g_T|$. Therefore, we take expectation and absolute value on the right of \eqref{eq:xT2m} and examine the upper bounds of the two terms separately.

For the first term of \eqref{eq:xT2m}, we have
\begin{equation} \label{eq:first_term}
\begin{aligned}
  &\left| \bbE\left[ \int_0^T   \Re \left \langle \int_0^t   \|\bx_s\|^{2(m-1)}  f_s \bu_s d s, f_t \bu_t \right \rangle dt \right]\right| \\
  &= \left|  \int_0^T  \int_0^t \Re \left( \bbE\left[ \left \langle f_t \bu_t ,  \|\bx_s\|^{2(m-1)}  f_s \bu_s \right \rangle  \right] \right)d s dt \right| \\
  & \le \int_0^T  \int_0^t \left| \bbE\left[ \left \langle f_t \bu_t ,  \|\bx_s\|^{2(m-1)}  f_s \bu_s \right \rangle  \right] \right| d s dt \\
  & =  \int_0^T  \int_0^t |\bar{f_t} f_s| \left| \bbE\left[ \left \langle \bu_t ,  \|\bx_s\|^{2(m-1)}  \bu_s \right \rangle  \right] \right| d s dt
\end{aligned}
\end{equation}
where the first equality uses the fact that linear operators commute and Fubini's theorem and the first inequality uses triangle inequality and modulus inequality for the real part. 

Let $\bz_s = \|\bx_s\|^{2(m-1)} \bu_s$. By definition, $\bz_s$ is $\cF_s$-measurable. 

Now, we focus on bounding $\left| \bbE\left[ \left \langle \bu_t ,  \|\bx_s\|^{2(m-1)}  \bu_s \right \rangle  \right] \right|$. Firstly, applying Lemma~\ref{lem:innerProd} with $p=2m, q= \frac{2m}{2m-1}$ gives 
\begin{align} \label{eq:expacted_innerprod}
\left| \bbE\left[ \left \langle \bu_t ,  \|\bx_s\|^{2(m-1)}  \bu_s \right \rangle  \right] \right| \le 2 \gamma_{2m}(t-s, \bu) \|\bz_s \|_{L_q}.
\end{align}

Then, applying H\"{o}lder's inequality to $\|\bz_s \|_{L_q} $ gives
\begin{align} \label{eq:z_Lq}
& \bbE\left[ \left\| \|\bx_s\|^{2(m-1)} \bu_s \right\|^q\right]^{1/q} \nonumber \\
& = \bbE\left[  \|\bx_s\|^{2(m-1)q} \|\bu_s\|^q \right]^{1/q} \nonumber\\
& \le \left( \left\| \|\bx_s\|^{2(m-1)q} \right\|_{L_\alpha} \left\| \|\bu_s\|^{q}  \right\|_{L_\beta}\right)^{1/q}  \nonumber \\
& = \bbE\left[ \|\bx_s\|^{2(m-1)q \alpha}  \right]^{\frac{1}{q \alpha}} \bbE\left[ \|\bu_s\|^{q\beta}\right]^{\frac{1}{q \beta}}.
\end{align}
Here, choose $\beta$ such that $q \beta = 2m$, i.e. $\beta = 2m-1$, and so $q \alpha = \frac{2m}{2m-1} \frac{2m-1}{2m-2} = \frac{2m}{2m-2}$.

Therefore, \eqref{eq:z_Lq} is upper bounded by 
\begin{align} \label{eq:z_Lq_bound}
 g_s^{1- \frac{1}{m}} M_{2m}(\bu).
\end{align}

Therefore, plugging \eqref{eq:z_Lq_bound} into \eqref{eq:expacted_innerprod}, we obtain 
\begin{align} \label{eq:first_bound}
\left| \bbE\left[ \left \langle \bu_t ,  \|\bx_s\|^{2(m-1)}  \bu_s \right \rangle  \right] \right|  \le 2 \gamma_{2m}(t-s, \bu) M_{2m}(\bu) g_s^{1- \frac{1}{m}}.
\end{align}

Now, we focus on the second term of \eqref{eq:xT2m}. With similar steps as in \eqref{eq:first_term}, we have
\begin{align*}
& \left| \bbE\left[ \int_0^T \Re \left\langle \int_0^t \|\bx_s\|^{2(m-2)}
 \Re \langle \bx_s, f_s \bu_s \rangle \bx_s ds, f_t \bu_t \right\rangle dt \right]\right| \\
 & \le  \int_0^T \int_0^t \left|\bbE\left[ \left\langle f_t \bu_t, \|\bx_s\|^{2(m-2)}
 \Re \langle \bx_s, f_s \bu_s \rangle \bx_s  \right\rangle\right] \right| ds dt.
\end{align*}

Let $\tilde{\bz}_s =  \|\bx_s\|^{2(m-2)}
 \Re \langle \bx_s, f_s \bu_s \rangle \bx_s $ and $\tilde{\bz}_s$ is $\cF_s$-measurable. Recall that $q= \frac{2m}{2m-1}$, and we have
 \begin{align*}
&\bbE\left[\left\| \|\bx_s\|^{2(m-2)}
 \Re \langle \bx_s, f_s \bu_s \rangle \bx_s \right\|^{q} \right]^{1/q} \\
& = \bbE\left[\|\bx_s\|^{2(m-2)q}
\|\Re \langle \bx_s, f_s \bu_s \rangle\|^q \left\|  \bx_s \right\|^{q} \right]^{1/q} \\
& \le \bbE\left[\|\bx_s\|^{2(m-2)q}
\| \bx_s\|^q \|f_s \bu_s \|^q \left\|  \bx_s \right\|^{q} \right]^{1/q} \\
& =  \bbE\left[\|\bx_s\|^{2(m-1)q}
\|f_s \bu_s \|^q \right]^{1/q} \\
& \le \bbE[ \|\bx_s\|^{2(m-1)q \alpha}]^{\frac{1}{q \alpha}} \bbE[
\|f_s \bu_s \|^{q \beta}]^{\frac{1}{q\beta}}
 \end{align*}
where the first equality uses absolute homogeneity, the first inequality uses the Cauchy–Schwarz inequality and the second inequality uses  H\"{o}lder's inequality by choosing $\alpha$, $\beta$ same as before:  $\alpha = \frac{2m-1}{2m-2}$ and $\beta = 2m-1$. 

Note that 
\begin{align*}
\bbE\left[ \| f_s \bu_s \|^{q \beta}\right]^{\frac{1}{q\beta}} \le |f_s| \bbE\left[ \|\bu_s \|^{q \beta}\right]^{\frac{1}{q\beta}}
\end{align*}
and 
\begin{align*}
\gamma_{2m}(t-s, f_t \bu) = |f_t|\gamma_{2m}(t-s, \bu).
\end{align*}

Similarly, using Lemma~\ref{lem:innerProd} and the bounds above, we obtain:
\begin{equation}\label{eq:second_bound}
\begin{aligned} 
& \left|\bbE\left[ \left\langle f_t \bu_t, \|\bx_s\|^{2(m-2)}
 \Re \langle \bx_s, f_s \bu_s \rangle \bx_s  \right\rangle\right] \right| \\
 & \le  2|f_t||f_s| \gamma_{2m}(t-s, \bu) M_{2m}(\bu) g_s^{1-\frac{1}{m}}.
\end{aligned}
\end{equation}

Therefore, combining the bounds in \eqref{eq:first_bound} and \eqref{eq:second_bound}, we have
\begin{align}
  \nonumber
& g_T \le 4m(2m-1) M_{2m}(\bu) \\ \nonumber
& \hspace{30pt} \int_0^T \int_0^t 
|f_s| |f_t| \gamma_{2m}(t-s, \bu) g_s^{1- \frac{1}{m}} ds dt \\ \nonumber
& = 4m(2m-1) M_{2m}(\bu) \\
& \hspace{30pt} \int_0^T g_s^{1- \frac{1}{m}} |f_s|\int_s^T |f_t| \gamma_{2m}(t-s, \bu)  dt ds
\label{eq:g_T_bound_intermediate}
\end{align}
where the equality is obtained via changing the order of the integration. Set $C= 4m(2m-1) M_{2m}(\bu)$.

Define the function $h_s$ as below and then apply Cauchy–Schwarz inequality
\begin{align*}
h_s &= \int_s^T |f_t| \gamma_{2m}(t-s, \bu)  dt \\
& \le \left( \int_s^T \left( |f_t| \gamma_{2m}(t-s, \bu)^{1/2} \right)^2 dt \right)^{1/2} \cdot \\
& \hspace{60pt} \left( \int_s^T \left( \gamma_{2m}(t-s, \bu)^{1/2} \right)^2 dt \right)^{1/2} \\
& \le \Gamma_{2m}(\bu)^{1/2} \left( \int_s^T \left( |f_t| \gamma_{2m}(t-s, \bu)^{1/2} \right)^2 dt \right)^{1/2} .
\end{align*}

Then, 
\begin{align} 
  \nonumber
& \|h_s\|_{L_2}  \\
\nonumber
&\le  \Gamma_{2m}(\bu)^{1/2}  \left(\int_0^T  \int_s^T  |f_t|^2 \gamma_{2m}(t-s, \bu) dt ds \right)^{1/2}\\
\nonumber
&\le  \Gamma_{2m}(\bu)^{1/2}  \left(\int_0^T  |f_t|^2 \int_0^t   \gamma_{2m}(t-s, \bu) ds dt \right)^{1/2}\\
& \le \Gamma_{2m}(\bu) \left(\int_0^T  |f_t|^2 dt \right)^{1/2} . \label{eq:hs_norm}
\end{align}

Also, applying Lemma~\ref{lem:support_innerProd} to \eqref{eq:g_T_bound_intermediate} by setting $k_s = C |f_s||h_s|$,  
we obtain
\begin{align} \label{eq:g_T_bound}
g_T \le (C/m)^m \left( \int_0^T |f_s| | h_s|ds\right)^m.
\end{align}

Then, by H\"{o}lder's inequality, we have 
\begin{align} \label{eq:int_fs_hs}
\int_0^T |f_s| |h_s|ds \le \left( \int_0^T |f_s|^2 ds \right)^{1/2} \left( \int_0^T |h_s|^2 ds \right)^{1/2}.
\end{align}

Plugging \eqref{eq:hs_norm} into \eqref{eq:int_fs_hs} and further into \eqref{eq:g_T_bound} and then raising both sides of \eqref{eq:g_T_bound} to an exponent $\frac{1}{2m}$ completes the proof.
\QED

The convergence analysis of this chapter repeatedly uses the following result. It is a discrete-time, multidimensional variation of Theorem 1.1 in \cite{gerencser1989class}. The following Corollary uses Lemma~\ref{lem:integral} with $\by_t = \by_{\floor{t}}$, $w_t = w_{\floor{t}}$ ($\by$ and $w$ below correspond to $\bu$ and $f$ in Lemma~\ref{lem:integral}), and $\Gamma_{2m}(\bu)$ replaced by discrete-time version. 
\begin{corollary}
  {\it
    \label{thm:L_mixing_sum}
    Let $\by_k\in\cY$ be a zero-mean $L$-mixing discrete-time process and let $w_k\in\bbC$. For all $M\ge 1$ and all $q\ge 1$:
    \begin{align*}
    \left\|\sum_{k=0}^{M-1}w_k \by_k \right\|_{L_{2q}} \hspace{-15pt} \le 
      2 \left(2(2q-1)M_{2q}(\by)\Gamma_{d,2q}(\by)
        \sum_{k=0}^{M-1}|w_k|^2
     \right)^{\frac{1}{2}}\hspace{-5pt}.
    \end{align*}
  }
\end{corollary}

\section{Proofs of Supporting Lemmas} \label{sec:proofs_supporting}
\subsection{Proof of Lemma~\ref{lem:L-mixing_constant_collection}}
Knowing that $\by[k] - \mu$ is zero-mean and then applying Corollary~\ref{thm:L_mixing_sum} gives 
\begin{align*}
 & \|\hat{\by}_i - h \mu  \|_{L_{2q}} \\
&\le \left\| \sum_{k=0}^{M-1} w_k(s)(\by[i] - \mu) \right\|_{L_{2q}} \\
&\le 2\sqrt{2(2q-1) M_{2q}(\by - \mu) \Gamma_{d,2q}(\by - \mu)}  \sqrt{\sum_{k=0}^{M-1} w_k(s)^2 }.
\end{align*}

We can show that for all $q \ge 1$,
\begin{align} \label{eq:Mbound_shifted}
\|\by - \mu\|_{L_{2q}} \le \|\by  \|_{L_{2q}} +\| \mu \|_{L_{2q}} \le 2M_{2q}(\by). 
\end{align}

This implies that $M_{2q}(\by - \mu) \le 2 M_{2q}(\by)$. Furthermore, directly from the definition, we have 
$
\gamma_{2q}(\by -  \mu) =  \gamma_{2q}(\by), 
$
which implies that $\Gamma_{d,2q}(\by -  \mu)  = \Gamma_{d,2q}(\by ) $. Then, the desired bound is obtained. 

In the following, we bound $\Gamma_{d,2q}(\tilde{\by})$.
%
%
By construction, $\tilde{\by}_i$ is $\cG_i$ measurable for all $i$ and $\cG_i$ and $\cG_i^+$ are independent. 
  When $\ell K \ge (M-1)$, we have that $(i-\ell)K+(M-1)=\left(iK+k\right)-\left(\ell K+k-(M-1)\right)$, where $\ell K+k-(M-1)\ge 0$ for all $k=0,\ldots,M-1$. In this case, using the triangle inequality, and that $|w_k|\le 1$ gives:
\begin{equation} \label{eq:Gamma_tilde_y_term_2}
  \begin{aligned}[b]
    \MoveEqLeft[0]
    \left\|\tilde{\by}_i-\bbE[\tilde{\by}_i|\cG_{i-\ell}^+] \right\|_{L_{2q}}\\
    &\le 
      \sum_{k=0}^{M-1} \left\|
      \by[iK+k] -\bbE[\by[iK+k]  |\cF_{(i-\ell)K+(M-1)}^+] \right\|_{L_{2q}} \\
    &\le \sum_{k=0}^{M-1}\gamma_{2q}(\ell K +k-(M-1),\by).
  \end{aligned}
\end{equation}  

Now, we can bound $\Gamma_{d,2q}(\tilde{\by})$ via
\begin{align} \label{eq:Gamma_tilde_y}
\MoveEqLeft[0] 
\sum_{\ell=0}^{\infty} \gamma_{2q}(\ell,\tilde{\by}) \le \sum_{l=0}^{\floor{\frac{M-1}{K}}} \gamma_{2q}(\ell,\tilde{\by}) + \sum_{\ell=\floor{\frac{M-1}{K}} + 1}^{\infty} \gamma_{2q}(\ell,\tilde{\by}).
\end{align}

We use that 
  $
  \|\tilde{\by}_i-\bbE[\tilde{\by}_i|\cG_{i-\ell}^+]\|_{L_{2q}} \le 2 M_{2q}(\tilde{\by})
  $ for all $0\le \ell \le \floor{\frac{M-1}{K}}$ to bound the first term in \eqref{eq:Gamma_tilde_y}. For the second term in \eqref{eq:Gamma_tilde_y}, we need to plug in the bound from \eqref{eq:Gamma_tilde_y_term_2} and count the repetition of $\gamma_{2q}(\cdot, \by)$ in the summation. Recall that $\tilde{\by}_i(s) = \hat{\by}_i(s) - h(s)\mu = \sum_{k=0}^{M-1} w_k(s)\by[iK+k] - h(s)\mu$. We know that the last data in $\tilde{\by}_i$ is $\by[iK+M-1]$ and the first data in $\tilde{\by}_{i+a}$ is $\by[iK+aK]$. To have $\by[\ell]$ appear in both $\tilde{\by}_i$ and $\tilde{\by}_{i+a}$ for $a>0$, we must have $ iK+aK \le \ell \le iK+M-1 $. Therefore, $\by[\ell]$ shows up in the summands of $\gamma_{2q}(\cdot, \tilde{\by})$  at most $\floor{a} + 1$, i.e., $\floor{\frac{M-1}{K}}+1$ times. In other words, $\gamma_{2q}(\cdot, \by)$, shows up at most $\floor{\frac{M-1}{K}} + 1$ times in the upper bound of $\gamma_{2q}(\ell, \tilde{\by})$.
(A similar argument for counting the repetitions is given in  the proof of Lemma~\ref{lem:mean_estimate_error}, below.) Therefore, we have the overall bound:
\begin{align*}
\MoveEqLeft[0]
\Gamma_{d,2q}(\tilde{\by}) \le 2 ( \floor{\frac{M-1}{K}} +1) M_{2q}(\tilde \by) + (\floor{\frac{M-1}{K}}+1) \Gamma_{d,2q}(\by).
\end{align*}

Note that for any vectors, $\|xy^\star\|_F=\|x\|_2 \|y\|_2$. In particular,
$
\|\tilde \by_i \tilde \by_i^\star\|_{L_q}=\| \|\tilde\by_i\|_2^2\|_{L_q}=\|\tilde\by_i\|_{L_{2q}}^2. 
$ The bound on $M_{2q}(\tilde \by \tilde \by^\star)$ now follows.

Furthermore, we bound $\Gamma_{d,2q}(\tilde{\by} \tilde{\by}^\star) $ in the following. First, for $0 \le \ell \le i$, we have the following decomposition by plugging in $\tilde{\by}_i = \tilde{\by}_i - \bbE[\tilde\by_i|\cG_{i-\ell}^+] + \bbE[\tilde\by_i|\cG_{i-\ell}^+] $ and simplifying:
\begin{align*}
  &\tilde{\by}_i \tilde{\by}_i^\star - \bbE[\tilde{\by}_i \tilde{\by}_i^\star \vert \cG_{i - \ell}] \\
  &=\left(\tilde\by_i-\bbE[\tilde\by_i|\cG_{i-\ell}^+]\right)\left(
    \tilde\by_i-\bbE[\tilde\by_i|\cG_{i-\ell}^+]\right)^\star+ \left(\tilde\by_i-\bbE[\tilde\by_i|\cG_{i-\ell}^+] \right)\bbE[\tilde\by_i|\cG_{i-\ell}^+]^\star\\
  & \hspace{20pt}+
    \bbE[\by_i|\cG_{i-\ell}^+]
    \left(\tilde\by_i-\bbE[\tilde\by_i|\cG_{i-\ell}^+]\right)^\star-\bbE\left[\left(\tilde\by_i-\bbE[\tilde\by_i|\cG_{i-\ell}^+]\right)\left(
    \tilde\by_i-\bbE[\tilde\by_i|\cG_{i-\ell}^+]\right)^\star\middle|\cG_{i-\ell}^+\right].
\end{align*}

Then, taking the $L_q$ norm gives:
\begin{equation} \label{eq:matrixTriangle}
\begin{aligned}
  & \left\| \tilde{\by}_i \tilde{\by}_i^\star - \bbE[\tilde{\by}_i \tilde{\by}_i^\star \vert \cG_{i - \ell}]  \right\|_{L_q} \\
  & \le 2\left\|(\tilde\by_i-\bbE[\tilde\by_i|\cG_{i-\ell}^+])\bbE[\tilde\by_i|\cG_{i-\ell}^+]^\star\right\|_{L_q}
   +  2 \left\|(\tilde\by_i-\bbE[\tilde\by_i|\cG_{i-\ell}^+])( \tilde\by_i-\bbE[\tilde\by_i|\cG_{i-\ell}^+])^\star\right\|_{L_q}.
\end{aligned}
\end{equation}

The first term on the right of \eqref{eq:matrixTriangle} can be bounded by:
\begin{align*}
  &\left\|\left\|\tilde\by_i-\bbE[\tilde\by_i|\cG_{i-\ell}^+]\right\| \left\|\bbE[\tilde\by_i|\cG_{i-\ell}^+] \right\| \right\|_{L_q}\\
  &\le  \left\|\tilde\by_i-\bbE[\tilde\by_i|\cG_{i-\ell}^+]\right\|_{L_{2q}}
    \left\|\bbE[\tilde\by_i|\cG_{i-\ell}^+] \right\|_{L_{2q}} \\
  &\le \gamma_{2q}(\ell,\tilde\by)M_{2q}(\tilde\by).
\end{align*}

The second term on the right of \eqref{eq:matrixTriangle} is bounded similarly by:
\begin{align*}
   & \left\|\left\|\tilde\by_i-\bbE[\tilde\by_i|\cG_{i-\ell}^+]\right\| \left\|\tilde\by_i-\bbE[\tilde\by_i|\cG_{i-\ell}^+]\right\| \right\|_{L_q} \\
&\le 2\|\tilde\by_i\|_{L_{2q}}  \|\tilde\by_i-\bbE[\tilde\by_i|\cG_{i-\ell}^+]\|_{L_{2q}} \\
  &\le 2M_{2q}(\tilde\by)\gamma_{2q}(\ell,\tilde\by). 
\end{align*}

Plugging the bounds into (\ref{eq:matrixTriangle}) and summing over $\ell$ gives:
%
\begin{align*}
\Gamma_{d,2q}(\tilde{\by} \tilde{\by}^\star) &\le 6 M_{4q}(\tilde{\by}) \Gamma_{d,4q}(\tilde{\by}).
\end{align*}

Then, plugging the bounds of $M_{4q}(\tilde{\by})$ and $\Gamma_{d,4q}(\tilde{\by})$ completes the proof.
\hfill \QED

\subsection{Proof of Lemma~\ref{lem:mean_estimate_error}}
The estimate of mean, $\hat{\bmu}_k$, is updated via running average, i.e. $\hat{\bmu}_k = \frac{1}{k} \sum_{i=0}^{k-1} \bar{\by}_i$ for all $k \ge 1$. Recall that $\bar{\by}_i = \frac{1}{M} \sum_{j=0}^{M-1}\by[iK +j]$ and so the total amount of data that $\hat{\bmu}_k$ takes average over is $N = (k-1)K + M$. We can rewrite the running average as $\hat{\bmu}_k = \frac{1}{kM} \sum_{l=0}^{N-1}p[l]\by[l]$, where $p[l]$ counts the number of times that $\by[l]$ appears in the summation.

Note that the last data in $\bar{\by}_i$ is $\by[iK + M-1]$ and the first data in $\bar{\by}_{i+a}$ is $\by[(i+a)K]$. If $\by[\ell]$ appears in the sums for both $\bar{\by}_i$ and $\bar{\by}_{i+a}$, for $a>0$, then
 we must have $iK+M-1 \ge \ell \ge (i+a) K$, i.e. $a \le \frac{M-1}{K}$. Therefore, $\by[l]$ shows up in the summands of $\hat{\bmu}_k$ at most $\floor{a} +1$ times, i.e. $p[l] \le \floor{\frac{M-1}{K}} + 1$.

Therefore, we have the following:
\begin{align*}
\hat{\bmu}_{k} - \mu &= \frac{1}{k} \sum_{i=0}^{k-1} \left(\bar{\by}[i] -  \mu \right)\\
& = \frac{1}{Mk} \sum_{l=0}^{N-1} p[l] \left( \by[l] - \mu \right).
\end{align*}
Taking the $L_{2q}$-norm and applying Corollary~\ref{thm:L_mixing_sum} gives
\begin{align*}
& \left\|\hat{\bmu}_{k} - \mu \right\|_{L_{2q}}\\
 &= \left\|\frac{1}{Mk} \sum_{l=0}^{N-1} p[l]  \left( \by[l] - \mu \right) \right\|_{L_{2q}} \\
& \le 2 \sqrt{2(2q-1) M_{2q}(\by - \mu) \Gamma_{d,2q}(\by - \mu)}
\sqrt{\sum_{i=0}^{N -1}\frac{ \left( \floor{\frac{M-1}{K}} + 1 \right)^2}{(Mk)^2}} \\
& \le 2 \sqrt{2(2q-1) M_{2q}(\by - \mu) \Gamma_{d,2q}(\by - \mu)} \frac{\floor{\frac{M-1}{K}} + 1 }{\sqrt{M k}}.
\end{align*}
where the last inequality uses: $K \le M \Rightarrow N \le kM$.

Then applying the bound from \eqref{eq:Mbound_shifted} and the definition of $\Gamma_{d,q}(\by)$ completes the proof.
%
%
\hfill \QED

\section{Proofs of Main Results} \label{sec:proofs_main}

\subsection{Proof of Theorem~\ref{theorem_main_batch}}
From the construction of the batch algorithm \eqref{eq:alg_batch}, we have
\begin{equation} \label{eq:decomposition_batch}
\begin{aligned}[b] 
\hat{\bPhi}_k - \bar{\Phi} &= \frac{1}{k} \sum_{i=0}^{k-1} (\hat{\by}_i - h \hat{\bmu}_k)(\hat{\by}_i - h \hat{\bmu}_k)^\star -\bar{\Phi} \\
& =\frac{1}{k} \sum_{i=0}^{k-1}  \left( (\hat{\by}_i - h \mu) (\hat{\by}_i - h \mu)^\star  -\bar{\Phi} \right)  \\ 
  & \hspace{10pt} 
 +  \frac{1}{k} \sum_{i=0}^{k-1} (\hat{\by}_i - h \mu) ( h \mu - h \hat{\bmu}_k)^\star  \\
 &  \hspace{10pt}   + \frac{1}{k} \sum_{i=0}^{k-1} ( h \mu - h \hat{\bmu}_k) (\hat{\by}_i - h \mu)^\star   \\
 & \hspace{10pt}  + \frac{1}{k} \sum_{i=0}^{k-1} ( h \mu - h \hat{\bmu}_k) ( h \mu - h \hat{\bmu}_k)^\star  
\end{aligned} 
\end{equation}
where the second equality comes from adding and subtracting $h \mu$ from $\hat{\by}_i - h \hat{\bmu}_k$ and then expanding the terms.

Now, we bound the $L_{2q}$-norm of the four terms in \eqref{eq:decomposition_batch} separately.

For the first term, Corollary~\ref{thm:L_mixing_sum} gives
\begin{equation} \label{eq:bound_first_term_batch}
\begin{aligned}[b]
& \left\| \frac{1}{k} \sum_{i=0}^{k-1}  \left( (\hat{\by}_i - h \mu) (\hat{\by}_i - h \mu)^\star  -\bar{\Phi} \right) \right\|_{L_{2q}} \\
 &  \le  2 \sqrt{2(2q-1)M_{2q}(\tilde{\by}\tilde{\by}^* - \bar{\Phi}) \Gamma_{d,2q}(\tilde{\by}\tilde{\by}^\star- \bar{\Phi})} \sqrt{ \sum_{i=0}^{k-1} \frac{1}{k^2}} \\
 & \le 4 \sqrt{(2q-1)M_{2q}(\tilde{\by}\tilde{\by}^\star) \Gamma_{d,2q}(\tilde{\by}\tilde{\by}^\star)} \frac{1}{\sqrt{k}}.
\end{aligned}
\end{equation}

Note that similar to \eqref{eq:Mbound_shifted}, applying the triangle inequality and then Jensen's inequality gives $M_{2q}(\tilde{\by}\tilde{\by}^\star - \bar{\Phi}) \le 2 M_{2q}(\tilde{\by}\tilde{\by}^\star) $. Besides, $\Gamma_{d,2q}(\tilde{\by}\tilde{\by}^\star- \bar{\Phi}) = \Gamma_{d,2q}(\tilde{\by}\tilde{\by}^\star)$ holds directly from the definition of the $L$-mixing property.

The second and third terms can be bounded in the same way:
\begin{equation} \label{eq:bound_cross_batch} 
\begin{aligned}[b]
&\left\| \frac{1}{k} \sum_{i=0}^{k-1} (\hat{\by}_i - h \mu) ( h \mu - h \hat{\bmu}_k)^\star \right\|_{L_{2q}} \\
&\le \frac{1}{k} \sum_{i=0}^{k-1} \|\hat{\by}_i - h \mu\|_{L_{4q}} \|h \mu - h \hat{\bmu}_k\|_{L_{4q}} \\
&\le \frac{1}{k} M_{4q}(\tilde{\by}) \sqrt{M} c_{2q} \frac{ 1}{\sqrt{M}} \sum_{i=0}^{k-1} \frac{1}{\sqrt{k}} \\
& \le M_{4q}(\tilde{\by})c_{2q}  \frac{1}{\sqrt{k}}
\end{aligned}
\end{equation}
where the first inequality uses the absolute homogeneity of $L_q$-norm, the triangle inequality followed by the fact that for any vectors $\|xy^\star\|_F = \|x\|_2 \|y\|_2$ and the Cauchy-Schwarz inequality.
The third inequality uses Lemma~\ref{lem:mean_estimate_error}.
Note that $|h| = \sqrt{M} $ from the Cauchy-Schwarz inequality.

Similarly, the fourth term is bounded as:
\begin{equation} \label{eq:bound_quadratic_batch}
\begin{aligned}[b]
& \left\|\frac{1}{k} \sum_{i=0}^{k-1} ( h \mu - h \hat{\bmu}_k) ( h \mu - h \hat{\bmu}_k)^\star  \right\|_{L_{2q}} \\
& \le \frac{1}{k} \sum_{i=0}^{k-1} \|h \mu - h \hat{\bmu}_k\|^2_{L_{4q}} \\
& \le \frac{1}{k} M c_{2q}^2 \frac{1}{M} \sum_{i=0}^{k-1} \frac{1}{k}  \le c_{2q}^2  \frac{1}{k}.
\end{aligned}
\end{equation}

Therefore, combining the bounds in \eqref{eq:bound_first_term_batch}, \eqref{eq:bound_cross_batch}, and \eqref{eq:bound_quadratic_batch} gives 
\begin{align*}
\left\|\hat{\bPhi}_k - \bar{\Phi}  \right\|_{L_{2q}} &\le \left(  4 \sqrt{(2q-1)M_{2q}(\tilde{\by}\tilde{\by}^\star) \Gamma_{d,2q}(\tilde{\by}\tilde{\by}^\star)} \right. \\
& \hspace{10pt} \left. +  2 M_{4q}(\tilde{\by})  c_{2q}  \right) \frac{1}{\sqrt{k}} + c_{2q}^2 \frac{1}{k}.
\end{align*}

Then, plugging the constant bounds from Lemma~\ref{lem:L-mixing_constant_collection} followed by the monotonicity of $L_q$-norm completes the proof.

\hfill \QED

\subsection{Proof of Theorem~\ref{theorem_main_online}}
The proof largely remains the same as that of Theorem~\ref{theorem_main_batch} and only varies in the parts containing the time-varying mean estimate $\hat{\bmu}_i$.


From the construction of the online algorithm \eqref{eq:alg_online}, we have
\begin{align}
\nonumber
\hat{\bPhi}_k - \bar{\Phi} &= \frac{1}{k} \sum_{i=0}^{k-1} ( \Delta \hat \by_i \Delta \hat \by_i^* - \bar{\Phi}) \\
\nonumber
& =\frac{1}{k} \sum_{i=0}^{k-1}  \left( (\hat{\by}_i - h \mu) (\hat{\by}_i - h \mu)^*  -\bar{\Phi} \right)  \\ 
\nonumber
  & \hspace{10pt} 
 +  \frac{1}{k} \sum_{i=0}^{k-1} (\hat{\by}_i - h \mu) ( h \mu - h \hat{\bmu}_i)^*  \\
\nonumber
 &  \hspace{10pt}   + \frac{1}{k} \sum_{i=0}^{k-1} ( h \mu - h \hat{\bmu}_i) (\hat{\by}_i - h \mu)^*   \\
 & \hspace{10pt}  + \frac{1}{k} \sum_{i=0}^{k-1} ( h \mu - h \hat{\bmu}_i) ( h \mu - h \hat{\bmu}_i)^*  \label{eq:decomposition}
\end{align}
where the second equality comes from plugging 
$\Delta \hat \by_k = \hat{\by}_k - h\mu+ h \mu - h \hat{\bmu}_k.$

Similarly, we bound the $L_{2q}$-norm of the four terms in \eqref{eq:decomposition} separately. The bound of the first term in \eqref{eq:decomposition} remains exactly the same. The processes of getting the bounds on the remaining three terms are slightly different.

The second and third term share the same bound:
\begin{equation} \label{eq:bound_cross_online}
\begin{aligned}[b]
&\left\| \frac{1}{k} \sum_{i=0}^{k-1} (\hat{\by}_i - h \mu) ( h \mu - h \hat{\bmu}_i)^\star \right\|_{L_{2q}} \\
& \le \frac{1}{k} \sum_{i=1}^{k-1} \|\hat{\by}_i - h \mu\|_{L_{4q}} \|h \mu - h \hat{\bmu}_i\|_{L_{4q}} \\
& \hspace{10pt} + \frac{1}{k} \|\hat{\by}_0 - h \bar{\mu}\|_{L_{4q}} \|h \mu - h \hat{\bmu}_0\|_{L_{4q}}
 \\
&\le \frac{1}{k} M_{4q}(\tilde{\by}) c_{2q} \sum_{i=1}^{k-1} \frac{1}{\sqrt{i}} + \frac{1}{k} M_{4q}(\tilde{\by}) \sqrt{M} \|\mu\|_{L_{4q}} \\
& \le 3 M_{4q}(\tilde{\by}) c_{2q}\frac{1}{\sqrt{k}} + M_{4q}(\tilde{\by}) M_{4q}(\by)  \frac{\sqrt{M} }{k}
\end{aligned}
\end{equation}
where the last two inequalities use $\hat{\bmu}_0 = 0$ and $\|\mu\|_{L_{4q}} = M_{4q}(\by)$ and the Riemann sum bound:  $\sum_{i=1}^{k-1} \frac{1}{\sqrt{i}} \le 1 + \int_{1}^{k-1}\frac{1}{\sqrt{t}}dt \le  1+ 2\sqrt{k} \le 3 \sqrt{k} $ for all $k\ge 1$.  

Similarly, the fourth term is bounded as below:
\begin{align} \label{eq:bound_quadratic_online}
\nonumber& \left\|\frac{1}{k} \sum_{i=0}^{k-1} ( h \mu - h \hat{\bmu}_i) ( h \bar{\mu} - h \hat{\bmu}_i)^*  \right\|_{L_{2q}} \\
\nonumber & \le c_{2q}^2 \frac{1}{k} \sum_{i=1}^{k-1}  \frac{1}{i} + \frac{1}{k} M \|\mu\|_{L_{4q}}^2 \\
& \le  2  c_{2q}^2 \frac{1}{\sqrt{k}} +  M_{4q}(\by)^2 \frac{M}{k}
\end{align}
where the last inequality uses the following approximations: $\sum_{i=1}^{k-1}  \frac{1}{i} = 1 + \int_1^{k-1} \frac{1}{t} dt \le 1+ \log (k-1)$, $\log (k -1) \le \log k \le \sqrt{k}$  for all $k \ge 2$ and $1 \le \sqrt{k}$ for all $k \ge 1$.

Therefore, combining the bounds in \eqref{eq:bound_first_term_batch}, \eqref{eq:bound_cross_online}, and \eqref{eq:bound_quadratic_online} gives
\begin{align*}
&\left\|\hat{\bPhi}_k - \bar{\Phi}  \right\|_{L_{2q}} \\
& \le \left( 4 \sqrt{(2q-1) M_{2q}(\tilde{\by}\tilde{\by}^* ) \Gamma_{d,2q}(\tilde{\by}\tilde{\by}^*)}  + 6  M_{4q}(\tilde{\by})c_{2q}  \right. \\
& \hspace{10pt}\left.   
 +  2 c_{2q}^2 \right) \frac{1}{\sqrt{k}} + \left(2 M_{4q}(\tilde{\by})M_{4q}(\by) +   M_{4q}(\by)^2\right) \frac{M}{k}.
\end{align*}



Then, plugging the constant bounds from Lemma~\ref{lem:L-mixing_constant_collection} followed by the monotonicity of $L_q$-norm completes the proof.

\hfill \QED
\subsection{Proof of Corollary~\ref{cor:known_mean}}

When $\mu$ is known, the last three terms of \eqref{eq:decomposition_batch} or \eqref{eq:decomposition} vanish because $\hat{\bmu}_k - \mu = 0$ for all $k \ge 1$. Then, plugging the bounds in Lemma~\ref{lem:L-mixing_constant_collection} completes the proof.

\hfill \QED

\section{Simulation} \label{sec:sim}

To verify the obtained error bounds for the two classical spectrum estimators, data samples are generated from measurements of a finite-state Markov chain. The Markov states are in $\{0,1\}$ and the transition matrix is $
P = \begin{bmatrix}
0.3 & 0.7 \\
0.5 & 0.5
\end{bmatrix}.
$ 
We emphasize that the error bound does not require the zero-mean assumption, so we don't have to demean the data before feeding to the algorithm as in many existing work (see, e.g., \citep{lamperski2023nonasymptotic}).

The work \cite{ gerencser2002new} shows that the Markov chain in our example is $L$-mixing. In particular, Proposition 4.1 of \cite{gerencser2002new} shows that the Doeblin coefficient $\delta = \min\{0.3/(5/12), 0.5/(7/12)\} = 0.72$. Therefore, we have the following $L$-mixing statistics: $\Gamma_{d,4q}(\by) \le   4 G_{\max} \frac{1}{1- (1-\delta)^{\frac{1}{4q}}} \le \frac{4 G_{\max}}{\delta} 4q$ and $M_{4q}(\by) \le G_{\max}$. This allows that explicit computation of the bound shown in Theorem~\ref{thm:highProb}.

We only present the simulation result for online algorithms since batch algorithms should have similar phenomena but requires many runs of simulations. The estimators estimate power spectral density $\Phi(s)$ of the stochastic process at $s= \frac{1}{2}$. The theoretical bounds for the unknown-mean case in Fig. \ref{fig:errors_spectrum} is from Theorem~\ref{thm:highProb} with $\nu=0.1$ regarding the online algorithm, meaning the theoretical bound holds with probability 0.9. Note that the iteration in the figures refer to the number of data segments used in the algorithms, namely $k$.  The empirical errors are calculated via $\|\hat \bPhi_k(s) -\bar{\Phi}(s)\|$ and are well below the theoretical bounds. Additionally, the best-fit curves of the empirical errors for both estimators show a $\Theta(\frac{1}{\sqrt{k}})$ dependence on $k$. From Fig.~\ref{fig:errors_spectrum_zero_mean}, we can observe that the errors in the case of zero means evolve almost the same as those with unknown means other than the first few steps. This is because the mean estimate converges to real average of the data very quickly. It is clear that the theoretical bounds are quite conservative. This is due to large constant factors. Note here, that we are giving the \emph{first} constant factors for this problem, and we are giving explicit bounds on them. (In many cases, bounds are stated in terms of \emph{unquantified} constant factors.)  Tightening these bounds is an important area for future research.

  \begin{figure}[H]
      \centering
      \subfloat[\textbf{Bartlett Estimator}. $M =5, L = 10^7$]{
      \includegraphics[width=.45\columnwidth]{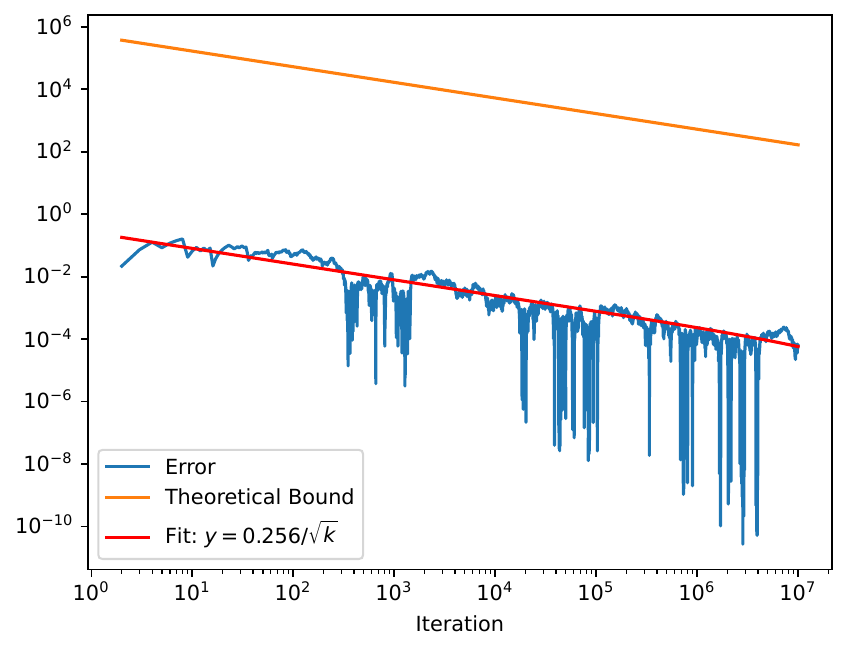}
    
      }
      \hfill
      \subfloat[\textbf{Welch Estimator}. Hann Window, $M =16, K=8, L = 10^7$]{
      \includegraphics[width=.45\columnwidth]{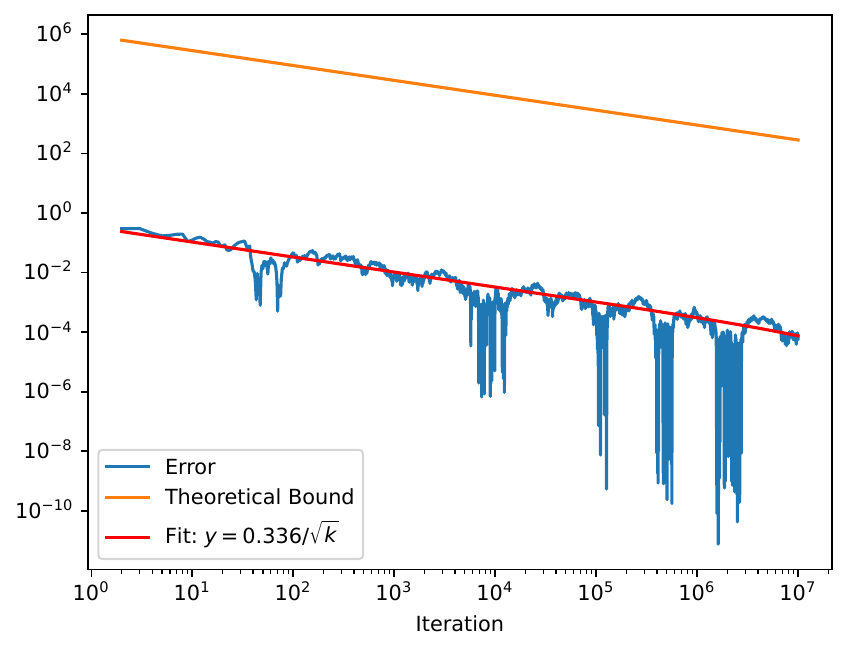}
      
      }
	\caption{Concentration of estimate to its mean on finite Markov chain data with estimated data means.}
	\label{fig:errors_spectrum}
  \end{figure}

  \begin{figure}[H]
    \centering
    \subfloat[\textbf{Bartlett Estimator}. $M =5, L = 10^7$]{
    \includegraphics[width=.45\columnwidth]{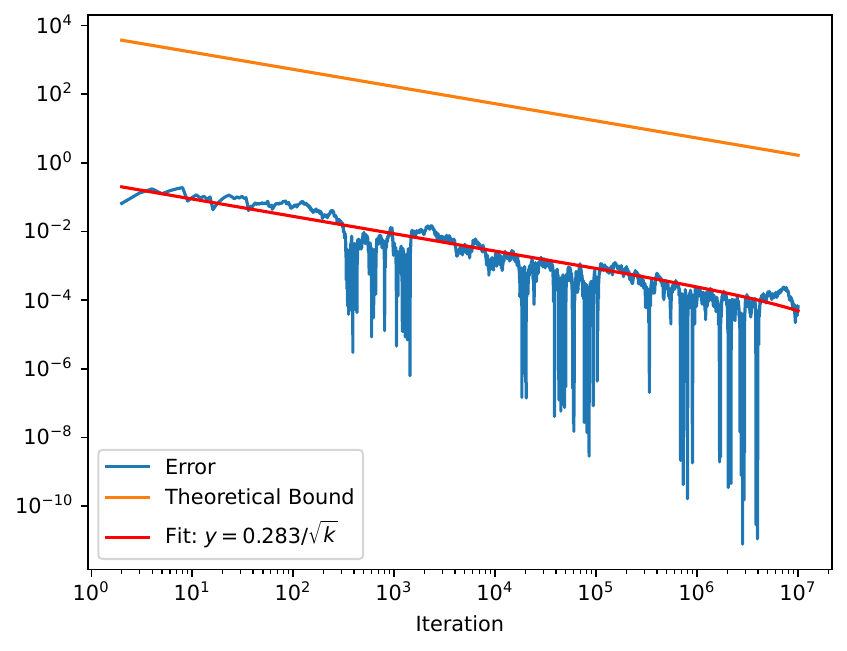}
  
    }
    \hfill
    \subfloat[\textbf{Welch Estimator}. Hann Window, $M =16, K=8, L = 10^7$]{
    \includegraphics[width=.45\columnwidth]{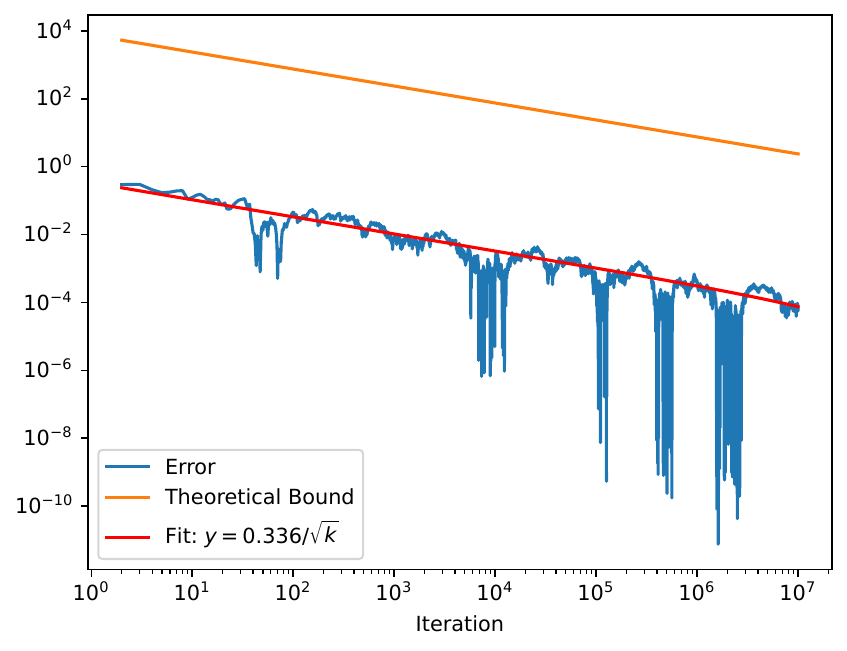}
    
    }
\caption{Concentration of estimate to its mean on finite Markov chain data with zero-mean data.}  
\label{fig:errors_spectrum_zero_mean}
\end{figure}

\section{Conclusion and Future Work} \label{sec:conclusion_spectrum}

This chapter derives non-asymptotic error bounds for Bartlett and Welch estimators for $L$-mixing data with unknown means using  batch and online algorithms. 
High probability error bounds are also obtained, and we have simulated a finite Markov chain to verify the theory. Our error bounds are $O(\frac{1}{\sqrt{k}})$, where $k$ is the number of data segments used in the algorithm, which are tighter than the results obtained in \cite{lamperski2023nonasymptotic}. 



One future direction is to obtain tighter error bounds, possibly by conducting a frequency-dependent analysis.
Furthermore, different choices of step size may improve the algorithm performance under the stationary assumption, and may also allow analysis in non-stationary settings.
Such work would benefit the analysis of complex dynamics where the presence of nonstationary time-series data is unavoidable. 





\chapter{Causally Conditioned Directed Information Rates of Gaussian Sequences}
\label{chap:directed_information}


This chapter examines the special case of data from infinite sets in which the data are sequences of Gaussian vectors. The main contribution is an estimation scheme for causally conditioned directed information rate which achieves an error of order $O(N^{-1/2}\log(N))$, where $N$ is the length of the time series data. To derive the estimator, we provide an analytic formula  for the causally conditioned directed information rate based on optimal prediction theory. 
Several closely related formulas appear in prior works \citep{etesami2014directed,divernois2024analysis,barnett2009granger,chicharro2011spectral,hempel2024simple} and match  intermediate steps of the derivation of Theorem~\ref{thm:exact}. However, none of them obtain our specific formula for causally conditioned DI rate, nor do they provide non-asymptotic error bounds.

The rest of the chapter is organized as follows. In Section \ref{sec:Setup_DI}, we present preliminaries to define the problem. Section~\ref{sec:results} gives the main results. The analytic formula for causally conditioned directed information rate is proved in Section~\ref{sec:exactProof} and the error bound for the estimator is proved in Section~\ref{sec:estimatorProof}. Section~\ref{sec:simulation} presents a simple simulation to verify the theoretical result. Conclusion is given in Section~\ref{sec:conclusion}.
The content of this chapter is largely based on \cite{zheng2025non-b}.

\section{Problem Setup} \label{sec:Setup_DI}

\subsection{Notation}
In addition to the notation defined in Section~\ref{sec:intro_notation}, we define the following notation. 


$I$ denotes identity matrix. 
$\|x\|_2$ denotes the Euclidean norm for vectors and the spectral norm for matrices. $\|A\|_F$ denotes the Frobenius norm of matrix.
$A^\star$ denotes the conjugate transpose while $A^\top$ denotes the transpose. We use Python-style indexing for vectors: $y[i:k]$ denotes the vertical stack $\begin{bmatrix}y[i]^\top & \cdots & y[k-1]^\top\end{bmatrix}^\top$, which is empty if $k\le i$. 
For Hermitian matrices $A$ and $B$, $A \succ B (A \succeq B)$ denotes that $A-B$ is positive definite (semidefinite). 
Trace of a square matrix $A$ is denoted by $\Tr(A)$ and the determinant is $\det(A)$.
$\bbP$ denotes probability.



The unit disc of complex number is denoted by $\bbD= \left\{z \in \bbC: |z|<1\right\}$ and its closure is denoted by $\bar{\bbD}$. The unit circle in $\bbC$ is denoted by $\bbT$.
If $M:\bbT \to \bbC^{m\times n}$ is a matrix-valued function, then $\|M\|_{L_{\infty}}=\esssup_{z\in\bbT}\|M(z)\|_2$.

\subsection{Causally Conditioned Directed Information Rates}
If $\bx$, $\by$, and $\bz$ are random variables with joint density $p_{XYZ}$ with respect to Lebesgue measure, then the mutual information of $\bx$ and $\by$, conditioned on $\bz$ is given by:
\begin{align}
  I(\bx;\by|\bz)
  \label{eq:conditionalMIBayes}
                &=\bbE\left[\log\frac{p_{Y|XZ}(\by|\bx,\bz)}{p_{Y|Z}(\by|\bz)}\right].
\end{align}
Here  $p_{Y|Z}$ is  the conditional density of $\by$ given $\bz$ while $p_{Y|XZ}$ is the conditional density of $\by$ given $(\bx,\bz)$. 

For stochastic processes $\bx$, $\by$, $\bz$,  causally conditioned directed information is defined as in \citep{quinn2015directed} by:
\begin{equation}
  \label{eq:ccdi}
I(\bx[0:k]\to \by[0:k]\| \bz[0:k])=\sum_{i=1}^{k-1}I(\bx[0:i];\by[i] | \by[0:i],\bz[0:i]).
\end{equation}

When $\bx$, $\by$, and $\bz$ are vector-valued, our Python-style indexing convention gives that 
$$\bx[0:i]=\begin{bmatrix}\bx[0]^\top & \cdots & \bx[i-1]^\top\end{bmatrix}^\top.
$$ 

We do not include the term with $i=0$ in the sum, since, in this case, $\bx[0:0]$, $\by[0:0]$, and $\bz[0:0]$ correspond to empty lists of vectors.  

The definition of causally conditioned directed information from \eqref{eq:ccdi} corresponds to Equation (5) from \citep{quinn2015directed}, and quantifies how much information the strict past values  $\bx[0],\ldots,\bx[i-1]$ contains about the present value of $\by[i]$, conditioned on the strict past values $\by[0],\ldots,\by[i-1]$ and $\bz[0],\ldots, \bz[i-1]$. The original definition from  \citep{kramer1998directed} deals with non-strict conditioning, and in that work, the terms in the sum actually correspond to $I(\bx[0:i+1];\by[i]|\by[0:i],\bz[0:i+1])$ in our notation.

The causally conditioned directed information rate is 
$$
I^{\infty}(\bx\to\by \| \bz) = \lim_{k\to\infty}\frac{1}{k} I(\bx[0:k]\to \by[0:k]\| \bz[0:k]).
$$

\subsection{Problem}

Let $\bw[k]=\begin{bmatrix}\bx[k]^\top & \by[k]^\top & \bz[k]^\top \end{bmatrix}^\top$ be a stationary stochastic process such that each $\bw[k]$ is a zero mean vector with real entries. The autocovariance sequence and power spectral density (PSD) are
$$R[k] = \bbE[\bw[i+k]\bw[i]^\top]
\quad
\Phi(z) = \sum_{k=-\infty }^{\infty} z^{-k} R[k].
$$ 

We make the following assumptions on $\bw[k]$:
\begin{assumption}
  There exist positive $c_{\min}$ and $c_{\max}$, such that
$c_{\min} I \preceq \Phi(e^{j \omega}) \preceq c_{\max}I$ for all $\omega \in[0, 2\pi]$. \label{assump:postive_psd}
\end{assumption}
\begin{assumption} \label{assump:rational_PSD}$\Phi(z)$ is rational. 
\end{assumption}
\begin{assumption}\label{assump:gaussian} $\bw[k]$ is Gaussian.
\end{assumption}

\begin{remark}
Assumption of positive rational spectral density guarantees the existence of the finite-dimensional state-space realization and further the existence of the optimal predictor. The upper bound assumption on the spectral density ensures the system is well-behaved across all frequencies. Assumption \ref{assump:gaussian} enables the simple formula for the exact causally conditioned directed information rate calculation.
\end{remark}

Under these assumptions, the problem studied in this chapter  is to compute estimates of the causally conditioned directed information rate, $I^{\infty}(\bx\to\by \| \bz)$, from a finite collection of data, $\bw[0:N]$, and quantify the error.

\section{Information Rate Formula and Estimate}
\label{sec:results}

\subsection{Optimal Prediction}
Recall that $\bw[k]=\begin{bmatrix}\bx[k]^\top & \by[k]^\top & \bz[k]^\top\end{bmatrix}^\top$. Set $\bv[k]=\begin{bmatrix}\by[k]^\top & \bz[k]^\top \end{bmatrix}^\top$. Then $\bv$ satisfies Assumptions~\ref{assump:postive_psd}, \ref{assump:rational_PSD}, and \ref{assump:gaussian}, with the same constants $c_{\min}$ and $c_{\max}$ for Assumption~\ref{assump:postive_psd}.

Assumptions~\ref{assump:postive_psd} and ~\ref{assump:rational_PSD} imply that there is a strictly causal transfer matrices, $H$ and $J$, such that the minimum mean-squared error predictors for $\bw[k]$ and $\bv[k]$ are given by:
\begin{align*}
  \hat \bw[k]&=\sum_{i=1}^{\infty}H_i \bw[k-i] 
  \\
             \hat \bv[k]&=\sum_{i=1}^{\infty}J_i \bv[k-i].
\end{align*}

The predictions, $\hat\bw[k]$ and prediction errors $\bw[k]-\hat\bw[k]$ are zero-mean by the assumption that $\bw[k]$ are zero mean. 
Under Assumptions~\ref{assump:postive_psd} and \ref{assump:rational_PSD}, the prediction errors $\bw[k]-\hat\bw[k]$ are orthogonal of the linear span of the past data. Specifically, if $\bzeta$ is vector which is a linear function of $\bw[k-1],\bw[k-2],\ldots$, then $\bbE[(\bw[k]-\hat\bw[k])\bzeta^\top]=0$. See \cite{wiener1957prediction}. 

Similarly, $\hat\bv[k]$ gives the minimum mean-squared error prediction of $\bv[k]$, given $\bv[k-1],\bv[k-2],\ldots$, and the prediction errors are zero mean and orthogonal to linear functions of the past measurements.

Under Assumption~\ref{assump:rational_PSD}, $H$ and $J$ can be computed from the Kalman filter, if $\Phi$ were known. See~\cite{kailath2000linear}.

Denote the prediction error covariance matrices by:
\begin{subequations}
  \label{eq:errorCov}
\begin{align}
  \Sigma&=\begin{bmatrix}\Sigma_{xx} & \Sigma_{xy} & \Sigma_{xz} \\
    \Sigma_{yx} & \Sigma_{yy} & \Sigma_{yz} \\\
    \Sigma_{zx} & \Sigma_{zy} & \Sigma_{zz}
  \end{bmatrix} = \bbE\left[(\bw[k]-\hat\bw[k]) (\bw[k]-\hat\bw[k])^\top\right] \\
    \Gamma&=\begin{bmatrix}\Gamma_{yy} & \Gamma_{yz} \\
    \Gamma_{zy} & \Gamma_{zz}\end{bmatrix}= 
\bbE\left[(\bv[k]-\hat\bv[k]) (\bv[k]-\hat\bv[k])^\top\right].
\end{align}
\end{subequations}

\subsection{Causally Conditioned Directed Information Rates from Optimal Predictors}
 
The following theorem gives an exact formula for the causally conditioned directed information rate in terms of the prediction error covariances described above. It is proved in Section~\ref{sec:exactProof}.

\begin{theorem}
  \label{thm:exact}
  {\it
  Let $\bw[k]=\begin{bmatrix}\bx[k]^\top & \by[k]^\top &\bz[k]^\top \end{bmatrix}$ be a stationary, zero-mean stochastic process satisfying Assumptions~\ref{assump:postive_psd}, \ref{assump:rational_PSD}, and \ref{assump:gaussian}. Let $\Sigma$ and $\Gamma$ be the matrices from \eqref{eq:errorCov}. The causally conditioned directed information rate is given by:
  \begin{align} \label{eq:causal_DI_rate}
  I^{\infty}(\bx\to\by\| \bz)
  =\frac{1}{2}\log\frac{\det(\Gamma_{yy})}{\det(\Sigma_{yy})}.
\end{align}
}
\end{theorem}

\subsection{Estimating Causally Conditioned Directed Information Rates} \label{subsec:empirical_causalDI_rate}

Here we present our estimation procedure and corresponding error bound. The estimation procedure is based on the Theorem~\ref{thm:exact} and the following preliminary result:
\begin{lemma}
  \label{lem:covConvergence}
  {\it 
    For $i\ge 1$ let $A_i = \bbE[\bw[0:i]\bw[0:i]^\top]$ and $B_i = \bbE[\bw[i]\bw[0:i]^\top]$. Let $\Sigma$ be the error covariance matrix from \eqref{eq:errorCov}. Let $H$ be the optimal predictor for $\bw$. Let $\rho \in (0,1)$ be such that every  pole, $s$, of $H$, satisfies $|s|<\rho$ and let $b\ge \sup_{|z|\ge \rho}\|H(z)\|_2$. 

If Assumptions~\ref{assump:postive_psd} and ~\ref{assump:rational_PSD} hold,  then for all $i\ge 1$ the following bound holds:
  $$
  \|\Sigma- \left(R[0]-B_i A_i^{-1}B_i^\top \right)\|_2 \le \frac{b^2 \rho^{2(i+1)}}{(1-\rho)^2}c_{\max}.
  $$
}
\end{lemma}
An analogous bound based on the properties of the predictor, $J$ also holds. To cover both cases, let $\rho\in (0,1)$ be such that $|s| \le \rho$ if $s$ is a pole of either $H$ or $J$, and let $b=\max\{\sup_{|z|\ge \rho}\|H(z)\|_2,\sup_{|z|\ge \rho}\|J(z)\|_2\}$.

For $p\ge 1$, note that 
$$
\bbE[\bw[0:p+1]\bw[0:p+1]^\top]= \begin{bmatrix}A_p & B_p^\top \\
  B_p & R[0]
\end{bmatrix}.
$$
So, Lemma~\ref{lem:covConvergence} indicates that to estimate $\Sigma$, it suffices to estimate $\underline{R}:=\bbE[\bw[0:p+1]\bw[0:p+1]^\top]$ for sufficiently large $p$. Similarly, to estimate $\Gamma$, it suffices to estimate $\underline{Q}:=\bbE[\bv[0:p+1]\bv[0:p+1]^\top]$. 

Let $\bw[0:N]$ be the available data set. (Recall that $\bv[i]$ is a subvector of $\bw[i]$.) Fix $1\le p < N$ and set $M=N-p$. Estimates of $\underline{R}$ and $\underline{Q}$ are given by
\begin{subequations}
  \label{eq:empCov}
\begin{align}
  \tilde\bR&=\frac{1}{M}\sum_{k=0}^{M-1}\bw[k:k+p+1] \bw[k:k+p+1]^\top\\
  \tilde\bQ&=\frac{1}{M}\sum_{k=0}^{M-1}\bv[k:k+p+1]\bv[k:k+p+1]^\top.
\end{align}
\end{subequations}

Partition the estimates as:
\begin{align*}
  \tilde\bR&=\begin{bmatrix}
    \tilde\bA & \tilde\bB^\top \\
    \tilde\bB & \tilde \bR[0]
  \end{bmatrix} 
           &
  \tilde\bQ&=\begin{bmatrix}
    \tilde\bC & \tilde\bD^\top \\
    \tilde\bD & \tilde \bQ[0]
  \end{bmatrix}.
\end{align*}
Then our estimates for the error covariances, $\Sigma$ and $\Gamma$ are given, respectively by:
\begin{align*}
  \tilde\bSigma&=\tilde\bR[0]-\tilde\bB\tilde\bA^{-1}\tilde\bB^\top=
  \begin{bmatrix}
    \tilde\bSigma_{xx} & \tilde\bSigma_{xy} & \tilde\bSigma_{xz} \\
    \tilde\bSigma_{yx} & \tilde\bSigma_{yy} & \tilde\bSigma_{yz} \\
    \tilde\bSigma_{zx} & \tilde\bSigma_{zy} & \tilde\bSigma_{zz}
  \end{bmatrix}
  \\
  \tilde\bGamma&=\tilde\bQ[0]-\tilde\bD\tilde\bC^{-1}\tilde\bD^\top=
  \begin{bmatrix}
    \tilde\bGamma_{yy} & \tilde\bGamma_{yz} \\
    \tilde\bGamma_{zy} & \tilde\bGamma_{zz}
  \end{bmatrix}.
\end{align*}
In our analysis, we will show that the required inverses exist with high probability, for sufficiently large $M$. 

Our estimate for causally conditioned directed information rate is then given by: 
\begin{align} \label{eq:empirical_ccdi_rate}
\tilde\bI = \frac{1}{2}\log\frac{\det(\tilde\bGamma_{yy})}{\det(\tilde\bSigma_{yy})}.
\end{align}

Our main result is the following non-asymptotic bound. It is proved in Section~\ref{sec:estimatorProof}.

\begin{theorem}
  \label{thm:error}
  {\it Let $N$, $M$, $p$, $I(\bx\to\by\| \bz)$, and $\tilde\bI$ be defined as above. Say that $\by \in\bbR^{n_Y}$ and $\bw \in \bbR^{n_W}$. For $\nu \in (0,1)$, set 
  \begin{align*}
    \MoveEqLeft[0]
    \epsilon=
    2 c_{\max}\max\left\{
  (p+1)8 \left(\frac{\log(2\nu^{-1})}{M} + \frac{n_W(1+p)}{M} \log (13) \right)
    \!, \right.  \\
    & \left.  
\sqrt{(2p+1)8 \left(\frac{\log(2\nu^{-1})}{M} \!+ \!\frac{n_W(1+p)}{M} \log (13) \right)}
    \right\}.
  \end{align*}
  If $\epsilon < c_{\min}$, then with probability at least $1-\nu$, the inverses required to compute $\tilde \bI$ exist, and the following error bound holds:
  \begin{equation*}
|I^\infty(\bx\to\by\| \bz)-\tilde\bI|\le  \frac{n_Y}{c_{\min}-\epsilon}
\left(
c_{\max}\frac{b^2 \rho^{2(p+1)}}{(1-\rho)^2}+
\epsilon\left(1+\frac{(c_{\max}+\epsilon)^2}{(c_{\min}-\epsilon)^2} \right)
\right).
  \end{equation*}

  In particular, if $a_1 \log(N) \le p \le a_2 \log(N)$ for some $a_2\ge a_1 \ge \frac{1}{4\log(\rho^{-1})}$, then with probability at least $1-\nu$
  $$
|I^\infty(\bx\to\by\| \bz)-\tilde\bI|=O\left(\log(N)\sqrt{\frac{\log(\nu^{-1})}{N}}\right) .
  $$
}
\end{theorem}

\begin{remark}
  Recall that $\rho \in (0,1)$ is a bound on the magnitudes of the poles of $H$ and $J$. To obtain the last error bound above, we need to know $\rho$. When estimating the causally conditioned directed information rates from data, such a bound will typically be unknown, and so choosing $p=\Theta(\log(N))$ could result in $\rho^{2p}$ shrinking more slowly than $N^{-1/2}$. This problem could be resolved by choosing a polylogarithmic $p$, e.g., $p=(\log(N))^2$, which does not rely on knowing $\rho$, but results in the slightly worse bound of  $O\left((\log(N))^2\sqrt{\frac{\log(\nu^{-1})}{N}}\right)$. Additionally, the error bound scales with the data dimension at the rate of $O(n_Y n_W^3)$, which indicates that our error bound is loose for high-dimensional data. 
\end{remark}

\begin{remark}
  Our estimators for $\Sigma$ and $\Gamma$ are precisely the empirical covariances of the residual errors from order $p$ vector autoregressive models (fit by least-squares) for $\bw$ and $\bv$, respectively. So, the estimates can be computed from autoregessive fits, rather than directly from empirical covariances of $\bw$ and $\bv$. 
\end{remark}

\section{Proof of Theorem~\ref{thm:exact}}
\label{sec:exactProof}

First we present some preliminary facts, including a proof of Lemma~\ref{lem:covConvergence}. Then Theorem~\ref{thm:exact} is proved.

\subsection{Preliminary Results}
\begin{lemma}
  \label{lem:covBounds}
  {\it
  If Assumption~\ref{assump:postive_psd} holds, then for all integers with $i < k$, 
  $$
  c_{\min}I\preceq \bbE[\bw[i:k]\bw[i:k]^\top]\preceq c_{\max} I.
  $$
}
\end{lemma}
\paragraph*{Proof} 
The following proof is modified from Lemma 3 in \citep{lamperski2023nonasymptotic}.

Let $\underline{R}_w= \bbE[\bw[i:k]\bw[i:k]^\top]$. Assume that $\bw[\ell]\in\bbR^{n_{W}}$ so that $\underline{R}_w$ is an $(k-i)n_W\times (k-i)n_W$ matrix. For any vector, $q\in \bbR^{(k-i)n_W}$, there is a signal $u[\ell]\in\bbR^{n_W}$, such that $q=u[0:k-i]$, $u[\ell]=0$ for $\ell <0$, and $u[\ell]=0$ for $\ell \ge k-i$. Let $\hat u$ be the Fourier transform of $u$. Then using Assumption~\ref{assump:postive_psd}, Plancharel's theorem, and direct computations gives:
\begin{align*}
  c_{\min}q^\top q &= \frac{c_{\min}}{2\pi}\int_{0}^{2\pi}\hat u(e^{j\omega})^\star \hat u(e^{j\omega})d\omega \\
                   &\le \frac{1}{2\pi}\int_{0}^{2\pi}\hat u(e^{j\omega})^\star \Phi(e^{j\omega}) \hat u(e^{j\omega})d\omega \\
                   &=q^\top \underline{R}_w q \\
                   &\le  \frac{c_{\max}}{2\pi}\int_{0}^{2\pi}\hat u(e^{j\omega})^\star  \hat u(e^{j\omega})d\omega \\
                   &=c_{\max}q^\top q.
\end{align*}
\hfill$\QED$

The next result is a variation of Lemma~2 of \cite{lee2020non}, which is, in turn, a generalization of Lemma~1 of \cite{goldenshluger2001nonasymptotic} from scalar-valued transfer functions to transfer matrices. 

\begin{lemma}
  \label{lem:predictorCoeffBound}
  {\it
    Let $\Phi$ satisfy Assumptions \ref{assump:postive_psd} and \ref{assump:rational_PSD}. Let $H$ be the corresponding optimal predictor. Let  $\rho \in (0,1)$ be such that every pole, $s$, of  $H$ satisfies $|s| < \rho$. Then $\sup_{|z|\ge \rho}\|H(z)\|_2 <\infty$. If $H_{i,\mathrm{tail}}(z)=\sum_{k=i+1}^{\infty}H_kz^{-k}$ for $i\ge 1$ and $b\ge \sup_{|z|\ge \rho}\|H(z)\|_2$, then
    $$
    \|H_{i,\mathrm{tail}}\|_{L_{\infty}}\le \frac{b \rho^{i+1}}{1-\rho}.
    $$
}
\end{lemma}
{\paragraph*{Proof}(sketch)}
From the assumptions, we know that $\|H(z^{-1})\|_2 \le b$ for all $|z| \le \rho^{-1}$. Furthermore, using Cauchy's estimate gives $\|H_i\|_2 \le b \rho^i$. Then, applying geometric-series bound completes the proof.
\hfill\QED

The following elementary fact will be used in a few places, including Lemma~\ref{lem:predictionCovBounds}, which follows afterwards.
\begin{lemma}
  \label{lem:completeSquare}
  {\it
  Let $\begin{bmatrix}
  A& B^\top \\
  B & C
  \end{bmatrix}$ be a block matrix such that $A$ is positive definite. For any $\Theta$ such that $\Theta B^\top$ and $C$ have the same dimensions, the following bound holds:
  \begin{align*}
  C-BA^{-1}B^\top &\preceq C-\Theta B^\top - B\Theta^\top +\Theta A \Theta^\top \\
                  &=\begin{bmatrix}
  -\Theta & I
\end{bmatrix}\begin{bmatrix}
  A & B^\top \\
  B & C
\end{bmatrix}
\begin{bmatrix}
-\Theta^\top \\
I
\end{bmatrix}
  \end{align*}
}
\end{lemma}
\paragraph*{Proof}
  The equality is a direct calculation. The inequality follows from completing the square:
  \begin{equation*}
  C-\Theta B^\top - B\Theta^\top +\Theta A \Theta^\top =
  C-BA^{-1}B^\top +(\Theta - BA^{-1})A(\Theta-BA^{-1})^\top.
  \end{equation*}
\hfill$\QED$

\begin{lemma}
  \label{lem:predictionCovBounds}
  {\it
    For $i\ge 1$ let $A_i = \bbE[\bw[0:i]\bw[0:i]^\top]$, $B_i = \bbE[\bw[i]\bw[0:i]^\top]$, and let $H_{i,\mathrm{tail}}$ be as in Lemma~\ref{lem:predictorCoeffBound}. Let $\Sigma$ be the error covariance matrix from \eqref{eq:errorCov}. If Assumptions~\ref{assump:postive_psd} and ~\ref{assump:rational_PSD} hold,  then for all $i\ge 1$ the following bounds hold:
    \begin{align*}
      \Sigma 
             &\preceq R[0]-B_iA_i^{-1} B_i^\top \\
             &\preceq \Sigma +
 \frac{1}{2\pi}\int_{0}^{2\pi}H_{i,\mathrm{tail}}(e^{i\theta})\Phi(e^{j\theta})
                            (H_{i,\mathrm{tail}}(e^{i\theta}))^\star
d\theta.
    \end{align*}
}
\end{lemma}

\paragraph*{Proof}
First, we prove a more general bound that implies the first inequality. Recall that the prediction errors, $\bw[i]-\hat\bw[i]$ are orthogonal to the linear span of $\bw[i-1],\bw[i-2],\ldots$. For any $\Theta$ such that $\bw[i]$ and $\Theta\bw[0:i]$, have the same dimensions, we have:
\begin{align}
  \MoveEqLeft[1]
  \nonumber
  R[0]-\Theta B_i^\top -B_i \Theta^\top +\Theta A_i \Theta^\top  \\
  \nonumber
  &=
  \bbE[\left(\bw[i]-\Theta \bw[0:i]\right)
\left(\bw[i]-\Theta \bw[0:i]\right)^\top
  ] \\
  \nonumber
  &= \bbE\left[\left(\bw[i]-\hat \bw[i]+\hat\bw[i]-\Theta \bw[0:i]\right)\cdot\right. \\
  \nonumber
  & \quad \quad \left.\left(\bw[i]-\hat\bw[i]+\hat\bw[i]-\Theta \bw[0:i]\right)^\top 
  \right] \\
  \label{eq:remainderCov}
  &=\Sigma + \bbE\left[(\hat \bw[i]-\Theta \bw[0:i])(\hat\bw[i]-\Theta\bw[0:i])^\top \right] \\
  \nonumber
  &\succeq \Sigma,
\end{align}
where the third equality follows from the orthogonality property.

Choosing $\Theta = B_iA_i^{-1}$ implies that $\Sigma\preceq R[0]-B_iA_i^{-1}B_i^\top$ for all $i\ge 1$. 

Finally, we prove the second inequality in the lemma.

For general $\Theta$ as above, we have
\begin{align}
  \nonumber
  \MoveEqLeft[1]
  \bbE[(\bw[i]-\Theta \bw[0:i])(\bw[i]-\Theta \bw[0:i])^\top] \\
  \nonumber
  &=R[0]-\Theta B_i^\top -B_i \Theta^\top +\Theta A_i \Theta^\top  \\
  \label{eq:covLB}
  &\succeq R[0]-B_i A_i^{-1}B_i^\top.
\end{align}
The second equality follows from Lemma~\ref{lem:completeSquare}.

Set $\Theta = \begin{bmatrix}H_i & \cdots & H_1\end{bmatrix}$. Then
$$
\hat\bw[i]-\Theta\bw[0:i]=\sum_{k=i+1}^{\infty}H_k \bw[i-k].
$$

In this case, \eqref{eq:covLB} and \eqref{eq:remainderCov} imply that
\begin{align*}
  R[0]-B_i A_i^{-1}B_i^\top &\preceq R[0]-\Theta B_i^\top -B_i\Theta^\top +\Theta A_i \Theta^\top \\
                            &
                            \hspace{-40pt}
                            =\Sigma + \frac{1}{2\pi}\int_{0}^{2\pi}H_{i,\mathrm{tail}}(e^{i\theta})\Phi(e^{j\theta})
                            (H_{i,\mathrm{tail}}(e^{i\theta}))^\star
d\theta.
\end{align*}
\hfill$\QED$

\paragraph*{Proof of Lemma~\ref{lem:covConvergence}}
Lemma~\ref{lem:predictionCovBounds} implies that 
\begin{align*}
  0&\preceq \left(R[0]-B_i A_i^{-1}B_i^\top \right) - \Sigma \\
   &\preceq 
\frac{1}{2\pi}\int_{0}^{2\pi}H_{i,\mathrm{tail}}(e^{i\theta})\Phi(e^{j\theta})
                            (H_{i,\mathrm{tail}}(e^{i\theta}))^\star d\theta.
                          \end{align*}
It follows that 
$$
\|\Sigma - \left(R[0]-B_i A_i^{-1}B_i^\top \right)\|_2 \le \|H_{i,\mathrm{tail}}\|_{L_{\infty}}^2 \|\Phi\|_{L_{\infty}}.
$$
The bound then follows from Lemma~\ref{lem:predictorCoeffBound} and Assumption~\ref{assump:postive_psd}. 
\hfill$\QED$

\subsection{Proof of Theorem~\ref{thm:exact}}
Using \eqref{eq:conditionalMIBayes}, we obtain
\begin{align*}
  \MoveEqLeft[0]
  I(\bx[0:i];\by[i]|\by[0:i],\bz[0:i])\\
  &=\bbE\left[
    \log\frac{p_{Y[i]|X[0:i]Y[0:i]Z[0:i]}(\by[i]|\bx[0:i],\by[0:i],\bz[0:i])}{
p_{Y[i]|Y[0:i]Z[0:i]}(\by[i]|\by[0:i],\bz[0:i])
    }
    \right].
\end{align*}

Let 
\begin{align*}
  \bbE[\bw[0:i+1]\bw[0:i+1]^\top] 
  =\begin{bmatrix}
    A_i & B_i^\top \\
    B_i & R[0]
  \end{bmatrix},
\end{align*}
where $A_i$ and $B_i$ were  defined in Lemma~\ref{lem:predictionCovBounds}.  
Bayes rule for Gaussians implies that conditioned on $\bw[0:i]$, $\bw[i]$ is a Gaussian random variable with mean $B_i A_i^{-1}\bw[0:i]$ and covariance $R[0]-B_i A_i^{-1} B_i^\top$.

Partition $R[0]$ and $B_i$ into blocks conforming to the sizes of $\bx$, $\by$, and $\bz$ as:
\begin{align*}
  R[0]&=\begin{bmatrix}
    R_{xx}[0] & R_{xy}[0] & R_{xz}[0] \\
    R_{yx}[0] & R_{yy}[0] & R_{yz}[0] \\
    R_{zx}[0] & R_{zy}[0] & R_{zz}[0]
  \end{bmatrix} 
  &
    B_i&=\begin{bmatrix}
    B_{i,x} \\
    B_{i,y} \\
    B_{i,z}
    \end{bmatrix}.
\end{align*}

Set $S_i = R_{yy}[0]-B_{i,y}A_i^{-1}B_{i,y}$.
Say that $\by[i]\in\bbR^{n_Y}$. 
Then, since $\bw[0:i]$ is precisely a re-arrangement of the entries of $\bx[0:i]$, $\by[0:i]$, and $\bz[0:i]$, we have that 
\begin{multline*}
  p_{Y[i]|X[:i]Y[:i]Z[:i]}(y[i]|x[:i],y[:i],z[:i])=\\
  \frac{1}{(2\pi)^{\frac{n_Y}{2}}\left(\det\left(S_i\right)\right)^{\frac{1}{2}}}
  \exp\left(-\frac{1}{2}
  (y[i]-B_{i,y}A_i^{-1}\bw[0:i])^\top S_i^{-1}  (y[i]-B_{i,y}A_i^{-1}\bw[0:i])
  \right).
\end{multline*}

It follows that 
\begin{multline*}
  \bbE\left[
\log p_{Y[i]|X[0:i]Y[0:i]Z[0:i]}(\by[i]|\bx[0:i],\by[0:i],\bz[0:i])
\right]\\
=-\frac{n_Y}{2}\log(2\pi e)-\frac{1}{2}\log\det(S_i).
\end{multline*}

Now, let 
\begin{align*}
  C_i&=\begin{bmatrix}
    C_{i,y} \\
    C_{i,z}
  \end{bmatrix}=\bbE[\bv[i]\bv[0:i]^\top] \\
    D_i&=\bbE[\bv[0:i]\bv[0:i]^\top] \\
    U_i&=R_{yy}[0]-C_{i,y}D_i^{-1}C_{i,y}^\top.
\end{align*}

An argument analogous to the analysis of $\by[i]$ conditioned on $\bw[0:i]$ gives:
\begin{equation*}
  \bbE\left[
\log p_{Y[i]|Y[0:i]Z[0:i]}(\by[i]|\by[0:i],\bz[0:i])
\right]
=-\frac{n_Y}{2}\log(2\pi e)-\frac{1}{2}\log\det(U_i).
\end{equation*}

It follows that
$$
I(\bx[0:i];\by[i]| \by[0:i],\bz[0:i])=\frac{1}{2}\log\left(\frac{\det(U_i)}{\det(S_i)} \right).
$$

Lemma~\ref{lem:covConvergence} implies that $\lim_{i\to\infty}S_i = \Sigma_{yy}$. Similarly, $\lim_{i\to\infty}U_i = \Gamma_{yy}$. It follows that 
$$
\lim_{i\to\infty}
I(\bx[0:i];\by[i]| \by[0:i],\bz[0:i])=\frac{1}{2}\log\left(\frac{\det(\Gamma_{yy})}{\det(\Sigma_{yy})} \right).
$$

The proof is finished by noting that 
$$
  I^{\infty}(\bx\to\by\|\bz) = \lim_{k\to\infty}\frac{1}{k}\sum_{i=1}^{k-1} I(\bx[0:i];\by[i]| \by[0:i],\bz[0:i]).
$$
  \hfill$\QED$

\section{Proof of Theorem~\ref{thm:error}}
\label{sec:estimatorProof}

The estimation error in $\|\tilde\bR-\underline{R}\|_2$ is quantified, and then a collection of elementary matrix bounds are given. These preliminary results are then used to prove Theorem~\ref{thm:error}.

\subsection{Probabilistic Error Bound}

\begin{lemma} \label{lem:error_R_est2real}
  {\it Let $\tilde\bR$ be defined from \eqref{eq:empCov} and set $\underline{R}  =\bbE[\tilde\bR]$. Say that $\bw[k]\in\bbR^{n_W}$.  
    If Assumption \ref{assump:postive_psd} holds and $M>0$, then, for all $\nu \in (0,1)$, the following bound holds with probability at least $1-\nu$:
  \begin{align*}
    & \|\underline{R} - \tilde{\bR}\|_2 \le   
    2 c_{\max}\max\left\{\!\sqrt{(2p+1)8 \left(\frac{\log(2\nu^{-1})}{M} \!+ \!\frac{n_W(1+p)}{M} \log (13) \right)}, \right.  \\
    & \hspace{120pt}\left. (p+1)8 \left(\frac{\log(2\nu^{-1})}{M} + \frac{n_W(1+p)}{M} \log (13) \right) \right\}.
  \end{align*}
}
\end{lemma}

\paragraph*{Proof}
Since $\tilde\bR-\underline{R}$ is symmetric, the variational characterization of the matrix $2$-norm implies that 
\begin{align*}
  \|\tilde{\bR} - \underline{R} \|_2 &= \max_{\|v\|_2 \le 1, s \in \{-1,1\}} s v^\top (\tilde{\bR} - \underline{R}) v.
\end{align*}

We will use a covering argument to reduce the problem of bounding the norm to bounding a finite number of terms of the form on the right. 

Let $\bbB$ denote the unit ball of $\bbR^{n_W+n_W p}$.
Let $\cC\subset\bbB$ be a $\delta$-cover of $\bbB$, i.e., $\forall \|u\|_2 \le 1$, $\exists v \in \cC$ s.t. $\|v\|_2 \le 1$ and $\| u - v \|_2 \le \delta$. As discussed in Example 5.8 of \cite{wainwright2019high}, the cardinality of $\cC$ is bounded by
$$
|\cC| \le \left(1 + \frac{2}{\delta}\right)^{n_W + n_W p}.
$$

For any vector, $u$, with $\|u\|_2\le 1$, there is a vector $v\in \cC$ such that 
$\|u-v\|_2 \le \delta$. Then, for $s\in \{-1,1\}$ we have
\begin{align*}
  s u^\top (\tilde{\bR} -\underline{R}) u &= s (v + u-v )^\top (\tilde{\bR} -\underline{R}) (v + u-v) \\
  & =  s v^\top (\tilde{\bR} -\underline{R}) v + s (u-v )^\top (\tilde{\bR} -\underline{R}) ( u-v) \\
  & +  s ( u-v )^\top (\tilde{\bR} -\underline{R}) v  +s v ^\top (\tilde{\bR} -R) (u-v) \\
  & \le  s v^\top (\tilde{\bR} -\underline{R}) v + \|\tilde{\bR} - \underline{R} \|_2 (2 \delta + \delta^2).
\end{align*} 

Maximizing both gives:
\begin{align*}
\sup_{(s,v) \subset \{-1,1\} \times \bbB} s v^\top (\tilde{\bR} -\underline{R}) v &\le \max_{(s,v) \subset \{-1,1\} \times \cC} s v^\top (\tilde{\bR} -\underline{R}) v  + \|\tilde{\bR} - \underline{R}\|_2 (2 \delta +\delta^2).
\end{align*}

Therefore, if $2 \delta +\delta^2 <1$, i.e. $\delta < \sqrt{2} -1$, we have the following:
\begin{align*}
  \|\tilde{\bR} - \underline{R}\|_2 \le \frac{1}{1-3 \delta} \max_{(s,v) \subset \{-1,1\} \times \cC} s v^\top (\tilde{\bR} -\underline{R}) v.
\end{align*}

In order to obtain the bound with high probability of the left side, it suffices to bound $sv^\top (\tilde{\bR}-\underline{R})v$ for fixed $s$ and $v$ and then use a union bound. 

We will utilize an argument based on the Hanson-Wright inequality. 

Recall that $N=M+p$.  For $k=0,\ldots,M-1$, let $F_k$ be the matrix such that $\frac{1}{\sqrt{M}}\bw[k:k+p+1]=F_k\bw[0:N]$. 
Note that $F_k$ will have the form $F_k=\frac{1}{\sqrt{M}}\begin{bmatrix}0 & I & 0\end{bmatrix}$ for zero matrices of appropriate size. 

Let $\bU=\uwave{R}^{-1/2}\bw[0:N]$ where $\uwave{R} = \bbE[\bw[0:N] \bw[0:N]^\top]$. Then $\bU$ is a Gaussian vector with mean $0$ and covariance $I$. Furthermore, we can express:
$$
\tilde\bR = \sum_{i=0}^{M-1}F_i \uwave{R}^{1/2} \bU\bU^\top \uwave{R}^{1/2}F_i^\top.
$$
If $A = s\uwave{R}^{1/2} \left( \sum_{k=0}^{M-1} F_k^\top v v^\top F_k \right) \uwave{R}^{1/2}$, then $sv^\top \tilde \bR v = \bU^\top A \bU$. Recall that $\bbE[\tilde \bR]=\underline{R}$. 

The Hanson-Wright inequality for Gaussians implies that 
\begin{equation} \label{eq:Gaussian_Hanson_Wright}
\begin{aligned}
&\bbP\left(sv^\top \tilde{\bR} v  - s v^\top \underline{R} v > \epsilon \right)  \le \exp\left( -\frac{1}{8} \min \left\{\frac{\epsilon^2}{\|A\|_F^2}, \frac{\epsilon}{\|A\|_2}\right\}\right) .
\end{aligned}
\end{equation}

See \citep{vershynin2018high} a general discussion of the Hanson-Wright inequality and \citep{lamperski2023nonasymptotic} for a derivation of the explicit $1/8$ factor for Gaussians.

So, we need to bound the matrix norms. 

Note that
\begin{align*}
  \|A\|_F\le  \|\uwave{R}\|_2  \left\|  \sum_{k=0}^{M-1} F_k^\top v v^\top F_k \right\|_F \!.
\end{align*}

Lemma~\ref{lem:covBounds} implies that $\|\uwave{R}\|_2 \le c_{\max}$.

Then we calculate
\begin{align*}
  \left\|  \sum_{k=0}^{M-1} F_k^\top v v^\top F_k \right\|_F^2&=\sum_{i=0}^{M-1}\sum_{k=0}^{M-1}\Tr\left(F_i^\top vv^\top F_i F_k^\top vv^\top F_k \right) \\
                                                              &=\sum_{i=0}^{M-1}\sum_{k=0}^{M-1}\left(v^\top F_i F_k^\top v \right)^2. 
\end{align*}

To bound the right, note that $F_iF_k^\top$ can only be non-zero when the index sets $\{i,\ldots,i+p\}$ and $\{k,\ldots,k+p\}$ have a non-empty intersection. In turn, a non-empty intersection can only occur when $|i-k|\le p$. For each $i\in \{0,\ldots,M-1\}$, there are at most $2p+1$ values of $k\in \{0,\ldots,M-1\}$ such that $F_i F_k^\top\ne 0$. For any such pair, 
$$
\left(v^\top F_i F_k^\top v\right)^2\le \|F_i^\top v\|_2^2 \|F_k^\top v\|_2^2 = \frac{\|v\|_2^4}{M^2}.
$$

Using that $\|v\|_2\le 1$, it follows that 
$$
\left\|  \sum_{k=0}^{M-1} F_k^\top v v^\top F_k \right\|_F^2\le \frac{2p+1}{M}\implies 
\|A\|_F^2\le c_{\max}^2 \frac{2p+1}{M}.
$$

To bound $\|A\|_2$, note that 
$$
\|A\|_2\le \|\uwave{R}\|_2 \left\|\sum_{k=0}^{M-1}F_k v v^\top F_k^\top \right\|_2.
$$
Then, since $\|v\|_2\le 1$, we have
\begin{align*}
  \left\|  \sum_{k=0}^{M-1} F_k^\top v v^\top F_k \right\|_2 &= \max_{\|u\|_2 \le 1} u^\top \left(\sum_{k=0}^{M-1} F_k^\top v v^\top F_k  \right) u  \\
                                                               & =\frac{1}{M}\max_{\|u\|_2\le 1}\sum_{i=0}^{M-1}(u[i:i+p+1]^\top v)^2
\\
                                                               &\le \frac{1}{M}\max_{\|u\|_2\le 1}\sum_{i=0}^{M-1}\|u[i:i+p+1]\|_2^2\\
                                                               &\le \frac{p+1}{M}.
\end{align*}
The final inequality follows because each term, $\|u[i]\|_2^2$,  appears in the sum at most $p+1$ times. 

Plugging the bounds on $\|A\|_2$ and $\|A\|_F$ into \eqref{eq:Gaussian_Hanson_Wright} gives
\begin{align*}
  &\bbP\left(sv^\top \tilde{\bR} v  - s v^\top \underline{R} v > \epsilon \right) \\
  & \hspace{30pt} \le \exp\left( -\frac{1}{8} \min \left\{\frac{\epsilon^2}{c_{\max}^2 \frac{2p+1}{M}}, \frac{\epsilon}{c_{\max} \frac{p+1}{M}}\right\}\right) \\
  &  \hspace{30pt} \le \exp\left( -M \min \left\{\frac{\epsilon^2}{c_{\max}^2 (2p+1)8}, \frac{\epsilon}{c_{\max} (p+1) 8 }\right\}\right) .
\end{align*}

Set $\kappa(\epsilon) = \min \left\{\frac{\epsilon^2}{c_{\max}^2 (2p+1)8}, \frac{\epsilon}{c_{\max} (p+1) 8 }\right\}$. Note that $\kappa$ is invertible mapping from $[0,\infty)$ to $[0,\infty)$, with 
$$
\kappa^{-1}(y)=c_{\max}\max\left\{\sqrt{(2p+1)8 y},(p+1)8 y\right\}.
$$

Then, we can obtain the following union bound:
\begin{align*}
  &\bbP\left( \|\underline{R} - \tilde{\bR}\|_2 > \epsilon \right) \\
  &\le \sum_{(s,v) \in \{-1,1\}\times \cC } \bbP\left( sv^\top (\underline{R} -\tilde{\bR})  v  > (1- 3 \delta) \epsilon\right) \\
  & \le 2 \left(1+\frac{2}{\delta}\right)^{n_W+n_W p} \exp(-M\kappa\left((1- 3 \delta) \epsilon)\right).
\end{align*}

Set the right side to $\nu$, for $\nu\in (0,1)$. Then, we have the following:
\begin{align*}
\log(\nu)\! =\! \log 2 \!+\! (n_W+n_W p) \log \left(1+ \frac{2}{\delta}\right) \!-\! M \kappa\left((1- 3 \delta) \epsilon\right).
\end{align*}

For simplicity set $\delta = \frac{1}{6}$ above, to give 
  \begin{align*}
    \kappa\left(\frac{1}{2} \epsilon\right) = \frac{\log(2\nu^{-1})}{M} + \frac{n_W+n_Wp}{M} \log (13)  .
    \end{align*}

The result follows by solving for $\epsilon$.
 \hfill $\QED$

\subsection{Elementary Matrix Calculus}

\begin{lemma}
  \label{lem:logDetDiff}
  {\it
Let $A$ and $B$ be positive definite $n\times n$ matrices. 
\begin{equation*}
\left|\log\det(A)-\log\det(B) \right|\le n\max\{\|A^{-1}\|_2,\|B^{-1}\|_2\} \|A-B\|_2.
\end{equation*}
}
\end{lemma}

\paragraph*{Proof:}
Let $f(t)=\log\det(A+t(B-A))$, so a standard matrix calculation, e.g. Section 0.8.10 of \cite{horn2012matrix}, gives that 
$$
\frac{df(t)}{dt}=\Tr\left((A+t(B-A))^{-1} (B-A) \right).
$$

The mean value theorem implies that there is some $t\in [0,1]$ such that 
$$
\log\det(B)-\log\det(A)=\frac{df(t)}{dt}.
$$

The von Neuman trace inequality implies that 
\begin{equation*}
\left|\Tr\left((A+t(B-A))^{-1} (B-A) \right)\right| \le \\ n \| (A+t(B-A))^{-1}\|_2 \|A-B\|_2.
\end{equation*}

The function $g(A)=\|A^{-1}\|_2$ is convex over the set of positive definite matrices. Indeed, $(A,\alpha)$ is in its epigraph if and only if 
$$
\begin{bmatrix}
  \alpha I & I \\
  I & A
\end{bmatrix} \succeq 0.
$$

Convexity, and the fact that $t\in [0,1]$ implies that 
\begin{align*}
  \| (A+t(B-A))^{-1}\|_2 &\le (1-t) \|A^{-1}\|_2 + t\|B^{-1}\|_2 \\
                         &\le \max\{\|A^{-1}\|_2,\|B^{-1}\|_2\}.
\end{align*}

Combining the bounds gives the result. 
\hfill$\QED$

\begin{lemma}
  \label{lem:schurInvBound}
  {\it
  If 
  $$
  \begin{bmatrix}
    A & B^\top \\
    B & C 
  \end{bmatrix} \succeq cI 
  $$
  for some $c>0$
  then the Schur complement satisfies
  $$
  \left\|\left(C-B A^{-1}B^\top\right)^{-1}\right\|_2\le c^{-1}.
  $$
}
\end{lemma}

\paragraph*{Proof}
The following direct calculation suffices:
\begin{align*}
  C-B A^{-1}B^{\top} &=\begin{bmatrix}
    -BA^{-1} & I
  \end{bmatrix}
  \begin{bmatrix}
  A & B^\top \\
  B & C
  \end{bmatrix}
  \begin{bmatrix}
    -A^{-1}B^\top \\
  I
  \end{bmatrix} \\
                   &\succeq c \begin{bmatrix}
                     -BA^{-1} & I
  \end{bmatrix}
  \begin{bmatrix}
    -A^{-1}B^\top \\
  I
  \end{bmatrix}  \\
                   &\succeq cI.
\end{align*}
\hfill$\QED$

\begin{lemma}
  \label{lem:schurDiff}
  {\it
  If the following bounds hold 
  \begin{gather*}
    c_1 I \preceq \begin{bmatrix}A & B^\top \\
    B & C \end{bmatrix} \preceq c_2 I,  \quad
      c_1 I \preceq \begin{bmatrix}\hat A & \hat B^\top \\
    \hat B & \hat C \end{bmatrix} \preceq c_2 I\\
    \left\|
 \begin{bmatrix}A & B^\top \\
    B & C \end{bmatrix} -
 \begin{bmatrix}\hat A & \hat B^\top \\
    \hat B & \hat C \end{bmatrix} 
    \right\|_2\le \delta
  \end{gather*} 
  for some $c_1 >0$, $c_2 >0$, and $\delta >0$, then
  $$
  \left\|\left(C-B A^{-1}B^\top \right) - \left(
  \hat C-\hat B \hat A^{-1}\hat B^\top
\right)\right\|_2 \le \delta\left(1+\frac{c_2^2}{c_1^2}\right).
  $$
}
\end{lemma}
\paragraph*{Proof}
Applying Lemma~\ref{lem:completeSquare} with $\Theta=\hat B \hat A^{-1}$ implies that 
\begin{align*}
\MoveEqLeft
\left(C-B A^{-1}B^\top \right) - \left(
  \hat C-\hat B \hat A^{-1}\hat B^\top
\right) \\
&\preceq 
\begin{bmatrix}
  -\hat B \hat A^{-1} & I
\end{bmatrix}
\left( 
  \begin{bmatrix}
  A & B^\top \\
  B & C
  \end{bmatrix} -
  \begin{bmatrix}
  \hat A & \hat B^\top \\
  \hat B & \hat C
  \end{bmatrix}
    \right)
\begin{bmatrix}
  -\hat A^{-1}\hat B^\top \\
  I
  \end{bmatrix}\\
&\preceq \delta 
\begin{bmatrix}
  -\hat B \hat A^{-1} & I
\end{bmatrix}
\begin{bmatrix}
  -\hat A^{-1}\hat B^\top \\
  I
  \end{bmatrix}\\
&\preceq \delta \left(1+\frac{c_2^2}{c_1^2} \right)I.
\end{align*}
The final bound follows because $\|\hat B\|_2\le c_2$ and $\|\hat A^{-1}\|_2 \le c_1^{-1}$. 

A  lower bound of $-\delta \left(1+\frac{c_2^2}{c_1^2}\right)$ is derived similarly.
\hfill$\QED$

\subsection{Proof of Theorem~\ref{thm:error}}
First, we give a sufficient condition for the required inverses to exist. 
For compact notation, let $\epsilon$ denote the upper bound on $\|\tilde\bR-\underline{R}\|_2$ from Lemma~\ref{lem:error_R_est2real}.

Then, with probability at least $1-\nu$:
$$
(c_{\min}-\epsilon)I\preceq \tilde \bR \preceq (c_{\max} + \epsilon) I.
$$

Note that $\epsilon=O\left(\frac{p\log(\nu^{-1})}{M}\right)$. So $\epsilon < c_{\min}$ for sufficiently large $M/p$, and in this case $\tilde \bR$ is positive definite with probability at least $1-\nu$.  

To bound $|I^{\infty}(\bx\to\by\|\bz)-\tilde\bI|$, it suffices to bound:
\begin{gather*}
  \left| \log\det(\Gamma_{yy})-\log\det(\tilde \bGamma_{yy})\right| \quad \textrm{and} \quad
\left| \log\det(\Sigma_{yy})-\log\det(\tilde \bSigma_{yy})\right|.
\end{gather*}

We focus on bounding $\left| \log\det(\Sigma_{yy})-\log\det(\tilde \bSigma_{yy})\right|$, since the other term will satisfy the same bound. 

If $\by[k]\in\bbR^{n_Y}$, then Lemma~\ref{lem:logDetDiff} implies that
\begin{equation*}
\left| \log\det(\Sigma_{yy})-\log\det(\tilde \bSigma_{yy})\right|\\\le n_Y \max\{\|\Sigma_{yy}^{-1}\|_2,\|\tilde\bSigma_{yy}^{-1}\|_2\}\|\Sigma_{yy}-\tilde\bSigma_{yy}\|_2.
\end{equation*}

Lemma~\ref{lem:schurInvBound} implies $\|\Sigma_{yy}^{-1}\|_2\le c_{\min}^{-1}$. Similarly, using the lower bound on $\tilde\bR$ and Lemma~\ref{lem:schurInvBound} implies that $\|\tilde\bSigma_{yy}^{-1}\|_2\le \frac{1}{c_{\min}-\epsilon}$. 

Let $S_p=R_{yy}[0]-B_{p,y}A_p^{-1}B_{p,y}^\top$. The triangle inequality, followed by Lemma~\ref{lem:covConvergence} implies that:
\begin{align*}
  \|\Sigma_{yy}-\tilde\bSigma_{yy}\|_2 &\le   \|\Sigma_{yy}-S_p\|_2 + \|S_p-\tilde\bSigma_{yy}\|_2\\
                                       &\le c_{\max}\frac{b^2 \rho^{2(p+1)}}{(1-\rho)^2}+\|S_p-\tilde\bSigma_{yy}\|_2.
\end{align*}

Then Lemma~\ref{lem:schurDiff} implies that 
$$
\|S_p-\tilde\bSigma_{yy}\|_2\le \epsilon\left(1+\frac{(c_{\max}+\epsilon)^2}{(c_{\min}-\epsilon)^2} \right).
$$

Putting the bounds together gives:
\begin{equation*}
  \left| \log\det(\Sigma_{yy})-\log\det(\tilde \bSigma_{yy})\right| \le 
  \frac{n_Y}{c_{\min}-\epsilon}
\left(
c_{\max}\frac{b^2 \rho^{2(p+1)}}{(1-\rho)^2}+
\epsilon\left(1+\frac{(c_{\max}+\epsilon)^2}{(c_{\min}-\epsilon)^2} \right)
\right).
\end{equation*}

Now, $\left|\log\det(\Gamma_{yy})-\log\det(\tilde\bGamma_{yy})\right|$ satisfies the same bound, and so the factor of $1/2$ cancels out, and the main bound has been proved.

In the case that $p\ge \frac{\log(N)}{4\log(\rho^{-1})}$, we have that $\rho^{2p}\le N^{-1/2}$. Furthermore, if $p\le a_2 \log(N)$, we have that $M=N-p=\Omega(N)$. Plugging the bounds on $M$ and $p$ into the expression for $\epsilon$ shows that $\epsilon=O\left(\log(N)\sqrt{\frac{\log(\nu^{-1})}{N}}\right)$. Plugging the bound on $\epsilon$ into the bound above gives the result.
\hfill$\QED$

\section{Simulation} \label{sec:simulation}

In this section, we present the errors, $|I^\infty(\bx\to\by\| \bz)-\tilde\bI|$, for a VAR(1) model as below:
\begin{align*}
\bs[k+1] &= A \bs[k] + B \be[k] \\
\bw[k] &= C_w \bs[k] + D_w \be[k] \\
\bv[k] &= C_v \bs[k] + D_v \be[k]
\end{align*}
where $\bs = [\bx; \by; \bz]$ is the true state, $\be \sim \cN(0, I)$, and 
\begin{align*}
  A &= \begin{bmatrix}
    0.5 & 0 & 0 \\
    0.4 & 0.5 & 0 \\
    0 & -0.2 & 0
  \end{bmatrix}, &
  B &= \begin{bmatrix}
    0.1 I & 0_{3 \times 3}
  \end{bmatrix}, \\[1ex]
  C_w &= I, &
  D_w &= \begin{bmatrix}
    0_{3 \times 3} & 0.01I
  \end{bmatrix}, \\[1ex]
  C_v &= \begin{bmatrix}
    0 & 1 & 0 \\
    0 & 0 & 1
  \end{bmatrix}, &
  D_v &= D_w[1:, :].
\end{align*}

 The process noise is $B \mathbf{e} \sim \mathcal{N}(0, Q)$ with $Q = BB^\top$. $\mathbf{w}$ and $\mathbf{v}$ are the measurements with observation noise $D_w \mathbf{e} \sim \mathcal{N}(0,R_w)$ with $R_w = D_w D_w^\top$ and $D_v \mathbf{e} \sim  \mathcal{N}(0,R_v)$ with $R_v = D_v D_v^\top$ respectively. Here $\mathbf{w} = [\mathbf{x}; \mathbf{y} ;\mathbf{z}]$ and $\mathbf{v}=[\mathbf{y}; \mathbf{z}]$.

To obtain $\Sigma$ and $\Gamma$, we use the following discrete algebraic Riccati equations (AREs) which are derived from the Kalman filter:
\begin{align*}
Y &= Q + AY A^\top - (A YC_w^\top  + S_w) (R_w+ C_wY C_w^\top )^{-1} (C_wYA^\top +S_w^\top)
\\
Z &= Q + AZ A^\top - (A ZC_v^\top  + S_v) (R_v+ C_v Z C_v^\top )^{-1} (C_v Z A^\top +S_v^\top)
\end{align*}
where $S_w =  B D_w^\top$ and $S_v = B D_v^\top$.

Then, $\Sigma = R_w + C_wYC_w^\top$ and $\Gamma = R_v+ C_vZC_v^\top$. Further, we use \eqref{eq:causal_DI_rate} to calculate $I^{\infty}(\bx\to\by\| \bz)$ and calculate $\tilde{\bI}$ based on \eqref{eq:empirical_ccdi_rate}.




 Fig. \ref{fig:errors} shows that the errors convergenves to a small value. Here, the theoretical bound in Theorem \ref{thm:error} is not shown because it is rather conservative. Getting tighter error bounds remains to be studied in the future.

  \begin{figure}[H]
      \centering
      \includegraphics[width=.6\columnwidth]{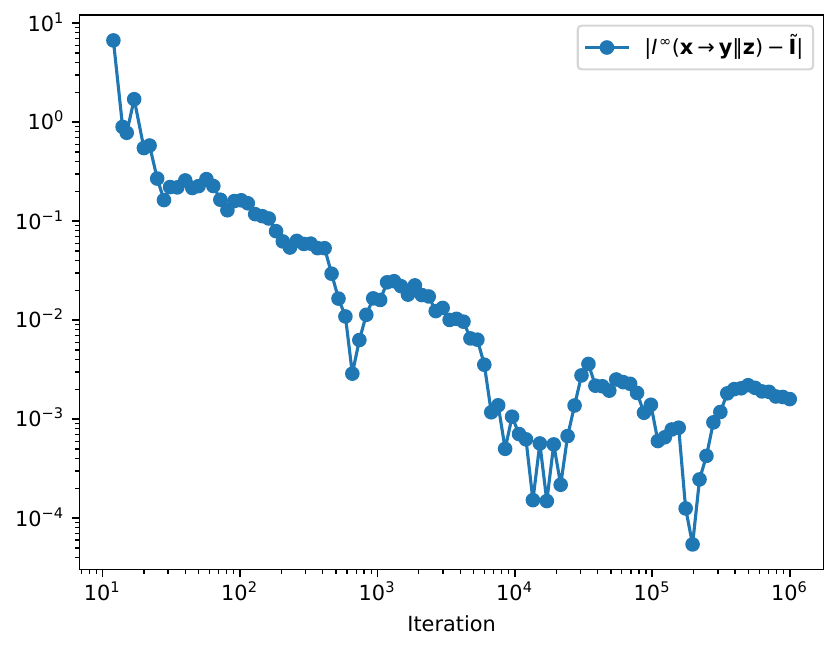}
	\caption{Errors between theoretical causally conditioned directed information rates and the empirical values in the VAR(1) simulation.}
	\label{fig:errors}
  \end{figure}    
  
\section{Conclusion and Future Work}
\label{sec:conclusion}

This chapter presents a non-asymptotic error bound for the causally conditioned directed information rate for stationary Gaussian sequences. The algorithm was enabled by a simple formula for the causally  conditioned directed information rate in terms of prediction error covariance matrices. 
Future work will focus on non-Gaussian and possibly non-stationary sequences. Such extensions will be applicable for the analysis of more complex dynamical systems, with nonlinear and time-varying behaviors. 




\chapter{Conclusion}
\label{chap:conclusion}

This thesis established rigorous, non-asymptotic convergence results for several statistical learning methods including stochastic optimization algorithms and estimation methods for time-series data.
This work addresses theoretical gaps by evaluating these algorithms under realistic assumptions including $L$-mixing data, finite samples (or finite iterations), and non-convex objective functions. Furthermore, by introducing convex compact constraints to the parameter updates, the theory provides a direct mathematical justification for practical constraint enforcement via parameter clipping. 
Consequently, these frameworks are a stepping stone towards analyzing more complex algorithms under real-world conditions.

Looking forward, the theoretical tools developed in this thesis can be extended in several key directions. We first discuss two immediate extensions regarding the underlying data assumptions and geometric constraints, followed by a brief overview of three broader research directions. 

\paragraph{Relaxation of Mixing Framework.} A natural extension of this thesis involves relaxing the dependent data framework. While $L$-mixing encompasses a broad class of random processes, investigating non-asymptotic convergence of the same group of learning algorithms under alternative mixing frameworks, such as $\phi$-, $\alpha$-, or $\beta$-mixing, remains an open problem. 

Classical mixing frameworks are primarily design for exogenously generated stochastic processes, in which the dependencies are fixed independently of the learning algorithms. Therefore, they do not naturally accommodate closed-loop systems where the data-generating mechanism involves feedback from the algorithm or decision maker. For example, in reinforcement learning, the actor-critic algorithm forms a feedback loop through the actor and critic updates.
The actor corresponds to policy improvement and the critic corresponds to policy evaluation. Together, the actor and critic updates introduce dependencies of the external random variables (an augmented variable that consists of agent's current state, action and next state) on the parameters that the algorithms actively optimize. The training data for such an algorithm, is hence non-Markovian and poses an interesting challenge.

\paragraph{Advanced Constraints.}

The constraints for the parameters we aim to optimize in this thesis are limited to simple, convex domains corresponding to standard convex projections. Additionally, in Chapter~\ref{chap:constrained_Langevin}, we consider a special case of non-compact constraints restricted to unbounded polyhedra. However, many modern statistical learning problems introduce non-convex, general non-compact constraints. For example, low-rank matrix factorization and neural networks with weight normalization have compact, non-convex constraints, and Gaussian process hyperparameter learning has convex, non-compact constraints. To account for these constraints, future research can focus on non-Euclidean optimization such as Riemannian optimization. Alternatively, obtaining the non-asymptotic convergence results for penalty-based methods or projection-free algorithms, such as the Frank-Wolfe framework, under dependent data assumptions would broaden the generality of the theory.

\paragraph{Non-Stationary Stochastic Processes.}

The thesis assumes that the underlying stochastic processes are stationary. In practice, training data are often non-stationary in online learning, reinforcement learning, and adaptive control. Developing non-asymptotic theory for learning and estimation algorithms under non-stationary data is an interesting future direction.

\paragraph{Networked and Distributed Systems.}
The analysis in this thesis mainly focuses on centralized algorithms. Extending non-asymptotic convergence analysis to networked systems is an exciting next step. This extension can potentially be useful for learning problems in statistical physics, where one aims to learn the global properties of a system such as particle interactions or spin configurations on a lattice. 

\paragraph{Advanced Optimization Algorithms.} Following the same goal of accounting for realistic assumptions, it is interesting  to analyze more advanced optimization methods. This could include the analysis of adaptive algorithms like ADAM and second-order Langevin algorithms under dependent training data and non-convex learning objectives.

\paragraph{}

Working on these future directions is valuable for developing a broader theory to better understand complex algorithms, particularly those proven effective in practice, and to establish rigorous performance guarantees for them.

\cleardoublepage
\phantomsection
\addcontentsline{toc}{chapter}{References}
\bibliographystyle{unsrtnat}
\bibliography{cool-refs}


\appendix
\chapter{A New Convergence Criterion for Projected Stochastic Gradient Descent}

\section{Convergence Analysis via Intermediate Processes}  \label{sec:convergence_intermediate}

In this section, we introduce some intermediate processes to bound $\bbE\left[\left\|\bx_t^A - \bx_t^C\right\| \right]$. The bound of $\bbE\left[\left\|\bx_t^A - \bx_t^C\right\| \right]$ and  all the supporting lemmas are shown in Appendix~\ref{app:supporting_lemmas}. The ideas of using the intermediate processes and the proofs on the quantitative bounds are similar to those in \citep{lamperski2021projected}. 

Other than the \textit{continuous} time process $\bx_t^C$ defined in \eqref{eq:x_C}, we further introduce the \textit{mean} process, $\bx_{\tau_k}^M$, and the \textit{discretized} process, $\bx_{\tau_k}^D$ with $\bx_{\tau_{k_0}}^A = \bx_{\tau_{k_0}}^M = \bx_{\tau_{k_0}}^C = \bx_{\tau_{k_0}}^D$ where integers $k_0 \le k$:
\begin{align} 
    \bx_{\tau_{k+1}}^M = \Pi_{\cX} \left(\bx_{\tau_k}^M - \alpha_k \nabla \bar{f}(\bx_{\tau_k}^M)\right).
\end{align}

The discretized processes $\bx_{\tau_k}^D$ uses the form of Skorokhod solution introduced in Appendix \ref{SGD-app:skorokhod}. 

Here is some preliminary to define $\bx_{\tau_k}^D$. To enable the construction of Skorokhod problem, which is key to prove Lemma~\ref{lem:x_C2D} relying on Lemma 2.2 (i) in \citep{tanaka1979stochastic}, we first show that the alternative representation of projected ODE \eqref{eq:x_C}:
\begin{align} \label{eq:x_C_Normal}
  \frac{d}{dt} \bx_t^C = - \nabla \bar{f}(\bx_t^C) - \bv_t^C
\end{align}
where $\bv_t^C \in N_{\cX}(\bx_t^C)$. 

The projected ODE \eqref{eq:x_C_Normal} in the context of constrained stochastic approximation can be found in \citep{kushner2003stochastic} and these two equivalent forms of projected ODE are also mentioned in \citep{borowski2025convergence}, but there was no proof. The equivalence of \eqref{eq:x_C} and \eqref{eq:x_C_Normal} follows from the Moreau decomposition (see, e.g., \cite{hiriart2004fundamentals}), which implies that for any vector $g \in \bbR^n$, $\Pi_{T_{\cX}(x)}(g) = g - \Pi_{N_{\cX}(x)}(g)$. In particular, $\bv_t^C = \frac{\Pi_{N(x)} (- \nabla \bar{f}(\bx_t^C))}{\|\Pi_{N(x)} (- \nabla \bar{f}(\bx_t^C))\|}$ when $\bx_t^C \in \partial \cX$.

Then, the projected ODE \eqref{eq:x_C_Normal} can be written as 
\begin{align} \label{eq:ODE_reflected}
  d \bx_{t}^C = - \nabla \bar{f}(\bx_{t}^C) dt - \bv_t^C d\bmu^C(t).
\end{align}
Here, $- \int_0^t \bv_t^C d\bmu^C(t)$ is a bounded variation reflection process that keeps $\bx_t^C \in \cX$ for all $t \in [0,\tau_N]$, as long as $\bx_0^C \in \cX$. The measure, $\bmu^C$, is non-negative and supported on $\{s \vert \bx_s^C \in \partial \cX\}$, while  $\bv_s^C \in N_{\cX} (\bx_s^C)$. With these conditions on \eqref{eq:ODE_reflected}, $\bv_t^C d\bmu^C(t)$ is uniquely defined and $\bx^C$ is the unique solution to the Skorokhod problem for a process defined below:
\begin{align}
    \by_{t}^C = \bx_0^C - \int_{0}^t \nabla \bar{f}(\bx_s^C) ds.
\end{align}

More details on Skorokhod problems are given in Appendix \ref{app:skorokhod}. 

In the following, we denote the Skorokhod solution for given trajectory, $\by$, by $\cS(\by)$.

Let  $\by_t^D = \by_{\tau_k}^C$ for all $t \in [\tau_k, \tau_{k+1})$. Such discretization operator is denoted by $\cD(\cdot)$. Then, we define $\bx^D = \cS(\cD(\by^C))$, i.e. $\bx_t^D = \by_{\tau_k}^C + \bphi_t^D$ for all $t \in [\tau_k, \tau_{k+1})$, where $\bphi_t^D = - \int_0^t \bv_t^C d\bmu^C(t)$.  

Therefore, we have
\begin{align}
\nonumber
    \bx_{\tau_{k+1}}^D &= \Pi_{\cX}\left(\bx_{\tau_k}^D + \by_{\tau_{k+1}}^C - \by_{\tau_{k}}^C \right) \\
    & =   \Pi_{\cX}\left(\bx_{\tau_k}^D - \int_{\tau_k}^{\tau_{k+1}} \nabla \bar{f}(\bx_t^C) dt \right).
\end{align}

The intermediate processes are used to bound the individual terms from the following triangle inequality:
\begin{align*}
  \|\bx_{t}^A - \bx_{t}^C\| \le \|\bx_{\tau_k}^A - \bx_{\tau_k}^M\| + \|\bx_{\tau_k}^M- \bx_{\tau_k}^D\| + \|\bx_{\tau_k}^D - \bx_{\tau_k}^C\| +\|\bx_{t}^C - \bx_{\tau_k}^C\|.
\end{align*}


\section{Proofs of Main Results} \label{app:main_results}
The section presents the proofs of the main results. 

\noindent

\paragraph*{Proof of Theorem~\ref{thm:convergence_general}} 
\hypertarget{proof:theorem_general}{}

Firstly, we have
\begin{equation} \label{eq:monotonicity_x_C}
  \begin{aligned}[b]
  \bar{f}(\bx_{s_{i+1}}^C) - \bar{f}(\bx_{s_i}^C)  &=  \int_{0}^{\tau_N} \frac{d}{dt} \bar{f}(\bx_t^C) dt \\
  & = \int_0^{\tau_N} \nabla \bar{f}(\bx_t^C)^\top \Pi_{T_{\cX}(\bx_t^C)}\left(- \nabla \bar{f}(\bx_t^C)\right) dt \\
  & = - \int_0^{\tau_N} \left\|\Pi_{T_{\cX}(\bx_t^C)}\left(- \nabla \bar{f}(\bx_t^C)\right) \right\|^2 dt
\end{aligned}
\end{equation}
where the first and second equalities use the fundamental theorem of calculus and the chain rule respectively and the last equality uses Lemma \ref{lem:proj_tangent_cone_2} in Appendix~\ref{app:variational_geometry}. 

  For one time interval, $[s_i, s_{i+1}]$, we have the following decomposition:
\begin{align*}
    \bar{f}(\bx_{s_{i+1}}^A) - \bar{f}(\bx_{s_i}^A) &= \bar{f}(\bx_{s_{i+1}}^A) - \bar{f}(\bx_{s_i}^A) -\left(\bar{f}(\bx_{s_{i+1}}^{C_i}) - \bar{f}(\bx_{s_i}^{C_i})\right) + \left(\bar{f}(\bx_{s_{i+1}}^{C_i}) - \bar{f}(\bx_{s_i}^{C_i})\right) \\
    & = \bar{f}(\bx_{s_{i+1}}^A) - \bar{f}(\bx_{s_{i+1}}^{C_i}) - \int_{s_{i}}^{s_{i+1}} \left\|\Pi_{T_{\cX}(\bx_t^{C_i})}\left(- \nabla \bar{f}(\bx_t^{C_i})\right)\right\|^2 dt 
  \end{align*}
  where the second equality uses $\bx_{s_i}^A = \bx_{s_i}^{C_i}$ and \eqref{eq:monotonicity_x_C}.

  Adding and subtracting $\Pi_{T_{\cX}(\bx_t^{C_i})}\left(- \nabla \bar{f}(\bx_t^A)\right)$ inside the norm of the second term on the RHS and rearranging gives
  \begin{align*}
      & \int_{s_i}^{s_{i+1}} \left\|\Pi_{T_{\cX}(\bx_t^{C_i})}\left(- \nabla \bar{f}(\bx_t^A)\right) + \Pi_{T_{\cX}(\bx_t^{C_i})}\left(- \nabla \bar{f}(\bx_t^{C_i})\right) - \Pi_{T_{\cX}(\bx_t^{C_i})}\left(- \nabla \bar{f}(\bx_t^A)\right) \right\|^2 dt  \\
      &= \bar{f}(\bx_{s_{i+1}}^A) - \bar{f}(\bx_{s_{i+1}}^{C_i}) - \left(\bar{f}(\bx_{s_{i+1}}^A) - \bar{f}(\bx_{s_i}^A)\right) \\
       \Rightarrow & \int_{s_i}^{s_{i+1}} \left( \left\|\Pi_{T_{\cX}(\bx_t^{C_i})}\left(- \nabla \bar{f}(\bx_t^A)\right)\right\| -\left\| \Pi_{T_{\cX}(\bx_t^{C_i})}\left(- \nabla \bar{f}(\bx_t^{C_i})\right) - \Pi_{T_{\cX}(\bx_t^{C_i})}\left(- \nabla \bar{f}(\bx_t^A) \right) \right\| \right)^2 dt  \\
       &\le \bar{f}(\bx_{s_{i+1}}^A) - \bar{f}(\bx_{s_{i+1}}^{C_i}) - \left(\bar{f}(\bx_{s_{i+1}}^A) - \bar{f}(\bx_{s_i}^A)\right) \\
      \Rightarrow & \int_{s_i}^{s_{i+1}} \left\|\Pi_{T_{\cX}(\bx_t^{C_i})}\left(- \nabla \bar{f}(\bx_t^A) \right) \right\|^2 dt \\
      &\le  \left(  \bar{f}(\bx_{s_{i+1}}^A) - \bar{f}(\bx_{s_{i+1}}^{C_i}) - \left(\bar{f}(\bx_{s_{i+1}}^A) - \bar{f}(\bx_{s_i}^A)\right)\right) \\
      &+ 2 \int_{s_i}^{s_{i+1}} \left\|\Pi_{T_{\cX}(\bx_t^{C_i})}\left(- \nabla \bar{f}(\bx_t^A)\right) \right\| \left\|  \Pi_{T_{\cX}(\bx_t^{C_i})}\left(- \nabla \bar{f}(\bx_t^{C_i})\right) - \Pi_{T_{\cX}(\bx_t^{C_i})}\left(- \nabla \bar{f}(\bx_t^A)\right)\right\| dt\\
      & \le u \left\|\bx_{s_{i+1}}^A - \bx_{s_{i+1}}^{C_i}\right\| - \left( \bar{f}(\bx_{s_{i+1}}^A) - \bar{f}(\bx_{s_i}^A)\right) + 2u \ell  \int_{s_i}^{s_{i+1}}  \left\|\bx_t^A - \bx_t^{C_i} \right\| dt
  \end{align*}
  where the first right arrow uses the fact that $(\|a\| - \|b\|)^2 \le \|a+b\|^2$ for all $a, b \in \bbR^n$.  The last inequality uses the fact that $\bar{f}$ is $u$-Lipschitz and $\nabla \bar{f}$ is $\ell$-Lipschitz as well as the non-expansiveness of the convex projection.

 Summing over $\chi(N)+1$ terms gives
 \begin{equation} \label{eq:sum_integral_subintervals}
  \begin{aligned}
    & \sum_{i=0}^{\chi(N)} \int_{s_i}^{s_{i+1}} \left\|\Pi_{T_{\cX}(\bx_t^{C_i})}\left(- \nabla \bar{f}(\bx_t^A)\right) \right\|^2 dt \\
    & \le u \sum_{i=0}^{\chi(N)} \left\|\bx_{s_{i+1}}^A - \bx_{s_{i+1}}^{C_i} \right\| - \sum_{i=0}^{\chi(N)}  \left(\bar{f}(\bx_{s_{i+1}}^A) - \bar{f}(\bx_{s_i}^A)\right) + 2u \ell  \sum_{i=0}^{\chi(N)}\int_{s_i}^{s_{i+1}}  \left\|\bx_t^A - \bx_t^{C_i}\right\| dt \\
    & = u \sum_{i=0}^{\chi(N)} \left\|\bx_{s_{i+1}}^A - \bx_{s_{i+1}}^{C_i}\right\| 
    +\left(\bar{f}(\bx_0^A)-\bar{f}(\bx_{\tau_N}^A)\right)
    + 2u \ell  \sum_{i=0}^{\chi(N)}\int_{s_i}^{s_{i+1}}  \left\|\bx_t^A - \bx_t^{C_i} \right\| dt \\
    & \le u \sum_{i=0}^{\chi(N)} \left\|\bx_{s_{i+1}}^A - \bx_{s_{i+1}}^{C_i} \right\|  + 2u \ell  \sum_{i=0}^{\chi(N)}\int_{s_i}^{s_{i+1}}  \left\|\bx_t^A - \bx_t^{C_i} \right\| dt +osc(\bar{f}) 
  \end{aligned}
\end{equation}
where the equality uses a telescoping sum.


Now, we examine the expected value case, which holds for all the assumptions. 

Lemma~\ref{lem:x_A2C} gives the bound below 
\begin{align*}
    \bbE\left[\left\|\bx_{s_{i+1}}^A - \bx_{s_{i+1}}^{C_i} \right\|\right] \le g_1(s_{i+1} - s_i) \sqrt{\sum_{ \{j \vert   s_i \le \tau_j < s_{i+1}\}} \alpha_j^2} + g_2(s_{i+1} -s_i) \max_{\{j \vert s_i \le \tau_j \le s_{i+1}\}} \sqrt{\alpha_j}
\end{align*}
where $g_1(q) = \sigma e^{\ell q} $ under Assumption \ref{assumption:bounded_var}, $g_1(q) = 2 \ell \Psi_2 (\bz) e^{\ell q} $ under Assumption \ref{assumption:L-mixing} and $g_2(q) = e^{\ell q} \left( u +  \sqrt{2 r^{-1}  u \left(q D u  + D^2 \right)   }  \right) $.

Therefore, we have 
\begin{equation} \label{eq:ave_sum}
\begin{aligned}
  &\frac{1}{\tau_N} \sum_{i=0}^{\chi(N)} \bbE\left[ \int_{s_i}^{s_{i+1}} \left\|\Pi_{T_{\cX}(\bx_t^{C_i})}\left(- \nabla \bar{f}(\bx_t^A)\right) \right\|^2 dt \right] \\
  & \le \frac{1}{\tau_N} \left(\sum_{i=0}^{\chi(N)} \left(u \bbE\left[  \left\|\bx_{s_{i+1}}^A - \bx_{s_{i+1}}^{C_i} \right\| \right] + 2 u \ell (s_{i+1} - s_i) \max_{j \in [s_i, s_{i+1}]} \bbE\left[  \left\|\bx_{j}^A - \bx_{j}^{C_i} \right\| \right] \right) + osc(\bar{f}) \right) \\
  & \le \frac{1}{\tau_N} \left(\sum_{i=0}^{\chi(N)}(u + 2 u \ell (s_{i+1} - s_i)) \left( g_1(s_{i+1} - s_i) \sqrt{\sum_{ \{j \vert   s_i \le \tau_j < s_{i+1}\}} \alpha_j^2} \right. \right.\\
  &\left. \left. \hspace{160pt} + g_2(s_{i+1} -s_i) \max_{\{j \vert s_i \le \tau_j \le s_{i+1}\}} \sqrt{\alpha_j}\right) + osc(\bar{f}) \right).
\end{aligned}
\end{equation}

Note that if $t\in [s_i,s_{i+1})$, we must have that $\bx_t^A=\bx_{\tau_k}^A=\bx_k$ for some integer $\cK(i)\le k < \cK(i+1)$. In this case, $\|\bx_t^A-\bx_t^{C_i}\|\le \boldb_k$, by the definition of $\boldb_k$.  

Lemma~\ref{lem:proj_tangent_normal}, followed by the definitions of the convex projection and the expression for the Goldstein subdifferential give 
\begin{align*}
  \left\|\Pi_{T_{\cX}(\bx_t^{C_i})}\left(- \nabla \bar{f}(\bx_t^A)\right)\right\| &= \left\|-\nabla \bar{f}(\bx_t^A)-\Pi_{N_{\cX}(\bx_t^{C_i})}\left(-\nabla \bar{f}(\bx_t^{A})\right)\right\| \\
                                                                                  &= \dist\left(-\nabla \bar{f}(\bx_t^A),N_{\cX}(\bx_t^{C_i}) \right) \\
                                                                                  &\ge \dist\left(-\nabla \bar{f}(\bx_t^A),\overline{\partial}_{\|\bx_t^A-\bx_t^{C_i}\|}\cI_{\cX}(\bx_t^A)\right) \\
                                                                                  &\ge \dist(-\nabla \bar{f}(\bx_k),\overline{\partial}_{\boldb_k}\cI_{\cX}(\bx_k) ).
\end{align*}

It then follows that 
$$
\int_{\tau_k}^{\tau_{k+1}} \left\|\Pi_{T_{\cX}(\bx_t^{C_i})}\left(- \nabla \bar{f}(\bx_t^A)\right) \right\|^2 dt \ge \alpha_k  
\dist(-\nabla \bar{f}(\bx_k),\overline{\partial}_{\boldb_k}\cI_{\cX}(\bx_k) )^2.
$$

Plugging this lower bound into the integrals on the left of \eqref{eq:ave_sum} and using that $s_{i+1}-s_i\le 1$ gives the bound on the expected value.

Now, we turn to the special case that Assumption~\ref{assumption:sub-Gaussian} holds, and give a bound in high probability.

Plugging the definition of $\boldb_k$ into \eqref{eq:sum_integral_subintervals} and using the bound on the Goldstein subdifferentials above gives
\begin{align}
  \label{eq:goldstein_b_bound}
  \sum_{k=0}^{N-1} \alpha_k  
  \dist(-\nabla \bar{f}(\bx_k),\overline{\partial}_{\boldb_k}\cI_{\cX}(\bx_k) )^2 &\le
  (u+2u\ell)
  \sum_{i=0}^{\chi(N)} \max_{k\in [\cK(i),\cK(i+1)-1]}\boldb_k
+\osc(\bar{f}).
\end{align}

Applying Lemma~\ref{lem:x_A2C_b}, and using a union bound gives that with probability at least $1-\sum_{i=0}^{\chi(N)}\delta_i$, we have  $\boldb_k\le h_{\zeta(k)}(\delta_{\zeta(k)})$ for all $k=0,\ldots,N-1$.  Recall that $\zeta(k)$ was defined in Section~\ref{sub:preliminaries}. Using the bound $\boldb_k\le h_{\zeta(k)}(\delta_{\zeta(k)})$ on the left and right now gives the result.
\hfill \QED

\paragraph*{Proof of Corollary~\ref{cor:convergence_Robbin_Monro}}


Firstly, we know $s_{i+1} -s_i \ge \frac{1}{2}$ for all $i \in [0, \chi(N)-1]$. Then $\tau_N > s_{\chi(N)} = \sum_{i=0}^{\chi(N)-1} (s_{i+1} -s_i) \ge \frac{1}{2} \chi(N)$.
Furthermore, from the condition that $\sum_{k=0}^{\infty} \alpha_k^2 < \infty$, we have $\lim_{m \rightarrow \infty}\sum_{k = m}^\infty \alpha_k^2 = 0$. Therefore, $\lim_{i \rightarrow \infty} \sum_{ \{j \vert   s_{i} \le \tau_j < s_{i+1} \}} \alpha_j^2 = 0$. This implies that if we choose $ \epsilon >0$, there exists $i_1 \in \bbN$ such that for all $i \ge i_1$, $\sum_{\{j \vert s_i \le \tau_j \le s_{i+1}\}} \alpha_j^2 \le \epsilon^2$, so $\sqrt{\sum_{\{j \vert s_i \le \tau_j \le s_{i+1}\}} \alpha_j^2} \le \epsilon$. Since $\alpha_j \le \sqrt{\sum_{\{j \vert s_i \le \tau_j \le s_i\}} \alpha_j^2}$ for all $j$ such that $s_i \le \tau_j \le s_{i+1}$, then $\alpha_j \le \epsilon$ for all $j$ such that $s_i \le \tau_j \le s_{i+1}$ and $i \ge i_1$. Therefore, $\max_{\{j \vert s_i \le \tau_j \le s_{i+1}\}} \sqrt{\alpha_j} \le \sqrt{\epsilon}$ for $ i \ge i_1$. 

Without loss of generality, we can ignore the constant factors, since the right of \eqref{eq:ave_sum} is arbitrarily small, if and only if the following quantity is arbitrarily small: 
\begin{align*}
  & \frac{\sum_{i=0}^{\chi(N)} \left\{ \sqrt{\sum_{\{j \vert s_i \le \tau_j \le s_{i+1}\}} \alpha_j^2 }+ \max_{\{j \vert s_i \le \tau_j \le s_{i+1}\}} \sqrt{\alpha_j} \right\}}{s_{\chi(N)}} \\
   \le & \frac{\sum_{i=0}^{i_1} \left\{ \sqrt{\sum_{\{j \vert s_i \le \tau_j \le s_{i+1}\}} \alpha_j^2 }+ \max_{\{j \vert s_i \le \tau_j \le s_{i+1}\}} \sqrt{\alpha_j} \right\}}{\frac{1}{2} \chi(N)} + \frac{(\epsilon+ \sqrt{\epsilon} )(\chi(N) - i_1)}{\frac{1}{2} (\chi(N) -i_1)}.
\end{align*} 
The first term converges to zero as $\chi(N) \rightarrow \infty$ (i.e. $N \rightarrow \infty$) and the second term is $2(\epsilon + \sqrt{\epsilon})$, which is arbitrarily small. Therefore, we obtain asymptotic convergence for the expected value.

Now consider the case that Assumption~\ref{assumption:sub-Gaussian} holds. Equation~\ref{eq:goldstein_b_bound} implies that:
\begin{equation*}
\frac{1}{\tau_N}
  \sum_{k=0}^{N-1} \alpha_k  
  \dist(-\nabla \bar{f}(\bx_k),\overline{\partial}_{\boldb_k}\cI_{\cX}(\bx_k) )^2 \le
  \frac{(u+2u\ell)}{\tau_N}
\sum_{i=0}^{\chi(N)} \max_{k\in [\cK(i),\cK(i+1)-1]}\boldb_k
  +\frac{\osc(\bar{f})}{\tau_N}.
\end{equation*}

Using again that $\tau_N\ge \frac{1}{2}\chi(N)$, it suffices to show that 
$$
\lim_{N\to\infty}\frac{\sum_{i=0}^{\chi(N)} \max_{k\in [\cK(i),\cK(i+1)-1]}\boldb_k}{\chi(N)}
$$

Proposition~\ref{prop:convergence} implies that there is an integer $i_1$ such that if $i\ge i_1$, then  $$\max_{k\in [\cK(i),\cK(i+1)-1]}\boldb_k\le h_i(\delta_i),$$ where $\delta_i=\frac{\sum_{j=\cK(i)}^{\cK(i+1)-1}\alpha_j^2}{\sum_{k=0}^{\infty}\alpha_k^2}$. 

Furthermore, Proposition~\ref{prop:convergence} implies that $h_i(\delta_i)\to 0$. In particular, given any $\epsilon>0$, there is a number $i_2\ge i_1$ such that if $i\ge i_2$, then $h_i(\delta_i)\le \epsilon$. In particular, for all $i\ge i_2$, we have $\max_{k\in[\cK(i),\cK(i+1)-1]}\boldb_k\le \epsilon. $ So, similar to the expected value case, we have:
$$
\frac{\sum_{i=0}^{\chi(N)} \max_{k\in [\cK(i),\cK(i+1)-1]}\boldb_k}{\chi(N)}\le 
\frac{\sum_{i=0}^{i_2} \max_{k\in [\cK(i),\cK(i+1)-1]}\boldb_k}{\chi(N)}+\epsilon \frac{\chi(N)-i_2}{\chi(N)}.
$$
The first term on the right converges to $0$, while the second is arbitrarily small.

Additionally, Proposition~\ref{prop:convergence} implies that $\boldb_k\to 0$ with probability $1$.  
\hfill \QED

\paragraph*{Proof of Corollary~\ref{cor:convergence_constant_step}}
  \label{proof:corollary_connstant_step}

  For a constant step size, the construction in Section \ref{sub:preliminaries} reduces to: $s_{i+1} - s_i = \alpha \floor{\frac{1}{\alpha}} \le 1$. Thus, we have $\chi(N) +  1= \ceil{\frac{N}{\floor{1/\alpha}}} < \frac{N}{\floor{1/\alpha}} +1  $. If $\alpha \le \frac{1}{2}$, $\alpha \floor{\frac{1}{\alpha}} > \alpha (\frac{1}{ \alpha}-1) > \frac{1}{2}$, so $\floor{\frac{1}{\alpha}} > \frac{1}{ 2 \alpha}$ and $\chi(N) < 2 \alpha N $. Therefore, the general bound in \eqref{eq:ave_sum} can be simplified as 
  \begin{align*}
    &\frac{1}{\tau_N} \sum_{i=0}^{\chi(N)} \bbE\left[ \int_{s_i}^{s_{i+1}} \left\|\Pi_{T_{\cX}(\bx_t^{C_i})}\left(- \nabla \bar{f}(\bx_t^A)\right) \right\|^2 dt \right] \\
    & \le \frac{1}{\alpha N} \left( \left(\frac{N}{\floor{1/\alpha}} +1\right) (u + 2 u \ell) \left(g_1(1) \sqrt{ \floor{\frac{1}{\alpha}} \alpha^2 }+ g_2(1) \sqrt{\alpha} \right) + osc(\bar{f})\right) \\
    & < 2 (1+ 2 \ell)u  (g_1(1) + g_2(1)) \alpha^{\frac{1}{2}} + \frac{\left(osc(\bar{f}) + (1+ 2 \ell)u  (g_1(1) + g_2(1)) \right)}{\alpha N} 
  \end{align*}
  where functions $g_1$ and $g_2$ were defined in the proof of Theorem~\ref{thm:convergence_general} and the last inequality holds because $\alpha^{-1/2} < \alpha^{-1}$ for any $0 < \alpha <1$.

  To derive the bound on $\boldb_k$, note that $\cK(i+1)-\cK(i)=\floor*{\frac{1}{\alpha}}\le \frac{1}{\alpha}$. Similar to above, we have $\sum_{j=\cK(i)}^{\cK(i+1)-1}\alpha_j^2 \le \alpha$. The bound then follows from Lemma~\ref{lem:x_A2C_b}.

  For the high probability bound, we apply the Theorem~\ref{thm:convergence_general} with $\delta_i = \frac{\delta}{\chi(N)+1}$.
  Then, we have with probability at least $\delta$
  $$
  \frac{1}{N}\sum_{k=0}^{N-1} \dist\left(-\nabla \bar{f}(\bx_k),\overline{\partial}_{h_{\zeta(k)}\left(\frac{\delta}{\chi(N)+1}\right)} \cI_{\cX}(\bx_k) \right)^2 \le 
  \frac{u+2u\ell}{\alpha N}\sum_{i=0}^{\chi(N)}h_i\left(\frac{\delta}{\chi(N)+1}\right) + \frac{Du}{\alpha N}. 
  $$

  Similar to the bound on $\boldb_k$ above, we use that $\sum_{j=\cK(i)}^{\cK(i+1)-1}\alpha_j^2 \le \alpha$.
    So, we can bound:
  \begin{align*}
    h_i(\delta_i)&\le 
    \left( c_{\ref{const_sum_sq_high_prob}} \sqrt{\alpha \log(2\delta_i^{-1})}  + \left( c_{\ref{const_max_high_prob_1}} \log(2\delta_i^{-1}) + c_{\ref{const_max_high_prob_2}}\right)  \alpha \right)^{1/2}
    +c_{\ref{const_general_2}} \sqrt{ \alpha} \\
                 &\le  \underbrace{\left(\left( c_{\ref{const_sum_sq_high_prob}} \sqrt{ \log(2\delta_i^{-1})}  + \left( c_{\ref{const_max_high_prob_1}} \log(2\delta_i^{-1}) + c_{\ref{const_max_high_prob_2}}\right)   \right)^{1/2}
                 +c_{\ref{const_general_2}}\right)}_{q(\delta_i)/(u+2 u\ell)} \alpha^{1/4}.
  \end{align*}

  Using that $\chi(N)+1\le 2\alpha N+1$ gives:
  \begin{align*}
    \MoveEqLeft
\frac{1}{N}\sum_{k=0}^{N-1} \dist\left(-\nabla \bar{f}(\bx_k),\overline{\partial}_{q\left(\frac{\delta}{2\alpha N+1}\right)\alpha^{1/4}} \cI_{\cX}(\bx_k) \right)^2
\\
&\le 
    \frac{1}{N}\sum_{k=0}^{N-1} \dist\left(-\nabla \bar{f}(\bx_k),\overline{\partial}_{q\left(\frac{\delta}{\chi(N)+1}\right)\alpha^{1/4}} \cI_{\cX}(\bx_k) \right)^2\\
  &\le  2 q\left(\frac{\delta}{\chi(N)+1}\right)\alpha^{1/4}+ \frac{q\left(\frac{\delta}{\chi(N)+1}\right)+Du}{\alpha N} \\
  &\le   2 q\left(\frac{\delta}{2\alpha N+1}\right)\alpha^{1/4}+ \frac{q\left(\frac{\delta}{2\alpha N+1}\right)+Du}{\alpha N} .
               \end{align*}
\hfill \QED

\section{Supporting Lemmas} \label{app:supporting_lemmas}

This section collects supporting lemmas which bound a series of intermediate processes.

The following lemma is directly used to prove Theorem~\ref{thm:convergence_general}.

\begin{lemma} \label{lem:x_A2C}
  {\it
  Assume $\bx_{\tau_{k_0}}^A = \bx_{\tau_{k_0}}^C \in \cX$ and $\alpha_k <\frac{1}{2}$ for all $k \in \bbN$, $k \ge k_0$ and $t \in [\tau_k, \tau_{k+1})$, the following bounds hold 
  \begin{enumerate}[label=(\roman*)]
  \item If $\bz_k$ satisfies Assumption \ref{assumption:bounded_var}, then
  \begin{align*}
   &\bbE\left[ \left\|\bx_{t}^A - \bx_{t}^C \right\| \right] \le \sigma e^{\ell(\tau_k-\tau_{k_0} )}  \sqrt{\sum_{j={k_0}}^{k-1} \alpha_j^2}  \\
   & \hspace{100pt}+ e^{\ell (\tau_{k}-\tau_{k_0})} \left( u +  \sqrt{2 r^{-1}  u \left((\tau_{k}-\tau_{k_0}) D u  + D^2 \right)   }  \right) \max_{j \in [k_0,k]} \sqrt{ \alpha_j}. 
  \end{align*}
  \item If $\bz_k$ satisfies Assumption \ref{assumption:L-mixing}, then
  \begin{align*}
    &\bbE\left[\left\|\bx_{t}^A - \bx_{t}^C\right\|\right] \le 2 \ell \Psi_2 (\bz) e^{\ell(\tau_k-\tau_{k_0})}   \sqrt{\sum_{j=k_0}^{k-1} \alpha_j^2}  \\
    & \hspace{100pt} +e^{\ell (\tau_{k}-\tau_{k_0})} \left( u +  \sqrt{2 r^{-1}  u \left((\tau_{k}-\tau_{k_0}) D u  + D^2 \right)   }  \right) \max_{j \in [k_0,k]} \sqrt{ \alpha_j}. 
  \end{align*}
  \item If $\bz_k$ satisfies Assumption \ref{assumption:sub-Gaussian} and $\epsilon >0$, then with probability at least $(1-  e^{-\epsilon})^{2}$, 
  \begin{align*}
    &\sup_{s \in [\tau_{k_0},\tau_k)}\left\|\bx_{s}^A - \bx_{s}^C \right\| \le  \\
    &e^{\ell(\tau_k - \tau_{k_0})} \left( 2 \sqrt{2} \hat{\sigma} D \sqrt{\epsilon}\sqrt{ \sum_{j=k_0}^{k-1} \alpha_j^2}  + \left( 4 \hat{\sigma}^2  \epsilon + \hat{\sigma}^2  + n \hat{\sigma}^2\right)  \sum_{j=k_0}^{k-1} \alpha_j^2 \right)^{1/2}\\
    & \hspace{100pt} +e^{\ell (\tau_{k}-\tau_{k_0})} \left( u +  \sqrt{2 r^{-1}  u \left((\tau_{k}-\tau_{k_0}) D u  + D^2 \right)   }  \right) \max_{j \in [k_0,k]} \sqrt{ \alpha_j}. 
  \end{align*}
  \end{enumerate}
}
\end{lemma}
%

Before proving Lemma~\ref{lem:x_A2C}, we will show how it can be used to prove Lemma~\ref{lem:x_A2C_b} and Proposition~\ref{prop:convergence} from the main text.

\paragraph*{Proof of Lemma~\ref{lem:x_A2C_b}}

  Recall that Assumption~\ref{assumption:sub-Gaussian} implies Assumption~\ref{assumption:bounded_var} with $\sigma = \sqrt{n}\hat\sigma$. Let $k_0 = \cK(i)$ and assume that $k\le \cK(i+1)-1$. In this case, $\tau_{k}-\tau_{k_0}\le s_{i+1}-s_i\le 1$. So, we can plug the upper bound of $1$ into all the $\tau_{k}-\tau_{k_0}$ terms in Lemma~\ref{lem:x_A2C}. Furthermore, $k\le \cK(i+1)-1$ implies that 
  $$
  \sum_{j=k_0}^{k-1}\alpha_j^2 \le \sum_{j=\cK(i)}^{\cK(i+1)-1}\alpha_j^2 \quad \textrm{and}
  \quad \max_{j\in[k_0,k]}\sqrt{\alpha_j}\le \max_{j\in [\cK(i),\cK(i+1))}\sqrt{\alpha_j}.
  $$

  Plugging these bounds into Lemma~\ref{lem:x_A2C} gives the bounds in expectation. 

  To get the bounds in high probability, we do the substitutions above. Furthermore, note that $(1-e^{-\epsilon})^2\ge 1-2e^{-\epsilon}$. Set $\delta = 2e^{-\epsilon}$, which gives $\epsilon = \log(2\delta^{-1})$. Substituting this value for $\epsilon$ gives the result.
\hfill \QED

\paragraph*{Proof of Proposition~\ref{prop:convergence}}

By Lemma~\ref{lem:x_A2C_b}, the event $\max_{k\in [\cK(i),\cK(i+1))}\boldb_k > h_i(\delta_i)$ occurs with probability at most $\delta_i$. By construction, 
  $$
  \sum_{i=0}^{\infty}\delta_i = 1.
  $$

So, the Borel-Cantelli Lemma implies that $\max_{k\in [\cK(i),\cK(i+1))}\boldb_k > h_i(\delta_i)$ can occur at most finitely many times. 

To complete the proof, it suffices to show that when $i \rightarrow \infty$, $h_i(\delta_i)\to 0$. Note that $\alpha_k\to 0$ and $\cK(i)\to \infty$. Thus, 
$$
\lim_{i\to\infty}\max_{k\in[\cK(i),\cK(i+1))}\sqrt{\alpha_k} = 0. 
$$

Similarly, $\sum_{k=0}^{\infty}\alpha_k^2<\infty$ and $\cK(i) \rightarrow \infty$ implies that
$$
\lim_{i\to\infty}\sum_{j=\cK(i)}^{\cK(i+1)-1}\alpha_j^2 = 0.
$$

Thus, to show that $h_i(\delta_i)=0$, using $\delta_i = \frac{\sum_{j=\cK(i)}^{\cK(i+1)-1}\alpha_j^2}{\sum_{k=0}^{\infty}\alpha_k^2}$, it suffices to show that
$$
\log\left(\frac{1}{\sum_{j=\cK(i)}^{\cK(i+1)-1}\alpha_j^2} \right) \sum_{j=\cK(i)}^{\cK(i+1)-1}\alpha_j^2 \to 0.
$$

This is now a special case of $\lim_{t\downarrow 0}t\log(t^{-1})=0.$ 
\hfill \QED

The following lemmas support the proof of Lemma~\ref{lem:x_A2C}. 
 
\begin{lemma} \label{lem:x_A2M_bounded_var}
{\it
  Assume $\bx_{\tau_{k_0}}^A = \bx_{\tau_{k_0}}^M \in \cX$ and $\bz_k$ satisfies assumption \ref{assumption:bounded_var}, for all $k \in \bbN$, $k \ge k_0$, the following bound holds:
  $$
  \bbE\left[\|\bx_{\tau_k}^A - \bx_{\tau_k}^M\|\right] \le \sigma e^{\ell( \tau_k -\tau_{k_0})} \sqrt{\sum_{s=k_0}^{k-1} \alpha_s^2}. 
  $$
}
\end{lemma}

\begin{lemma} \label{lem:x_A2M_L_mixing}
 {\it
  Assume $\bx_{\tau_{k_0}}^A = \bx_{\tau_{k_0}}^M \in \cX$ and $\bz_k$ satisfies assumption \ref{assumption:L-mixing}, for all $k \in \bbN$, $k \ge k_0$, the following bound holds:
  $$
  \bbE\left[\left\|\bx_{\tau_k}^A - \bx_{\tau_k}^M\right\|\right] \le   2 \ell \Psi_2 (\bz) e^{\ell( \tau_k -\tau_{k_0})} \sqrt{\sum_{s=k_0}^{k-1} \alpha_s^2}.
  $$
 }
\end{lemma}

\begin{lemma} \label{lem:x_A2M_high_P}
  {\it
  Assume $\bx_{\tau_{k_0}}^A = \bx_{\tau_{k_0}}^M \in \cX$, $\bz_k$ satisfies assumption \ref{assumption:sub-Gaussian}, $\alpha_k \le \frac{1}{2}$, for all $k \in \bbN$, $k \ge k_0$ and $\epsilon>0$, then with probability at least $(1 -  e^{-\epsilon})^2 $, the following bound holds:
  \begin{align*}
    \max_{s \in [k_0,k]}
    \left\|\bx_{\tau_s}^A - \bx_{\tau_s}^M \right\| \le e^{\ell(\tau_k - \tau_{k_0})} \left( 2 \sqrt{2} \hat{\sigma} D \sqrt{\epsilon}\sqrt{ \sum_{j=k_0}^{k-1} \alpha_j^2}  + \left( 4 \hat{\sigma}^2  \epsilon + \hat{\sigma}^2  + n \hat{\sigma}^2\right)  \sum_{j=k_0}^{k-1} \alpha_j^2 \right)^{1/2}.
  \end{align*}
  }
\end{lemma}



%
\begin{lemma} \label{lem:x_C2D}
  {\it
  Assume that $\bx_{\tau_{k_0}}^C = \bx_{\tau_{k_0}}^D$, for all $k \in \bbN$, $k \ge k_0$, the following bound holds
  \begin{align*}
    \left\|\bx_{\tau_k}^C - \bx_{\tau_k}^D \right\| \le \sqrt{2 r^{-1}  u \left((\tau_k -\tau_{k_0}) D u  + D^2\right) \max_{j \in [k_0,k]} \alpha_j}.
  \end{align*}
  }
\end{lemma}

\begin{lemma} \label{lem:x_C2C}
 {\it
  For all $t \in [ \tau_k, \tau_{k+1})$, the following bound holds
  $$
  \left\|\bx_t^C - \bx_{\tau_k}^C \right\| \le \alpha_k u.
  $$
 }
\end{lemma}

\begin{lemma} \label{lem:x_C2D_continuous}
  {\it
  Assume $\bx_{\tau_{k_0}}^C = \bx_{\tau_{k_0}}^D \in \cX$, for all $t \in [\tau_k,\tau_{k+1})$ where $k \in \bbN$, $k \ge k_0$, the following bound holds
  \begin{align*}
    \left\|\bx_{t}^C - \bx_t^D \right\| \le \alpha_k u + \sqrt{2 r^{-1} u \left((\tau_k -\tau_{k_0}) D u  + D^2\right) \max_{j \in [k_0,k]} \alpha_j}.
  \end{align*}
  }
\end{lemma}


\begin{lemma} \label{lem:x_M2D}
  {\it
  Assume $\bx_{\tau_{k_0}}^M = \bx_{\tau_{k_0}}^D \in \cX$, $\alpha_k \le \frac{1}{2}$ for all $k \in \bbN$, $k \ge k_0$, the following bound holds 
  \begin{align*}
     \left\|\bx_{\tau_k}^M - \bx_{\tau_k}^D\right\| \le (e^{\ell (\tau_{k}-\tau_{k_0})} -1) \max_{s \in [k_0, k]} \sqrt{\alpha_s}\left( u+ \sqrt{2 r^{-1}  u \left((\tau_{k}-\tau_{k_0}) D u  + D^2 \right)  }\right).
  \end{align*}
  }
\end{lemma}

\paragraph*{Proof of Lemma~\ref{lem:x_A2C}}
  
  For $t \in [\tau_{k}, \tau_{k+1})$, $\bx_t^A = \bx_{\tau_k}^A$, then the triangle inequality gives
\begin{align*}
    \|\bx_{t}^A - \bx_{t}^C\| \le \|\bx_{\tau_k}^A - \bx_{\tau_k}^M\| + \|\bx_{\tau_k}^M- \bx_{\tau_k}^D\| + \|\bx_{\tau_k}^D - \bx_{\tau_k}^C\| +\|\bx_{t}^C - \bx_{\tau_k}^C\|.
\end{align*}

For part (i), under Assumption \ref{assumption:bounded_var}, combining Lemma~\ref{lem:x_A2M_bounded_var}, Lemma~\ref{lem:x_M2D}, Lemma~\ref{lem:x_C2D} and Lemma~\ref{lem:x_C2C} gives  

\begin{align*} 
  & \bbE\left[\left\|\bx_{t}^A - \bx_{t}^C \right\| \right]\\
  &\le \sigma e^{\ell(-\tau_{k_0} + \tau_k)} \sqrt{\sum_{j=k_0}^{k-1} \alpha_j^2} +  (e^{\ell (\tau_{k}-\tau_{k_0})} -1) \max_{j \in [k_0, k]} \sqrt{\alpha_j}\left( u+ \sqrt{2 r^{-1}  u \left((\tau_{k}-\tau_{k_0}) D u  + D^2 \right)  }\right)  \nonumber\\
  & \hspace{190pt}+ \sqrt{2 r^{-1}  u \left((\tau_{k}-\tau_{k_0}) D u  + D^2 \right)  \max_{j \in [k_0,k]} \alpha_j  } + \alpha_k u\\
  & \le \sigma e^{\ell(\tau_k -\tau_{k_0})}  \sqrt{\sum_{j=k_0}^{k-1} \alpha_j^2}  +e^{\ell (\tau_{k} -\tau_{k_0})} \left( u +  \sqrt{2 r^{-1}  u \left((\tau_{k}- \tau_{k_0}) D u  + D^2 \right)   }  \right) \max_{j \in [k_0,k]} \sqrt{ \alpha_j}  \nonumber
\end{align*}
where the last inequality uses that $\alpha_k \le \sqrt{\alpha_k}$ for all $\alpha_k \le \frac{1}{2}$.

For part (ii), under Assumption \ref{assumption:L-mixing}, combining Lemma~\ref{lem:x_A2M_L_mixing}, Lemma~\ref{lem:x_M2D}, Lemma~\ref{lem:x_C2D} and Lemma~\ref{lem:x_C2C}  gives the desired result.

For part (iii), under Assumption \ref{assumption:sub-Gaussian}, combining Lemma~\ref{lem:x_A2M_high_P}, Lemma~\ref{lem:x_M2D}, Lemma~\ref{lem:x_C2D} and Lemma~\ref{lem:x_C2C}  gives the desired result.
\hfill \QED

\paragraph*{Proof of Lemma~\ref{lem:x_A2M_bounded_var}}

  We introduce another intermediate process where $\bx_{\tau_{k_0}}^B = \bx_{\tau_{k_0}}^M$:
  \begin{align} \label{eq:x_B}
    \bx_{\tau_{k+1}}^B = \Pi_{\cX}\left( \bx_{\tau_k}^B  - \alpha_k \nabla f(\bx_{\tau_k}^M, \bz_k)\right).
  \end{align}
  
 The  triangle inequality gives
  \begin{align} \label{eq:x_B_decomposed}
    \left\|\bx_{\tau_k}^A - \bx_{\tau_k}^M \right\| \le \left\|\bx_{\tau_k}^A - \bx_{\tau_k}^B \right\| + \left\|\bx_{\tau_k}^B - \bx_{\tau_k}^M\right\|.
  \end{align}
  
  Bound the first term on the RHS of \eqref{eq:x_B_decomposed} as:
  \begin{equation} \label{eq:x_A2B}
  \begin{aligned}
      \left\|\bx_{\tau_{k+1}}^A - \bx_{\tau_{k+1}}^B\right\| & \le \left\|\bx_{\tau_{k}}^A - \alpha_k \nabla f(\bx_{\tau_k}^A, \bz_k) - \left( \bx_{\tau_{k}}^B - \alpha_k \nabla f(\bx_{\tau_k}^M, \bz_k)\right) \right\| \\
      & \le \left\|\bx_{\tau_{k}}^A - \bx_{\tau_{k}}^B \right\| +\alpha_k \left\|\nabla f(\bx_{\tau_k}^A, \bz_k) - \nabla f(\bx_{\tau_k}^M, \bz_k) \right\| \\
      & \le \left\|\bx_{\tau_{k}}^A - \bx_{\tau_{k}}^B\| +\alpha_k \ell \| \bx_{\tau_k}^A - \bx_{\tau_k}^M\right\| \\
      & \le (1 + \alpha_k \ell )\left\|\bx_{\tau_{k}}^A - \bx_{\tau_{k}}^B\| +\alpha_k \ell \|\bx_{\tau_{k}}^B - \bx_{\tau_{k}}^M\right\|.
  \end{aligned}
  \end{equation}
  
  Bound the second term on the RHS of \eqref{eq:x_B_decomposed} as:
  \begin{equation} \label{eq:x_B2M}
  \begin{aligned}
    \left\|\bx_{\tau_{k+1}}^B - \bx_{\tau_{k+1}}^M \right\|^2 & \le \left\| \bx_{\tau_{k}}^B - \alpha_k \nabla f(\bx_{\tau_k}^M, \bz_k) - \left( \bx_{\tau_{k}}^M - \alpha_k \nabla \bar{f}(\bx_{\tau_k}^M)\right) \right\|^2 \\
    & = \left\|\bx_{\tau_{k}}^B - \bx_{\tau_{k}}^M\|^2 + \alpha_k^2 \|\nabla f(\bx_{\tau_k}^M, \bz_k) - \nabla \bar{f}(\bx_{\tau_k}^M )\right\|^2 \\
    & - 2 \alpha_k \left(\bx_{\tau_{k}}^B - \bx_{\tau_{k}}^M\right)^\top \left(\nabla f(\bx_{\tau_k}^M, \bz_k) - \nabla \bar{f}(\bx_{\tau_k}^M )\right).
  \end{aligned}
  \end{equation}

  Since $\bx_0$ is independent of all $\bz_k$ and all $\bz_k$ are independent, taking the expectation of the cross term of \eqref{eq:x_B2M} gives
  \begin{align*}
    &\bbE\left[ \left(\bx_{\tau_{k}}^B - \bx_{\tau_{k}}^M\right)^\top \left(\nabla f(\bx_{\tau_k}^M, \bz_k) - \nabla \bar{f}(\bx_{\tau_k}^M )\right) \right] \\
    =& \bbE\left[ \bbE\left[ \left(\bx_{\tau_{k}}^B - \bx_{\tau_{k}}^M\right)^\top \left(\nabla f(\bx_{\tau_k}^M, \bz_k) - \nabla \bar{f}(\bx_{\tau_k}^M )\right) \right] \middle| \cF_{k-1} \vee \cG \right] \\
    =& \bbE\left[\left(\bx_{\tau_{k}}^B - \bx_{\tau_{k}}^M \right)^\top \bbE\left[\nabla f(\bx_{\tau_k}^M, \bz_k) - \nabla \bar{f}(\bx_{\tau_k}^M ) \middle| \cF_{k-1} \vee \cG \right] \right] 
    = 0
  \end{align*}
  where $\cG = \sigma(\{\bx_{k_0} \})$ and recall that $\cF_k$ is a $\sigma$-algebra  such that $\bz_k$ is $\cF_k$-measurable. (See definition of the class of $L$-mixing processes in Section~\ref{sec:intro_Lmixing}.)

  Therefore, taking expectation over \eqref{eq:x_B2M} gives
  \begin{align} 
    \bbE\left[\left\|\bx_{\tau_{k+1}}^B - \bx_{\tau_{k+1}}^M\right\|^2 \right] & \le \bbE\left[\left\|\bx_{\tau_{k}}^B - \bx_{\tau_{k}}^M\right\|^2 \right] + \alpha_k^2 \sigma^2.
  \end{align}

  Iterating and Jensen's inequality gives
  \begin{align} \label{eq:exp_x_B2M}
    \bbE\left[\left\|\bx_{\tau_{k}}^B - \bx_{\tau_{k}}^M\right\| \right]\le  \sigma \sqrt{ \sum_{j=k_0}^{k-1}\alpha_j^2 }.
  \end{align}
  
  Taking expectation over \eqref{eq:x_A2B} and plugging \eqref{eq:exp_x_B2M}, we get 
  \begin{align} \label{eq:exp_x_A2B}
    \bbE[\|\bx_{\tau_{k}}^A - \bx_{\tau_{k}}^B\|] &\le (1 + \alpha_{k-1} \ell) \bbE[\|\bx_{\tau_{k-1}}^A - \bx_{\tau_{k-1}}^B\|] + \alpha_{k-1} \ell \sqrt{\sum_{j=k_0}^{k-2} \alpha_j^2} \sigma  \nonumber \\
    & \le \sum_{i=k_0+1}^{k-1} \Pi_{j = i+1}^{k-1}(1 + \alpha_{j} \ell) \alpha_i \ell \sqrt{\sum_{s= k_0}^{i-1} \alpha_s^2} \sigma  \nonumber\\
    & \le \sum_{i=k_0+1}^{k-1} e^{\ell (\tau_k - \tau_{i+1})} \alpha_{i} \ell \sqrt{\sum_{s=k_0}^{i-1} \alpha_s^2} \sigma \nonumber\\
    & \le e^{\ell \tau_k}  \ell \int_{\tau_{k_0+1}}^{\tau_{k}} e^{-\ell w} dw \sqrt{\sum_{s={k_0}}^{k-2} \alpha_s^2} \sigma \nonumber \\
    & \le (e^{\ell(-\tau_{k_0+1} + \tau_k)}-1) \sqrt{\sum_{s=k_0}^{k-2} \alpha_s^2} \sigma \nonumber \\
    & \le (e^{\ell( \tau_k-\tau_{k_0})}-1) \sqrt{\sum_{s=k_0}^{k-1} \alpha_s^2} \sigma
  \end{align}
  where the third inequality is because $1 + x \le e^x$ for all $x \ge 0$ and the second to the last inequality uses a Riemann sum bound.

  Combining \eqref{eq:exp_x_B2M} and \eqref{eq:exp_x_A2B} completes the proof.
\hfill \QED

  \paragraph*{Proof of Lemma~\ref{lem:x_A2M_L_mixing}}

    To obtain the desired bound, we further introduce the following two intermediate processes:
    \begin{subequations}
    \begin{equation}
      \bx_{\tau_{k+1}}^{M,s} = \Pi_{\cX} \left(\bx_{\tau_{k}}^{M,s} - \alpha_k \bbE\left[\nabla f(\bx_{\tau_k}^{M,s}, \bz_k) \vert \cF_{k-s} \vee \cG\right]\right)
    \end{equation}
    \begin{equation}
      \bx_{\tau_{k+1}}^{B,s} = \Pi_{\cX} \left(\bx_{\tau_{k}}^{B,s} - \alpha_k \bbE\left[\nabla f(\bx_{\tau_k}^{M,s}, \bz_k) \vert \cF_{k-s-1} \vee \cG \right]\right)
    \end{equation}
  \end{subequations}
    where $\cG = \sigma(\{\bx_{k_0}\})$. We set $\cF_j =  \{\emptyset, \cZ\}$ for all $j < 0$. $\bx_{\tau_{k_0}}^{M,s} = \bx_{\tau_{k_0}}^{B,s} = \bx_{\tau_{k_0}}^A$ for all $s \ge 0$. For $s=0$, $\bx_{\tau_k}^{M,0} = \bx_{\tau_k}^{A}$ and for $ s> k$, $\bx_{\tau_k}^{M,s} = \bx_{\tau_k}^M$.
  
    Therefore, using the triangle inequality, we have 
    \begin{equation} \label{eq:x_A2M_decomposed}
    \begin{aligned}[b]
      \left\|\bx_{\tau_k}^A - \bx_{\tau_k}^M\right\| & \le \sum_{s= 0}^{k} \left\|\bx_{\tau_k}^{M,s} - \bx_{\tau_k}^{M,s+1} \right\| 
      & \le \sum_{s= 0}^{k} \left\|\bx_{\tau_k}^{M,s} - \bx_{\tau_k}^{B,s} \right\| + \sum_{s= 0}^{k} \left\|\bx_{\tau_k}^{B,s} - \bx_{\tau_k}^{M,s+1}\right\|.
    \end{aligned}
    \end{equation}

    In the following, we want to bound $\bbE\left[\left\|\bx_{\tau_k}^{M,s} - \bx_{\tau_k}^{B,s}\right\|\right]$ and $\bbE\left[\left\|\bx_{\tau_k}^{B,s} - \bx_{\tau_k}^{M,s+1}\right\|\right]$.
    \begin{align} \label{eq:x_M2Bs}
      & \left\|\bx_{\tau_{k+1}}^{M,s} - \bx_{\tau_{k+1}}^{B,s}\right\|^2 \nonumber \\
      & \le \left\|\bx_{\tau_{k}}^{M,s} - \bx_{\tau_{k}}^{B,s} -\alpha_k \left( \bbE[\nabla f(\bx_{\tau_k}^{M,s}, \bz_k) \vert \cF_{k-s} \vee \cG] - \bbE[\nabla f(\bx_{\tau_k}^{M,s}, \bz_k) \vert \cF_{k-s-1} \vee \cG ]\right) \right\|^2 \nonumber \\
      & = \left\|\bx_{\tau_{k}}^{M,s} - \bx_{\tau_{k}}^{B,s} \right\|^2 + \alpha_k^2 \left\|\bbE[\nabla f(\bx_{\tau_k}^{M,s}, \bz_k) \vert \cF_{k-s} \vee \cG] - \bbE\left[\nabla f(\bx_{\tau_k}^{M,s}, \bz_k) \vert \cF_{k-s-1} \vee \cG \right] \right\|^2  \\
      & - 2 \alpha_k \left(\bx_{\tau_{k}}^{M,s} - \bx_{\tau_{k}}^{B,s} \right)^\top  \left( \bbE\left[\nabla f(\bx_{\tau_k}^{M,s}, \bz_k) \vert \cF_{k-s} \vee \cG \right] - \bbE\left[\nabla f(\bx_{\tau_k}^{M,s}, \bz_k) \vert \cF_{k-s-1} \vee \cG\right]\right) \nonumber
    \end{align}
  
    We can show that the cross term has zero mean. By definition, $\bx_{\tau_k}^{M,s}$ is $\cF_{k-s-1}\vee \cG $-measurable and $\bx_{\tau_k}^{B,s}$ is $\cF_{k-s-2}\vee \cG $-measurable. Therefore, we have the following 
    \begin{align*}
      &\bbE\left[ \left(\bx_{\tau_{k}}^{M,s} - \bx_{\tau_{k}}^{B,s} \right)^\top  \left( \bbE\left[\nabla f(\bx_{\tau_k}^{M,s}, \bz_k) \vert \cF_{k-s} \vee \cG \right] - \bbE\left[\nabla f(\bx_{\tau_k}^{M,s}, \bz_k) \vert \cF_{k-s-1} \vee \cG \right]\right) \right] \\
      & = \bbE\left[ \left(\bx_{\tau_{k}}^{M,s} - \bx_{\tau_{k}}^{B,s} \right)^\top  \left( \bbE\left[ \bbE\left[\nabla f(\bx_{\tau_k}^{M,s}, \bz_k) \vert \cF_{k-s} \vee \cG \right] \Big| \cF_{k-s-1} \vee \cG\right] 
      \right. \right. \\
  &\left. \left. \hspace{160pt}
      - \bbE\left[ \bbE\left[\nabla f(\bx_{\tau_k}^{M,s}, \bz_k) \vert \cF_{k-s-1} \vee \cG \right] \Big| \cF_{k-s-1} \vee \cG \right]\right) \right] \\
      &=0.
    \end{align*}
  
    For the second term of \eqref{eq:x_M2Bs}, 
    \begin{align*}
      & \left\|\bbE\left[\nabla f(\bx_{\tau_k}^{M,s}, \bz_k) \vert \cF_{k-s} \vee \cG  \right] - \bbE\left[\nabla f(\bx_{\tau_k}^{M,s}, \bz_k) \vert \cF_{k-s-1} \vee \cG  \right] \right\|^2 \\
      & \le 2 \left\|\bbE\left[\nabla f(\bx_{\tau_k}^{M,s}, \bz_k) \vert \cF_{k-s} \vee \cG  \right] - \bbE\left[\nabla f\left(\bx_{\tau_k}^{M,s}, \bbE\left[\bz_k \vert \cF_{k-s}^+ \right]\right) \vert \cF_{k-s} \vee \cG  \right] \right\|^2  \\
      & +  2 \left\|\bbE[\nabla f(\bx_{\tau_k}^{M,s}, \bz_k) \vert \cF_{k-s-1} \vee \cG ] - \bbE[\nabla f\left(\bx_{\tau_k}^{M,s}, \bbE[\bz_k \vert \cF_{k-s}^+] \right) \vert \cF_{k-s}\vee \cG  ] \right\|^2  \\
      & \le 2 \ell^2 \bbE\left[\|\bz_k -   \bbE[\bz_k \vert \cF_{k-s}^+]\|^2 \vert \cF_{k-s} \vee \cG \right] + 2 \ell^2 \bbE\left[\|\bz_k -   \bbE[\bz_k \vert \cF_{k-s}^+ ]\|^2 \vert \cF_{k-s-1} \vee \cG \right].
    \end{align*} 

    Taking expectation and plugging in the $L$-mixing property gives
    \begin{align} \label{eq:L_mixing_ineq}
      \bbE\left[ \left\|\bbE[\nabla f(\bx_{\tau_k}^{M,s}, \bz_k) \vert \cF_{k-s} \vee \cG ] - \bbE[\nabla f(\bx_{\tau_k}^{M,s}, \bz_k) \vert \cF_{k-s-1} \vee \cG ] \right\|^2 \right] \le 4 \ell^2 \psi_2(s,\bz)^2.
    \end{align}
  
    Therefore, taking expectation of \eqref{eq:x_M2Bs} and plugging in \eqref{eq:L_mixing_ineq}, we have 
    \begin{align*}
      & \bbE\left[ \left\|\bx_{\tau_{k+1}}^{M,s} - \bx_{\tau_{k+1}}^{B,s} \right\|^2 \right] \le \bbE\left[ \left\|\bx_{\tau_{k}}^{M,s} - \bx_{\tau_{k}}^{B,s} \right\|^2 \right] + 4 \ell^2 \psi_2(s,\bz)^2 \alpha_k^2.
    \end{align*}
    
    Iterating gives
    \begin{align*}
      \bbE\left[ \left\|\bx_{\tau_{k}}^{M,s} - \bx_{\tau_{k}}^{B,s} \right\|^2 \right] \le  4 \ell^2 \psi_2(s,\bz)^2\sum_{j=k_0}^{k-1} \alpha_{j}^2.
    \end{align*}
  
    Jensen's inequality gives
    \begin{align} \label{eq:x_M2B}
      \bbE\left[ \left\|\bx_{\tau_{k}}^{M,s} - \bx_{\tau_{k}}^{B,s}\right\| \right] \le 2 \ell \psi_2(s,\bz) \sqrt{\sum_{j=k_0}^{k-1} \alpha_{j}^2}.
    \end{align}
  
    Now, we proceed to bound $\bbE\left[ \left\|\bx_{\tau_k}^{B,s} - \bx_{\tau_k}^{M,s+1} \right\|\right]$.
    \begin{align*}
      & \left\|\bx_{\tau_{k+1}}^{B,s} - \bx_{\tau_{k+1}}^{M,s+1} \right\| \\
      & \le \left\|\bx_{\tau_{k}}^{B,s} - \bx_{\tau_{k}}^{M,s+1} - \alpha_k \left(  \bbE\left[\nabla f(\bx_{\tau_k}^{M,s}, \bz_k) \vert \cF_{k-s-1} \vee \cG \right] - \bbE\left[\nabla f(\bx_{\tau_k}^{M,s+1}, \bz_k) \vert \cF_{k-s-1} \vee \cG  \right] \right) \right\| \\
      & \le  \left\|\bx_{\tau_{k}}^{B,s} - \bx_{\tau_{k}}^{M,s+1} \right\| + \alpha_k \ell \bbE\left[ \left\|\bx_{\tau_k}^{M,s} - \bx_{\tau_k}^{M,s+1} \right\| \Big| \cF_{k-s-1} \vee \cG  \right].
    \end{align*}
  
   Taking expectation gives 
    \begin{align*}
     \bbE\left[\left\|\bx_{\tau_{k+1}}^{B,s} - \bx_{\tau_{k+1}}^{M,s+1} \right\| \right]  &\le \bbE\left[\left\|\bx_{\tau_{k}}^{B,s} - \bx_{\tau_{k}}^{M,s+1} \right\| \right] + \alpha_k \ell \bbE\left[\left\|\bx_{\tau_k}^{M,s} - \bx_{\tau_k}^{M,s+1} \right\| \right]  \\
      & \le \bbE\left[\left\|\bx_{\tau_{k}}^{B,s} - \bx_{\tau_{k}}^{M,s+1} \right\| \right] + \alpha_k \ell \bbE\left[\left\|\bx_{\tau_k}^{M,s} - \bx_{\tau_k}^{B,s} \right\| \right] + \alpha_k \ell \bbE\left[\left\|\bx_{\tau_k}^{B,s} - \bx_{\tau_k}^{M,s+1} \right\| \right] \\
      & \le (1 + \alpha_k \ell)  \bbE\left[\left\|\bx_{\tau_{k}}^{B,s} - \bx_{\tau_{k}}^{M,s+1} \right\| \right]  + \alpha_k \ell \bbE\left[\left\|\bx_{\tau_k}^{M,s} - \bx_{\tau_k}^{B,s} \right\| \right].
    \end{align*}
  
    Plugging \eqref{eq:x_M2B} and iterating gives
    \begin{equation} \label{eq:x_B2Mplus}
    \begin{aligned}[b]
      \bbE\left[\left\|\bx_{\tau_{k}}^{B,s} - \bx_{\tau_{k}}^{M,s+1} \right\| \right] 
      & \le \sum_{i=k_0}^{k-1} \Pi_{j = i+1}^{k-1} (1+ \alpha_j \ell) \alpha_i \ell \bbE\left[\left\|\bx_{\tau_i}^{M,s} - \bx_{\tau_i}^{B,s} \right\| \right] \\
      & \le \sum_{i =k_0}^{k-1} e^{\ell \sum_{j = i+1}^{k-1} \alpha_j } \alpha_i \ell 2 \ell \psi_2(s,\bz) \sqrt{\sum_{s=k_0}^{i-1} \alpha_s^2} \\
      & \le 2 \ell \psi_2(s,\bz) \sqrt{\sum_{s=k_0}^{k-2} \alpha_s^2} \sum_{i=k_0}^{k-1} e^{\tau_k} e^{-\tau_{i+1}} \alpha_i  \ell \\
      & \le 2 \ell \psi_2(s,\bz) \sqrt{\sum_{s=k_0}^{k-2} \alpha_s^2}  e^{\tau_k} \ell \int_{\tau_{k_0+1}}^{\tau_k} e^{-\ell w} dw  \\
      & \le  2 \ell \psi_2(s,\bz) \sqrt{\sum_{s=k_0}^{k-2} \alpha_s^2}  ( e^{\ell(\tau_k - \tau_{k_0+1})}  -1) \\
      & \le 2 \ell \psi_2(s,\bz)  ( e^{\ell(\tau_k - \tau_{k_0})}  -1) \sqrt{\sum_{s=k_0}^{k-1} \alpha_s^2} .
    \end{aligned}
    \end{equation}
  
  Plugging the bounds from \eqref{eq:x_M2B} and \eqref{eq:x_B2Mplus} into \eqref{eq:x_A2M_decomposed} gives the desired bound.
  \hfill \QED

\paragraph*{Proof of Lemma~\ref{lem:x_A2M_high_P}}

  $\bx_{\tau_k}^B$ is defined in Lemma~ \ref{lem:x_A2M_bounded_var}. Recall
  \begin{align*}
    \bx_{\tau_{k+1}}^B = \Pi_{\cX}\left( \bx_{\tau_k}^B  - \alpha_k \nabla f(\bx_{\tau_k}^M, \bz_k)\right).
  \end{align*}
  
  Triangle inequality gives
  \begin{align} \label{eq:decomposed_x_A2M}
    \left\| \bx_{\tau_k}^A - \bx_{\tau_k}^M \right\| \le \left\| \bx_{\tau_k}^A - \bx_{\tau_k}^B \right\|  + \left\| \bx_{\tau_k}^B - \bx_{\tau_k}^M \right\|.
  \end{align}
 So the goal is to bound $\| \bx_{\tau_k}^A - \bx_{\tau_k}^B\| $ and $\| \bx_{\tau_k}^B - \bx_{\tau_k}^M\|$.

  Similar to \eqref{eq:exp_x_A2B} but without taking expectation, 
  we have 
  \begin{equation}
  \begin{aligned} \label{eq:deterministic_x_A2B}
   \left\| \bx_{\tau_k}^A - \bx_{\tau_k}^B \right\| &\le  \sum_{i=k_0+1}^{k-1} \Pi_{j = i+1}^{k-1}(1 + \alpha_{j} \ell) \alpha_i \ell \max_{i \in [k_0, k-1]} \left\|\bx_{\tau_i}^{B} - \bx_{\tau_i}^M \right\|  \\
   & \le  (e^{\ell(\tau_k-\tau_{k_0} )}-1) \max_{i \in [k_0, k-1]} \left\|\bx_{\tau_i}^{B} - \bx_{\tau_i}^M \right\|.
  \end{aligned}
\end{equation}

Thus, we want to bound $\|\bx_{\tau_i}^B - \bx_{\tau_i}^M \|$ for all $i \in [k_0, k-1]$.
  
  Iterating \eqref{eq:x_B2M} gives
  \begin{equation} 
    \label{eq:determinisitc_x_B2M}
    \begin{aligned}
      \|\bx_{\tau_{k}}^B - \bx_{\tau_{k}}^M\|^2 & 
      & \le \sum_{i=k_0}^{k-1} 2 \alpha_i (\bx_{\tau_{i}}^M - \bx_{\tau_{i}}^B)^\top \bz_i  + \sum_{i=k_0}^{k-1}\alpha_i^2 \|\bz_i\|^2 .
    \end{aligned}
    \end{equation}

    In the following, we show how to bound the two terms on the RHS respectively.

    Let $\bv_i=  \bx_{\tau_i}^M - \bx_{\tau_i}^B$, and we have $\|\bv_i\| \le D$ for all $i$ from the assumption on $\cX$. First, we want to show $\max_{s \in [k_0,k-1]} 2 \sum_{i=k_0}^{s} \alpha_i \bv_i^\top \bz_i$ is sub-Gaussian. 
From the uniform sub-Gaussian Assumption \ref{assumption:sub-Gaussian}, we can obtain that for all $\lambda \in \bbR$:
    \begin{align*}
       \bbE\left[e^{\lambda 2 \sum_{i=k_0}^{k-1} \alpha_i \bv_i^\top \bz_i}\right]
      & \le e^{\frac{1}{2}{\lambda^2 4  D^2 \hat{\sigma}^2 } \sum_{i=k_0}^{k-1} \alpha_i^2 }.
  \end{align*}

By definition, $\bv_i^\top \bz_i$ is $\cF_{i} \vee \cG $-measurable, where $\cG$ is defined in Lemma~\ref{lem:x_A2M_L_mixing}. Then, 
  \begin{align*}
    \bbE\left[e^{\lambda 2 \sum_{i=k_0}^{s} \alpha_i \bv_i^\top \bz_i} \Big| \cF_{s-1} \vee \cG \right]
   & \le e^{ \lambda 2 \sum_{i=k_0}^{s-1} \alpha_i \bv_i^\top \bz_i + \frac{1}{2}{\lambda^2 4  D^2 \hat{\sigma}^2 }  \alpha_{s}^2 }.
\end{align*}

Let $M_{s}(\lambda) = e^{  \sum_{i=k_0}^{s} \left( 2 \lambda \alpha_i \bv_i^\top \bz_i - \frac{1}{2}{\lambda^2 4  D^2 \hat{\sigma}^2 }  \alpha_{i}^2 \right)} $. We can show that $M_{s}(\lambda)$ is supermartingale:
\begin{equation}\label{eq:supermartingale}
\begin{aligned}
  \bbE\left[ M_{s}(\lambda) \vert \cF_{s-1} \vee \cG \right] &\le   e^{  \sum_{i=k_0}^{s-1} \left( 2 \lambda \alpha_i \bv_i^\top \bz_i - \frac{1}{2}{\lambda^2 4  D^2 \hat{\sigma}^2 }  \alpha_{i}^2 \right)} \bbE\left[ e^{2 \lambda \alpha_s \bv_s^\top \bz_s - \frac{1}{2} \lambda^2 4 D^2 \hat{\sigma}^2 \alpha_s^2} \Big| \cF_{s-1} \vee \cG \right]  \\
  &\le M_{s-1}(\lambda)
\end{aligned}
\end{equation}
almost surely for all $s \ge k_0+1$.

By iterating \eqref{eq:supermartingale}, we have for all $s \in [k_0, k-1]$,
\begin{align*}
  \bbE\left[ M_{s}(\lambda) \right] \le 1.
\end{align*}

Using Doob's maximal inequality (see \cite{lattimore2020bandit}, Theorem 3.9) and choosing an $\epsilon >0$, we have 
\begin{align} 
  &\bbP\left( \max_{s \in [k_0,k-1]} M_{s}(\lambda) \ge e^{\epsilon}\right) \le e^{- \epsilon} \bbE\left[M_{k_0} (\lambda)\right]  \le e^{- \epsilon} \nonumber \\
   \Leftrightarrow & \; \bbP\left( \max_{s \in [k_0,k-1]}   \sum_{i=k_0}^{s} \left( 2 \lambda \alpha_i \bv_i^\top \bz_i - \frac{1}{2}{\lambda^2 4  D^2 \hat{\sigma}^2 }  \alpha_{i}^2 \right)  \ge \epsilon\right) \le e^{- \epsilon} \nonumber\\
    \Rightarrow & \;
   \bbP\left( \max_{s \in [k_0,k-1]}   \sum_{i=k_0}^{s} 2 \lambda \alpha_i \bv_i^\top \bz_i   \ge \epsilon + \sum_{i=k_0}^{k-1} \frac{1}{2}{\lambda^2 4  D^2 \hat{\sigma}^2 }  \alpha_{i}^2 \right) \le e^{-\epsilon}  \nonumber\\
   \Leftrightarrow & \;   \bbP\left( \max_{s \in [k_0,k-1]}   \sum_{i=k_0}^{s} 2  \alpha_i \bv_i^\top \bz_i   \ge \frac{\epsilon}{\lambda} + \sum_{i=k_0}^{k-1} \frac{1}{2}{\lambda 4  D^2 \hat{\sigma}^2 }  \alpha_{i}^2 \right) \le e^{-\epsilon}.  \label{eq:lastline}
\end{align}

The RHS of the inequality inside the probability of \eqref{eq:lastline} is minimized at $\lambda^* = \sqrt{\frac{\epsilon}{ \frac{1}{2}{ 4  D^2 \hat{\sigma}^2 }  \sum_{i=k_0}^{k-1}\alpha_{i}^2}}$.

Then plugging $\lambda^*$ into \eqref{eq:lastline} gives 
\begin{align} \label{eq:pr_event_A}
  \bbP\left( \max_{s \in [k_0,k-1]}   \sum_{i=k_0}^{s} 2  \alpha_i \bv_i^\top \bz_i   \ge  2 \sqrt{2} D \hat{\sigma} \sqrt{\epsilon} \sqrt{\sum_{i=k_0}^{k-1} \alpha_i^2}\right) \le e^{-\epsilon}.
\end{align}

Next, we want to bound $\max_{s \in [k_0, k-1]} \sum_{i=k_0}^{s} \alpha_i^2 \|\bz_i\|^2$.

The following is the modification of the proof of Theorem 2.6, IV in \cite{wainwright2019high}.

Multiplying both sides of the definition of sub-Gaussian random vectors \eqref{eq:sub-Gaussian} by $e^{-\frac{1}{2t} \|v\|^2 \hat{\sigma}^2}$ with $t \in (0,1)$ gives
\begin{align} \label{eq:left_eq_right}
  \bbE\left[e^{v^\top \bz - \frac{1}{2t} \|v\|^2 \hat{\sigma}^2 }\right] \le e^{-\frac{1}{2}(\frac{1}{t} -1 ) \hat{\sigma}^2 \|v\|^2}.
\end{align}

Integrating both sides over $v$ gives
\begin{align} \label{eq:right}
  \int e^{-\frac{1}{2}(\frac{1}{t} -1 ) \hat{\sigma}^2 \|v\|^2} dv = \frac{\left(2 \pi\right)^{\frac{n}{2}}}{\left((\frac{1}{t} -1) \hat{\sigma}^2\right)^{\frac{n}{2}}}
\end{align}
and
\begin{equation}\label{eq:left}
\begin{aligned}[b]
  \int e^{v^\top \bz -\frac{1}{2t} \hat{\sigma}^2 \|v\|^2} dz 
  &= e^{\frac{1}{2}\frac{t}{\hat{\sigma}^2} \|\bz\|^2} \int e^{-\frac{1}{2} \frac{\hat{\sigma}^2}{t} \|v- \frac{t}{\hat{\sigma}^2} \bz\|^2}dv \\
  & =  e^{\frac{1}{2}\frac{t}{\hat{\sigma}^2} \|\bz\|^2} \frac{\left(2 \pi\right)^{\frac{n}{2}}}{\left(\frac{\hat{\sigma}^2}{t}\right)^{\frac{n}{2}}}.
\end{aligned}
\end{equation}

Plugging \eqref{eq:right} and \eqref{eq:left} into \eqref{eq:left_eq_right}, we have for all $t \in (0,1)$, 
\begin{align*}
  \bbE\left[ e^{\frac{1}{2}\frac{t}{\hat{\sigma}^2} \|\bz\|^2}\right] \le \frac{1}{(1-t)^{\frac{n}{2}}}.
\end{align*}

Let $\lambda = \frac{1}{2} \frac{t}{\hat{\sigma}^2}$.
Then for $0 < \lambda < \frac{1}{2 \hat{\sigma}^2}$,
\begin{align*}
  \bbE\left[ e^{\lambda \|\bz\|^2}\right] \le \frac{1}{(1- 2\hat{\sigma}^2 \lambda)^{\frac{n}{2}}}.
\end{align*}

Let $g(\lambda) = \log \frac{1}{(1- 2\hat{\sigma}^2 \lambda)^{\frac{n}{2}}} = - \frac{n}{2} \log(1-2 \lambda \hat{\sigma}^2)$. 
Then, applying the Taylor expansion gives 
\begin{align*}
  g(\lambda) = \frac{n}{2} \sum_{k=1}^\infty \frac{1}{k !} (2 \lambda \hat{\sigma}^2)^k &= n \lambda \hat{\sigma}^2 + \sum_{k=2}^\infty \frac{1}{k !} (2 \lambda \hat{\sigma}^2)^k \\
  & \le  n \lambda \hat{\sigma}^2 + \frac{1}{2} \frac{(2 \lambda \hat{\sigma}^2)^2}{1 - (2 \lambda \hat{\sigma}^2)}.
\end{align*}

If $2 \lambda \hat{\sigma}^2 \le \frac{1}{2}$, then $\lambda \le \frac{1}{4 \hat{\sigma}^2}$.
Therefore, $g(\lambda) \le  n \lambda \hat{\sigma}^2 + 4 \lambda^2 \hat{\sigma}^4$ and 
\begin{align*}
  \bbE\left[ e^{\lambda \|\bz\|^2}\right] \le e^{ n \lambda \hat{\sigma}^2 + 4 \lambda^2 \hat{\sigma}^4}.
\end{align*}

If $0 < \lambda \le \frac{1}{4 \alpha_i^2 \hat{\sigma}^2}$ for all $i \in [k_0, k-1]$, then we can show that 
\begin{align*}
  M_{s}(\lambda) = e^{\sum_{i = k_0}^s \left(\lambda \alpha_i^2 \|\bz_i\|^2 - n \lambda \alpha_i^2 \hat{\sigma}^2 - 4 \lambda^2 \alpha_i^4 \hat{\sigma}^4\right)}
\end{align*}
is also supermartingale with $\bbE\left[ M_{s}(\lambda)\right] \le 1$ for all $s \in [k_0, k-1]$.

Similar to the process of getting \eqref{eq:lastline} and choosing the same $\epsilon$, we have 
\begin{align}
  &\bbP\left(\max_{s \in [k_0, k-1]} M_{s}(\lambda) \ge e^{\epsilon} \right) \le e^{-\epsilon} \bbE\left[ M_{k_0}(\lambda)\right] \le e^{- \epsilon} \nonumber \\
  \Rightarrow \: & \bbP \left( \max_{s \in [k_0, k-1]}  \sum_{i = k_0}^{s} \alpha_i^2 \|\bz_i\|^2 \ge \frac{\epsilon}{\lambda} + \lambda 4 \sum_{i=k_0}^{k-1} \alpha_i^4 \hat{\sigma}^4 + \sum_{i=k_0}^{k-1} \alpha_i^2 n \hat{\sigma}^2 \right) \le e^{- \epsilon} \label{eq:lastline_2}
\end{align}

We can choose $\lambda = \frac{1}{4 \hat{\sigma}^2 \max_{i \in [k_0, k-1] }\alpha_i^2}$ and plugging it into the RHS of the inequality inside the probability in \eqref{eq:lastline_2}. Then, the following holds:
\begin{align}
  \nonumber
  &\bbP \left( \max_{s \in [k_0, k-1]}  \sum_{i = k_0}^{s} \alpha_i^2 \|\bz_i\|^2 \ge  4 \hat{\sigma}^2 \epsilon  \max_{i \in [k_0, k-1]} \alpha_i^2 + \hat{\sigma}^2 \frac{1}{\max_{i \in [k_0, k-1]} \alpha_i^2} \sum_{i=k_0}^{k-1} \alpha_i^4  + \sum_{i=k_0}^{k-1} \alpha_i^2 n \hat{\sigma}^2 \right)  \le e^{- \epsilon} \\
  \Rightarrow \:&
  \bbP \left( \max_{s \in [k_0, k-1]}  \sum_{i = k_0}^{s} \alpha_i^2 \|\bz_i\|^2 \ge  4 \hat{\sigma}^2 \epsilon \max_{i \in [k_0, k-1]} \alpha_i^2 + \left(\hat{\sigma}^2 + n \hat{\sigma}^2\right)\sum_{i=k_0}^{k-1} \alpha_i^2  \right)  \le e^{- \epsilon}  \nonumber \\
  \Rightarrow \: &
  \bbP \left( \max_{s \in [k_0, k-1]}  \sum_{i = k_0}^{s} \alpha_i^2 \|\bz_i\|^2 \ge \left( 4 \hat{\sigma}^2 \epsilon + \hat{\sigma}^2 + n \hat{\sigma}^2\right) \sum_{i=k_0}^{k-1} \alpha_i^2\right)  \le e^{- \epsilon} . \label{eq:pr_event_B}
\end{align}
where the first arrow holds because $\sum_{i=k_0}^{k-1} \alpha_i^4 \le  \max_{j \in [k_0, k-1]} \alpha_j^2 \sum_{i=k_0}^{k-1} \alpha_i^2$.

The intersection of the respective complements of the events in \eqref{eq:pr_event_A} and \eqref{eq:pr_event_B} is the event that $\max_{i \in [k_0, k-1]} \|\bx_{\tau_i}^B - \bx_{\tau_i}^M\|$ is upper bounded by 
$$
\left( 2 \sqrt{2} \hat{\sigma} D \sqrt{\epsilon}\sqrt{ \sum_{j=k_0}^{k-1} \alpha_j^2}  + \left( 4 \hat{\sigma}^2  \epsilon + \hat{\sigma}^2  + n \hat{\sigma}^2\right)  \sum_{j=k_0}^{k-1} \alpha_j^2 \right)^{1/2}.
$$
Such an event occurs with probability $(1-e^{-\epsilon})^2$.

Further combining \eqref{eq:decomposed_x_A2M} and \eqref{eq:deterministic_x_A2B} completes the proof.

\hfill \QED

  In the following proof, we follow the notation in \citep{rockafellar2015convex}. Let $\gamma(x \vert \cX)$ denote the gauge function:
\begin{align*}
  \gamma(x \vert \cX) = \inf\{t >0 \vert x \in t \cX\}
\end{align*}
and let $\delta(x \vert \cX)$ be the support function:
\begin{align*}
  \delta(x \vert \cX) = \sup\{y^\top x \vert y \in \cX\}.
\end{align*}

\paragraph*{Proof of Lemma~\ref{lem:x_C2D}}

Applying  Lemma 2.2 (i) in \citep{tanaka1979stochastic} gives

\begin{align} \label{eq:x_C2D}
    \left\|\bx_{\tau_k}^C - \bx_{\tau_k}^D \right\|^2 &\le \left\|\by_{\tau_k}^C - \by_{\tau_k}^D \right\|^2 + 2 \int_{\tau_{k_0}}^{\tau_k} (\by_{\tau_k}^C - \by_{\tau_k}^D - \by_s^C + \by_s^D)^\top(\bv_s^D d \bmu^D(s) - 
    \bv_s^C d \bmu^C(s)) \nonumber \\
    & \le 2 \int_{\tau_{k_0}}^{\tau_k} (\by_s^C - \by_s^D)^\top \bv_s^C d \bmu(s)  \nonumber\\
    & \le 2 \int_{\tau_{k_0}}^{\tau_k} \gamma(\by_s^C - \by_s^D \vert \cX) \delta(\bv_s^C \vert \cX) d \bmu^C(s) \nonumber\\
    & \le 2 \sup_{s \in [\tau_{k_0}, \tau_k] }\gamma(\by_s^C - \by_s^D \vert \cX) \int_{\tau_{k_0}}^{\tau_k} \delta(\bv_s^C \vert \cX) d \bmu^C(s).
\end{align}
The second inequality is because $\by_s^D = \by_{\tau_k}^C$ for all $s \in [\tau_k, \tau_{k+1})$, $\bmu^D$ is supported on the discrete set $\{\tau_0,\tau_1,\tau_2,\cdots\}$ and the integrand is zero on this set. The third inequality uses the inequality $x^\top y \le \gamma(x\vert \cX) \delta(y \vert \cX)$ and the last inequality follows H\"{o}lder's inequality.

Since $\cX$ contains a ball of radius $r$ around the origin, we have $\gamma(x \vert \cX) \le r^{-1} \|x\|$. Then, the following holds
\begin{equation}\label{eq:max_gauge}
\begin{aligned}[b] 
  \sup_{s \in [\tau_{k_0}, \tau_k] } \gamma(\by_s^C - \by_s^D \vert \cX) &\le r^{-1} \sup_{s \in [\tau_{k_0}, \tau_k] } \|\by_s^C - \by_s^D\| \\
    &\le r^{-1} \max_{j \in [{k_0},k]} \int_{\tau_j}^{\tau_{j+1}} \left\|\nabla \bar{f}(\bx_s^C)\right\| ds \\
    &\le r^{-1}  u \max_{j \in [{k_0},k]} \alpha_j.
\end{aligned}
\end{equation}

To bound the integral in \eqref{eq:x_C2D}, we take the following derivative
\begin{align} \label{eq:support_fun}
    d \|\bx_t^C\|^2 = 2 (\bx_t^C)^\top \left( - \nabla \bar{f}(\bx_t^C)dt - \bv_t^C d \bmu^C(t)\right) \nonumber\\
    \Leftrightarrow 2 (\bx_t^C)^\top \bv_t^C d \bmu^C(t) = -2 (\bx_t^C)^\top \nabla \bar{f}(\bx_t^C)dt - d \|\bx_t^C\|^2 
\end{align}

  By construction, $(\bx_t^C)^\top \bv_t^C = \sup\{x^\top \bv_t^C \vert x \in \cX\} = \delta(\bv_t^C \vert \cX)$. Therefore, taking the integral of  \eqref{eq:support_fun} gives
  \begin{equation} \label{eq:support_integral}
\begin{aligned}[b]
    & 2 \int_{\tau_{k_0}}^{\tau_k} \delta(\bv_s^C \vert \cX) d \mu(s) = -2 \int_{\tau_{k_0}}^{\tau_k}(\bx_s^C)^\top \nabla \bar{f}(\bx_s^C) ds+ \|\bx_{\tau_{k_0}}^C\|^2-  \|\bx_{\tau_k}^C\|^2 \\
\Leftrightarrow &
    \int_{\tau_{k_0}}^{\tau_k} \delta(\bv_s^C \vert \cX) d \mu(s) = - \int_{\tau_{k_0}}^{\tau_k}(\bx_s^C)^\top \nabla \bar{f}(\bx_s^C) ds + \frac{1}{2}\|\bx_{\tau_{k_0}}^C\|^2-  \frac{1}{2}\|\bx_{\tau_k}^C\|^2  \\
    & \hspace{90pt}\le (\tau_k - \tau_{k_0} )D u  + D^2.
\end{aligned}
\end{equation}

Plugging \eqref{eq:max_gauge} and \eqref{eq:support_integral} into \eqref{eq:x_C2D}, we have 
\begin{align*}
    \left\|\bx_{\tau_k}^C - \bx_{\tau_k}^D \right\|^2 \le 2 r^{-1}  u \left((\tau_k-\tau_{k_0}) D u  + D^2\right) \max_{j \in [k_0,k]} \alpha_j
\end{align*}
which gives 
\begin{align*}
  \left\|\bx_{\tau_k}^C - \bx_{\tau_k}^D \right\| \le \sqrt{2 r^{-1}  u \left( (\tau_k-\tau_{k_0}) D u  + D^2\right) \max_{j \in [k_0,k]} \alpha_j}.
\end{align*}
\hfill \QED

\paragraph*{Proof of Lemma~\ref{lem:x_C2C}}
    \begin{align*}
        \left\|\frac{d\bx_t^C}{dt}\right\| &= \left\|\Pi_{T_{\cX}(\bx_t^C)}\left(- \nabla \bar{f}(\bx_t^C) \right)\right\| \\
        & = \left\|\Pi_{T_{\cX}(\bx_t^C)}\left(- \nabla \bar{f}(\bx_t^C)\right) - \Pi_{{T_{\cX}(\bx_t^C)}}\left(0\right) \right\| \\
        & \le \left\|\nabla \bar{f}(\bx_t^C)\right\|
    \end{align*}
    where the first equality uses $0 \in T_{\cX}(x)$ and the inequality uses the non-expansiveness of the convex projection.
    
    Therefore, 
    \begin{align*}
        \left\|\bx_t^C - \bx_{\tau_k}^C \right\| &= \left\|\int_{\tau_k}^t \Pi_{T_{\cX}(\bx_s^C)}\left(- \nabla \bar{f}(\bx_s^C)\right) ds\right\| \\
        & \le \alpha_k u.
    \end{align*}

\hfill \QED

\paragraph*{Proof of Lemma~\ref{lem:x_C2D_continuous}}

  For $t \in [\tau_k, \tau_{k+1})$, the triangle inequality gives
  \begin{align*}
      \|\bx_{t}^C - \bx_t^D\| & \le \|\bx_{t}^C - \bx_{\tau_k}^C +  \bx_{\tau_k}^C - \bx_t^D \| \\
      & \le \|\bx_{t}^C - \bx_{\tau_k}^C \| + \|\bx_{\tau_k}^C - \bx_{\tau_k}^D \| 
  \end{align*}
  
  Plugging Lemma~\ref{lem:x_C2C} and Lemma~\ref{lem:x_C2D} gives the desired bound.
\hfill \QED
  
\paragraph*{Proof of Lemma~\ref{lem:x_M2D}}

  Define $\brho_t = \bx_t^M + \by_t^M - \by_{\tau_k}^M - (\bx_t^D + \by_t^C -\by_t^D)$ for all $t \in [\tau_k, \tau_{k+1})$. This gives $\brho_{\tau_k} = \bx_{\tau_k}^M - \bx_{\tau_k}^D$.
  
  Then calculate 
  \begin{equation} \label{eq:d_rho}
  \begin{aligned}
      {d \|\brho_t\|} &= \left(\frac{\brho_t}{\|\brho_t\|} \right)^\top d \brho_t \\
      &= \left(\frac{\brho_t}{\|\brho_t\|} \right)^\top \left( \nabla \bar{f}(\bx_t^C) - \nabla \bar{f} (\bx_t^M)\right) dt \\
      & \le \left\| \nabla \bar{f}(\bx_t^C) - \nabla \bar{f}(\bx_t^M) \right\| dt \\
      &\le \ell \left\|\bx_t^M - \bx_t^C \right\| dt \\
      & \le \ell \left(\left\|\bx_t^M - \bx_t^D \right\| +\left\|\bx_t^D - \bx_t^C \right\| \right) dt
  \end{aligned}
\end{equation}
  where the second inequality is because $\nabla \bar{f}(x)$ is $\ell$-Lipschitz. 
  
  Taking the integral gives
  \begin{align*}
    \MoveEqLeft
      \|\brho_t\|  = \|\brho_{\tau_k}\| + \int_{\tau_k}^t d \|\brho_s\| \\
      & = \|\brho_{\tau_k}\|  + \lim_{\epsilon \downarrow 0 } \int_{\tau_k}^t  \indic{(\|\brho_s\| \ge \epsilon)} d \|\brho_s\| \\
      & \le \|\brho_{\tau_k}\|  + \lim_{\epsilon \downarrow 0 } \int_{\tau_k}^t  \indic{(\|\brho_s\| \ge \epsilon)} \ell  \left(\left\|\bx_s^M - \bx_s^D \right\| + \left\|\bx_s^D - \bx_s^C \right\| \right) ds \\
      & =  \|\brho_{\tau_k}\|  + \int_{\tau_k}^t  \ell  \left\|\bx_s^M - \bx_s^D \right\|ds + \int_{\tau_k}^t \ell  \left\|\bx_s^D - \bx_s^C \right\|  ds
  \end{align*}
  where the second equality is from Lemma 20 in \citep{lamperski2021projected} and the inequality uses \eqref{eq:d_rho}.
  
  Setting $t = \tau_{k+1}$ gives
  \begin{align}
      \|\brho_{\tau_{k+1}}\| \le (1+ \ell \alpha_k) \|\brho_{\tau_k}\| + \ell \int_{\tau_k}^{\tau_{k+1}} \left\|\bx_s^C - \bx_s^D \right\| ds.
  \end{align}
  
 Using the assumption that $\brho_{k_0} = \bx_{k_0}^M - \bx_{k_0}^D = 0$ and iterating gives
  \begin{align*}
      \|\brho_{\tau_k}\| &\le \sum_{i=k_0}^{k-1} \Pi_{j=i+1}^{k-1} (1 + \ell \alpha_j) \ell \int_{\tau_{i}}^{\tau_{i+1}} \left\|\bx_s^C - \bx_s^D \right\| ds \\
      & \le \sum_{i=k_0}^{k-1} \Pi_{j=i+1}^{k-1} (1 + \ell \alpha_j) \ell \alpha_{i}  \left(\max_{s \in [i, i+1]} \alpha_{s} u  +  \sqrt{2 r^{-1}  u \left((\tau_{i+1} -\tau_{k_0}) D u  + D^2 \right) \max_{j \in [k_0,i+1]} \alpha_j  }\right)\\
      & \le   \sum_{i=k_0}^{k-1} e^{\ell (\tau_{k} -\tau_{i+1})}\ell \alpha_{i} \left(\max_{s \in [i, i+1]} \alpha_{s} u  +   \sqrt{2 r^{-1}  u \left((\tau_{i+1} -\tau_{k_0}) D u  + D^2 \right) \max_{j \in [k_0,i+1]} \alpha_j  }\right) \\
      & =   \ell e^{\ell \tau_{k}} \sum_{i=k_0}^{k-1}  e^{-\ell \tau_{i+1}} \alpha_{i}  \left(\max_{s \in [i, i+1]} \alpha_{s} u  +  \sqrt{2r^{-1}  u \left((\tau_{i+1} -\tau_{k_0}) D u  + D^2 \right) \max_{j \in [k_0,i+1]} \alpha_j  }\right) \\
      & \le \ell e^{\ell \tau_{k}} \sum_{i=k_0}^{k-1} \int_{\tau_{i}}^{\tau_{i+1}} e^{-\ell w} dw \left(\max_{s \in [i, i+1]} \alpha_{s} u  +  \sqrt{2 r^{-1}  u \left((\tau_{i+1} -\tau_{k_0}) D u  + D^2 \right) \max_{j \in [k_0,i+1]} \alpha_j  }\right)\\
      & \le \ell e^{\ell \tau_{k}} \int_{\tau_{k_0}}^{\tau_k} e^{-\ell w} dw \left(\max_{s \in [k_0, k]} \alpha_{s} u  +  \sqrt{2 r^{-1}  u \left((\tau_{k}-\tau_{k_0}) D u  + D^2 \right)  \max_{j \in [k_0,k]} \alpha_j  }\right) \\
      & \le \ell e^{\ell \tau_{k}} \frac{1}{\ell} (e^{-\ell \tau_{k_0}}- e^{-\ell \tau_k}) \left(\max_{s \in [k_0, k]} \alpha_{s} u  +\sqrt{2 r^{-1}  u \left((\tau_{k}-\tau_{k_0}) D u  + D^2 \right)  \max_{j \in [k_0,k]} \alpha_j  }\right) \\
      & \le (e^{\ell (\tau_{k}-\tau_{k_0})} -1) \left(\max_{s \in [k_0, k]} \alpha_{s} u  +  \sqrt{2 r^{-1}  u \left((\tau_{k}-\tau_{k_0}) D u  + D^2 \right)  \max_{j \in [k_0,k]} \alpha_j  }\right) \\
      & \le (e^{\ell (\tau_{k}-\tau_{k_0})} -1) \max_{s \in [k_0, k]} \sqrt{\alpha_{s}} \left( u+ \sqrt{2 r^{-1}  u \left((\tau_{k}-\tau_{k_0}) D u  + D^2 \right)  }\right)
  \end{align*}
  where the second inequality uses Lemma~\ref{lem:x_C2D_continuous} and the last inequality uses that $\alpha_s \le \frac{1}{2}$ for all $s \in \bbN$.
%
  %
  \hfill \QED

  \section{Supporting Results on Variational Geometry} \label{app:variational_geometry}
  The following lemmas are standard in the field of optimization and variational analysis. We present the proofs to support the results in the main chapter.
  
  \begin{lemma} \label{lem:projection_characteristic}
    {\it
    For any $x \in \bbR^n$ and convex set $\cX$, $y^* = \Pi_{\cX}(x)$ iff $x - y^* \in N_{\cX}(y^*)$ and $y^* \in \cX$.
    }
  \end{lemma}
  \paragraph*{Proof}
    First, the definition of the convex projection is equivalent to
    \begin{align*}
      \Pi_{\cX}(x) = \argmin_{y \in \cX} \frac{1}{2} \|y-x\|^2.
    \end{align*}

    Set $f(y) = \frac{1}{2} \|y-x\|^2$ which is strongly convex thus has a unique minimizer.
  
    ($\Rightarrow$)
  
     Let $y^*$ be the minimizer of $f$, i.e. $y^* = \Pi_{\cX}(x)$. From the necessary optimality condition, we have $ - \nabla f(y^*) \in N_{\cX}(y^*)$, i.e. $x - y^* \in N_{\cX}(y^*)$. 
  
    ($\Leftarrow$)

    Let $y^* \in \cX$ and $x - y^* \in N_{\cX}(y^*)$.
  
    From the definition of normal cone, $x - y^* \in N_{\cX}(y^*)$ $\Leftrightarrow$ $\left< x - y^*,  y - y^* \right> \le 0, \; \forall y \in \cX$. Besides,
    \begin{align*}
      \|x - y\|^2 - \|x -y^*\|^2 &= \|x - y^* + y^* -y\|^2 -\|x-y^*\|^2 \\
      & = \|x - y^*\|^2 + \|y^* -y\|^2 +2 (x - y^*)^\top (y^* -y) -\|x-y^*\|^2  \\
      & \ge 0
    \end{align*}
    which implies that  $y^*$ is the minimizer of $f$, i.e. $y^* = \Pi_{\cX}(x)$.
 \hfill \QED
  
  \begin{lemma} \label{lem:proj_tangent_cone_2}
    {\it
    For all $x  \in \cX$, $g \in \bbR^n$, we have 
    \begin{align*}
      g^\top \Pi_{T_{\cX}(x)}(g) = \|\Pi_{T_{\cX}(x)}(g)\|^2
    \end{align*}
    }
  \end{lemma}
  \paragraph*{Proof}
    It suffices to show that $\left(g - \Pi_{T_{\cX}(x)}(g)\right)^\top \Pi_{T_{\cX}(x)}(g) =0 $.
    

    Firstly, from Lemma~\ref{lem:projection_characteristic}, we have $g - \Pi_{T_{\cX}(x)}(g) \in N_{T_{\cX}(x)}(\Pi_{T_{\cX}(x)}(g))$, i.e. 
    \begin{align} \label{eq:orthogonality}
      \left(g - \Pi_{T_{\cX}(x)}(g)\right)^\top \Pi_{T_{\cX}(x)}(g) \ge \left(g - \Pi_{T_{\cX}(x)}(g)\right)^\top  y,  \;\forall y \in T_{\cX}(x).
    \end{align}
  
    For notation simplicity, set $\phi = g - \Pi_{T_{\cX}(x)}(g)$ for the analysis below. 
  
    Note that $0 \in T_{\cX}(x)$, then we have  $\phi^\top \Pi_{T_{\cX}(x)}(g) \ge 0$. Furthermore, from the definition of tangent cone, if $y \in T_{\cX}(x)$, then $t y \in  T_{\cX}(x) $ for all $t \ge 0$. 
    For the sake of contradiction, suppose $\phi^\top y > 0 $. Then, there exists $t >0$, such that $\phi^\top t y \ge \phi^\top \Pi_{T_{\cX}(x)}(g) $, which contradicts \eqref{eq:orthogonality}. Therefore, we conclude that $\phi^\top y \le 0 $, which further implies that $\phi^\top \Pi_{T_{\cX}(x)}(g) \le 0$ since $\Pi_{T_{\cX}(x)}(g) \in T_{\cX}(x)$. Therefore, we have $\phi^\top \Pi_{T_{\cX}(x)}(g) =0$ as desired.
  \hfill \QED
  
  The following lemma is a special case of the Moreau decomposition, and enables us to use the Skorokhod problem framework. See \cite{hiriart2004fundamentals}. 
  \begin{lemma} \label{lem:proj_tangent_normal}
    {\it
  For all $x \in \cX$, $g \in \bbR^n$,  the following holds
  \begin{align} \label{eq:equi_tangent_normal}
    \Pi_{T_{\cX}(x)}(g) = g - \Pi_{N_{\cX}(x)}(g).
  \end{align}
    }
  \end{lemma}

  \section{Background on the Skorokhod Problem} \label{SGD-app:skorokhod}

This appendix presents background on the Skorokhod problem needed for Chapter~\ref{chap:projected_SGD} and Chapter~\ref{chap:constrained_Langevin}.


The Skorokhod problem is a classical framework for constraining stochastic processes to remain in a set. It is a useful tool to analyze projection-based algorithms in continuous time. 

Let $\cX$ be a convex subset of $\bbR^n$ with non-empty interior. Let $y: [0, \infty) \rightarrow \bbR^n$ be a trajectory which is right-continuous with left limits and has $y_0 \in \cK$. For each $x \in \bbR^n$, let $N_{\cX}$ be the normal cone at $x$. Then the functions $x_t$ and $\phi_t$ solve the \textit{Skorokhod problem} for $y_t$ if the following conditions hold:
\begin{itemize}
 \item $x_t = y_t + \phi_t \in \cX$ for all $t \in [0,T)$.
 \item The function $\phi$ has the form $\phi_t = - \int_0^t v_s d \mu(s)$, where $\|v_s\| \in\{0,1\}$ and $v_s \in N_{\cX}(x_s)$ for all $s \in [0,T)$, while the measure, $\mu$, satisfies $\mu([0, T)) < \infty$ for any $T >0$.
\end{itemize}

 It is shown in \citep{tanaka1979stochastic} that a solution exists and is unique when $y$ is right-continuous with left limits  and $\cX$ is compact. The existence and uniqueness of the solution implies that we can view the Skorokhod solution as a mapping: $x = \cS(y)$. As we are often interested in $x_t$, thus we will call $x_t$ as the solution of the Skorokhod problem corresponding to $y_t$.

 In the following, we present the connection between Skorokhod problems and projected algorithms assuming $y_t$ is piecewise constant. Specifically, assuming that $0 = \tau_0 < \tau_1 <\cdots <\tau_{N-1} \le T$ are the jump points of $y_t$, and let $S_k = [\tau_k, \tau_{k+1})$ for $k < N -1$ and $S_{N-1} = [\tau_{N-1}, T]$. Then $y_t$ can be represented as 
 \begin{align*}
  y_t = \sum_{k=0}^{N-1} y_{\tau_k} \indic_{S_k}(t).
 \end{align*}

 Then, the solution of the Skorokhod problem has the form 
 \begin{align*}
    x_{\tau_{k+1}} = \Pi_{\cX}(x_{\tau_k} + y_{\tau_{k+1} }- y_{\tau_k}).
 \end{align*}
\chapter{Constrained Langevin Algorithms with $L$-mixing External Random Variables}

\section{Background and Results on Skorokhod Problems}
\label{app:skorokhod}

In this section, we will show that when the domain is a polyhedron, rather tight bounds on solutions to Skorokhod problems can be obtained.

Recall that the general background on Skorokhod problems was introduced in Appendix~\ref{SGD-app:skorokhod}. Below, we will utilize results from \cite{anulova1991diffusional} to prove existence in the case that $\cK$ is a polyhedron.



\subsection{Existence of Solutions over Polyhedra}

The following is a consequence of Theorem 4 from \cite{anulova1991diffusional}.

\begin{lemma}
  \label{lem:skorokhodExistence}
  {\it
  Let $\cK$ be a polyhedron with non-empty interior.
  If $y_t$ is a trajectory in $\bbR^n$ which is right-continuous with left-limits, then $x=\cS(y)$ exists, is unique, and is right-continuous with left-limits.
  }
\end{lemma}

\paragraph{Proof}
  To verify the conditions of Theorem 4 from \cite{anulova1991diffusional}, we just need to show that $\cK$ satisfies condition $\beta$ of that paper, which states that there exist constants $\epsilon >0 $ and $\bar \delta >0$ such that for all $x\in\partial \cK$, there exist $x_0\in \cK$ such that  $\|x-x_0\|\le \bar \delta$ and $\{y|\|y-x_0\| <\epsilon\} \subset \cK$.  We will show how to construct $\epsilon$, $\bar \delta$, and we will see that a suitable vector, $x_0$, exists for any $x\in\cK$. 

  Note that since $\cK$ is a polyhedron, there are vectors $u_1,\ldots,u_p$ such that $x\in\cK$ if and only if it  can be expressed as
  $$
  x = \sum_{i=1}^k \lambda_i u_i + \sum_{i=k+1}^p \lambda_i u_i
  $$
  with $\lambda_i\ge 0$ for $i=1,\ldots,p$ and $\sum_{i=1}^k\lambda_i = 1$. See~\cite{rockafellar2015convex}. (If $p=k$, then $\cK$ is a compact polytope, while if $k=0$, then $\cK$ is a convex cone.)

  Let $x^\star$ be an arbitrary point in the interior of $\cK$ and let $\epsilon >0$ be such that $\{y|\|y-x^\star\| <\epsilon\} \subset\cK$. 

  Pick $\bar \delta$ such that $\|u_i-x^\star\| \le \bar\delta$ for $i=1,\ldots,k$.
  
  For any $x=\sum_{i=1}^p \lambda_i u_i \in \cK$, let $x_0 = x^\star + \sum_{i=k+1}^p \lambda_i u_i$. It follows that
  \begin{align*}
    \|x-x_0\| &= \left\| \sum_{i=1}^k \lambda_i u_i - x^\star \right\| \\
              &= \left\| \sum_{i=1}^k \lambda_i (u_i - x^\star) \right\| \\
              &\le \sum_{i=1}^k \lambda_i \|u_i-x^\star\| \\
              &\le \bar \delta.
  \end{align*}

  Also, if $y\in \{y|\|y-x_0\| < \epsilon\}$, then there is a vector, $v$, with $\|v\|< \epsilon$, such that
  \begin{align*}
    y = x_0 + v = (x^\star + v) + \sum_{i=k+1}^p \lambda_i u_i.
  \end{align*}

  Now note that $x^\star + v\in \cK$, so there must be numbers $\lambda'_i\ge 0$ such that $\sum_{i=1}^k\lambda_i'=1$ and $x^\star + v = \sum_{i=1}^p \lambda_i' u_i$.
  It follows that
  $$
  y = \sum_{i=1}^p \lambda_i' u_i + \sum_{i=k+1}^p \lambda_i u_i = \sum_{i=1}^k \lambda_i' u_i + \sum_{i=k+1}^p (\lambda_i+\lambda_i')u_i \in \cK.
  $$
\hfill$\blacksquare$

%
%

\subsection{Proof of Theorem~\ref{thm:skorokhodConst}}
\label{app:diamProof}
In this subsection, we provide a short proof of Theorem \ref{thm:skorokhodConst}. A supporting Lemma is firstly presented to complete the proof.

The technical work in this subsection relies on some notation about the vectors defining $\cK$ from (\ref{eq:halfspaceRep}). 
  Let $A = \begin{bmatrix} a_1 & \cdots a_m\end{bmatrix}^\top$ be the matrix whose rows are the $a_i^\top$ vectors. For $\cI\subset \{1,\ldots,m\}$ let $A_{\cI}$ be the matrix whose rows are $a_i^\top$ for $i\in\cI$. Let $\begin{bmatrix} W_{\cI} &  V_{\cI}\end{bmatrix}$ be an orthogonal matrix such that $\cN(A_{\cI})=\cR(W_{\cI})$. Here $\cN(A_{\cI})$ denotes the null space of $A_{\cI}$ and $\cR(W_{\cI})$ denotes the range space of $W_{\cI}$. Let $P_{\cI}=W_{\cI}W_{\cI}^\top$, which is the orthogonal projection onto $\cN(A_{\cI})$. We  will use the convention that $A_{\emptyset}$ is a $1\times n$ matrix of zeros, so that $\cN(A_{\emptyset})=\bbR^n$, and thus $P_{\emptyset}=I$.

The following lemma is a quantitative and explicit version of Theorem 2.1 of \cite{dupuis1991lipschitz}:
\const{diamBound}
\newcommand{\diamBoundVal}{6 \left(\frac{1}{\alpha}\right)^{\rank(A)/2}}
\begin{lemma}
  \label{lem:boundingExistence}
  {\it
  If  $\cK$ is a polyhedron defined by (\ref{eq:halfspaceRep}), then there is a compact, convex set $\cB$ with $0\in\mathrm{int}(\cB)$ such that if $z\in\partial \cB$, $v\in N_{\cB}(z)$, and $a_j$ is a unit vector from (\ref{eq:halfspaceRep}) with $a_j^\top v\ne 0$, then
  \begin{enumerate}
  \item \label{item:largeProduct}
    $|a_j^\top z| \ge 1$
  \item \label{item:sameSign}
    $\mathrm{sign}(a_j^\top z) = \mathrm{sign}(a_j^\top v)$.
  \end{enumerate}
  Furthermore, the diameter of $\cB$ is at most $c_{\ref{diamBound}}$, defined by
  $$
  c_{\ref{diamBound}} = 6 \left(\frac{1}{\alpha}\right)^{\rank(A)/2}
  $$
  where 
\begin{align*}
\alpha=\frac{1}{2}\min\left\{\|P_{\cI} a_j\|^2 \middle| P_{\cI}a_j\ne 0, 
\: \cI\subset \{1,\ldots,m\},\: j\in\{1,\ldots,m\}  \right\}, 
\end{align*}  
 and $\alpha \in (0,1/2] $.
  }
\end{lemma}

A non-constructive proof of the existence of $\cB$ was given in \cite{dupuis1991lipschitz}. While that paper shows that $\cB$ is compact, it does not quantitatively bound its diameter. The diameter of $\cB$ is precisely the quantity that is used to bound the difference between Skorokhod solutions. 

 \paragraph*{Proof of Theorem \ref{thm:skorokhodConst}.}
 Theorem 2.2 of \cite{dupuis1991lipschitz} shows that if a compact convex set with $0\in\mathrm{int}(B)$ satisfying conditions \ref{item:largeProduct} and \ref{item:sameSign} exists, then
 $$
\sup_{0\le s \le t} \|x_s-x_s'\| \le (\mathrm{diameter}(\cB)+1) \sup_{0\le s\le t} \|y_s-y'_s\|.
 $$

 The result now follows since $c_{\ref{diamBound}}$ is an upper bound on the diameter of the set $\cB$ constructed in Lemma~\ref{lem:boundingExistence}.
\hfill$\blacksquare$

  \paragraph*{Proof of Lemma \ref{lem:boundingExistence}.}
  We will focus on constructing a compact, convex $\cB$ with $0\in\mathrm{int}(\cB)$ which satisfies condition \ref{item:largeProduct}. Lemma 2.1 of \cite{dupuis1991lipschitz} shows that condition \ref{item:sameSign} must also hold. (Note that  the sign is opposite of what appears in \cite{dupuis1991lipschitz}, because that paper examines inward normal vectors, while we are examining outward normal vectors.)

  We will find numbers $\epsilon \in (0,1)$ and $r_{\cI}\in (0,1)$ for $\cI\subset \{1,\ldots,m\}$ such that
  $$
  \cB = \{x |  \|P_{\cI} x\| \le \epsilon^{-1} r_{\cI} \textrm{ for } \cI \in \{1,\ldots,m\} \}
  $$
  has the desired properties. By construction, $\cB$ is compact and convex, $0\in\mathrm{int}(\cB)$, and the diameter is at most $2\epsilon^{-1} r_{\emptyset} < 2\epsilon^{-1}$, since every $x\in\cB$ satisfies $\|P_{\emptyset}x\|=\|x\|\le \epsilon^{-1}r_{\emptyset}$. Furthermore, $\cB = \epsilon^{-1} \hat\cB$, where
  $$
  \hat \cB = \{x | \|P_{\cI} x\| \le r_{\cI} \textrm{ for } \cI \subset \{1,\ldots,m\}\}.
  $$

A similar construction for $\cB$ was utilized in \cite{dupuis1991lipschitz}. The main distinction is that this proof will give an explicit procedure for determining the values of $\epsilon$ and $r_{\cI}$.

  Note that $z\in \hat \cB$ if and  only if $\epsilon^{-1}z \in \cB$, $z\in\partial \hat\cB$ if and only if $\epsilon^{-1}z\in \partial \cB$, and 
  $N_{\hat\cB}(z)=N_{\cB}(\epsilon^{-1} z)$. Thus, Condition \ref{item:largeProduct} holds for $\cB$ if and only if
  \begin{equation}
    \label{eq:revisedImplication}
    z\in\partial\hat\cB,\: v\in N_{\hat\cB}(z),\: \textrm{ and } a_j^\top v\ne 0 \implies |a_j^\top z|\ge \epsilon>0.
  \end{equation}

  Note that if $x\in\partial\hat \cB$, then
  \begin{align}
    \nonumber
  N_{\hat\cB}(x) &= \mathrm{cone}\{P_{\cI}x | \|P_{\cI}x\|=r_{\cI}\} \\
  \label{eq:normalConeRep}
  &= \left\{\sum_{\{\cI | \|P_{\cI}x\|=r_{\cI} \}} \lambda_{\cI}P_{\cI}x \middle| \lambda_{\cI}\ge 0 \right\}. 
  \end{align}
  See Corollary 23.8.1 of \cite{rockafellar2015convex}.

  The representation in (\ref{eq:normalConeRep}) implies that 
   if $x\in\partial\hat\cB$, $v\in N_{\cB}(x)$, and $a_j^\top v\ne 0$, then there must be a set $\cI$ such that, $\|P_{\cI}x\|=r_{\cI}$, $\lambda_{\cI}>0$, and $a_j^\top P_{\cI}\ne 0$.
  We will choose $\epsilon$ such that for all $\cI$ and $j$ with $P_{\cI}a_j\ne 0$, $\epsilon$ is a lower bound on the optimal value of the following (non-convex) optimization problem:
  \begin{subequations}
    \label{eq:epsDefProblem}
  \begin{align}
    &\min_{x} && |a_j^\top x| \\
    &\textrm{subject to} && \|P_{\cI}x\| \ge r_{\cI} \\
    &&& \|P_{\cI\cup\{j\}} x\| \le r_{\cI\cup \{j\}} \\
    &&& \|x\|\le 1.
  \end{align}
\end{subequations}

By construction, if $x\in\partial\hat \cB$, $v\in N_{\cB}(x)$, and $a_j^\top v\ne 0$, there must be some $\cI$ such that $x$ is feasible for (\ref{eq:epsDefProblem}). As a result, we must have that $|a_j^\top x|\ge \epsilon$. Thus, the implication from (\ref{eq:revisedImplication}) will hold, provided that the values of $r_{\cI}$ can be chosen so that all the problems of the form (\ref{eq:epsDefProblem}) have strictly positive optimal values.

The rest of the proof proceeds as follows. First we derive conditions on $r_{\cI}$ that ensure that the problems from  (\ref{eq:epsDefProblem}) always have positive optimal values. Next, we compute specific values of  $r_{\cI}$  that satisfy these conditions. Finally, we use those values of $r_{\cI}$ to compute $\epsilon$, the desired lower bound on the optimal value of (\ref{eq:epsDefProblem}).

We now assume that $r_{\cI},r_{\cI\cup\{j\}}\in (0,1)$ and derive sufficient conditions to make the optimal value in (\ref{eq:epsDefProblem}) strictly positive.

To derive the optimal value of (\ref{eq:epsDefProblem}), we need a few basic facts:
\begin{itemize}
\item If $\cI\subset \cJ$, then $P_{\cJ}P_{\cI}=P_{\cJ}$ and $P_{\cI}P_{\cJ}=P_{\cJ}$.
\item The matrix $\begin{bmatrix}W_{\cI\cup\{j\}} & \frac{P_{\cI}a_j}{\|P_{\cI}a_j\|} & V_{\cI} \end{bmatrix}$ is orthogonal.
\end{itemize}

First we show that $\cI\subset \cJ$ implies that $P_{\cJ}P_{\cI}=P_{\cJ}$. Symmetry of the projection matrices would then imply that $P_{\cI}P_{\cJ}=P_{\cJ}$. Note that $P_{\cI}=I-V_{\cI}V_{\cI}^\top$, where
$$
\cR(V_{\cI}) = \cR(P_{\cI})^{\perp} = \cN(A_{\cI})^\perp \subset \cN(A_{\cJ})^\perp = \cR(P_{\cJ})^\perp.
$$

It follows that $P_{\cJ}V_{\cI}=0$ and thus $P_{\cJ}P_{\cI}=P_{\cJ}$.

Now we will show that $P_{\cI} a_j \in \cR(P_{\cI})\setminus \cR(P_{\cI\cup\{j\}})$. By construction, $P_{\cI}a_j \in \cR(P_{\cI})$. Also, we have that $P_{\cI\cup \{j\}}P_{\cI}a_j = P_{\cI\cup \{j\}} a_j = 0$, where the second equality follows because $a_j \in \cN(A_{\cI\cup\{j\}})^\perp = \cR(P_{\cI\cup\{j\}})^\perp$.  Thus, we have that $P_{\cI}a_j\ne P_{\cI\cup\{j\}} P_{\cI} a_j$.
Now, if $P_{\cI}a_j\in \cR(P_{\cI\cup\{j\}})$, then $P_{\cI}a_j = P_{\cI\cup \{j\}} z$ for some vector $z$. But then $P_{\cI\cup \{j\}}^2 = P_{\cI\cup\{j\}}$ would imply that $P_{\cI\cup \{j\}}P_{\cI}a_j = P_{\cI\cup\{j\}}z = P_{\cI}a_j$, which gives a contradiction.
Thus, $P_{\cI}a_j\notin \cR(P_{\cI\cup\{j\}})$.

Now the rank nullity theorem implies that
\begin{align*}
\rank(A_{\cI})&=n-\dim(\cN(A_{\cI}))\\
  \rank(A_{\cI\cup\{j\}})&=n-\dim(\cN(A_{\cI\cup\{j\}})).
\end{align*}

Now since $A_{\cI\cup\{j\}}$ has only one more row than $A_{\cI}$, we must have that $\rank(A_{\cI})\le \rank(A_{\cI\cup\{j\}})\le \rank(A_{\cI})+1$. Also, $\cN(A_{\cI\cup\{j\}})\subset \cN(A_{\cI}) $ by construction, and we just saw that $P_{\cI}a_j \in \cN(A_{\cI})\setminus \cN(A_{\cI\cup \{j\}})$, so the inclusion is strict. 
It follows that
\begin{align}
  \label{eq:nullspaceDimensions}
  \nonumber
\dim(\cN(A_{\cI}))&=\dim(\cR(P_{\cI}))\\
&=\dim(\cN(A_{\cI\cup\{j\}}))+1   
\nonumber
\\ 
&=\dim(\cR(P_{\cI\cup\{j\}}))+1.
\end{align}

Now, since $\cR(W_{\cI\cup\{j\}})=\cN(A_{\cI\cup\{j\}})$, we must have that
  $$
  \cR\left(\begin{bmatrix}W_{\cI\cup\{j\}} & \frac{P_{\cI}a_j}{\|P_{\cI}a_j\|} \end{bmatrix}\right) = \cN(A_{\cI}).
  $$

Furthermore, since $\cR(W_{\cI\cup\{j\}})=\cR(P_{\cI\cup\{j\}})$ and $P_{\cI\cup \{j\}} P_{\cI}a_j=0$, we must  have that 
$$
\begin{bmatrix}W_{\cI\cup\{j\}}^\top \\ \frac{(P_{\cI}a_j)^\top}{\|P_{\cI}a_j\|} \\ V_{\cI}^\top \end{bmatrix}
\begin{bmatrix}W_{\cI\cup\{j\}} & \frac{P_{\cI}a_j}{\|P_{\cI}a_j\|} & V_{\cI} \end{bmatrix}
=I.
$$

Now we use this orthogonal matrix to perform a change of coordinates. In particular, let $y_1$, $y_2$, and $y_3$ be such that
$$
x = W_{\cI\cup \{j\}} y_1 + \frac{P_{\cI}a_j}{\|P_{\cI}a_j\|} y_2 + V_{\cI}y_3.
$$

In these new coordinates, (\ref{eq:epsDefProblem}) is equivalent to
\begin{subequations}
\label{eq:epsDefChanged}
\begin{align}
  & \min_{y} && |\|P_{\cI}a_j\|y_2 + a_j^\top V_{\cI} y_3| \\
  \label{eq:partialProj1}
  &\textrm{subject to}&& \|y_1\|^2 + y_2^2 \ge r_{\cI}^2 \\
  &&& \|y_1\| \le r_{\cI\cup\{j\}} \\
  \label{eq:totalNormBound}
  &&& \|y_1\|^2 + y_2^2 + \|y_3\|^2 \le 1.
\end{align}
\end{subequations}

The equivalence arises because
\begin{align*}
  a_j^\top x &= \|P_{\cI}a_j\| y_2 + a_j^\top V_{\cI}y_3  \\
  P_{\cI}x &= W_{\cI\cup \{j\}} y_1 + \frac{P_{\cI}a_j}{\|P_{\cI}a_j\|}y_2 \\
  P_{\cI\cup\{j\}} x &= W_{\cI\cup \{j\}} y_1 
\end{align*}
along with orthogonality of the corresponding transformation from $y$ to $x$.

If we choose $r_{\cI} > r_{\cI\cup \{j\}}$, then we must have
$$
y_2^2 \ge r_{\cI}^2 - \|y_1\|^2 \ge r_{\cI}^2-r_{\cI\cup \{j\}}^2 > 0.
$$

Now, if $y$ is feasible, $-y$ is also feasible, and they have the same objective value in (\ref{eq:epsDefChanged}). So, without loss of generality, we may assume that $y_2 > 0$.

The Cauchy-Schwartz inequality, combined with (\ref{eq:totalNormBound}),  implies that
\begin{equation}
  \|P_{\cI}a_j\|y_2 +  a_j^\top V_{\cI} y_3   
    \label{eq:csLower}
  \ge  \|P_{\cI}a_j\|y_2 -  \|V_{\cI}^\top a_j\| \sqrt{1-\|y_1\|^2-y_2^2}. 
\end{equation}

Note that this bound is achieved by setting $y_3 = -\frac{V_{\cI}^\top a_j}{\|V_{\cI}^\top a_j\|}\sqrt{1-\|y_1\|^2-y_2^2}$. 

The right side of (\ref{eq:csLower}) is monotonically increasing in $y_2$. So, (\ref{eq:partialProj1}) implies that it is minimized over $y_2$ by setting $y_2=\sqrt{r_{\cI}^2-\|y_1\|^2}$. This leads to a lower bound of the form:
\begin{equation*}
  \|P_{\cI}a_j\|y_2 -  \|V_{\cI}^\top a_j\| \sqrt{1-\|y_1\|^2-y_2^2}
  \ge
  \|P_{\cI}a_j\|\sqrt{r_{\cI}^2-\|y_1\|^2} - \|V_{\cI}^\top a_j\| \sqrt{1-r_{\cI}^2}.
\end{equation*}

The right  side is now monotonically decreasing with respect to $\|y_1\|$, and so it is minimized by setting $\|y_1\|=r_{\cI\cup\{j\}}$. This leads to the characterization: 
\begin{align}
  &\textrm{Optimal Value of (\ref{eq:epsDefChanged})}  \nonumber \\
  &= 
  \|P_{\cI}a_j\|\sqrt{r_{\cI}^2-r_{\cI\cup\{j\}}^2} - \|V_{\cI}^\top a_j\| \sqrt{1-r_{\cI}^2} \nonumber \\
  \label{eq:optVal}  
  &= \|P_{\cI}a_j\|\sqrt{r_{\cI}^2-r_{\cI\cup\{j\}}^2} - \sqrt{1-\|P_{\cI}^\top a_j\|^2} \sqrt{1-r_{\cI}^2}. 
\end{align}
The second equality follows because
$$
\|V_{\cI}^\top a_j\|^2 = a_j^\top V_{\cI}V_{\cI}^\top a_j = a_j^\top (I-P_{\cI})a_j = 1-\|P_{\cI}a_j\|^2.
$$

Now, we have that 
the right side of (\ref{eq:optVal}) is positive if and only if:
\begin{subequations}
\label{eq:inductiveRbound}
\begin{align}
  \MoveEqLeft
\|P_{\cI}a_j\|^2\left(r_{\cI}^2-r_{\cI\cup\{j\}}^2 \right) > \left(1-\|P_{\cI} a_j\|^2\right)\left(1-r_{\cI}^2\right)
  \\
  \label{eq:inductiveRboundIterative}
  &\iff r_{\cI}^2 > 1-\|P_{\cI}a_j\|^2 + \|P_{\cI}a_j\|^2 r_{\cI\cup\{j\}}^2\\
  \label{eq:inductiveRboundMonotone}
  &\iff r_{\cI}^2 > 1-\|P_{\cI}a_j\|^2 (1-r_{\cI\cup\{j\}}^2) \\
  \label{eq:inductiveRboundFinal}
  & \iff r_{\cI}^2 > r_{\cI\cup\{j\}}^2 +(1-\|P_{\cI}a_j\|^2)(1-r_{\cI\cup\{j\}}^2).
\end{align}
\end{subequations}


Note that (\ref{eq:inductiveRboundFinal}) implies that $r_{\cI} > r_{\cI\cup\{j\}}$ holds.

Also note that any collection of $r_{\cI}$ values in $(0,1)$ that satisfy (\ref{eq:inductiveRbound}) will ensure that  the corresponding set, $\hat\cB$, satisfies the implication from (\ref{eq:revisedImplication}). In that case, we have that $\cB$ has the desired properties.

Now we seek a simpler, more explicit formula for the $r_{\cI}$ values which satisfy (\ref{eq:inductiveRbound}). 
Note that (\ref{eq:inductiveRboundMonotone}) implies that the right side is monotonically decreasing with respect to $\|P_{\cI}a_j\|^2$. So, if $\alpha>0$ is a number such that $\alpha \le \frac{1}{2}\|P_{\cI}a_j\|^2$ for all $\cI$ and $j$ with $P_{\cI}a_j\ne 0$ we obtain a sufficient condition for (\ref{eq:inductiveRbound}): 
\begin{subequations}
  \label{eq:relaxedRbound}
\begin{align}
  r_{\cI}^2& = 1-\alpha(1-r_{\cI\cup\{j\}}^2) \\
  r_{\cI}^2& =   (1-\alpha) + \alpha r_{\cI\cup\{j\}}^2.
\end{align}
\end{subequations}

Now we use (\ref{eq:relaxedRbound}) to derive the desired formula for $r_{\cI}$. In particular, consider the recursion
$$
x_{k+1}=(1-\alpha) + \alpha x_k.
$$

This has an explicit solution given by
$$
x_{k} = \alpha^k x_0 + 1-\alpha^k = 1-\alpha^k(1-x_0).
$$

In particular, if $x_0\in (0,1)$, we have that $x_k\in (0,1)$ for all $k\ge 0$.

We define $r_{\cI}$ by fixing a value $x_0\in (0,1)$, which will be defined explicitly later, and setting $r_{\cI}^2=x_k=1-\alpha^k(1-x_0)$ if $\rank(A)-\rank(A_{\cI})=k$. 

To see that this definition satisfies (\ref{eq:relaxedRbound}), first note that $r_{\cI}^2= x_0$ for all $\cI$ with $\rank(A)=\rank(A_{\cI})$. Now, recall that if $P_{\cI}a_j\ne 0$, then (\ref{eq:nullspaceDimensions}) implies that $\rank(A_{\cI\cup\{j\}})=\rank(A_{\cI})+1$. The converse is also true: If $\rank(A_{\cI\cup\{j\}})=\rank(A_{\cI})+1$, then we must have that  $a_j\notin \cR(A_{\cI}^\top)=\cR(V_{\cI})=\cR(P_{\cI})^\perp$. It follows that $P_{\cI}a_j\ne 0$. Thus, if $\rank(A)-\rank(A_{\cI\cup\{j\}})=k\ge 0$, we have that $P_{\cI}a_j\ne 0$ precisely when $\rank(A)-\rank(A_{\cI})=k+1$. So we see that setting $r_{\cI}^2=x_{k+1}=1-\alpha(1-x_k)$ gives the same value as specified in (\ref{eq:relaxedRbound}). 

The final step in the proof requires finding a lower bound, $\epsilon$, for the optimal value from (\ref{eq:optVal}). Let $r_{\cI}^2=x_k$ and $r_{\cI\cup\{j\}}^2=x_{k-1}$. Then we have that
\begin{align*}
  r_{\cI}^2-r_{\cI\cup\{j\}}^2 &= (1-\alpha)\alpha^{k-1}(1-x_0)\\
  1-r_{\cI}^2 &= \alpha \alpha^{k-1} (1-x_0).
\end{align*}

Also note that the right side of (\ref{eq:optVal}) is monotonically increasing with respect to $\|P_{\cI}a_j\|^2$ and that $\|P_{\cI}a_j\|^2 \ge 2\alpha$ by our choice of $\alpha$. So, plugging in this lower bound gives  
\begin{align*}
  \MoveEqLeft
  \|P_{\cI}a_j\|\sqrt{r_{\cI}^2-r_{\cI\cup\{j\}}^2} - \sqrt{1-\|P_{\cI}^\top a_j\|^2} \sqrt{1-r_{\cI}^2}
  \\
  &\ge
 \left(\sqrt{2\alpha}\sqrt{1-\alpha}-\sqrt{1-2\alpha}\sqrt{\alpha}\right)\sqrt{\alpha^{k-1}(1-x_0)}
  \\
  &=\left(\sqrt{2-2\alpha}-\sqrt{1-2\alpha}\right)\sqrt{\alpha^k(1-x_0)}
  \\
  &\ge \left(\sqrt{2}-1\right) \sqrt{\alpha^{\rank(A)} (1-x_0)}.
\end{align*}
The final inequality follows because $k\le \rank(A)$ and the minimum value of $\sqrt{2-2\alpha}-\sqrt{1-2\alpha}$ over $\alpha \in [0,\|P_{\cI}a_j\|^2/2] \subset [0,1/2]$ occurs at $\alpha=0$.

To simplify the final formula for $\epsilon$, note that $\sqrt{2}-1>1/3$, and thus we can choose $x_0\in(0,1)$ so that
$$
(\sqrt{2}-1)\sqrt{1-x_0}=\frac{1}{3} \iff x_0 = 1-\frac{1}{9\left(\sqrt{2}-1\right)^2}\approx 0.352.
$$
Plugging in this value for $x_0$ gives the bound:
\begin{equation*}
  \textrm{Optimal Value of (\ref{eq:epsDefChanged})} \ge \frac{1}{3}\alpha^{\frac{\rank(A)}{2}}=:\epsilon.
\end{equation*}

Now recalling that the diameter of $\cB$ is at most $2/\epsilon$ completes the proof.
\hfill$\blacksquare$

\section{Invariance of the Gibbs Measure}
\label{sec:gibbs}

\begin{lemma}
  \label{lem:gibbs}
  {\it
 The Gibbs measure, (\ref{eq:gibbs}), is stationary under the dynamics of the reflected SDE from (\ref{eq:AvecontinuousProjectedLangevin}).
  } 
\end{lemma}

\paragraph{Proof}
Before showing invariance of the Gibbs measure, we first remark that it is well-defined. In particular, we have that $\int_{\cK}e^{-\beta \bar f(x)} dx<\infty$.

To see this, let $\|x\| \ge R/\theta$, where $\theta\in (0,1)$ is a number to be chosen later. Note that for $t\in [\theta,1]$, we have that $\|\theta x\|\ge R$. So, we can use strong convexity outside a ball of radius $R$ to show
\begin{align}
  \nonumber
  \bar f(x)&\ge \bar f(0)+\int_0^1 \nabla \bar f(tx)^\top x dt \\
  \nonumber
           &=\bar f(0) + \nabla \bar f(0)^\top x + \int_0^\theta \left(\nabla \bar f(tx)-\nabla\bar f(0) \right)^\top x dt +
             \int_{\theta}^1 \left(\nabla \bar f(tx)-\nabla\bar f(0) \right)^\top x dt  \\
  \nonumber
           &\ge \bar f(0)-\|\nabla \bar f(0)\| \|x\| -\ell \|x\|^2 \int_0^\theta t dt
             +\mu \|x\|^2 \int_{\theta}^1 t dt \\
  \nonumber
           & \ge \bar f(0)-\|\nabla \bar f(0)\| \|x\| + \frac{1}{2} \|x\|^2\left(
             - \ell \theta^2 + \mu(1-\theta^2) 
             \right)
\end{align}

The coefficient $-\ell^2 \theta^2 + \mu (1-\theta^2)$ is positive, as long as $\theta < \sqrt{\frac{\mu}{\mu+\ell}}$. In particular, choosing $\theta^2 = \frac{1}{2}\frac{\mu}{\mu+\ell}$ gives
\begin{equation}
  \label{eq:quadraticLower}
  \bar f(x) \ge \bar f(0)-\|\nabla \bar f(0)\| \|x\| +\frac{1}{4}\mu \|x\|^2.
\end{equation}

  It follows that $Z=\int_{\cK}e^{-\beta \bar f(x)}dx < \infty$.

  In \cite{lamperski2021projected}, it was shown in that the Gibbs measure is invariant under (\ref{eq:AvecontinuousProjectedLangevin}) when $\cK$ is compact. We will extend the result to non-compact $\cK$ via a limiting argument.

  Let $\cK_i = \cK \cap \{x\in\bbR^n | \|x\|_{\infty}\le i\}$. Let $Z_i=\int_{\cK_i}e^{-\beta \bar f(x)}dx$. Note that $\lim_{i\to\infty}Z_i=Z$, by monotone convergence. We choose $\|x\|_\infty = \max\{|x_1|,\ldots,|x_n|\} \le i$ so that $\cK_i$ becomes a compact polyhedron for $i\ge 1$.
  
  Let $\bx_t^C$ be a solution to the original form of (\ref{eq:AvecontinuousProjectedLangevin}) and let $\bx_t^{C,i}$ be a solution to the RSDE from (\ref{eq:AvecontinuousProjectedLangevin}), with $\cK_i$ used in place of $\cK$. Since $\cK_i$ is polyhedral, Lemma~\ref{lem:skorokhodExistence} in Appendix~\ref{app:skorokhod} shows that $\bx_t^{C,i}$ is uniquely defined. 
  Define the diffusion operators $P$ and $P^i$ by 
  \begin{align*}
    (P_tg)(x) &= \bbE[g(\bx_t^C)|\bx_0=x] \\
    (P_t^i g)(x) &= \bbE[g(\bx_t^{C,i})|\bx_0=x].
  \end{align*}
  
  Let $L_2(\cK,\pi_{\beta \bar f})$ be the set of functions $g:\cK\to \bbR$ which are square integrable with respect to the measure $\pi_{\beta \bar f}$. We will show that $\pi_{\beta \bar f}$ is invariant for (\ref{eq:AvecontinuousProjectedLangevin}) by showing that for all $g\in L_2(\cK,\pi_{\beta \bar f})$ the following equality holds for all $t\ge 0$:
  \begin{equation}
  \label{eq:stationaryTransition}
  \frac{1}{Z}\int_{\cK} g(x)e^{-\beta \bar f(x)}dx = \frac{1}{Z}\int_{\cK} (P_tg)(x)e^{-\beta \bar f(x)}dx. 
  \end{equation} 

  The subset of bounded, compactly supported functions in $L_2(\cK,\pi_{\beta \bar f})$ is a dense subset.
  Fix an arbitrary bounded, compactly supported $g\in L_2(\cK,\pi_{\beta \bar f})$. It suffices to show that \eqref{eq:stationaryTransition} holds for $g$.

  Lemma 19 of \cite{lamperski2021projected} shows that for all $i\ge 1$, the following holds:
    \begin{equation}
  \label{eq:stationaryTransitionCompact}
  \frac{1}{Z_i}\int_{\cK_i} g(x)e^{-\beta \bar f(x)}dx = \frac{1}{Z_i}\int_{\cK_i} (P_t^ig)(x)e^{-\beta \bar f(x)}dx. 
  \end{equation} 

  We saw earlier that $Z_i\to Z$. Furthermore, since $g$ is compactly supported, there is a number, $m$, such that $i\ge m$ implies that
$$
\int_{\cK_i} g(x)e^{-\beta \bar f(x)}dx = \int_{\cK}g(x)e^{-\beta \bar f(x)}dx.
$$

It follows that the left of \eqref{eq:stationaryTransitionCompact} converges to the left of \eqref{eq:stationaryTransition}.

The proof will be completed if we can show that for $t>0$,
\begin{align}
  \label{eq:doubleIntegralSeq}
  \lim_{i\to\infty} \int_{\cK_i} (P_t^ig)(x)e^{-\beta \bar f(x)}dx 
  =&\lim_{i\to\infty}\int_{\cK_i}\bbE[g(\bx_t^{C,i})|\bx_0=x] e^{-\beta \bar f(x)}dx \\
  \label{eq:doubleIntegralFinal}
  =&
\int_{\cK}\bbE[g(\bx_t^{C})|\bx_0=x] e^{-\beta \bar f(x)}dx \\
  \nonumber
  = &\int_{\cK}(P_tg)(x)e^{-\beta \bar f(x)}dx. 
\end{align}

We assumed that $g$ was bounded, and so there is a number, $b$, such that $|g(x)|\le b$ for all $x\in\cK$. It follows from the definition of $P_t$ and $P_t^i$ that $|P_tg(x)|\le b$ and $|P_t^i g(x)|\le b$ for all $t$.

Fix any $t>0$. The Brownian motion, $\bw$, is continuous, and so for each $t$, $\bw_s$ is bounded for $s\in [0,t]$. Now the form of (\ref{eq:AveContinuousY}) shows that $\by^C$, and thus $\bx^C$ must also be continuous, and thus also bounded for $s\in [0,t]$. Thus, for each realization, we see that there is a number $m$ such that $\bx_s^C\in \cK_i$ for all $s\in [0,t]$ and all $i\ge m$. Thus, we see that $\bx_s^{C}=\bx_s^{C,i}$ for $s\in [0,t]$. This argument shows that the integrand on the right of \eqref{eq:doubleIntegralSeq} converges pointwise to the integrand of \eqref{eq:doubleIntegralFinal}. So, the desired equality follows by the dominated convergence theorem. 
\hfill$\blacksquare$

\section{Bounded Variance of the Processes}
\label{app:bounded}

In this section, we derive variance bounds on all the main processes, $\bbE[\|\bx_k^A\|^2]$ and $\bbE[\|\bx_t^C\|^2]$. The bound on $\bbE[\|\bx_t^C\|^2]$ is used to prove bounds on the discretization error from $\bx_t^M$ to $\bx_t^C$. The bound on $\bbE[\|\bx_k^A\|^2]$ is used to derive the  time-uniform bounds on $W_1(\cL(\bx_k^A),\cL(\bx_k^C))$ from Lemma~\ref{lem:AtoC}.

\subsection{Continuous-Time Bounds}
\label{app:contBounds}
In this subsection, we show that the assumption that $\bar f$  is strongly convex outside a ball implies that $\cV(x)=\frac{1}{2}\|x\|^2$ can be used as a Lyapunov function for $\bx_t^C$. In turn, we use this Lyapunov function to derive bounds on $\bbE[\|\bx_t^C\|^2]$. 

\const{LyapunovConst}
\newcommand{\LyapunovConstVal}{(\ell+\mu)R^2 + R\|\nabla_x \bar f(0)\| + \frac{n}{\beta}}

\begin{lemma}
\label{lem:GeometricDrift}
{\it
If $\bar f(x)$ is $\mu$-strongly convex outside a ball with radius $R$, then  $\cV(x) = \frac{1}{2} x^\top x$ satisfies the following the geometric drift condition:
\begin{align*}
	\cA \cV(x) \le  -2\eta \mu \cV(x) + c_{\ref{LyapunovConst}} \eta.
\end{align*}
Here $c_{\ref{LyapunovConst}}$ is defined by
\begin{align*}
	c_{\ref{LyapunovConst}} &= \LyapunovConstVal.
\end{align*}
}
\end{lemma}
\paragraph{Proof}
By Ito's formula, we have
\begin{align*}
	d\cV(\bx^C_t) &= \nabla_x \cV ^\top d\bx^C_t 	+	
	\frac{1}{2} d(\bx^C_t)^\top (\nabla_x^2\cV)d\bx^C_t\\
	&= (\bx^C_t)^\top \left(-\eta \nabla_x \bar{f}(\bx^C_t)dt 
	+ \sqrt{\frac{2\eta}{\beta}}d\bw_t 
	- \bv_t d\bmu_t \right) + \frac{1}{2}d(\bx^C_t)^\top d\bx^C_t\\
	&= - \eta (\bx^C_t)^\top \nabla_x \bar{f}(\bx^C_t)dt
	+ \sqrt{\frac{2\eta}{\beta}} (\bx^C_t)^\top d\bw_t  - (\bx^C_t)^\top \bv_t d\bmu_t + \frac{\eta}{\beta} \Tr(d\bw_t d\bw_t^\top) \\
	&= \left(- \eta (\bx^C_t)^\top \nabla_x \bar{f}(\bx^C_t)+ \frac{n \eta}{\beta} \right)dt 
	+ \sqrt{\frac{2\eta}{\beta}}  (\bx^C_t)^\top d\bw_t - (\bx^C_t)^\top \bv_t d\bmu_t. 
\end{align*}
The third equality holds because $\int_0^t \bv_s d \bmu_s$ has bounded variation. The last equality is based on the fact that $d\bw_t d\bw_t^\top =  dt \:I$.

Since $\bv_t \in N_\cK(\bx_t^C)$, $\bmu_t$ is a nonnegative measure, and $0\in\cK$, we have that $- (\bx_t^C)^\top \bv_t d\bmu_t  \le 0 $. Thus, the generator of the Lyapunov function satisfies 
\begin{align}
	\label{eq:generalLyapunovGen}
	\cA \cV(x) &\le - \eta x^\top \nabla_x \bar{f}(x)+ \frac{n \eta}{ \beta}.
\end{align}

If $\|x\|\ge R$, strong convexity outside a ball of radius $R$, along with the Cauchy-Schwartz inequality imply that
\begin{align}
  \nonumber
  x^\top \nabla_x \bar f(x) & = (x-0)^\top (\nabla_x \bar f(x)-\nabla_x \bar f(0)) + x^\top \nabla_x \bar f(0) \\
  \label{eq:bigXInnerProduct}
  &\ge \mu \|x\|^2 - R\|\nabla_x \bar f(0)\|
\end{align}

It follows that when $\|x\|\ge R$, we have that
\begin{align*}
  \cA\cV(x) &\le -\eta\mu \|x\|^2 + \eta \left( R\|\nabla_x \bar f(0)\| + \frac{n}{\beta} \right)  \\
  &= -\eta 2\mu \cV(x) + \eta \left( R\|\nabla_x \bar f(0)\| + \frac{n}{\beta} \right).
\end{align*}

If $\|x\|\le R$, then  the Cauchy-Schwartz inequality and the Lipschitz continuity imply that
\begin{align}
  \nonumber
  - x^\top \nabla_x \bar{f}(x) &= -  x^\top \left(\nabla_x \bar{f}(x)-\nabla_x \bar{f}(0) +\nabla_x \bar{f}(0) \right)\\
  \nonumber
  &\le  \|x \| \|\nabla_x \bar{f}(x)-\nabla_x \bar{f}(0)\| + R \|\nabla_x \bar{f}(0)\|\\
  \nonumber
                               &\le \ell \|x \|^2 + R \|\nabla_x \bar{f}(0)\| \\
  \nonumber
                               &= -\mu \|x\|^2 + (\ell+\mu) \|x\|^2 + R \|\nabla_x \bar{f}(0)\| \\
  \label{eq:smallXInnerProduct}
  &\le -\mu \|x\|^2 + (\ell+\mu)R^2 + R\|\nabla_x \bar f(0)\|.
\end{align}

Note that \eqref{eq:bigXInnerProduct} implies that \eqref{eq:smallXInnerProduct} also holds whenever $\|x\|\ge R$. So, combining  (\ref{eq:smallXInnerProduct}) with (\ref{eq:generalLyapunovGen}) shows that for all $x\in\cK$, 
\begin{align*}
  \cA\cV(x)&\le \eta \left(  -\mu \|x\|^2 + (\ell+\mu)R^2 + R\|\nabla_x \bar f(0)\| \right) + \frac{n\eta}{\beta} \\
  &=-\eta 2\mu \cV(x) + \eta \left(
     (\ell+\mu)R^2 + R\|\nabla_x \bar f(0)\| + \frac{n}{\beta}
    \right).
\end{align*}
\hfill$\blacksquare$

\begin{lemma}
  \label{lem:continuousBound}
  {\it
  If $\bbE[\|\bx^C_0\|^2]\le \varsigma$, then for all $t\ge 0$, we have that
  $$
  \bbE[\|\bx^C_t\|^2]\le \varsigma +\frac{1}{\mu} c_{\ref{LyapunovConst}},
  $$
  where $c_{\ref{LyapunovConst}}$ is defined in Lemma~\ref{lem:GeometricDrift}.
  }
\end{lemma}
\paragraph{Proof}
Recall that the infinitesimal generator $\cA$ is defined as below
\begin{align*}
	\cA\cV(x) = \lim_{t\downarrow0} \bbE\left[ \frac{1}{t}(\cV(\bx^C_t) - \cV(\bx^C_0))\vert \bx^C_0 = x\right].
\end{align*}
Using Dynkin's formula and Lemma $\ref{lem:GeometricDrift}$ gives
\begin{align*}
	\bbE\left[ \cV(\bx^C_t) - \cV(\bx^C_0) \right] 
	&= \int_0^t \bbE\left[ \cA \cV(\bx^C_s)\right] ds\\
	&\le - 2\eta \mu \int_0^t \bbE\left[ \cV(\bx^C_s)\right]ds + c_{\ref{LyapunovConst}}\eta t.
\end{align*}


Let $u_t = \bbE\left[ \cV(\bx^C_t)\right]$, $u_0 = \bbE\left[ \cV(\bx^C_0)\right]$.  By Gr\"{o}nwall's inequality, we get
\begin{align*}
  u_t &\le e^{-2\eta \mu t} u_0 + \eta c_{\ref{LyapunovConst}} \int_0^t e^{-2\eta \mu s} ds \\
      &= e^{-2\eta \mu t}  u_0 + \frac{c_{\ref{LyapunovConst}}}{2\mu}\left(1 -e^{-2\eta \mu t}\right) \\
      &\le u_0 + \frac{c_{\ref{LyapunovConst}}}{2\mu}.
\end{align*}

Recalling that $u_t = \frac{1}{2}\bbE[\|\bx_t\|^2]$ and $\bbE[\|\bx_0\|^2]\le \varsigma$ completes the proof. 
\hfill$\blacksquare$

\subsection{Discrete-Time Bounds}
\label{app:dis-timeBounds}

Here we derive a uniform bound on $\bbE[\|\bx_k^A\|^2]$.

\const{AlgBound}
\newcommand{\AlgBoundVal}{\frac{4}{\mu} \left(\frac{ n}{\beta}+(\ell+\mu)R^2 + (2+R)\|\nabla_x \bar f(0)\|   + \left(8 \ell^2 + \frac{1}{\mu}\right)\ell^2\cM_2(\bz)\right)}
\begin{lemma}
  \label{lem:algBound}
  {\it
  Assume that $\bbE[\|\bx_0^A\|^2] \le \varsigma$ and that $\eta\le \min\left\{1, \frac{\mu}{4\ell^2} \right\}$. There is a constant, $c_{\ref{AlgBound}}$ such that for all $k\ge 0$, we have that
  $$
  \bbE[\|\bx_k^A\|^2]\le \varsigma + c_{\ref{AlgBound}}.
  $$
  The constant is given by
  $$
  c_{\ref{AlgBound}}=\AlgBoundVal.
  $$
  }
\end{lemma}

\paragraph{Proof}
Using non-expansiveness of the projection and then expanding the square of the norm gives:
\begin{align*}
\bbE \left[ \|\bx_{t+1}^A\|^2 \right]
  &=
    \bbE\left[
    \left\|
    \Pi_{\cK}\left(
    \bx_t^A - \eta \nabla_x f(\bx_t^A,\bz_t) + \sqrt{\frac{2\eta}{\beta}}\hat \bw_t
    \right) - \Pi_{\cK}(0)
    \right\|^2 \right] \\
  &\le
    \bbE\left[
    \left\|
    \bx_t^A - \eta \nabla_x f(\bx_t^A,\bz_t) + \sqrt{\frac{2\eta}{\beta}}\hat \bw_t
    \right\|^2 \right] \\
  &= \bbE\left[\|\bx_t^A\|^2 + \eta^2 \|\nabla_x f(\bx_t^A,\bz_t)\|^2 
    -2\eta (\bx_t^A)^\top \nabla_x f(\bx_t^A,\bz_t)\right] + \frac{2n\eta}{\beta}.
\end{align*}

Now we bound the term $\bbE\left[\|\nabla_x f(\bx_t^A,\bz_t)\|^2\right]$. 
For any $x\in\cK$, we have that
\begin{align}
\label{eq:gradientSquareBound1}
\nonumber
  \|\nabla_x f(x,z)\|^2 &= \|\nabla_x f(x,z)-\nabla_x f(0,z)+ \nabla_x f(0,z)\|^2\\
  &\le 2\|\nabla_x f(0,z)\|^2 + 2\ell^2\|x\|^2.
\end{align}

This leads to:
\begin{multline}
  \nonumber
    \bbE\left[\|\bx_{t+1}^A\|^2\right] \le \left(1+2\ell^2\eta^2\right) \bbE\left[ \|\bx_{t}^A\|^2 \right]
    \\
    +\left(\frac{2\eta n}{\beta} + 2\eta^2\bbE[ \|\nabla_x f(0,\bz_t)\|^2] \right)
    -2\eta \bbE\left[
      (\bx_t^{A})^\top \nabla_x  f(\bx_t^A,\bz_t)
      \right].
\end{multline}

To bound the term $\bbE[\|\nabla_x f(0,\bz_t)\|^2]$, note that $\nabla_x \bar f(0)=\bbE[\nabla_x f(0,\hat\bz_t)]$, where $\hat \bz_t$ is identically distributed to $\bz_t$ and independent of $\bz_t$.
\begin{align}
\label{eq:gradientSquareBound2}
\nonumber
  \bbE[\|\nabla_x f(0,\bz_t)\|^2] &= \bbE\left[
                                    \|
          \nabla_x \bar f(0)+\nabla_x f(0,\bz_t)-\bbE[\nabla_x f(0,\hat\bz_t)]\|^2
                                    \right] \\
                                    \nonumber
  & \le 2\|\nabla_x \bar f(0)\|^2+ 2\bbE[\|\nabla_x f(0,\bz_t)-\bbE[\nabla_x f(0,\hat\bz_t)]\|^2] \\
  \nonumber
  & \overset{\textrm{Jensen}}{\le} 
   2\|\nabla_x \bar f(0)\|^2+ 2\bbE[\|\nabla_x f(0,\bz_t)-\nabla_x f(0,\hat\bz_t)\|^2] \\
   \nonumber
  & \le 2\|\nabla_x \bar f(0)\|  + 2\ell^2 \bbE[\|\bz_t-\hat\bz_t\|^2] \\
  \nonumber
  &\le 2\|\nabla_x \bar f(0)\|  + 4\ell^2 \bbE[\|\bz_t\|^2+\|\hat\bz_t\|^2] \\
  &\le 2\|\nabla_x \bar f(0)\|  + 8 \ell^2 \cM_2(\bz),
\end{align}
where $\cM_2(\bz)$ is a bound on $\bbE[\|\bz_t\|^2]$ from \ref{condition:Mbounded}.

So, we have a bound of the form
\begin{multline}
    \label{eq:meanSquareIntermediateZ}
    \bbE\left[\|\bx_{t+1}^A\|^2\right] \le \left(1+2\ell^2\eta^2\right) \bbE\left[ \|\bx_{t}^A\|^2 \right]
    \\
    +\left(\frac{2\eta n}{\beta} + \eta^2 \left(4\|\nabla_x \bar f(0)\|  + 16 \ell^2 \cM_2(\bz)\right) \right)
    -2\eta \bbE\left[
      (\bx_t^{A})^\top \nabla_x  f(\bx_t^A,\bz_t)
      \right].
\end{multline}

To bound the inner product term, note that
\begin{align*}
  \bbE\left[
  (\bx_t^A)^\top \nabla_x f(\bx_t^A,\bz_t)
  \right]
  &=
  \bbE\left[
  (\bx_t^A)^\top \left(\nabla_x f(\bx_t^A,\bz_t) - \nabla_x f(\bx_t^A,\hat\bz_t)\right)
    \right]  +  \bbE\left[
  (\bx_t^A)^\top \nabla_x f(\bx_t^A,\hat\bz_t)
  \right]
  \\
  &=
    \bbE\left[
  (\bx_t^A)^\top \left(\nabla_x f(\bx_t^A,\bz_t) - \nabla_x f(\bx_t^A,\hat\bz_t)\right)
    \right]  +  \bbE\left[
  (\bx_t^A)^\top \nabla_x \bar f(\bx_t^A)
  \right].
\end{align*}
The second equality follows because $\hat\bz_t$ is independent of $\bx_t^A$ and identically distributed to $\bz_t$. So, we can use the Cauchy-Schwartz inequality on the first term on the right and (\ref{eq:smallXInnerProduct}) on the second term to give:
\begin{align*}
  \bbE\left[
  (\bx_t^A)^\top \nabla_x f(\bx_t^A,\bz_t)
  \right]
  \ge -\ell \bbE[\|\bx_t^A\| \|\bz_t-\hat\bz_t\|] +\mu\bbE[\|\bx_t^A\|^2]
-\left((\ell+\mu)R^2 + R\|\nabla_x \bar f(0)\|\right).
\end{align*}

  Using a completing-the-squares argument shows that for any numbers $a$ and $b$
  \begin{align*}
    \frac{\mu}{2}a^2 -\ell ab
    &=
      \frac{\mu}{2}\left(a - \frac{\ell}{\mu}b\right)^2 - \frac{\ell^2}{2\mu}b^2  \\
    &\ge -\frac{\ell^2}{2\mu}b^2.
  \end{align*}

 Setting $a = \|\bx_t^A\|$ and $b = \|\bz_t-\hat\bz_t\|$ leads to a bound of the form
\begin{align}
\label{eq:innerProductBound}
\nonumber
  \bbE\left[
  (\bx_t^A)^\top \nabla_x f(\bx_t^A,\bz_t)
  \right]&\ge \frac{\mu}{2}\bbE[\|\bx_t^A\|^2]-\frac{\ell^2}{2\mu}\bbE[\|\bz_t-\hat\bz_t\|^2]
-\left((\ell+\mu)R^2 + R\|\nabla_x \bar f(0)\|\right) \\
         &\ge
 \frac{\mu}{2}\bbE[\|\bx_t^A\|^2]-\frac{\ell^2}{\mu} \cM_2(\bz) 
-\left((\ell+\mu)R^2 + R\|\nabla_x \bar f(0)\|\right).
\end{align}

Plugging the new bounds into (\ref{eq:meanSquareIntermediateZ}) gives
\begin{multline}
  \nonumber
  \bbE\left[\|\bx_{t+1}^A\|^2\right]\le  
  \left(1-\mu\eta+2\ell^2\eta^2\right) \bbE\left[ \|\bx_{t}^A\|^2 \right] 
  \\
  + \left(\frac{2\eta n}{\beta} + \eta^2\left( 4\|\nabla_x \bar f(0)\|  + 16 \ell^2 \cM_2(\bz)\right) \right)
  +2\eta \left(  \frac{\ell^2}{\mu}\cM_2(\bz) +\left((\ell+\mu)R^2 + R\|\nabla_x \bar f(0)\|\right)\right)
\end{multline}

Note that if $\eta \le \frac{\mu}{4\ell^2}$, then
$$
1-\mu\eta+2\ell^2\eta^2\le 1-\frac{\mu\eta}{2}.
$$

Furthermore, if $\eta \le 1$, we get the simplified bound:
\begin{multline}
  \label{eq:algIterateBound}
    \bbE\left[\|\bx_{t+1}^A\|^2\right]\le  
  \left(1-\frac{\mu\eta}{2}\right) \bbE\left[ \|\bx_{t}^A\|^2 \right] 
  \\
  + 2\eta\left(\frac{ n}{\beta} + 2\|\nabla_x \bar f(0)\|  + 8 \ell^2 \cM_2(\bz) +  \frac{\ell^2}{\mu}\cM_2(\bz) +
(\ell+\mu)R^2 + R\|\nabla_x \bar f(0)\|
  \right).
\end{multline}

Now for any $a\in [0,1)$ and any $b\ge 0$, if $u_t\ge 0$ satisfies
$$
u_{t+1} \le au_t  +b
$$
then
\begin{align*}
  u_{t} &\le a^t u_0 + b\sum_{k=0}^{t-1} a^k \\
        &= a^t u_0 + b\frac{1-a^t}{1-a} \\
        &\le u_0 + \frac{b}{1-a}.
\end{align*}

Applying this bound  to $\bbE[\|\bx_t^A\|^2]$ and using that $\bbE[\|\bx_0^A\|^2]\le \varsigma$ gives
\begin{align*}
  \nonumber
  \bbE[\|\bx_t^A\|^2] \le \varsigma + 
  \frac{4}{\mu} \left(\frac{ n}{\beta}+(\ell+\mu)R^2 + (2+R)\|\nabla_x \bar f(0)\|   + \left(8 \ell^2 + \frac{1}{\mu}\right)\ell^2\cM_2(\bz)\right).
\end{align*}
\hfill$\blacksquare$


\section{Stochastic Contraction Analysis}
\label{sec:contraction}
In this Appendix, we prove Lemma~\ref{lem:convergeToStationary}.
\subsection{Contraction for the Reflected SDEs}

We extend the analysis of standard SDEs from \cite{eberle2016reflection} to the case of reflected SDEs. The main idea of \cite{eberle2016reflection} is to construct a specialized metric over $\bbR^n$ and corresponding Wasserstein distance under which contraction rates can be computed. In the context of this chapter, we only use Euclidean norm to construct the metric, whereas in \cite{eberle2016reflection}, both Euclidean and a second norm were used to construct the specialized metric. Using just one norm leads to some simplifications. Our choice of reflection term in the coupling process is also slightly different, leading to further simplifications. 

In the following, we firstly examine the contractivity properties of the generalized reflected SDEs and then associate the generalized process with the original process from (\ref{eq:projectedLangevin}).

Let $\cK$ be a closed convex subset of $\bbR^n$ and consider a reflected stochastic differential equations of the form:
\begin{equation}\label{eq:diffX}
d\bx_t = H(\bx_t)dt + G d\bw_t - \bv_td\bmu(t) ,
\end{equation}
where $G$ is an invertible $n\times n$ matrix with minimum singular value $\sigma_{\min}(G)$, $\bw_t$ is a standard Brownian motion, and $-\int_0^t \bv_sd\bmu(s)$ is a reflection term that ensures that $\bx_t\in\cK$ for all $t\ge 0$. (We are slightly abusing notation, since here $\bx_t$ denotes the solution to a general RSDE, and is not the iterates of the original algorithm from (\ref{eq:projectedLangevin}).)

Following \cite{eberle2016reflection},  we construct a function $\delta: [0,+\infty) \rightarrow \bbR $ such that $\delta(0) = 0$, $\delta'(0) = 1$, $\delta'(r) >0$,  and $\delta''(r) \le 0$ for all $r \ge 0 $. With these properties, it can be shown that $\delta(\|x-y\|)$ forms a metric over $\cK$. The particular metric is constructed so that the dynamics are contractive with respect to the corresponding Wasserstein distance. 

Assume there exists a continuous function $\kappa(r): [0, +\infty) \rightarrow \bbR$ such that for any $ x, y \in \bbR^n, x \neq y$, 
\begin{equation}
  \label{eq:oneSided}
  (x-y)^\top\left( H(x)-H(y)\right) \le \kappa(\|x-y\|)\|x-y\|^2.
\end{equation}
Also, assume that 
\begin{equation}
\lim \sup \kappa(r) < 0.
\end{equation}
This implies that there is a postive constant, $R_0$, and a negative constant $\bar \kappa$, such that $  \kappa(r) \le \bar \kappa <0$ for all $r>R_0$.

We choose 
$$R_1 = \frac{R_0}{2} + \frac{1}{2}\sqrt{R_0^2 - \frac{16 \sigma_{min}(G)^2e^{h(R_0)}}{\bar \kappa}} > R_0,$$
and define $\delta$ via the following chain of definitions:
\begin{subequations}
    \label{eq:deltaDef}
    \begin{align}
    \label{eq:delta}
\delta(r) &= \int_0^{r} \varphi(s) g(s) ds\\
\label{eq:g}
g(r) &= 1- \frac{\xi}{2} \int_0^{r \wedge R_1} \Phi(s)\varphi(s)^{-1} ds \\
\label{eq:xi}
\xi^{-1} &= \int_0^{R_1} \Phi(s)\varphi(s)^{-1} ds \\
\label{eq:Phi}
\Phi(r) &= \int_0^r \varphi(s) ds \\
      \label{eq:phi}
      \varphi(r) &= e^{-h(r)}\\
      \label{eq:lipschitzIntegral}
h(r) &= \frac{1}{2\sigma_{\min}(G)^2}\int_0^r s(\kappa(s) \vee 0) ds.
  \end{align}
  \end{subequations}
In the above definition, we use the shorthand notation $a \wedge b = \min \{a,b \}$ and $a \lor b = \max \{a,b \}$.

The details on the choices of $R_0$ and $R_1$ will be presented during the proof of Theorem \ref{thm:contraction_general} for the general reflection coupling related to \eqref{eq:diffX} and Corollary \ref{cor:contraction} for the specific reflection coupling related to \eqref{eq:AvecontinuousProjectedLangevin}.
 
%
%
As discussed above, $\delta(\|x-y\|)$ is a metric. See \cite{eberle2016reflection} for details.
The corresponding Wasserstein distance is defined by 
\begin{equation}
\nonumber
 W_{\delta}(P,Q) = \inf_{\Gamma \in \mathfrak{C}(P,Q)}  \int_{\cK \times \cK} \delta(\|x-y \|) d \Gamma(x,y)
\end{equation}   
Here, $\mathfrak{C}$ is the couplings between $P$ and $Q$.

To get an explicit form of the constant factor in Lemma~\ref{lem:convergeToStationary}, we  use the following theorem, which is analogous to Corollary 2 of \cite{eberle2016reflection}.

\begin{theorem}
  \label{thm:contraction_general}
  {\it
  If $\bx_t^1$ and $\bx_t^2$ are two solutions to (\ref{eq:diffX}), then for all $0\le s\le t$, their laws satisfy 
  $$
  W_{\delta}(\cL(\bx_t^1),\cL(\bx_t^2))\le e^{-\tilde a (t-s)} W_{\delta}(\cL(\bx_s^1),\cL(\bx_s^2))
  $$
  where $\tilde a = \xi \sigma_{\min}(G)^2$.
  }
\end{theorem}

\paragraph{Proof}
The proof closely follows the proof of Theorem 1 from \cite{eberle2016reflection} with constraints handled similar to works in \cite{lamperski2021projected,lekang2021wasserstein_accepted}. 
The key is to create an explicit coupling between $\bx_t^1$ and $\bx_t^2$, which is known as a \emph{reflection coupling} \cite{lindvall1986coupling}.

To define the reflection coupling, let $\btau$ be coupling time: $\btau = \inf \left\{ t \vert \bx_t^1 = \bx_t^2 \right\}$.
Let $\br_t = \|\bx_t^1 -\bx_t^2\|$, $\bu_t = (\bx_t^1 -\bx_t^2)/{\br_t}$.  Then the reflection coupling between $\bx_t^1$ and $\bx_t^2$ is defined by:
\begin{subequations}
\label{eq:reflectionCoupling}
	\begin{align}
	d\bx_t^1 &= H(\bx_t^1)dt + G d\bw_t - \bv^1_td\bmu^1(t)\\
	d\bx_t^2 &= H(\bx_t^2)dt + (I - 2\bu_t \bu_t^\top \indic (t<\btau)) G d\bw_t - \bv^2_td\bmu^2(t)
	\end{align}
\end{subequations}
where $-\int_0^t \bv^1_sd\bmu^1(s)$ and $-\int_0^t \bv^2_s d\bmu^2(s)$ are reflection terms that ensure that $\bx_t^1\in\cK$ and $\bx_t^2\in\cK$ for all $t\ge 0$.

The processes from (\ref{eq:reflectionCoupling}) define a valid coupling since $\int_0^T (I - 2\bu_t \bu_t^\top \indic(t<\btau)) G d\bw_t$ is a Brownian motion by L\'evy's characterization. 

The main idea is to show that with the specially constructed metric (\ref{eq:deltaDef}), there will be a constant $\tilde{a}$ such that $e^{\tilde{a}t}\delta(\br_t)$ is a supermartingale.
Then, the definition of $W_{\delta}$ and the supermartingale property shows that
\begin{align*}
W_{\delta} (\cL(\bx_t^1),\cL(\bx_t^2)) \le \bbE\left[ \delta(\br_t)\right] 
\le e^{-\tilde{a}(t-s)} \bbE[\delta( \br_s )].
\end{align*}  
Since this bound holds for all couplings of the laws $ \cL(\bx_s^1)$ and $\cL(\bx_s^2)$, it must hold for the optimal coupling, and so
\begin{align*}
W_{\delta} (\cL(\bx_t^1),\cL(\bx_t^2)) \le  e^{-\tilde{a}(t-s)} W_{\delta}(\cL(\bx_s^1),\cL(\bx_s^2)),
\end{align*}
which is the desired conclusion.

Therefore, to complete the proof, we must show that $e^{\tilde{a}t}\delta(\br_t)$ is a supermartingale, which is to ensure that this process is non-increasing on average. Recall that $\btau$ is the coupling time, so that $e^{\tilde{a}t}\delta(\br_t) =0$ for $t \ge \btau$. So we want to bound the behavior of the process for all $t <\btau$. Specifically, it is required to show that non-martingale terms of $d \left( e^{\tilde{a} t } \delta(\br_t)\right)$  are non-positive. 
By It\^o's formula, we have that
\begin{align*}
d \left( e^{\tilde{a} t } \delta( \br_t)\right) =  e^{\tilde{a} t } \left( \tilde{a} \delta(r)dt + \delta'(r) d \br_t 
+ \frac{1}{2} \delta''( r) (d \br_t)^2 \right).
\end{align*}

To achieve the desired differential, we have to derive the terms $d \br_t$ and $(d \br_t)^2$.
%
\begin{align*}
d \br_t &=  \bu_t^\top \left( d\bx_t^1 - d \bx_t^2\right)  \\
&= \bu_t^\top \left( \left( H(\bx_t^1)- H(\bx_t^2)\right) dt + 2 \bu_t \bu_t^\top G d\bw_t  - \bv^1_td\bmu^1(t) +  \bv^2_td\bmu^2(t) \right)
\end{align*}

The above equation is simplified because $(d\bx_t^1 - d \bx_t^2)^\top (\nabla^2 \br_t) (d\bx_t^1 - d \bx_t^2)=0$.

Also, by assumption we have  
\begin{equation}
  (\bx_t^1-\bx_t^2)^\top\left( H(\bx_t^1)-H(\bx_t^2)\right) \le \kappa(\|\bx_t^1-\bx_t^2\|)\|\bx_t^1-\bx_t^2\|^2.
\end{equation}


By the definition of $\bu_t$ and the facts that $\bv_t^1\in N_{\cK}(\bx_t^1)$ and $\bv_t^2\in N_{\cK}(\bx_t^2)$ imply that 
$- \bu_t^\top \bv^1_td\bmu^1(t) \le 0$ and $\bu_t^\top \bv^2_td\bmu^2(t) \le 0$. It follows that
and the assumption (\ref{eq:oneSided})
gives
\begin{align*}
d \br_t \le \kappa(r) r dt + 2 \bu_t^\top G d\bw_t. 
\end{align*}

Now, since the terms that were dropped in the inequality have bounded variation, we  have that
\begin{align*}
(d \br_t)^2 = 4\bu_t G G^\top \bu_t dt \ge 4 \sigma_{\min}(G)^2 dt.
\end{align*}

By construction $\delta'(r)\ge 0$ and $\delta''(r)\le 0$, and so It\^o's formula gives
\begin{align*}
d \left( e^{\tilde{a} t } \delta(\br_t)\right) 
&\le dt e^{\tilde{a}t } \left(  \tilde{a} \delta(r) + \delta'(r)\kappa(r) r + \delta''(r) 2 \sigma_{\min}(G)^2 \right)   + \bfm_t\\
&= 2 \sigma_{\min}(G)^2  e^{\tilde{a} t } dt \left( \frac{\tilde{a}}{2 \sigma_{\min}(G)^2} \delta(r) + \frac{k(r) r}{2 \sigma_{\min}(G)^2} \delta'(r) +\delta''(r) \right) + \bfm_t,
\end{align*}
where $\bfm_t$ denotes a local martingale.

So it suffices to pick certain $\tilde{a}$ and $R_1$ to ensure that for all $r \ge 0 $, the following holds:
\begin{align}
\label{eq:driftTerm}
\frac{\tilde{a}}{2 \sigma_{\min}(G)^2} \delta(r) + \frac{\kappa(r) r}{2 \sigma_{\min}(G)^2} \delta'(r) +\delta''(r) \le 0.
\end{align}

Recall that 
\begin{subequations}
\begin{align*}
\delta''(r) &= \varphi'(r)g(r) + g'(r)\varphi(r) \\
&= -\frac{1}{2\sigma_{\min} (G)^2} r(\kappa(r) \vee 0 )\delta'(r) -\frac{\xi}{2} \Phi(r) \indic(r<R_1).
\end{align*}
\end{subequations}
So if we set $\tilde{a} = \xi \sigma_{\min}(G)^2$,  then $\delta(r)\le \Phi(r)$ implies that (\ref{eq:driftTerm}) holds for all $r<R_1$.

The remaining work is to find a sufficient condition under which (\ref{eq:driftTerm}) holds when $r \ge R_1$.

Recall that we assume that there exists $0<R_0$, such that $k(r) <0$ for all $r\ge R_0$. So, if we choose $R_1 > R_0$, we have for all $r\ge R_1$ that $\varphi(r) = \varphi(R_0)$. By definition, $g(r) = \frac{1}{2}$ for all $r\ge R_1$, and so we must also have $\delta'(r) = \frac{1}{2} \varphi(R_0)$.

Therefore, for $r\ge R_1$, (\ref{eq:driftTerm}) becomes
\begin{align*}
\label{driftInft}
\frac{\tilde{a}}{2 \sigma_{\min}(G)^2} \delta(r) + \frac{\kappa(r) r}{2 \sigma_{\min}(G)^2} \frac{1}{2} \varphi(R_0) \le 0.
\end{align*}



So, a sufficient condition for (\ref{eq:driftTerm}) to hold when $r \ge R_1$ is given by:
\begin{subequations}
\label{eq:sufficientarguement}
\begin{align}
&\frac{\tilde a \delta(r)}{2 \sigma_{\min}(G)^2} + \frac{\kappa(r)r}{2 \sigma_{\min}(G)^2} \frac{1}{2} \varphi(R_0) \le 0 \\
\iff & \tilde a \delta(r) + \kappa(r)r \frac{1}{2} \varphi(R_0) \le 0 \\
\iff & \kappa(r)r \frac{1}{2} \varphi(R_0) \le -\tilde a \delta(r) \\
\iff & \kappa(r)r \frac{1}{2} \varphi(R_0) \le -\xi \sigma_{min}(G)^2 \delta(r) \\
\iff  & \kappa(r)r \frac{1}{2} \varphi(R_0) \le -\frac{\sigma_{min}(G)^2 }{\int_0^{R_1} \Phi(s)\varphi(s)^{-1} ds}\delta(r)  
\label{eq:sufficient1}\\
\impliedby & \kappa(r)r \frac{1}{2} \varphi(R_0) \le -\frac{\sigma_{min}(G)^2 }{(R_1-R_0)\Phi(R_1) \varphi(R_0)^{-1} /2} \delta(r) \label{eq:sufficient2}\\
\impliedby  & \kappa(r)r \frac{1}{2} \varphi(R_0) \le -\frac{\sigma_{min}(G)^2 }{(R_1-R_0)\Phi(R_1) \varphi(R_0)^{-1} /2} r \label{eq:sufficient3}\\
\iff & \kappa(r) \le -\frac{4 \sigma_{min}(G)^2 }{(R_1-R_0)\Phi(R_1) } \\
\iff & (R_1-R_0)\Phi(R_1)   \ge -\frac{4 \sigma_{min}(G)^2 }{\kappa(r)} \label{eq:sufficient4}\\
\impliedby & (R_1-R_0)R_1 e^{-h(R_0)}   \ge -\frac{4 \sigma_{min}(G)^2 }{\kappa(r)} \label{eq:sufficient5} \\
\impliedby & (R_1-R_0)R_1 e^{-h(R_0)}   \ge -\frac{4 \sigma_{min}(G)^2 }{\bar \kappa} \label{eq:sufficient6}
\end{align}
\end{subequations}
Note
(\ref{eq:sufficient1}) is implied by (\ref{eq:sufficient2}) because 
for $r>R_0$, $\varphi(r) = \varphi(R_0)$, therefore, $\Phi(r) = \Phi(R_0) + \varphi(R_0)(r-R_0)$ which gives
\begin{align}
\nonumber
\int_0^{R_1} \Phi(s)\varphi(s)^{-1} ds & \ge \int_{R_0}^{R_1}\Phi(s)\varphi(s)^{-1} ds \\ 
\nonumber
&= \int_{R_0}^{R_1} \left( \Phi(R_0) +\varphi(R_0)(s-R_0) \right) \varphi(R_0)^{-1} ds \\
\nonumber
 &= \Phi(R_0)\varphi(R_0)^{-1}(R_1-R_0) + \frac{(R_1-R_0)^2}{2} \\
 \nonumber
 & \ge \frac{\Phi(R_0)\varphi(R_0)^{-1}(R_1-R_0)}{2} + \frac{(R_1-R_0)^2}{2}\\
 \nonumber
 &= (R_1-R_0) \left( \Phi(R_0) + (R_1-R_0)\varphi(R_0)\right) \varphi(R_0)^{-1}/2\\
 &= (R_1-R_0)\Phi(R_1) \varphi(R_0)^{-1} /2.
 \label{eq:xiInverseBound}
\end{align}

Also, (\ref{eq:sufficient2}) is implied by (\ref{eq:sufficient3}) because $\delta(r) < r$.

From (\ref{eq:sufficient4}) to (\ref{eq:sufficient5}), we use:
\begin{align}
\label{eq:PhiBound}
\nonumber
\Phi(R_1) &= \int_0^{R_1} \varphi(s) ds\\
\nonumber
&= \int_0^{R_1} e^{-h(s)}ds \\
\nonumber
&\ge  \int_0^{R_1} e^{-h(R_0)}ds \\
&= R_1 e^{-h(R_0)}.
\end{align}
The implication (\ref{eq:sufficient6}) $\implies$ 
(\ref{eq:sufficient5}) arises because of the assumption that $ \kappa(r) \le \bar \kappa <0$ for all $r>R_0$.

Therefore,  (\ref{eq:driftTerm}) will hold all $r\ge R_1$, as long as $R_1$ satisfies (\ref{eq:sufficient6}). The smallest such $R_1$ is given by
\begin{equation}
\label{R_1}
R_1 = \frac{R_0}{2} + \frac{1}{2}\sqrt{R_0^2 - \frac{16 \sigma_{min}(G)^2e^{h(R_0)}}{\bar \kappa}} > R_0.
\end{equation} 
\hfill$\blacksquare$

We choose our reflection term as $(I - 2\bu_t \bu_t^\top \indic (t<\btau)) G d\bw_t$, while \cite{eberle2016reflection} uses $G(I - 2\be_t \be_t^\top \indic (t<\btau)) d\bw_t$, with  $\be_t = \frac{G^{-1}(\bx_t^1-\bx_t^2)}{\|G^{-1}(\bx_t^1-\bx_t^2)\|}$. Our form of the reflection term leads to mild simplification of some  formulas. 

Now we specialize the result from the previous theorem to the specific case of this chapter:

\begin{corollary}
 \label{cor:contraction}
{\it
 If $\bx_t^1$ and $\bx_t^2$ are two solutions to \eqref{eq:AvecontinuousProjectedLangevin},
then for all $0\le s\le t$, their laws satisfy 
  $$       
  W_{\delta}(\cL(\bx_t^1),\cL(\bx_t^2))\le e^{-\tilde a (t-s)} W_{\delta}(\cL(\bx_s^1),\cL(\bx_s^2))
  $$
  where $\tilde a = \xi \frac{2\eta}{\beta}$, $R_0=R$, and
  $R_1 = \frac{R}{2} +\frac{1}{2} \sqrt{R^2 + \frac{32}{\mu
      \beta}e^{\frac{\beta \ell R^2}{8}}}$ in the construction of
  $\delta$.
}
\end{corollary}

\paragraph{Proof}
We can see that \eqref{eq:AvecontinuousProjectedLangevin} is a special case of \eqref{eq:diffX} with
  \begin{align*}
H(x) &= -\eta \nabla_x \bar f(x) \\
G &= \sqrt{\frac{2\eta}{\beta}}I .
\end{align*}

Since we assume that $\bar f$ is $\ell$-Lipschitz and convex outside a ball with radius $R$, we have that \eqref{eq:oneSided} holds with $\kappa(s)=\eta \ell$ for $0\le s<R$ and $\kappa(s) = - \eta \mu$ for $s\ge  R$. Therefore, we can pick $R_0 = R$ to construct the metric \eqref{eq:deltaDef}.

Now, $\sigma_{\min}(G)^2 =\frac{2\eta}{\beta}$ implies that $\tilde a = \xi \frac{2\eta}{\beta}$. Furthermore, the choice of $\kappa(r)$ implies that $h(R_0)=h(R) = \frac{\beta \ell R^2}{8}$.

The choice of $\kappa(r)$ also implies that $\bar\kappa = -\eta \mu$. Thus, the form of $R_1$ is given by plugging terms into \eqref{R_1}.
\hfill$\blacksquare$

%
%

\begin{corollary}
\label{cor:contractionW1}
{\it
If $\bx_t^1$ and $\bx_t^2$ are two solutions to \eqref{eq:AvecontinuousProjectedLangevin},
then for all $0\le s\le t$, their laws satisfy 
  $$
  W_{1}(\cL(\bx_t^1),\cL(\bx_t^2))\le 2 \varphi(R)^{-1}e^{-\tilde a (t-s)} W_{1}(\cL(\bx_s^1),\cL(\bx_s^2)).
  $$
}
\end{corollary}

\paragraph{Proof}
From the special constructed of $\delta$, we that $\delta'(r)$ is monotonically decreasing, and also $\delta'(r)=\delta(R_1)$ for all $r\ge R_1$.  Furthermore, $\delta(r)=\int_0^r \delta'(s) ds \ge \delta'(r) \int_0^r ds = r\delta'(r)$. Thus, for all $r\ge 0$, the following bounds hold:
$$\delta'(R_1)r \le \delta'(r)r \le \delta(r) \le  r.$$

These bounds are now used to relate the $W_{\delta}$ and $W_1$ distances:
\begin{align}
  \label{eq:W1Upper}
\delta'(R_1) W_1(\cL(\bx_t^1),\cL(\bx_t^2))\le W_{\delta}(\cL(\bx_t^1),\cL(\bx_t^2)) 
\le W_1(\cL(\bx_t),\cL(\by_t)).
\end{align}
In particular, 
\begin{align}
\label{eq: deltaR1}
\delta'(R_1) = \varphi(R_1)g(R_1) = \frac{1}{2} \varphi(R).
\end{align}

Plugging (\ref{eq: deltaR1}) into the first inequality of (\ref{eq:W1Upper}) gives
\begin{align}
W_1(\cL(\bx_t^1),\cL(\bx_t^2))\le 2 \varphi(R)^{-1} W_{\delta}(\cL(\bx_t^1),\cL(\bx_t^2)).
\end{align}
And combining with Corollary \ref{cor:contraction} gives 
\begin{align}
W_1(\cL(\bx_t^1),\cL(\bx_t^2))\le 2 \varphi(R)^{-1} e^{-\tilde a (t-s)} W_{\delta}(\cL(\bx_s^1),\cL(\bx_s^2)). 
\end{align}

Finally, utilizing the second inequality of \eqref{eq:W1Upper} gives the desired result.
\hfill$\blacksquare$

\subsection{Proof of Lemma~\ref{lem:convergeToStationary}}

\label{ss:proofLemmaconvergeToStationary}

In Lemma~\ref{lem:gibbs} of Appendix~\ref{sec:gibbs}, we showed that the Gibbs distribution, $\pi_{\beta \bar f}$, defined in (\ref{eq:gibbs}) is invariant for the dynamics of $\bx_t^C$. Thus, setting $\cL(\bx_t^1)=\cL(\bx_t^C)$ and $\cL(\bx_t^2)=\pi_{\beta\bar f}$ in Corollary ~\ref{cor:contractionW1} gives
\begin{equation}
  \label{eq:convergeW1}
  W_{1}(\cL(\bx_t^C),\pi_{\beta \bar f})\le 2 \varphi(R)^{-1} e^{-\tilde a t} W_{1}(\cL(\bx_0^C),\pi_{\beta \bar f}).
\end{equation}


Let $\by$ be distributed according to $\pi_{\beta \bar f}$. For any joint distribution over $(\bx_0^C,\by)$ whose marginals are $\cL(\bx_0^C)$ and $\pi_{\beta \bar f}$, we  have that
\begin{align}
  \nonumber
  W_{1}(\cL(\bx_0^C),\pi_{\beta \bar f})
  \nonumber
  &\le 
  \nonumber
    \bbE[ \|\bx_0^C -\by \| ] \\
    \nonumber
&\le \sqrt{\bbE[ \|\bx_0^C -\by \|^2 ]}\\
\nonumber
&\le \sqrt{\bbE[ 2\|\bx_0^C\|^2 +2\|\by \|^2 ]}\\
\nonumber
&= \sqrt{2\bbE[ \|\bx_0^C\|^2 ] +2\bbE[ \|\by \|^2 ]}\\
\nonumber
&\le \sqrt{ 2\varsigma  + 2\left(\varsigma+ \frac{1}{\mu} c_{\ref{LyapunovConst}}\right)}\\
&\le  \sqrt{\frac{2}{\mu} c_{\ref{LyapunovConst}}} + 2 \sqrt{\varsigma}.
  \label{eq:WrhoBound}
\end{align}

The second to last inequality uses Lemma~\ref{lem:continuousBound}.


Combining \eqref{eq:convergeW1}, \eqref{eq:WrhoBound} shows that
\begin{equation*}
  W_1(\cL(\bx_t^C),\pi_{\beta \bar f}) \le 
  2 \varphi(R)^{-1} e^{-\tilde a t}   \left(   \sqrt{\frac{2}{\mu} c_{\ref{LyapunovConst}}} +  2\sqrt{\varsigma}\right).
\end{equation*}
Thus, the lemma is proved, and the constants are given by:
\begin{subequations}
  \label{eq:contractionConstants}
\begin{align}
a &=  \frac{2\xi}{\beta}\\
c_{\ref{contraction_const1}} &=  \contractionConstOneVal  \\
  c_{\ref{contraction_const2}} &= \contractionConstTwoVal
\end{align}
where $\xi$ is given in \eqref{eq:xi}.
\end{subequations}
\hfill$\blacksquare$

\section{Proofs of Averaging Lemmas}
\label{app:aveLemmas}

\paragraph{Proof of Lemma~\ref{lem:MeanBetween1}}
  Non-expansiveness of the projection and the definitions of $\bx_t^{M,s}$ and  $\bx_t^{B,s}$ show that:
  \begin{align}
    \nonumber
    \MoveEqLeft
    \|\bx_{t+1}^{M,s}-\bx_{t+1}^{B,s}\|^2
   \\ 
    \nonumber
    &  \le
      \left\|
      \bx_t^{M,s}-\bx_t^{B,s} +\eta \left(
      \bbE[ \nabla_x f(\bx_t^{M,s},\bz_t) | \cF_{t-s-1}\lor \cG_t ] -
      \bbE[ \nabla_x f(\bx_t^{M,s},\bz_t) | \cF_{t-s} \lor \cG_t]
      \right)
      \right\|^2 \\
    \nonumber
    &= \|\bx_t^{M,s}-\bx_t^{B,s}\|^2 
     +
      2\eta \left( \bx_t^{M,s}-\bx_t^{B,s}\right)^\top \\ \nonumber
      & \quad{} \left(
      \bbE[ \nabla_x f(\bx_t^{M,s},\bz_t) | \cF_{t-s-1} \lor \cG_t]   -
      \bbE[ \nabla_x f(\bx_t^{M,s},\bz_t) | \cF_{t-s} \lor \cG_t ]
      \right)  \\ 
      &\quad{} \quad{} + \eta^2 \left\|\bbE[ \nabla_x f(\bx_t^{M,s},\bz_t) | \cF_{t-s-1}\lor \cG_t ] 
    -
      \bbE[ \nabla_x f(\bx_t^{M,s},\bz_t) | \cF_{t-s}\lor \cG_t ] \right\|^2.
      \label{eq:meanBetweenExpand}
  \end{align}

 We will show that the second term on the right of (\ref{eq:meanBetweenExpand}) has mean zero, and then we will bound the mean of the third term on the right of (\ref{eq:meanBetweenExpand}).  

  By construction, we have that $\bx_t^{M,s}$ is $\cF_{t-s-1}\lor \cG_{t}$-measurable, while $\bx_t^{B,s}$ is $\cF_{t-s-2}\lor \cG_{t}$-measurable. Thus, the only part of the second term on the right of  (\ref{eq:meanBetweenExpand}) which is not $\cF_{t-s-1}\lor \cG_t$-measurable is $\bbE[ \nabla_x f(\bx_t^{M,s},\bz_t) | \cF_{t-s} \lor \cG_t ]$.
  Therefore, the tower-property gives:
  \begin{align*}
    \MoveEqLeft
    \bbE\left[
\left( \bx_t^{M,s}-\bx_t^{B,s}\right)^\top  \left(
      \bbE[ \nabla_x f(\bx_t^{M,s},\bz_t) | \cF_{t-s-1}\lor \cG_t ]  -
      \bbE[ \nabla_x f(\bx_t^{M,s},\bz_t) | \cF_{t-s}\lor \cG_t ]
    \right) \right] \\
    &=
\bbE\left[
      \left( \bx_t^{M,s}-\bx_t^{B,s}\right)^\top \left(
      \bbE[ \nabla_x f(\bx_t^{M,s},\bz_t) | \cF_{t-s-1}\lor \cG_t ]  \right. \right. \\
      & \left. \left. \quad \quad \quad \quad\quad \quad-
      \bbE\left[\bbE[ \nabla_x f(\bx_t^{M,s},\bz_t) | \cF_{t-s}\lor \cG_t ]
      \right)\middle | \cF_{t-s-1}\lor \cG_t \right] \right] \\
    &=0.
  \end{align*}

  Now we focus on bounding the mean of the third term on the right of (\ref{eq:meanBetweenExpand}). Recall that $\bx_t^{M,s}$ is $\cF_{t-s-1}\lor \cG_t$-measurable. Furthermore, since $\cF_{t-s}^+$ is independent of $\cF_{t-s}\lor \cG_t$, it must also be independent of $\cF_{t-s-1}\lor \cG_t$ because $\cF_{t-s-1}\subset \cF_{t-s}$. It follows that
  \begin{align*}
\bbE[\nabla_x f(\bx_t^{M,s},\bbE[\bz_t|\cF_{t-s}^+]) | \cF_{t-s}\lor \cG_t] =  \bbE[\nabla_x f(\bx_t^{M,s},\bbE[\bz_t|\cF_{t-s}^+]) | \cF_{t-s-1}\lor \cG_t].
  \end{align*}

  Thus, adding and subtracting $\bbE\left[\nabla_x f(\bx_t^{M,s},\bbE[\bz_t|\cF_{t-s}^+])\middle|\cF_{t-s}\lor \cG_t \right]$ gives
  \begin{align}
    \nonumber
    \MoveEqLeft[0]
    \left\|\bbE[ \nabla_x f(\bx_t^{M,s},\bz_t) | \cF_{t-s-1}\lor \cG_t ]  -
    \bbE[ \nabla_x f(\bx_t^{M,s},\bz_t) | \cF_{t-s}\lor \cG_t ] \right\|^2 \\
    \nonumber
    &\le 2  \left\|\bbE\left[ \nabla_x f(\bx_t^{M,s},\bz_t)- \nabla_x f(\bx_t^{M,s},\bbE[\bz_t | \cF_{t-s}^+] )  \middle| \cF_{t-s-1}\lor \cG_t \right] \right\|^2 \\
    \label{eq:conditionalSplit}
    &\quad \quad + 2 
      \left\|\bbE\left[ \nabla_x f(\bx_t^{M,s},\bz_t)  - \nabla_x  f(\bx_t^{M,s},\bbE[\bz_t|\cF_{t-s}^+])
      \middle| \cF_{t-s}\lor \cG_t \right]
      \right\|^2.
  \end{align}
  
  To bound the second term on the right of (\ref{eq:conditionalSplit}), we have
  \begin{align*}
    \MoveEqLeft
    \bbE\left[
\left\|\bbE\left[ \nabla_x f(\bx_t^{M,s},\bz_t)  - \nabla_x  f(\bx_t^{M,s},\bbE[\bz_t|\cF_{t-s}^+])
      \middle| \cF_{t-s}\lor \cG_t \right]
      \right\|^2
    \right]
 \\
    &\overset{\textrm{Jensen}}{\le}
       \bbE\left[   \left\|\nabla_x f(\bx_t^{M,s},\bz_t)  -
\nabla_x f(\bx_t^{M,s},\bbE[\bz_t|\cF_{t-s}^+])
      \right\|^2 \right]  \\
    &\overset{\textrm{Lipschitz}}{\le} \ell^2 \bbE\left[\|
      \bz_t - \bbE[\bz_t|\cF_{t-s}^+\|^2
      \right] \\
    &\le \ell^2 \psi_2(s,\bz)^2.
  \end{align*}
  Here  $\psi_2(s,\bz)$ was defined in \ref{condition:mixing}.

  The first term on the right  of (\ref{eq:conditionalSplit}) is bounded by analogous calculations with $\cF_{t-s-1}$ used in place of $\cF_{t-s}$, and gives rise to the same bound of $\ell^2 \psi(s,\bz)^2$.

  Plugging these bounds into (\ref{eq:meanBetweenExpand}) shows that 
  \begin{equation}
    \label{eq:meanBetweenAve}
    \bbE\left[
    \|\bx_{t+1}^{M,s}-\bx_{t+1}^{B,s}\|^2
  \right]
  \le     \bbE\left[
    \|\bx_{t}^{M,s}-\bx_{t}^{B,s}\|^2
  \right]
  +4\eta^2 \ell^2 \psi_2(s,\bz)^2.
  \end{equation}

  Iterating \eqref{eq:meanBetweenAve} $t$ times and using the fact that $\bx_0^{B,s}=\bx_0^{M,s}$, shows that
  \begin{equation*}
    \bbE\left[\|\bx_t^{M,s}-\bx_t^{B,s}\|^2 \right] \le 4\eta^2 t \ell^2 \psi_2(s,\bz)^2.   
  \end{equation*}
  
 Using the fact that $$\bbE[\|\bx_t^{M,s}-\bx_t^{B,s}\|]\le \sqrt{\bbE\left[\|\bx_t^{M,s}-\bx_t^{B,s}\|^2 \right]}$$ gives the result. 
\hfill$\blacksquare$


\paragraph{Proof of Lemma~\ref{lem:MeanBetween2}}
Non-expansiveness of the projection and the definitions of $\bx_t^{B,s}$ and  $\bx_t^{M,s+1}$, shows that
  \begin{multline}
    \nonumber
    \|\bx_{t+1}^{B,s}-\bx_{t+1}^{M,s+1}\|
    \\
    \nonumber
    \le
      \left\|\bx_{t}^{B,s}-\bx_t^{M,s+1}+\eta \left( \bbE[ \nabla_x f(\bx_t^{M,s+1},\bz_t) | \cF_{t-s-1} \lor \cG_t ] 
      - \bbE[ \nabla_x f(\bx_t^{M,s},\bz_t) | \cF_{t-s-1} \lor \cG_t ]
      \right)
    \right\|.
    \end{multline}
Let $\|\bx\|_2=\sqrt{\bbE[\|\bx\|^2]}$ denote the $2$-norm over random vectors. The triangle inequality then implies that 
\begin{align}
\nonumber
  \hspace{-10pt}
  \nonumber
      &\left\|\bx_{t}^{B,s}-\bx_t^{M,s+1}+\eta \left( \bbE[ \nabla_x f(\bx_t^{M,s+1},\bz_t) | \cF_{t-s-1} \lor \cG_t ] - \bbE[ \nabla_x f(\bx_t^{M,s},\bz_t) | \cF_{t-s-1} \lor \cG_t ]
      \right)
    \right\|_2  \\ 
     &\le
       \left\|\bx_{t}^{B,s}-\bx_t^{M,s+1}\right\|_2
       +\eta \left\|\bbE[ \nabla_x f(\bx_t^{M,s+1},\bz_t) -\nabla_x f(\bx_t^{M,s},\bz_t)  | \cF_{t-s-1} \lor \cG_t ]
    \right\|_2.
             \label{eq:twoNormSplit}
  \end{align}

  For any random vector, $\bx$, and any $\sigma$-algebra, $\cF$, Jensen's inequality followed by the tower property implies that $\bbE[\|\bbE[\bx|\cF]\|^2]\le \bbE[\|\bx\|^2]$. Applying this fact to the second term on the right of (\ref{eq:twoNormSplit}) and then using the Lipschitz property shows that 
  \begin{align*}
    \left\|\bbE[ \nabla_x f(\bx_t^{M,s+1},\bz_t) -\nabla_x f(\bx_t^{M,s},\bz_t)  | \cF_{t-s-1} \lor \cG_t ]
    \right\|_2
    \le \ell \|\bx_t^{M,s+1}-\bx_t^{M,s}\|_2. 
  \end{align*}

  Plugging this bound into (\ref{eq:twoNormSplit}) then adding and subtracting $\bx_t^{B,s}$ gives:
  \begin{align}
    \nonumber
    \MoveEqLeft[0]
    \|\bx_{t+1}^{B,s}-\bx_{t+1}^{M,s+1}\|_2
    \\
    \nonumber
    &\le \|\bx_{t}^{B,s}-\bx_t^{M,s+1}\|_2+\eta \ell \|\bx_t^{M,s+1}-\bx_t^{M,s}\|_2 \\
    \nonumber
    &\le \|\bx_{t}^{B,s}-\bx_t^{M,s+1}\|_2+\eta \ell \|\bx_t^{M,s+1}-\bx_t^{B,s}\|_2 + \eta \ell \|\bx_t^{B,s}-\bx_t^{M,s}\|_2
    \\
    &= (1+\eta\ell) \|\bx_{t}^{B,s}-\bx_t^{M,s+1}\|_2 + \eta \ell \|\bx_t^{B,s}-\bx_t^{M,s}\|_2.  \nonumber
  \end{align}
  
  Using the fact that $\bx_0^{B,s}=\bx_0^{M,s+1}$ and iterating this inequality shows that:
  \begin{align*}
   & \|\bx_t^{B,s}-\bx_t^{M,s+1}\|_2 \\
   &\le \eta \ell \sum_{k=0}^{t-1}(1+\eta \ell)^{k} \|\bx_{t-k}^{B,s}-\bx_{t-k}^{M,s}\|_2\\
                                        &\overset{\textrm{Lemma~\ref{lem:MeanBetween1}}}{\le}  \left(2\ell \psi_2(s,\bz) \eta \sqrt{t}\right) \eta \ell \sum_{k=0}^{t-1}(1+\eta\ell)^k\\
    &=
\left(2\ell \psi_2(s,\bz) \eta \sqrt{t}\right) \left((1+\eta \ell)^t-1\right) \\
    &\le
\left(2\ell \psi_2(s,\bz) \eta \sqrt{t}\right)  \left(e^{\eta t \ell}-1\right).
  \end{align*}
  The final inequality follows by taking logarithms and using the fact that $\log(1+\eta \ell)\le \eta \ell$. 

\hfill$\blacksquare$


\section{Discretization Bounds}
\label{app:disBounds}
\paragraph{Proof of Lemma~\ref{lem:C2D}} 
Recall that $\by_t^D= \by_{\floor{t}}^C$ and so for all $k \in \bbN$, $\by_k^D= \by_{k}^C$. 
By the construction of Skorokhod solutions to the process $\bx_t^C$ and $\bx_t^D$, and 
using Theorem $\ref{thm:skorokhodConst}$, we have for all $  k \in \bbN$
\begin{align*}
	\left\|\bx_k^C - \bx_k^D \right\| 
	\le (c_{\ref{diamBound}}+1) \sup_{0 \le s \le k } \left\| \by_s^C - \by_{\lfloor s \rfloor}^C \right\|.
\end{align*}
Since
\begin{align*}
\by_t^C = \bx_0^C - \eta \int_0^t \nabla_x \bar{f}(\bx_s^C) ds + \sqrt{\frac{2 \eta}{\beta} } \bw_t,
\end{align*}
the triangle inequality implies that
\begin{align*}
	\left\|\bx_k^C - \bx_k^D \right\|  
	&\le 
	(c_{\ref{diamBound}}+1) \eta \sup_{s \in [0,k]} \left\| \int_{\lfloor s \rfloor}^s \nabla_x \bar{f}(\bx_{\tau}^C) d\tau \right\| 
	+ (c_{\ref{diamBound}}+1) \sqrt{\frac{2 \eta}{\beta} } \sup_{s \in [0,k]} \left\|  \bw_s - \bw_{\lfloor s \rfloor}\right\|.
\end{align*}
$\bbE\left[  \sup_{s \in [0,k]} \left\|  \bw_s - \bw_{\lfloor s \rfloor}\right\|\right]$ is upper bounded by $2n\sqrt{\log(4k)}$. See  Lemma 9 in \cite{lamperski2021projected}. So, the remaining work is to bound the first term on the right.
%

Take the expectation of the first term, we have
\begin{align*}
\label{eq:FirstSupremeBound}
	&\bbE\left[ \sup_{s \in [0,k]}\left\| \int_{\lfloor s \rfloor}^s \nabla_x \bar{f}(\bx_{\tau}^C) d\tau \right\|\right]\\
	&= \bbE\left[ \max_{i=0,\cdots, k-1}\sup_{s \in [i,i+1]}\left\| \int_i^s \nabla_x \bar{f}(\bx_{\tau}^C) d\tau \right\|\right]\\
	&\le \bbE\left[ \left( \sum_{i=0}^{k-1}\left(\sup_{s \in [i,i+1]}\left\| \int_i^s \nabla_x \bar{f}(\bx_{\tau}^C) d\tau \right\|\right)^2 \right)^{1/2}\right]\\
	&\overset{\textrm{Jensen}}{\le} 
	\left( \bbE\left[  \sum_{i=0}^{k-1}\left(\sup_{s \in [i,i+1]}\left\| \int_i^s \nabla_x \bar{f}(\bx_{\tau}^C) d\tau \right\|\right)^2 \right]\right)^{1/2}\\
	&\overset{}{=} 
	\left(   \sum_{i=0}^{k-1}\bbE\left[\left(\sup_{s \in [i,i+1]}\left\| \int_i^s \nabla_x \bar{f}(\bx_{\tau}^C) d\tau \right\|\right)^2 \right]\right)^{1/2}.
\end{align*}
So we want to upper bound the supremum  inside the expectation operation.

We can show for all $ s \in [0,k]$,
\begin{align*}
	\left\| \int_{\lfloor s \rfloor}^s \nabla_x \bar{f}(\bx_{\tau}^C) d\tau \right\|
	&\overset{\textrm{triangle inequality}}{\le}
	\int_{\lfloor s \rfloor}^s \left\| \nabla_x \bar{f}(\bx_{\tau}) \right\| d\tau \\
	&\le  \int_{\lfloor s \rfloor}^{\lfloor s \rfloor+1} \left\| \nabla_x \bar{f}(\bx_{\tau}^C) \right\| d\tau \\
	&\overset{\textrm{Jensen}}{\le} \left( \int_{\lfloor s \rfloor}^{\lfloor s \rfloor+1} \| \nabla_x \bar{f}(\bx_{\tau}^C) \|^2 d\tau \right)^{1/2}.
\end{align*}

Therefore, 
\begin{align*}
	 \bbE\left[ \sup_{s \in [0,k]}\left\| \int_{\lfloor s \rfloor}^s \nabla_x \bar{f}(\bx_{\tau}^C) d\tau \right\|\right]
	&{\le} 
	\left(   \sum_{i=0}^{k-1}\bbE\left[\int_{i}^{i+1} \| \nabla_x \bar{f}(\bx_{\tau}^C) \|^2 d\tau \right]\right)^{1/2}\\
	&\overset{\textrm{Fubini}}{=}
	\left(   \sum_{i=0}^{k-1}\int_{i}^{i+1} \bbE\left[\| \nabla_x \bar{f}(\bx_{\tau}^C) \|^2 \right]d\tau \right)^{1/2}.
\end{align*}

Here, we can see it suffices to bound $\bbE\left[  \| \nabla_x \bar{f}(\bx_{t}) \|^2 \right]$.

We have assumed that $0 \in \cK$, and so we have
\begin{align*}
	\left\| \nabla_x \bar{f}(\bx_{t}^C) \right\|^2 
	&= \left\| \nabla_x \bar{f}(\bx_{t}^C) - \nabla_x \bar{f}(0) + \nabla_x \bar{f}(0)\right\|^2 \\
	&\le 2\left\| \nabla_x \bar{f}(\bx_{t}^C) - \nabla_x \bar{f}(0)\right\|^2 + 2  \left\| \nabla_x \bar{f}(0)\right\|^2 \\
	&\le 2\ell^2\left\| \bx_{t}^C  \right\|^2 + 2  \left\| \nabla_x \bar{f}(0) \right\|^2.
\end{align*}

Plugging in the bound from Lemma~\ref{lem:continuousBound} shows that 
\begin{align*}
	\bbE\left[  \| \nabla_x \bar{f}(\bx_{t}^C) \|^2 \right] &\le \bbE\left[ 2\ell^2 \| \bx_{t}^C\|^2 + 2  \| \nabla_x \bar{f}(0)\|^2\right]\\
	&= 2 \ell^2 \bbE\left[ \| \bx_{t}^C\|^2 \right]+ 2  \| \nabla_x \bar{f}(0)\|^2\\
	&\le 2\ell^2 \left( \varsigma  +\frac{1}{\mu} c_{\ref{LyapunovConst}} \right) + 2  \| \nabla_x \bar{f}(0)\|^2.
\end{align*}


Therefore, we have 
\begin{align*}
	\bbE\left[ \sup_{s \in [0,k]}\left\| \int_{\lfloor s \rfloor}^s \nabla_x \bar{f}(\bx_{\tau}^C) d\tau \right\|\right]
	&{\le}
	\left(   \sum_{i=0}^{k-1}\int_{i}^{i+1} \bbE\left[\| \nabla_x \bar{f}(\bx_{\tau}^C) \|^2 \right]d\tau \right)^{1/2}\\
	&\le \sqrt{2\ell^2 \left(\varsigma+\frac{1}{\mu} c_{\ref{LyapunovConst}} \right) + 2  \| \nabla_x \bar{f}(0)\|^2 } \sqrt{k} \\
	&\le \left(\sqrt{\frac{2}{\mu}\ell^2 c_{\ref{LyapunovConst}}  + 2 \| \nabla_x \bar{f}(0)\|^2} + \sqrt{2 \ell^2} \sqrt{\varsigma}\right) \sqrt{k}.
\end{align*}

Setting
\begin{align*}
c_{\ref{BoundCtoD1}} &= \BoundCtoDOneVal\\
 c_{\ref{BoundCtoD2}} &= \BoundCtoDTwoVal \\
  c_{\ref{BoundCtoD3}} &= \BoundCtoDThreeVal 
\end{align*}
 where
 $c_{\ref{LyapunovConst}}$ is defined in Lemma~\ref{lem:continuousBound} and $c_{\ref{diamBound}}$ is defined in Theorem~\ref{thm:skorokhodConst}
and combining the bound on the second supreme term gives the desired result.
\hfill$\blacksquare$

\paragraph{Proof of Lemma~\ref{lem:M2D}} 

The argument of bounding $\bx_t^M$ and $\bx_t^D$ closely follows the proof of Lemma 10 in \citep{lamperski2021projected}.
Recall that $\bx_t^M$ is a discretized process and $\bx_t^M = \bx_{\floor{t}}^M$. We also have $\bx_t^M = \cS(\cD(\by_t^M))$, where $\by_t^M$ is defined by
\begin{align*}
 \by_t^M = \bx_0^M - \eta \int_0^t \nabla \bar{f} (\bx_{\floor{s}}^M) ds + \sqrt{\frac{2 \eta}{\beta}} \bw_t.
\end{align*}

The intermediate process $\bx_t^D$ satisfies $\bx_t^D = \cS(\cD(\by_t^C))$, where 
\begin{align*}
 \by_t^C = \bx_0^C - \eta \int_0^t \nabla \bar{f} (\bx_s^C) ds + \sqrt{\frac{2 \eta}{\beta}} \bw_t.
\end{align*}

So in particular,
\begin{align*}
	\bx_{k+1}^M &= \Pi_{\cK} \left(\bx_k^M + \by_{k+1}^M - \by_k^M\right) \\
	&= \Pi_{\cK} \left(\bx_k^M -\eta \nabla \bar{f} (\bx_{k}^M)  + \sqrt{\frac{2 \eta}{\beta}} (\bw_{k+1}- \bw_{k}) \right)\\
	\bx_{k+1}^D &= \Pi_{\cK} \left(\bx_k^D + \by_{k+1}^C - \by_k^C \right) \\
	&= \Pi_{\cK} \left(\bx_k^D -\eta  \int_{k}^{k+1} \nabla \bar{f} (\bx_{s}^C) ds + \sqrt{\frac{2 \eta}{\beta}} (\bw_{k+1}- \bw_{k})\right).
\end{align*}

Define a difference process $$\brho_t = \left( \bx_t^M + \by_t^M - \by_{\floor{t}}^M \right) - \left( \bx_t^D + \by_t^C - \by_{\floor{t}}^C \right).$$

Note that at integers
$k \in \bbN$, $\brho_k =\bx_k^M - \bx_k^D$ and for $t \in [k, k+1)$, we have
$$
\brho_t =\left(\bx_k^M-\by_k^M - \bx_k^D + \by_k^D\right) + \by_t^M - \by_t^C.
$$

It follows that
\begin{align*}
	d \brho_t = d(\by_t^M - \by_t^C) = \eta \left(\nabla \bar{f}(\bx_t^C) - \nabla \bar{f}(\bx_t^M)\right)
\end{align*}

By construction, $\brho_t$ is a continuous bounded variation process on the interval $[k, k+1)$. Thus, when $\brho_t \neq 0 $, we can calculate $d\|\brho_t\|$ using the chain rule.
\begin{align*}
	d \left\|\brho_t \right\| &\overset{\textrm{chain rule}}{=} \left( \frac{\brho_t}{\left\| \brho_t \right\|} \right)^\top d \brho_t \\
	 &= \left( \frac{\brho_t}{\left\| \brho_t \right\|} \right)^\top \eta \left(  \nabla \bar{f}(\bx_t^C) - \nabla \bar{f}(\bx_t^M)\right) dt\\
	& \overset{\textrm{Cauchy-Schwarz}}{\le} \eta \left\| \nabla \bar{f}(\bx_t^C) - \nabla \bar{f}(\bx_t^M) \right\| dt\\
	& \overset{\textrm{Lipschitz}}{\le} \eta \ell \left\| \bx_t^C - \bx_t^M \right\| dt \\
	& = \eta \ell \left\| \bx_t^C - \bx_t^D + \bx_t^D - \bx_t^M \right\| dt \\
	& \overset{\textrm{triangle}}{\le} \eta \ell \left( \left\| \bx_t^C - \bx_t^D  \right\| + \left\|  \bx_t^D - \bx_t^M \right\| \right) dt.
\end{align*}

To include the case that $\brho_t = 0$, we use the Lemma 19 from \citep{lamperski2021projected}. The analysis is as below:

For $t \in [k,k+1)$,
\begin{align*}
\MoveEqLeft
	\left\| \brho_t \right\| = \left\| \brho_k \right\| + \int_{k}^{t} d \left\|\brho_t \right\|\\
	& =\left\| \brho_k \right\| +
	\lim_{\epsilon \downarrow 0} \int_k^{t} \indic \left( \left\| \brho_s \right\| \ge \epsilon \right)d \left\|\brho_s \right\| \\
	& \overset{}{\le} \left\| \brho_k \right\| 
	 + \lim_{\epsilon \downarrow 0} \int_k^{t} \indic \left( \left\| \brho_s \right\| \ge \epsilon \right) \eta \ell \left( \left\| \bx_s^C - \bx_s^D  \right\| + \left\|  \bx_s^D - \bx_s^M \right\| \right) dt \\
	& = (1+ \eta \ell )\left\| \brho_k \right\| +  \eta \ell\int_k^t  \left( \left\| \bx_s^C - \bx_s^D  \right\| \right)  ds. 
\end{align*}
The second equality follows from Lemma 19 from \cite{lamperski2021projected}.
The last equality holds because that $ \brho_k =  \bx_s^M - \bx_s^D  $, $\forall s \in [k, k+1 )$.

Non-expansiveness of the convex projection implies that 
\begin{align}
	\left\| \brho_k \right\| = \left\| \bx_s^M - \bx_s^D \right\| \le \lim_{t\uparrow k } \left\| \brho_t \right\|.
\end{align}

Letting $t=k+1$ gives
\begin{align*}
	\left\| \brho_{k+1} \right\| \le (1+ \eta \ell )\left\| \brho_k \right\| +  \eta \ell\int_k^{k+1}  \left\| \bx_s^C - \bx_s^D  \right\|  ds. 
\end{align*}

Iterating this inequality, and using the assumption that $\bx_0^M = \bx_0^D$ gives
\begin{align*}
	\left\| \brho_k \right\| \le \sum_{i=0}^{k-1} \eta \ell (1+\eta \ell )^{k-i-1} \int_i^{i+1} \left\| \bx_s^C - \bx_s^D  \right\|  ds.
\end{align*}

Taking expectation, and using Lemma \ref{lem:C2D} gives
\begin{align*}
	\bbE\left[ \left\| \brho_k \right\|\right] &\le \sum_{i=0}^{k-1} \eta \ell (1+\eta \ell )^{k-i-1} \int_i^{i+1} \left( (c_{\ref{BoundCtoD1}} + c_{\ref{BoundCtoD2}} \sqrt{\varsigma} ) \eta \sqrt{s} + c_{\ref{BoundCtoD3}} \sqrt{\eta \log(4s)}  \right) ds \\
	&\le \eta\ell    \left( (c_{\ref{BoundCtoD1}} + c_{\ref{BoundCtoD2}} \sqrt{\varsigma} ) \eta \sqrt{k} + c_{\ref{BoundCtoD3}} \sqrt{\eta \log(4k)}  \right) \sum_{i=0}^{k-1}  (1+\eta \ell )^{k-i-1} \\
	&\le  \left( (c_{\ref{BoundCtoD1}} + c_{\ref{BoundCtoD2}} \sqrt{\varsigma} ) \eta \sqrt{k} + c_{\ref{BoundCtoD3}} \sqrt{\eta \log(4k)}  \right) \left( (1+\eta \ell)^k -1 \right)\\
	&\le  \left( (c_{\ref{BoundCtoD1}} + c_{\ref{BoundCtoD2}} \sqrt{\varsigma} ) \eta \sqrt{k} + c_{\ref{BoundCtoD3}} \sqrt{\eta \log(4k)}  \right) \left( e^{\eta \ell k} -1 \right).
\end{align*}
The last inequality is based on the fact that $(1+\eta \ell)^k \le e^{ \eta \ell k}$ for all $\eta \ell  >0$.

Recall that for all $k \in \bbN$, $\brho_k =\bx_k^M - \bx_k^D$, which gives the desired result.
\hfill$\blacksquare$

\section{Conclusion of the Proof of Lemma~\ref{lem:AtoC}}
\label{app:switching}

This section uses a ``switching'' trick to derive a bound on $W_1(\cL(\bx_k^A),\cL(\bx_k^C))$ that is uniform in time. The essential idea is to utilize a family of processes that switch from the dynamics of $\bx_k^A$ to the dynamics of $\bx_k^C$, and utilize contractivity of the law of $\bx_k^C$ to derive the uniform bounds.  
A similar methodology was utilized in \cite{chau2019stochastic}. 

For $s\ge 0$, 
let $\bx_{s,t}^{A,C}$ be the process such that $\bx_{s,t}^{A,C}=\bx_t^A=\bx_{\floor*{t}}^A$ for $t\le s$ and for $t\ge s$, $\bx_{s,t}^{A,C}$ follows:
$$
  d\bx^{A,C}_{s,t} = -\eta \nabla_x \bar{f} (\bx^{A,C}_{s,t}) dt +
  \sqrt{\frac{2\eta}{\beta}} d\bw_t - \bv_{s,t}^{A,C} d\bmu_s^{A,C}(t).
  $$

  In other words, $\bx_{s,t}^{A,C}$ follows the algorithm for $t\le s$, and then switches to the dynamics of the continuous-time approximation from (\ref{eq:AvecontinuousProjectedLangevin}) at $t= s$.


  Now let $0\le s\le \hat s \le t$ where $s, \hat{s} \in \bbN$, then Corollary~\ref{cor:contractionW1} from Appendix~\ref{sec:contraction} shows that
  \begin{equation}
  \label{eq:switchContraction}
    W_{1}(\cL(\bx_{s,t}^{A,C}),\cL(\bx_{\hat s,t}^{A,C}))\le  2 \varphi(R)^{-1} e^{-\tilde a (t-\hat s)} W_{1}(\cL(\bx_{s,\hat s}^{A,C}),\cL(\bx_{\hat s,\hat s}^{A,C})).
  \end{equation}

%

  By starting the analysis of the processes $\bx^A$ and $\bx^C$ at time $s$, rather than time $0$, Lemma~\ref{lem:AtoCdependent} implies the following bound:
  \begin{align}
  W_{1}(\cL(\bx_{s,\hat s}^{A,C}),\cL(\bx_{\hat s,\hat s}^{A,C})) &= W_1(\cL(\bx_{s,\hat s}^{A,C}),\cL(\bx_{\hat{s}}^{A})) \nonumber\\
    &\le \left(
      \left(c_{\ref{AtoC1}}+c_{\ref{BoundCtoD2}}\sqrt{\bbE[\|\bx_s^{A}\|^2]}\right) \eta \sqrt{\hat{s}-s}+
    c_{\ref{BoundCtoD3}} \sqrt{\eta \log(4(\hat{s}-s))}
    \right)e^{\eta \ell (\hat{s}-s)} \nonumber\\
        \label{eq:basicSwitch}
    &\le
    \left(
      \left(c_{\ref{AtoC1}}+c_{\ref{BoundCtoD2}}\sqrt{\varsigma + c_{\ref{AlgBound}}}\right) \eta \sqrt{\hat{s}-s}+
    c_{\ref{BoundCtoD3}} \sqrt{\eta \log(4(\hat{s}-s))}
    \right)e^{\eta \ell (\hat{s}-s)}.
  \end{align}



The second inequality is based on Lemma~\ref{lem:algBound}.

Let $H=\floor*{1/\eta}$ and $t \in [\hat{k}H, (\hat{k}+1)H)$ where $\hat{k} \in \bbN$, we have $\bx_{0,t}^{A,C} = \bx_{t}^{C}$ and $\bx_{(\hat{k}+1)H,t}^{A,C} = \bx_{t}^{A} = \bx_{\floor*{t}}^{A}$.  Then, the triangle inequality implies that
   \begin{align*}
  W_1(\cL(\bx_{t}^A),\cL(\bx_{t}^C)) \le 
  \sum_{i=0}^{\hat{k}} W_{1}(\cL(\bx_{iH,t}^{A,C}),\cL(\bx_{(i+1)H,t}^{A,C})). 
  \end{align*}

For $i<\hat{k}$, setting $s=iH$, $\hat s = (i+1)H$ in \eqref{eq:switchContraction} gives that
  \begin{align*}
    W_{1}(\cL(\bx_{iH,t}^{A,C}),\cL(\bx_{(i+1)H,t}^{A,C})) &\le 
    2\varphi(R)^{-1} e^{-\tilde a \left(t-(i+1)H\right)} W_{1}(\cL(\bx_{iH,(i+1)H}^{A,C}),\cL(\bx_{(i+1)H,(i+1)H}^{A,C}))\\
    &\le  2\varphi(R)^{-1} e^{-\eta a \left(t-(i+1)H\right)}g(H) \\
    &\le 	2\varphi(R)^{-1} e^{- a \left(\hat k -i-1)/2\right)} g(\eta^{-1})
  \end{align*}
  where 
  \begin{align}
   g(r) = \left(
      \left(c_{\ref{AtoC1}}+c_{\ref{BoundCtoD2}}\sqrt{\varsigma + c_{\ref{AlgBound}}}\right) \eta \sqrt{r}+
    c_{\ref{BoundCtoD3}} \sqrt{\eta \log(4r)}
    \right)e^{\eta \ell r}.
  \end{align}
  The last inequality uses the facts that $1/2 \le \eta H \le 1 $ along with monotonicity of $g$. The lower bound of $\eta H$ arises because $H  \ge \eta^{-1} -1 $ and so $\eta H \ge 1- \eta \ge 1/2$, since $\eta \le 1/2$.

  Thus, the first $\hat k$ terms are bounded by:
  \begin{align*}
  \nonumber
  \sum_{i=0}^{\hat k-1} W_{1}(\cL(\bx_{iH,t}^{A,C}),\cL(\bx_{(i+1)H,t}^{A,C})) &\le \sum_{i=0}^{\hat k-1} 2\varphi(R)^{-1} e^{- a \left(\hat k-i-1)/2\right)} g(\eta^{-1}) \\
  &\le  2\varphi(R)^{-1} \frac{g(\eta^{-1})}{1-e^{-{a}/2}}.
  \end{align*}

  For $ i =\hat{k}$, 
  \begin{align*}
  W_{1}(\cL(\bx_{iH,t}^{A,C}),\cL(\bx_{(i+1)H,t}^{A,C})) &= W_1(\cL(\bx_{\hat k H,t}^{A,C}),\cL(\bx_{t}^{A}))\\
  &\le g(t-\hat k H) \le g(\eta^{-1}).
  \end{align*}
  By triangle inequality, adding all the $\hat k+1$ terms gives 
  \begin{align}
\nonumber
\MoveEqLeft[0]
  W_1(\cL(\bx_t^A),\cL(\bx_t^C))\\
  \nonumber
  &\le g(\eta^{-1}) \left( 1+  \frac{2\varphi(R)^{-1}}{1-e^{-{a}/2}}\right)\\
  &\le \left(
      \left(c_{\ref{AtoC1}}+c_{\ref{BoundCtoD2}}\sqrt{\varsigma + c_{\ref{AlgBound}}}\right) \eta \sqrt{\eta^{-1}}+
    c_{\ref{BoundCtoD3}} \sqrt{\eta \log(4\eta^{-1})}
    \right)e^{\ell} \left( 1+  \frac{2\varphi(R)^{-1}}{1-e^{-{a}/2}}\right)
    .
  \label{eq:AtoCGen}  
  \end{align}

  For $\eta^{-1} \ge 4$, we have $\log(4\eta^{-1}) \le 2 \log(\eta^{-1})$, and also $\log \eta^{-1}>1$. Thus, if $\eta \le 1/4$, then \eqref{eq:AtoCGen} can be further upper bounded by 
   \begin{align*}
    \nonumber
    \MoveEqLeft[0]
  W_1(\cL(\bx_t^A),\cL(\bx_t^C))\\
    &\le \left(
      \left(c_{\ref{AtoC1}}+c_{\ref{BoundCtoD2}}\sqrt{\varsigma + c_{\ref{AlgBound}}}\right) \eta \sqrt{\eta^{-1} \log(\eta^{-1})}+
    c_{\ref{BoundCtoD3}} \sqrt{2\eta \log( \eta^{-1})}
    \right)e^{\ell} \left( 1+  \frac{2\varphi(R)^{-1}}{1-e^{-{a}/2}}\right)\\
    &=\left(c_{\ref{AtoC1}}+c_{\ref{BoundCtoD2}}\sqrt{\varsigma + c_{\ref{AlgBound}}}+ \sqrt{2}c_{\ref{BoundCtoD3}} \right) e^{\ell}\left( 1+  \frac{2\varphi(R)^{-1}}{1-e^{-{a}/2}}\right)\sqrt{\eta \log( \eta^{-1})} \\
    &\le \left(c_{\ref{AtoC1}}+c_{\ref{BoundCtoD2}}\sqrt{ c_{\ref{AlgBound}}}+ \sqrt{2}c_{\ref{BoundCtoD3}}  + c_{\ref{BoundCtoD2}} \sqrt{\varsigma}\right) e^{\ell}\left( 1+  \frac{2\varphi(R)^{-1}}{1-e^{-{a}/2}}\right)\sqrt{\eta \log( \eta^{-1})}.
  \end{align*}
  
   So setting
 \begin{align*}	
c_{\ref{error_polyhedron1}} &= \left(c_{\ref{AtoC1}}+c_{\ref{BoundCtoD2}}\sqrt{c_{\ref{AlgBound}}}+ \sqrt{2} c_{\ref{BoundCtoD3}} \right) e^{\ell}\left( 1+  \frac{2\varphi(R)^{-1}}{1-e^{-{a}/2}}\right) 
\\
c_{\ref{error_polyhedron2}}  &= c_{\ref{BoundCtoD2}} e^{\ell}\left( 1+  \frac{2\varphi(R)^{-1}}{1-e^{-{a}/2}}\right)
 \end{align*}
 completes the proof.
\hfill$\blacksquare$


\section{Bounding the Constants}
\label{app:constants}
In this section, we summarize all the constants in Table \ref{tb:constants}. The second column of the table points to the place where these values are defined or computed. Then we show the simplified bounds of the main constants $c_{\ref{contraction_const1}}, c_{\ref{contraction_const2}}, c_{\ref{error_polyhedron1}}, c_{\ref{error_polyhedron2}},a  $ in Theorem~{\ref{thm:nonconvexLangevin}} explicitly and also discuss their dependencies on state dimension $n$ and parameter $\beta$.

\begin{table}[ht]
  \caption{List of constants}
  \label{tb:constants}
  \centering
  \resizebox{\textwidth}{!}{
  \begin{tabular}{l l}
    \toprule
	Constant & Definition \\
		\midrule
		$a =  \frac{2\xi}{\beta}$ \\
$c_{\ref{contraction_const1}} = \contractionConstOneVal $ \\
$c_{\ref{contraction_const2}} =  \contractionConstTwoVal $
& {Appendix \ref{ss:proofLemmaconvergeToStationary} (Proof of Lemma~\ref{lem:convergeToStationary})} \\
 \midrule

$c_{\ref{error_polyhedron1}} = \errorPolyhedronOneVal$
 \\
$c_{\ref{error_polyhedron2}}  = \errorPolyhedronTwoVal $ & {Appendix \ref{app:switching} (Proof of Lemma~\ref{lem:AtoC})} \\
  \midrule

$
c_{\ref{BoundCtoD1}} = \BoundCtoDOneVal $
\\
 $c_{\ref{BoundCtoD2}} = \BoundCtoDTwoVal $\\
  $c_{\ref{BoundCtoD3}} =  \BoundCtoDThreeVal $
 & {Appendix \ref{app:disBounds} (Proof of Lemma~\ref{lem:C2D}) }  \\ 
   \midrule

$
c_{\ref{AtoC1}} = \AtoCOneVal $
& Section \ref{ss:proofOverviewofLemmaAtoC} (Proof of Lemma \ref{lem:AtoCdependent}) \\ %
 \midrule

$
c_{\ref{diamBound}} = \diamBoundVal $
& Appendix \ref{app:diamProof} (Proof of Lemma~\ref{lem:boundingExistence})\\
  \midrule

$
  c_{\ref{LyapunovConst}}
    = \LyapunovConstVal $ 
& Appendix \ref{app:contBounds} (Proof of Lemma \ref{lem:GeometricDrift})\\ 
	  \midrule

$
c_{\ref{AlgBound}} = \AlgBoundVal  
$ 
& Appendix \ref{app:dis-timeBounds} (Proof of Lemma \ref{lem:algBound}) \\ %
    \bottomrule
  \end{tabular}
  }
\end{table}

\begin{proposition}
\label{prop:mainConstantsBound}
{\it
The constants $c_{\ref{contraction_const2}}$ and $c_{\ref{error_polyhedron2}}$ grow linearly with $n$. The constants $c_{\ref{contraction_const1}}$ and $c_{\ref{error_polyhedron1}}$ have $O(\sqrt{n})$ and $O(n)$ dependencies respectively. So overall, the dimension dependency of convergence guarantee is $O(n)$. Constants $c_{\ref{contraction_const1}}, c_{\ref{contraction_const2}},c_{\ref{error_polyhedron1}}, c_{\ref{error_polyhedron2}}$ all grow exponentially with respect to $\frac{\beta \ell R^2}{2}$. And for all $\beta>0$, $a \ge \frac{2}{\frac{\beta R^2}{2}+\frac{16}{\mu}}  e^{-\frac{\beta \ell R^2}{4}}$.
}
\end{proposition}

\paragraph{Proof}

Recall that $a = 2\xi / \beta$, and from (\ref{eq:xi}) we have that 
from
$$
\xi^{-1} = \int_0^{R_1} \Phi(s)\varphi(s)^{-1} ds. 
$$

So, to get a lower bound on $\xi$, we need an upper bound on the right side. Recalling the definitions of the various functions for our scenario gives:
\begin{align*}
  h(s) &=  \frac{\ell\beta \min\{s^2,R^2\}}{8} \\
  \varphi(s) &= e^{-h(s)} \\
  \Phi(s)&= \int_0^s \varphi(r)dr.
\end{align*}

It follows that $\Phi(s)\le s$ and $\varphi(s)^{-1}=e^{h(s)}\le e^{\frac{\ell \beta R^2}{8}}$. Thus, we have that
$$
\xi^{-1}\le \frac{1}{2}R_1^2 e^{\frac{\ell\beta R^2}{8}}. 
$$

Now, note that in Corollary~\ref{cor:contraction}, we have set
$$
R_1 = \frac{R}{2} +\frac{1}{2} \sqrt{R^2 + \frac{32}{\mu
      \beta}e^{\frac{\beta \ell R^2}{8}}}.
  $$

  So, a bit of crude upper bounding gives:
  \begin{align*}
    \xi^{-1}&\le \frac{1}{2}R_1^2 e^{\frac{\ell\beta R^2}{8}}    \\
            &\le \frac{1}{2}\left( R^2 + \frac{32}{\mu
      \beta}e^{\frac{\beta \ell R^2}{8}}\right) 
              e^{\frac{\beta \ell R^2}{8}} \\
    &\le \left(\frac{R^2}{2}+\frac{16}{\mu\beta} \right) e^{\frac{\beta \ell R^2}{4}}.
  \end{align*}

  The final bound on $a$ becomes:
  \begin{align*}
    a &= 2\xi/\beta \ge \frac{2}{\frac{\beta R^2}{2}+\frac{16}{\mu}}  e^{-\frac{\beta \ell R^2}{4}}.
  \end{align*}

  The rest focuses on bounding the other constants as $\beta$ grows large. For all sufficiently large $\beta$, we have that
  $$
  \frac{\frac{\beta R^2}{2}+\frac{16}{\mu}}{2}\le e^{\frac{\beta \ell R^2}{4}}.
  $$
  
Therefore, we have
  \begin{equation}
    \label{eq:crudeA}
    a\ge e^{-\frac{\beta \ell R^2}{2}}
    .
  \end{equation}

We have the following inequality for all sufficiently large $\beta$:
\begin{align*}
\frac{1}{1-e^{-a/2}} &\le  \max\left\{ \frac{4}{a}, \frac{1}{1-e^{-1}}\right\}\\
                     &\le  \max\left\{ 4 e^{\frac{\beta \ell R^2}{2} }, \frac{1}{1-e^{-1}}\right\} \\
                     &= 4 e^{\frac{\beta \ell R^2}{2}}.
\end{align*}
The first inequality uses the fact that for all $y>0$, $\frac{1}{1-e^{-y}} \le \max\left\{ \frac{2}{y}, \frac{1}{1-e^{-1}}\right\}$, which is shown in \citep{lamperski2021projected}.

So 
\begin{align}
\label{eq:mainBoundExponential}
  1+ \frac{2 \varphi(R)^{-1}}{1-e^{-a/2}} \le 1+
 4 e^{\frac{\beta \ell R^2}{2}}.
\end{align}

Now we bound the growth of the other constants for large $\beta$. So,
without loss of generality, assume $\beta \ge 1$.
Then, plugging the definition of $\xi$ and $\varphi$ and (\ref{eq:mainBoundExponential}) gives  
\begin{align*}
c_{\ref{contraction_const1}} &= 2 e^{\frac{\beta \ell R^2}{8}}\sqrt{\frac{2}{\mu}\left( (\ell +\mu)R^2 + R \|\nabla_x \bar{f}(0)\| + \frac{n}{\beta}\right)} \\
&\le 2 e^{\frac{\beta \ell R^2}{8}}\sqrt{\frac{2}{\mu}\left( (\ell +\mu)R^2 + R \|\nabla_x \bar{f}(0)\| + n\right)}\\
c_{\ref{contraction_const2}} &= 4 e^{\frac{\beta \ell R^2}{8}}\\
c_{\ref{error_polyhedron1}} &= \left(c_{\ref{AtoC1}}+c_{\ref{BoundCtoD2}}\sqrt{c_{\ref{AlgBound}}}+ \sqrt{2} c_{\ref{BoundCtoD3}} \right) e^{\ell}\left( 1+  \frac{2 \varphi(R)^{-1}}{1-e^{-a/2}}\right) \\
& \le \left(c_{\ref{AtoC1}}+c_{\ref{BoundCtoD2}}\sqrt{c_{\ref{AlgBound}}}+ \sqrt{2} c_{\ref{BoundCtoD3}} \right) e^{\ell}\left(1+ 4e^{\frac{\beta\ell R^2}{2}}\right) \\
&\le r(\sqrt{n})  e^{\ell}\left(1+4e^{\frac{\beta \ell R^2}{2}}\right)\\
c_{\ref{error_polyhedron2}} &= \left( 6(\frac{1}{\alpha})^{\textrm{rank}(A)/2}+1\right) \sqrt{2\ell^2}e^{\ell}\left( 1+  \frac{2 \varphi(R)^{-1}}{1-e^{-a/2}}\right)\\
& \le \left( 6(\frac{1}{\alpha})^{\textrm{rank}(A)/2}+1\right) \sqrt{2\ell^2}e^{\ell} \left(1+ 4e^{\frac{\beta \ell R^2}{2}}1\right) .
\end{align*}

For constant $c_{\ref{error_polyhedron1}}$, $r(\sqrt{n})$ is a monotonically increasing function of order $\sqrt{n}$, (independent of $\eta$ and $\beta$). The upper bound of $c_{\ref{error_polyhedron1}}$ is derived by direct observation of the corresponding constants.
 
We can see neither $c_{\ref{contraction_const2}}$ nor $c_{\ref{error_polyhedron2}}$ depends on the state dimension, so the two constants grow linearly with $n$. The constant $c_{\ref{contraction_const1}}$ are $O(\sqrt{n})$ and $c_{\ref{error_polyhedron1}}$ are $O(n)$. As for the dependencies on $\beta$, we can see that all four constants are $O(e^{\frac{\beta \ell R^2}{2}})$.

\hfill $\blacksquare$


\section{Near-Optimality of Gibbs Distributions}

In this appendix, we prove Proposition~\ref{prop: app_optimization} which shows that $\bx_k$ can be near-optimal. The proof closely follows \cite{lamperski2021projected} and \cite{raginsky2017non}. The main difference is that in our case we have to deal with the unbounded polyhedral constraint, while in \cite{raginsky2017non} there is no constraint and in \cite{lamperski2021projected} the constraint is compact.

Firstly, we need a preliminary result shown as below.
\const{const_subopt}
\begin{lemma}
  \label{lem:gibbsSuboptimality}
  {\it
Assume $\bx$ is drawn according to $\pi_{\beta \bar f}$. There exists a positive constant $c_{\ref{const_subopt}}$ such that the following bounds hold:
\begin{align*}
\bbE[\bar f(\bx)] \le \min_{x \in \cK} \bar f(x) +\frac{n}{ \beta} \left( 2\max\{0,\log\varsigma\} +c_{\ref{const_subopt}}\right)
\end{align*}
where $c_{\ref{const_subopt}} =\log n +  2 \log( 1 +\frac{1}{\mu} c_{\ref{LyapunovConst}} ) +  \frac{1}{6}\log 3 + \log 2 \sqrt{\pi} -   \log r_{\min}$ and $r_{\min}$ is a positive constant.
  } 
\end{lemma}

\paragraph{Proof}
Recall that the probability measure $\pi_{\beta \bar f }(A)$ is defined by $\pi_{\beta \bar f (A)}(A) = \frac{\int_{A \cap \cK} e^{-\beta \bar f(x)}dx}{\int_{\cK} e^{- \beta \bar f(y)}dy}$.

Let $\Lambda = \int_{\cK} e^{-\beta \bar f(y)} dy $ and $p(x) = \frac{e^{-\beta \bar f(x)}}{\Lambda}$. So  $\log p(x) =  -\beta \bar f(x) - \log \Lambda$, which implies that $\bar f(x) = -\frac{1}{\beta} \log p(x) -\frac{1}{\beta} \log \Lambda$. Then we have
\begin{align}
\nonumber
\bbE_{\pi_{\beta \bar f}} [\bar f(\bx)] &=  \int_{\cK}  \bar f(x) p(x) dx \\
\label{eq:sub_optimal}
 &=  -\frac{1}{\beta} \int_{\cK} p(x) \log p(x) dx -\frac{1}{\beta} \log \Lambda.
\end{align}

We can bound the first term by maximizing the differential entropy. 

Let $h(x) = - \int_{\cK} p(x) \log p(x) dx$. Using the fact that the differential entropy of a distribution with finite moments is upper-bounded by that of a Gaussian density with the same second moment (see Theorem 8.6.5 in \cite{cover2012elements}), we have 
\begin{align}
\label{eq:diff_entropy_bound}
h(x) \le \frac{n}{2}\log(2 \pi e \sigma^2) \le \frac{n}{2}\log(2 \pi e ( \varsigma +\frac{1}{\mu} c_{\ref{LyapunovConst}})),
\end{align}
where $\sigma^2 = \bbE_{\pi_{\beta\bar f}}[\|\bx\|^2]$ and 
the second inequality uses Lemma \ref{lem:continuousBound}.

We aim to derive the upper bound of the second term of (\ref{eq:sub_optimal}).

First we show that there is a vector $x^\star \in \cK$ which minimizes $\bar f$ over $\cK$. In other words, an optimal solution exists. The bound (\ref{eq:quadraticLower}) from the proof of Lemma~\ref{lem:gibbs} implies that $\bar f(x)\ge  \bar f(0)+1$ for all sufficiently large $x$. This implies that there is a compact ball, $B$ such that if $x_n\in \cK$ is a sequence such that $\lim_{n\to \infty}\bar f(x_n)=\inf_{x\in\cK} \bar f(x)$, then $x_n$ must be in $B\cap \cK$ for all sufficiently large $n$. Then since $\bar f$ is continuous and $B\cap \cK$ is compact, there must be a limit point $x^\star \in B\cap \cK$ which minimizes $\bar f$.

Let $x^* \in \cK$ be a minimizer. The normalizing constant can be expressed as:
\begin{align*}
\label{eq:logNormalizationConstant}
\log \Lambda &= \log \int_{\cK} e^{-\beta \bar f(x)} dx\\
	&= \log e^{-\beta \bar f(x^*)} \int_{\cK} e^{\beta \left( \bar f(x^*) - \bar f(x)\right) } dx\\
	&= -\beta \bar f(x^*) + \log  \int_{\cK} e^{\beta \left( \bar f(x^*) - \bar f(x)\right) } dx
\end{align*}

So, to derive our desired upper bound on $-\log\Lambda$, 
it suffices to derive a lower bound on
\begin{equation}
  \label{eq:suboptIntegral}
\int_{\cK} e^{\beta \left( \bar f(x^*) - \bar f(x)\right) } dx.
\end{equation}

We have 
\begin{align*}
\bar f(x) - \bar f(x^*) =  \int_0^1 \nabla \bar f(x^* + t(x-x^*))^\top (x-x^*)dt.
\end{align*} 

Let $y = x^* + t(x-x^*)$, $t \in [0,1]$, then
\begin{align*}
\|\nabla \bar f(y)\| &= \| \nabla \bar f(y) - \nabla \bar f(x^*) +  \nabla \bar f(x^*) - \nabla \bar f(0) + \nabla \bar f(0)\| \\
 &\le \ell \| y- x^*\| + \ell \| x^*\|  + \| \nabla \bar f(0)\| \\
 & \le \ell \|x-x^*\| t + \ell \| x^*\|  + \| \nabla \bar f(0)\|.
\end{align*}

We can show $\|x^*\|$ is upper bounded by $\max \{R, \frac{\| \nabla \bar f(0)\|}{\mu}\}$. 

We have to find the bound for the case $\|x^*\| > R$.

The convexity outside a ball assumption gives
\begin{equation}
\label{eq:conv_opt}
\left( \nabla \bar f(x^*) - \nabla \bar f(0) \right)^\top x^* \ge \mu \|x^*\|^2.
\end{equation}

The optimality of $x^*$ gives $-\nabla \bar f(x^*) \in N_{\cK}(x^*)$, which is to say for all $y \in \cK$, $-\nabla \bar f(x^*)^\top (y- x^*) \le 0$. Since $0 \in \cK$, $\nabla \bar f(x^*)^\top x^* \le 0 $ holds. Applying the Cauchy-Schwartz inequality to the left side of \eqref{eq:conv_opt} gives 
\begin{align*}
 \| \nabla \bar f(0) \|  \|x^*\| \ge \mu \|x^*\|^2.
\end{align*}

\const{xoptBound}
This implies that $\|x^*\| \le  \frac{\|\nabla \bar f(0)\|}{\mu}  $. So we can conclude that $\|x^*\| \le \max \{R,  \frac{\|\nabla \bar f(0)\|}{\mu} \} = c_{\ref{xoptBound}}$.

Therefore,
\begin{align*}
\bar f(x) - \bar f(x^*) &\le \int_0^1 \|\nabla \bar f(x^*+t(x-x^*))\| \|x -x^*\| dt \\
&\le \frac{\ell}{2} \|x- x^*\|^2 + \left( \ell \| x^*\|  + \| \nabla \bar f(0)\|\right) \|x-x^*\| \\
&\le \frac{\ell}{2} \|x- x^*\|^2 + \left( \ell c_{\ref{xoptBound}} + \| \nabla \bar f(0)\|\right) \|x-x^*\|.
\end{align*}

To lower-bound the integral from (\ref{eq:suboptIntegral}), we restrict our attention to the points $x$ such that the integrand is at least $1/2$. 
For these values, we have the following implications:
\begin{align*}
&e^{\beta \left( \bar f(x^*) - \bar f(x)\right)}  \ge 1/2 \\
\iff &\beta \left( \bar f(x^*) - \bar f(x)\right) \ge -\log 2 \\
\impliedby & -\frac{\ell}{2} \|x- x^*\|^2 - \left( \ell c_{\ref{xoptBound}}  + \| \nabla \bar f(0)\|\right) \|x-x^*\| \ge -\frac{1}{\beta} \log 2.
\end{align*}

So solving the corresponding quadratic equation and taking the positive root gives an upper bound of $\|x- x^*\|$:
\begin{align*}
\|x - x^*\| \le - \frac{1}{\ell}\left( \ell c_{\ref{xoptBound}}  + \| \nabla \bar f(0)\|\right) + \frac{1}{\ell}\sqrt{\left( \ell c_{\ref{xoptBound}}  + \| \nabla \bar f(0)\|\right)^2 + 2 \ell \frac{1}{\beta} \log 2}.
\end{align*}

So let $\epsilon =  -\frac{1}{\ell}\left( \ell c_{\ref{xoptBound}}  + \| \nabla \bar f(0)\|\right) + \frac{1}{\ell}\sqrt{\left( \ell c_{\ref{xoptBound}}  + \| \nabla \bar f(0)\|\right)^2 + 2 \ell \frac{1}{\beta} \log 2}$ and let $\cB_{x^*}(\epsilon)$ be the ball of radius $\epsilon$ centered at $x^*$. Then we want to find a ball $\cS$ such that 
\begin{align*}
\int_{\cK} e^{\beta \left( \bar f(x^*) - \bar f(x)\right)} dx \ge \frac{1}{2} \textrm{vol} (\cK \cap \cB_{x^*}(\epsilon)) \ge \frac{1}{2} \textrm{vol}(\cS).
\end{align*}

To find the desired ball $\cS$, we consider the problem of finding the largest ball inscribed within $\cK\cap \cB_{x^\star}(\epsilon)$. This is a Chebyshev centering problem, and can be formulated 
as the following convex optimization problem.
  \begin{subequations}
    \label{eq:chebyOptimization}
  \begin{align}
    &\max_{r,y} && r \\
    \label{eq:ballInPolyhedron}
    &\textrm{subject to} && Ay \le b - r \boldsymbol{1} \\
    \label{eq:ballInBall}
    &&&\|x^* -y\| + r  \le \epsilon
  \end{align}
\end{subequations}
where $r$ and $y$ denotes the radius and the center of the Chebyshev ball respectively. The particular form arises because the rows of $A$ are unit vectors, and so the ball of radius $r$ around $y$ is inscribed in $\cK$ if and only if (\ref{eq:ballInPolyhedron}) holds, while this ball is contained in $\cB_{x^\star}(\epsilon)$ if and only if (\ref{eq:ballInBall}) holds. 
 

We rewrite this optimization problem as:
  \begin{subequations}
    \label{eq:chebyOptimization2}
  \begin{align}
    &\min_{r,y }&& -r + I_S\left(x^*, [\begin{smallmatrix}r\\y \end{smallmatrix}]\right)\\
    &\textrm{subject to} && Ay \le b - r \boldsymbol{1}
  \end{align}
\end{subequations}
where $S = \{(x^*, [\begin{smallmatrix}r\\y \end{smallmatrix}]) \vert \|x^* -y\| + r <\epsilon \}$.

Here, $I_S$ is defined by
\begin{equation}
I_S(x,[\begin{smallmatrix}r\\y \end{smallmatrix}]) =  \left\{ 
  \begin{array}{ c l }
    +\infty & \quad \textrm{if } (x,[\begin{smallmatrix}r\\y \end{smallmatrix}]) \notin S \\
    0                 & \quad \textrm{otherwise}.
  \end{array}
\right.
\end{equation}

Let $g(x^\star)$ denote the optimal value of (\ref{eq:chebyOptimization2}). We will show that there is a positive constant $r_{\min}>0$ such that $-g(x) \ge r_{\min}$ for all $x \in \cK$. As a result, for any $x^\star$ the corresponding Chebyshev centering solutions has radius at least $r_{\min}$. 


Let $F(x^*,[\begin{smallmatrix}r\\y \end{smallmatrix}])=  -r + I_s(x^*, [\begin{smallmatrix}r\\y \end{smallmatrix}])$.  We can see that $F$ is convex in $(x^*, [\begin{smallmatrix}r\\y \end{smallmatrix}])$  and $\textrm{dom}\:F = S$.

Let $C = \{ [\begin{smallmatrix}r\\y \end{smallmatrix}] \vert [\boldsymbol{1} \; A] [\begin{smallmatrix}r\\y \end{smallmatrix}]  \le b \}$. Then the optimal value of (\ref{eq:chebyOptimization2}) can be expressed as $g(x)= \inf_{[\begin{smallmatrix}r\\y \end{smallmatrix}] \in C} F(x, [\begin{smallmatrix}r\\y \end{smallmatrix}])$ and $\textrm{dom}\:g = \{ x \vert \exists [\begin{smallmatrix}r\\y \end{smallmatrix}] \in C \; \textrm{s.t.} \; (x, [\begin{smallmatrix}r\\y \end{smallmatrix}]) \in S\}$. 

The results of Section 3.2.5 of \cite{boyd2004convex} imply that if $F$ is convex, $S$ is convex, and $g(x) >-\infty$ for all $x$, then $g$ is also convex.


If $(x, [\begin{smallmatrix}r\\y \end{smallmatrix}])\in \textrm{dom} \:F$, then 
\begin{align*}
\|x-y\| + r \le \epsilon & \implies r \le \epsilon - \|x-y\|\\
& \implies -r \ge - \epsilon + \|x-y\| > - \infty.
\end{align*}
In particular, if there exist $ y,r $ such that $(x, [\begin{smallmatrix}r\\y \end{smallmatrix}]) \in \textrm{dom} \:F$, then $\inf_{[\begin{smallmatrix}r\\y \end{smallmatrix}] \in C} F(x, [\begin{smallmatrix}r\\y \end{smallmatrix}]) \ge -\epsilon $.

There are two cases:
\begin{itemize}
\item If there exists $[\begin{smallmatrix}r\\y \end{smallmatrix}] \in C$ such that $(x, [\begin{smallmatrix}r\\y \end{smallmatrix}]) \in \textrm{dom}\: F$, then $\inf_{[\begin{smallmatrix}r\\y \end{smallmatrix}] \in C} F(x, [\begin{smallmatrix}r\\y \end{smallmatrix}])  $ is finite and bounded below.
\item If there does not exist $[\begin{smallmatrix}r\\y \end{smallmatrix}] \in C$ such that $(x, [\begin{smallmatrix}r\\y \end{smallmatrix}]) \in \textrm{dom} \:F$, then for all $[\begin{smallmatrix}r\\y \end{smallmatrix}] \in C$, $F(x, [\begin{smallmatrix}r\\y \end{smallmatrix}]) = +\infty$. So $g(x) = \inf_{[\begin{smallmatrix}r\\y \end{smallmatrix}] \in C} F(x,[\begin{smallmatrix}r\\y \end{smallmatrix}]) = +\infty > - \infty$.
\end{itemize}

Hereby, we can conclude that for all $x$, $g(x) >-\infty$, so $g(x)$ is convex. 

%
%

So, to found a lower bound on the inscribed radius, we want to maximize $g(x)$ over $\cK$.
Specifically, we analyze the following optimization problem
\begin{subequations}
    \label{eq:chebyOptimization3}
  \begin{align}
    &\max_{x \in \cK }&& g(x) 
  \end{align}
\end{subequations}
which corresponds to maximizing a convex function over a convex set. 

Note that $\cK \subset \dom{(g )}$. In particular, if $x\in\cK$, then $(x,[\begin{smallmatrix} 0\\x \end{smallmatrix}])\in S$, which implies that  $g(x) \le 0$. Thus, $g(x)\le 0$  for all $x\in \cK$. 
Therefore, using Theorem 32.2 \cite{rockafellar2015convex}, given $\cK$ is closed convex by our assumption and $g(x)$ is bounded above gives
\begin{align*}
\sup \left\{ g(x) \vert x \in \cK \right\} = \sup \left\{ g(x) \vert x \in E \right\}
\end{align*} 
where $E$ is a subset of $\cK$ consisting of the extreme points of $\cK \cap L^{\perp}$, where $L$ is the linearity space of $C$ and $L = \{x \vert Ax = 0  \} = \cN(A)$.

Now, we will show that $E$ is a finite set.

Let 
\begin{align*}
A = \begin{bmatrix}
U_1 & U_2
\end{bmatrix}
\begin{bmatrix}
\Sigma & 0 \\
0& 0 
\end{bmatrix}
\begin{bmatrix}
V_1^\top \\
 V_2^\top
\end{bmatrix}.
\end{align*}

Then $\cN(A) =  L = \cR(V_2)$
and $L^\perp = \cR(V_1)$, and 
\begin{align*}
K\cap L^\perp = \{ V_1 Z_1 \vert A V_1 Z_1 \le b \}. 
\end{align*}

This is a polyhedral with no lines so has a finite set of extreme points, i.e. $E$ is finite. In particular, they are contained in a compact subset of $\cK$. Then it is shown in the proof of Proposition 16 of \cite{lamperski2021projected} that the Chebyshev centering problem has a positive global lower bound, when restricted to a compact convex set with $0$ in its interior. Denote this value by $r_{\min}$.

%
Thus, we have that $\textrm{vol}(\cS)\ge \frac{\pi^{n/2}}{\Gamma(n/2+1)}r_{\min}^n $, using the fact that a ball of radius $\rho$ has volume given by $\frac{\pi^{n/2}}{\Gamma(n/2+1)}\rho^n$

Then, utilizing an upper bound of Gamma function recorded in \cite{ramanujan1988lost} shown as below:  

\begin{equation}
\label{eq:stirling}
\Gamma(x+1) < \sqrt{\pi} \left( \frac{x}{e}\right)^x \left( 8x^3 + 4x^2 +x + \frac{1}{30}\right)^{1/6}, \; x \ge 0.
\end{equation}

Setting $x = \frac{n}{2}$ in (\ref{eq:stirling}) gives:
\begin{equation}
\Gamma(\frac{n}{2}+1) < \sqrt{\pi} \left( \frac{n}{2e}\right)^{\frac{n}{2}} \left( n^3 + n^2 + \frac{n}{2} + \frac{1}{30}\right)^{1/6}.
\end{equation}

Therefore, we can find the lower bound of $\log \frac{1}{2} \textrm{vol}(S)$:
\begin{align}
\nonumber
\log \frac{1}{2} \textrm{vol}(S) &= \log \frac{\pi^{n/2}}{\Gamma(n/2+1)}r_{\min}^n - \log 2\\
\nonumber
&> \frac{n}{2} \log \pi + n \log r_{\min} - \log \left\{ \sqrt{\pi} \left( \frac{n}{2e}\right)^{\frac{n}{2}} \left( n^3 + n^2 + \frac{n}{2} + \frac{1}{30}\right)^{1/6} \right\} - \log 2\\\nonumber
\label{eq:logvolumn_bound}
&= -\frac{1}{2}  \log \pi + n \log r_{\min} + \frac{n}{2} \log (2 \pi e)  - \frac{n}{2} \log n \\
& \hspace{120pt} - \frac{1}{6} \log \left( n^3 + n^2 + \frac{n}{2} + \frac{1}{30}\right) - \log 2\\
& > n \log r_{\min} + \frac{n}{2} \log (2 \pi e)  - \frac{n}{2} \log n -\frac{1}{6} \log \left(  3 n^3 \right) - \log (2 \sqrt{\pi})
\end{align}

The last inequality holds because  $n \ge 1 $.

Plugging (\ref{eq:logvolumn_bound}) and (\ref{eq:diff_entropy_bound}) in (\ref{eq:sub_optimal}) gives
\begin{align*}
\bbE_{\pi_{\beta \bar f}} [\bar f(x)] & <  \min f(x) + \frac{n}{2 \beta} \log(2 \pi e ( \varsigma +\frac{1}{\mu} c_{\ref{LyapunovConst}})) \\
& -\frac{1}{\beta} \left(  n \log r_{\min} + \frac{n}{2} \log (2 \pi e)  - \frac{n}{2} \log n  -\frac{1}{2} \log n - \frac{1}{6}\log 3 - \log 2 \sqrt{\pi} \right)\\
&= \min f(x) +\frac{n}{2 \beta} \log( \varsigma +\frac{1}{\mu} c_{\ref{LyapunovConst}}) - \frac{1}{\beta} \left(  n \log r_{\min} - \frac{n}{2} \log n  - \frac{1}{2} \log n \right)\\
&  \hspace{150pt} +
\frac{1}{\beta} ( \frac{1}{6}\log 3 + \log 2 \sqrt{\pi})\\
                                      &\le \min f(x) +\frac{n}{ \beta} \left(
2 \log( \varsigma +\frac{1}{\mu} c_{\ref{LyapunovConst}} ) +  \frac{1}{6}\log 3 + \log 2 \sqrt{\pi} -   \log r_{\min}
                                        + \log n \right)
\end{align*}
where last inequality holds because $n \ge 1$.

The final form of the bound holds because for any $c>0$
\begin{align*}
  \log\left(\varsigma + c \right) &\le \log\left( \max\{\varsigma,1\} + c\right) \\
                                  &= \log \max\{\varsigma,1\} + \log\left( 1 + \frac{c}{\max\{\varsigma,1\}}\right) \\
  &\le \max\{\log\varsigma,0\}+ \log\left( 1 + c\right).
\end{align*}
\hfill $\blacksquare$

Now we cover the case of compact sets for comparison with \cite{lamperski2021projected}.

\const{compactLipschitz}
\const{subOptIndep}
\const{TExponent}

\begin{proposition}
  \label{prop:suboptCompact}
  {\it
  Assume that $\cK$ has diameter $D$ and $0\in \cK$ and let $c_{\ref{compactLipschitz}}=\ell D + \|\nabla \bar f(0)\|$. Then for all $k\ge 0$, the iterates of the algorithm satisfy
  \begin{equation}
    \label{eq:compactKantorovich}
    \bbE[\bar f(\bx^A_k)]\le \min_{x\in\cK} f(x) + c_{\ref{compactLipschitz}} W(\cL(\bx^A_k),\pi_{\beta \bar f}) + \frac{n}{ \beta} \left(\max\{\log\varsigma,0\}+ c_{\ref{const_subopt}} \right)
  \end{equation}
  In particular, there are constants $c_{\ref{subOptIndep}}$ and $c_{\ref{TExponent}}$ such that, for all sufficiently small $\epsilon$,  if
  \begin{subequations}
    \label{eq:betaOpt}
    \begin{align}
      \beta &= \frac{2n(\max\{\log\varsigma,0\}+c_{\ref{subOptIndep}})}{\epsilon}\\
      T&= e^{c_{\ref{TExponent}/\epsilon}}
    \end{align}
  \end{subequations}
  then 
   \begin{equation}
    \label{eq:compactSuboptimality}
    \bbE[\bar f(\bx^A_T)]\le \min_{x\in\cK} \bar f(x) +\epsilon. 
  \end{equation}
  }
\end{proposition}

\paragraph{Proof}
  First, we show that $\bar f(x)$ is Lipschitz with Lipschitz constant $c_{\ref{compactLipschitz}}$. Indeed,
  $$
  \|\nabla \bar f(x)\| \le \|\nabla \bar f(x)-\nabla \bar f(0)\| + \| \nabla \bar f(0)\| \le \ell D + \|\nabla \bar f(0)\|.
  $$
  So, if $x$ and $y$ are in $\cK$, we have
  \begin{align*}
    |\bar f(x)-\bar f(y)|
    &= \left|
      \int_0^1 \nabla \bar f(y+t(x-y))^\top (x-y)dt 
      \right|\\
    &\le c_1 \|x-y\|.
  \end{align*}
  Then (\ref{eq:compactKantorovich}) follows by Kantorovich duality combined with Lemma~\ref{lem:gibbsSuboptimality}.

  Now, using our bound from Theorem~\ref{thm:nonconvexLangevin} gives that for $T\ge 4$:
\begin{multline*}
  \bbE[\bar f(\bx^A_T)]\le \min_{x\in\cK} \bar f(x) + \frac{n}{ \beta} \left(\max\{\log\varsigma,0\}+ c_{\ref{const_subopt}}  \right)\\
  +c_{\ref{compactLipschitz}}
  \left( c_{\ref{contraction_const1}} 
  + c_{\ref{contraction_const2}} \sqrt{\varsigma} + \frac{c_{\ref{error_polyhedron1}} + c_{\ref{error_polyhedron2}}\sqrt{\varsigma}}{(2a)^{1/2}} \right)  T^{-1/2} \log T
\end{multline*}

  Now, note that $c_{\ref{const_subopt}}$ is monotonically decreasing in $\beta$. In particular, for $\beta \ge 1$
  $$
  c_{\ref{LyapunovConst}}=\LyapunovConstVal \le (\ell+\mu)R^2 + R\|\nabla_x \bar f(0)\| + n,
  $$
  so that
  \begin{align*}
    c_{\ref{const_subopt}} &= \log n +  2 \log( 1 +\frac{1}{\mu} c_{\ref{LyapunovConst}} ) +  \frac{1}{6}\log 3 + \log 2 \sqrt{\pi} -   \log r_{\min} \\
                           &\le \log n +  2 \log\left( 1 +\frac{(\ell+\mu)R^2 + R\|\nabla_x \bar f(0)\| + n}{\mu}  \right) +  \frac{1}{6}\log 3 + \log 2 \sqrt{\pi} -   \log r_{\min} \\
    &=: c_{\ref{subOptIndep}}.
  \end{align*}

  It follows that for $\beta\ge 1$ we have the bound 
 \begin{multline*}
  \bbE[\bar f(\bx^A_T)]\le \min_{x\in\cK} \bar f(x) + \frac{n}{ \beta} \left(\max\{\log\varsigma,0\}+ c_{\ref{subOptIndep}}  \right) \\
  +c_{\ref{compactLipschitz}}
  \left( c_{\ref{contraction_const1}} + c_{\ref{contraction_const2}} \sqrt{\varsigma} + \frac{c_{\ref{error_polyhedron1}} + c_{\ref{error_polyhedron2}}\sqrt{\varsigma}}{(2a)^{1/2}} \right)  T^{-1/2} \log T.
 \end{multline*}

  Now, picking $\beta$ as in (\ref{eq:betaOpt}) gives
  $$
  \frac{n}{ \beta} \left(\max\{\log\varsigma,0\}+ c_{\ref{subOptIndep}} \right) = \epsilon / 2.
  $$

  Proposition~\ref{prop:mainConstantsBound} implies that there is some constant, $c$ (independent of $\eta$ and $\beta$) such that $c_{\ref{contraction_const1}}, c_{\ref{contraction_const2}},c_{\ref{error_polyhedron1}}, c_{\ref{error_polyhedron2}}\le c e^{\frac{\beta \ell R^2}{2}}$. Furthermore, for all $\beta$ sufficiently large, we have from \eqref{eq:crudeA} that 
  \begin{equation}
  \frac{1}{\sqrt{a}} \le e^{\frac{\beta \ell R^2}{4}}.
\end{equation}
\const{crudeExp}

Thus, for all $\beta$ sufficiently large we have that 
  $$
c_{\ref{compactLipschitz}}
  \left( c_{\ref{contraction_const1}} + c_{\ref{contraction_const2}} \sqrt{\varsigma} + 
   \frac{c_{\ref{error_polyhedron1}} + c_{\ref{error_polyhedron2}}\sqrt{\varsigma}}{(2a)^{1/2}} \right) \le e^{\beta \ell R^2}. 
  $$

  Thus, for our choice of $\beta$ (which is large for sufficiently small $\epsilon$), we have that
  $$
  \bbE[\bar f(\bx^A_T)]\le \min_{x\in\cK} \bar f(x) + \frac{\epsilon}{2} +   e^{\beta \ell R^2} T^{-1/2} \log T.
  $$

  For simple notation, let $\alpha$ be such that 
  $$
  \beta\ell R^2 = \frac{\alpha}{\epsilon}.
  $$
  In this case, $\alpha = 2n\left(\max\{\log \varsigma,0\}+c_{\ref{subOptIndep}}\right)\ell R^2$.

  We will choose $T=e^{\gamma/\epsilon}$ and choose $\gamma$ to ensure that
  $$
  e^{\beta \ell R^2} T^{-1/2}\log T = \exp\left(\frac{1}{\epsilon}\left(\alpha - \frac{\gamma}{2}\right)\right) \frac{\gamma}{\epsilon}\le \frac{\epsilon}{2}.
  $$

  The desired inequality holds if and only if:
  $$
\exp\left(\frac{1}{\epsilon}\left(\alpha - \frac{\gamma}{2}\right)\right) \frac{2\gamma}{\epsilon^2}\le 1.
  $$
  Note that if $\gamma/2 > \alpha$, then the left side is maximized over $(0,\infty)$ at $\epsilon = \frac{\frac{\gamma}{2}-\alpha}{2}$. Thus, a sufficient condition for this inequality to hold is:
  $$
  \frac{8\gamma e^{-2}}{\left(\frac{\gamma}{2}-\alpha\right)^2}\le 1. 
  $$
  A clean sufficient condition is $T=e^{c_{\ref{TExponent}/\epsilon}}$, where
  $$c_{\ref{TExponent}}:=\gamma = 4\alpha + 32 e^{-2}=
  8n\left(\max\{\log \varsigma,0\}+c_{\ref{subOptIndep}}\right)\ell R^2 + 32 e^{-2}.
  $$
\hfill $\blacksquare$

Now we extend the analysis to the non-compact case. 

\const{optimization_const1}
\const{optimization_const2}
\const{TExpGeneral}
\const{2qmomentremainder1}
\const{2qmomentremainder2}
\begin{proposition} \label{prop: app_optimization}
{\it
  Let $\bx_k$ be the iterates of the algorithms and assume $\eta \le \frac{\mu}{3\ell^2}$ and $\bbE[\|\bx_0\|^{2q}] < \infty$ for all $q>1$. For all $q>1$, there exist positive constants  $c_{\ref{optimization_const1}}, c_{\ref{optimization_const2}}$ such that for all integers $k \ge 0$, the following bound holds:
\begin{equation}   \label{eq:noncompactGenSuboptimality}
\begin{aligned}
  \bbE[\bar f(\bx_k)] &\le \min_{x \in \cK} \bar f(x) + c_{\ref{optimization_const1}} W_1(\cL(\bx_k), \pi_{\beta \bar f}) + c_{\ref{optimization_const2}} W_1 (\cL(\bx_k), \pi_{\beta \bar f})^{\frac{2-2q}{1-2q}} \\
  & \hspace{150pt} +
\frac{n}{ \beta} \left(\max\{\log\varsigma,0\}+ c_{\ref{const_subopt}} \right)
\end{aligned}
\end{equation}
where
\begin{align*}
c_{\ref{optimization_const1}} &= \|\nabla \bar f(0)
\|
      + \ell \frac{2\left(\|\nabla \bar f(0)\|+\sqrt{\|\nabla \bar f(0)\|} + \sqrt{\mu \bar f(0)}\right)}{\mu} \\
c_{\ref{optimization_const2}} &=  \left( \frac{2 \ell }{\sqrt{\mu}} +\left( \bbE[\|\bx_0\|^{2q}] + c_{\ref{2qmomentremainder2}}\right) \frac{\ell^q 2^{q-1}}{(q-1)} \right) \left( \frac{\ell }{\sqrt{\mu} (q-1)\left( \bbE[\|\bx_0\|^{2q}] + c_{\ref{2qmomentremainder2}} \right) \frac{\ell^q 2^{q-1}}{(q-1)}}\right)^{\frac{2-2q}{-2q+1}}
\end{align*}
and $c_{\ref{2qmomentremainder2}}$ depends on $q$, the statistics of $\bz$, the parameters $\mu$,  $\ell$ and $\nabla \bar{f}(0)$ and decreases monotonically with respect to $\beta$.

Furthermore, there is a constant $c_{\ref{TExpGeneral}}$ such if $\epsilon$ is sufficiently small, $\beta$ is chosen as in (\ref{eq:betaOpt}), and $T=e^{c_{\ref{TExpGeneral}}/\epsilon}$, then
$$
\bbE[\bar f(\bx_T)]\le \min_{x\in\cK}\bar f(x) +\epsilon.
$$
}
\end{proposition}
\paragraph{Proof}
  Let $\bx$ be drawn according to $\pi_{\beta \bar f}$. Then Lemma~\ref{lem:gibbsSuboptimality} implies:
  \begin{align}
  \label{eq:optimizationBound}
  \nonumber
    \bbE[\bar f(\bx_k)] &= \bbE[\bar f(\bx)] + \bbE[\bar f(\bx_k)-\bar f(\bx)]\\
                          &\le
    \min_{x \in \cK} \bar f(x) + \bbE[\bar f(\bx_k)-\bar f(\bx)] + \frac{n}{ \beta} \left(\max\{\log\varsigma,0\}+ c_{\ref{const_subopt}} \right)
  \end{align}

  So, it now suffices to bound $ \bbE[\bar f(\bx_k)-\bar f(\bx)]$. Ideally, we would bound this term via Kantorovich duality. The problem is that $\bar f$ may not be globally Lipschitz. So, we must approximate it with a Lipschitz function, and then bound the gap induced by this approximation. 

  Namely, fix a constant $m>\bar f(0)$ with $m$ to be chosen later. Set $g(x)=\min\{\bar f(x),m\}$. The inequality from (\ref{eq:quadraticLower}) implies that if $\|x\|\ge \hat R:=\frac{2\left(\|\nabla \bar f(0)\|+\sqrt{\|\nabla \bar f(0)\|+\mu (m-\bar f(0))}\right)}{\mu}$,  then $\bar f(x)\ge m$. We claim that $g$ is globally Lipschitz.

  For $\|x\|\le \hat R$, we have that
  $$
  \|\nabla \bar f(x)\|\le \|\nabla \bar f(0)\| + \ell \hat R=:u.
  $$
  We will show that $g$ is $u$-Lipschitz.

  In the case that $f(y)\ge m$ and $f(x)\ge m$, we have $|g(x)-g(y)|=0$, so the property holds.
  
  Now say that $\bar f(x) < m$ and $\bar f(y) < m$. Then we must have $\|x\|\le \hat R$ and $\|y\|\le \hat R$. Then for all $t\in [0,1]$, we have $\|(1-t)x+ty \|\le \hat R$. It follows that 
  \begin{align*}
    g(x)-g(y)&= 
    \bar f(x)-\bar f(y) \\
             &= \int_0^1 \nabla \bar f(x+t(y-x))^\top (y-x) dt \\
    &\le u \|x-y\|.
  \end{align*}

  Finally, consider the case that $\bar f(x) \ge m$ and $\bar f(y) < m$. Then there is some $\theta \in [0,1]$ such that $\bar f(y + \theta (x-y))=m$. Furthermore,
  \begin{align*}
    |g(x)-g(y)| &= m-\bar f(y) \\
                &= \bar f(y+\theta (x-y))-\bar f(y) \\
                &=\int_0^\theta \nabla \bar f( y + t(x-y))^\top (x-y) dt\\
                &\le u \|x-y\|.
  \end{align*}
  It follows that $g$ is $u$-Lipschitz.

  Now noting that $g(x)\le \bar f(x)$ for all $x$ gives
  \begin{align}
    \nonumber
    \bbE[\bar f(\bx_k)-\bar f(\bx)]&\le \bbE[\bar f(\bx_k)-g(\bx)] \\
    \nonumber
                                   &=\bbE[g(\bx_k)-g(\bx)] + \bbE[\indic(\bar f(\bx_k) > m) (\bar f(\bx_k)-m)] \\
    \label{eq:kantorovichSplit}
                                   &\le u W_1(\cL(\bx_k),\pi_{\beta \bar f}) + \bbE[\indic(\bar f(\bx_k) > m) (\bar f(\bx_k)-m)].
  \end{align}
  The final inequality uses Kantorovich duality. Now, it remains to bound
  $
  \bbE[\indic(\bar f(\bx_k) > m) (\bar f(\bx_k)-m)].
  $

  Note that if $\by$ is a non-negative random variable, a standard identity gives that $\bbE[\by]=\int_0^\infty \bbP(\by > \epsilon)d\epsilon$. Thus, we  have
  $$
  \bbE[\indic(\bar f(\bx_k) > m) (\bar f(\bx_k)-m)] = \int_0^\infty \bbP(\bar f(\bx_k) -m > \epsilon)d\epsilon.
  $$

  For all $x\in \cK$, we have
  \begin{align*}
    \bar f(x) &= \bar f(0) - \nabla \bar f(0)^\top x + \int_0^1 (\nabla \bar f(tx)-\nabla \bar f(0))^\top x dt \\
    &\le \bar f(0) +  \|\nabla \bar f(0)\| \|x \| + \frac{1}{2} \ell \|x\|^2 \\
    &\le \bar f(0) + \frac{\|\nabla \bar f(0)\|^2}{2\ell} + \ell \|x\|^2.
  \end{align*}

  So, 
  \begin{align*}
    \bar f(x)-m > \epsilon &\implies  \bar f(0) + \frac{\|\nabla \bar f(0)\|^2}{2\ell} + \ell \|x\|^2 > m+\epsilon \\
    &\iff \|x\|^2 > \frac{m+\epsilon-  \left(\bar f(0) + \frac{\|\nabla \bar f(0)\|^2}{2\ell}\right)}{\ell}.
  \end{align*}

  Now assume that $m/2 > \bar f(0) + \frac{\|\nabla \bar f(0)\|^2}{2\ell}$. Then the right side implies $\|x\|^2 \ge \frac{\frac{m}{2}+\epsilon}{\ell}$.  
  It follows that for any $q>1$, we have, via Markov's inequality and direct computation:
  \begin{align*}
    \bbE[\indic(\bar f(\bx_k) > m) (\bar f(\bx_k)-m)] & \le \int_0^{\infty} \bbP\left(\|\bx_k\|^2 >  \frac{\frac{m}{2}+\epsilon}{\ell} \right) d\epsilon \\
                                                      &= \int_0^{\infty} \bbP\left(\|\bx_k\|^{2q} >  \left(\frac{\frac{m}{2}+\epsilon}{\ell}\right)^q \right) d\epsilon  \\
                                                      &\le \bbE[\|\bx_k\|^{2q}] \int_0^{\infty} \left(\frac{\frac{m}{2}+\epsilon}{\ell}\right)^{-q} d\epsilon \\
    &= \bbE[\|\bx_k\|^{2q}] \frac{\ell^q 2^{q-1}}{(q-1)m^{q-1}}. 
  \end{align*}

  Plugging this expression into (\ref{eq:kantorovichSplit}) and using the definition of $u$ gives
  \begin{align}
  \label{eq:kantorovichSplit2}
    \MoveEqLeft
    \nonumber
    \bbE[\bar f(\bx_k)-\bar f(\bx)] \\
    & \nonumber
      \le \left(\|\nabla \bar f(0)
\|
      + \ell \frac{2\left(\|\nabla \bar f(0)\|+\sqrt{\|\nabla \bar f(0)\|+\mu (m-\bar f(0))}\right)}{\mu} \right) W_1(\cL(\bx_k),\pi_{\beta \bar f}) \\
    &\qquad +  \bbE[\|\bx_k\|^{2q}] \frac{\ell^q 2^{q-1}}{(q-1)m^{q-1}}.
  \end{align}

We want to derive the bound of $\bbE[\|\bx_k\|^{2q}]$.

We have
\begin{align*}
\|\bx_{k+1}\|^{2q} \le \|\bx_k - \eta \nabla f(\bx_k, \bz_k) + \sqrt{\frac{2\eta}{\beta}} \hat{\bw}_k\|^2.
\end{align*}

For notational simplicity, let $\by = \frac{\bx_k - \eta \nabla f(\bx_k, \bz_k)}{\sqrt{2\eta /\beta}}$ and $\bw = \hat{\bw}_k$, then the above inequality can be expressed as 
\begin{align}
\label{eq:binomial_expand} \nonumber
\|\bx_{k+1}\|^{2q} &\le \left( \frac{2 \eta}{\beta}\right)^q\|\by + \bw\|^{2q}\\ \nonumber
&= \left( \frac{2 \eta}{\beta}\right)^q \left( \|\by\|^2 + \|\bw\|^2 +2 \by^\top \bw \right)^q\\ \nonumber
&= \left( \frac{2 \eta}{\beta}\right)^q \sum_{k=0}^q  \binom qk \left( 2 \by^\top \bw \right)^{q-k}\left( \|\by\|^2 + \|\bw\|^2 \right)^k   \\
& = \left( \frac{2 \eta}{\beta}\right)^q \sum_{k=0}^q   \binom qk \left( 2 \by^\top  \bw \right)^{q-k} \sum_{i=0}^k \binom ki\left( \|\by\|^{2i} \|\bw\|^{2(k-i)}    \right).
\end{align}

The last two equalities use the binomial theorem. Here, we construct an orthogonal matrix $U =  \begin{bmatrix}\frac{1}{\|\by\|  } \by^\top \bw\\ s \end{bmatrix}$  such that we can linearly transform the Gaussian noise $\bw$ into $\bv = U\bw =  \begin{bmatrix}\bv_1\\ \bv_2 \end{bmatrix}$, where $\bv_1 = \frac{1}{\|\by\|} \by^\top \bw$ and $\bv_2 = s\bw$. And the orthogonality of the matrix $U$ gives $\bv_1 \perp \bv_2$ and thus $\bv_1^2 + \bv_2^\top \bv_2$ follows a chi-squared distribution with $n$ degrees of freedom. Furthermore, we have $\|\bw\|^2 = \bv_1^2 + \bv_2^\top \bv_2$ and $\by^\top \bw = \|\by\| \bv_1$.

Therefore, with the change of variables, (\ref{eq:binomial_expand}) can be expressed as 
\begin{align*}
\|\bx_{k+1}\|^{2q} \le \left( \frac{2 \eta}{\beta}\right)^q \sum_{k=0}^q   \binom qk \left( 2 \|\by\| \bv_1 \right)^{q-k} \sum_{i=0}^k \binom ki\left( \|\by\|^{2i} (\bv_1^2 + \bv_2^\top \bv_2)^{(k-i)}    \right).
\end{align*}

Taking the expectation of the above inequality gives 
\begin{align}
\label{eq:expectaion_x_2q}
\bbE[\|\bx_{k+1}\|^{2q}] &\le \left( \frac{2 \eta}{\beta}\right)^q \bbE \left[ \sum_{k=0}^q   \binom qk \left( 2 \|\by\|\bv_1 \right)^{q-k} \sum_{i=0}^k \binom ki\left( \|\by\|^{2i} (\bv_1^2 + \bv_2^\top \bv_2)^{(k-i)} \right) \right]\\ \label{eq:simplified_momentBound}
&\le \bbE\left[ \|\bx_k - \eta \nabla f(\bx_k, \bz_k )\|^{2q} \right] + \eta \bbE\left[ p(\|\bx_k - \eta \nabla f(\bx_k, \bz_k ) \|^{2})\right]
\end{align}
%
%
where $p(\|\bx_k - \eta \nabla f(\bx_k, \bz_k )\|^2)$ is a polynomial in $\|\bx_k - \eta \nabla f(\bx_k, \bz_k )\|^2$ with order strictly lower than $q$ and the coefficients of $\bbE[p(\|\bx_k - \eta \nabla f(\bx_k, \bz_k )\|^2)]$ depend on the moments of the chi-squared distributions and $q$. (Additionally, note that the coefficients of $p$ can be taken to be monotonically decreasing with respect to $\beta$.) And the reason the polynomial only have even order terms in $\|\bx_k - \eta \nabla f(\bx_k, \bz_k )\|$ is that in (\ref{eq:expectaion_x_2q}), when $q-k$ is odd, the expectation is zero since $\bv_1 \sim \cN(0,1)$ whose odd order moments are all zero. 



Then, we firstly aim to bound $\bbE[\|\bx_k - \eta \nabla \bar{f}(\bx_k)\|^{2q}]$.
 
We have 
\begin{align}
\label{eq:x_2q_first_term}
\|\bx_k - \eta \nabla f(\bx_k, \bz_k)\|^{2q} &= \left( \|\bx_k\|^2 - 2 \eta \bx_k^\top \nabla f(\bx_k, \bz_k) + \eta^2 \|\nabla f(\bx_k, \bz_k)\|^2\right)^q.
\end{align}

We examine the second term:
\begin{align*}
\bx_k^\top \nabla f(\bx_k, \bz_k) &= \bx_k^\top (\nabla \bar{f}(\bx_k) - \nabla \bar{f}(0)) + \bx_k^\top( \nabla \bar{f}(0) - \nabla \bar{f}(\bx_k) + \nabla f(\bx_k, \bz_k) ) \\
&\ge \mu \|\bx_k\|^2 - (\ell+ \mu) R^2 + \bx_k^\top(\nabla \bar{f}(0) + \bbE_{\hat \bz}[\nabla f(\bx_k, \bz_k) - \nabla f(\bx_k, \hat \bz_k) ])
\end{align*} 
where the first term is bounded by the assumption of the strong convexity outside a ball and the detailed statement is shown below:

If $\|x\| \ge R$, then $x^\top (\nabla \bar f(x) - \nabla \bar  f(0)) \ge \mu \|x\|^2$.

If $\|x\| \le R$, then $x^\top (\nabla \bar f(x) - \nabla \bar  f(0)) \ge - \ell \|x\|^2 \ge - \ell R^2$.

Therefore, we have for all $x \in \cK$, $x^\top (\nabla \bar f(x) - \nabla \bar f(0)) \ge \mu \|x\|^2 - (\ell+\mu) R^2$.

Note here and below $\hat \bz$ and $\bz$ are IID.

Taking expectation of (\ref{eq:x_2q_first_term}) gives
\begin{align}
\nonumber
& \bbE\left[ \|\bx_k - \eta \nabla f(\bx_k, \bz_k)\|^{2q} \right] \nonumber \\
\nonumber
&= \bbE\left[\left( \|\bx_k\|^2 - 2 \eta \bx_k^\top \nabla f(\bx_k, \bz_k) + \eta^2 \|\nabla f(\bx_k, \bz_k)\|^2\right)^q\right] \\
\nonumber
&\le \bbE\left[\left((1- 2 \mu \eta) \|\bx_k\|^2 + 2 \eta (\ell+ \mu) R^2  \right.\right. \\ \nonumber & \left. \left. \qquad - 2 \eta\bx_k^\top(\nabla \bar{f}(0) + \bbE_{\hat \bz}[\nabla f(\bx_k, \bz_k) - \nabla f(\bx_k, \hat \bz_k) ]) + \eta^2 \|\nabla f(\bx_k, \bz_k)\|^2\right)^q\right] \\
\nonumber
&\le \bbE\left[\left((1- 2 \mu \eta) \|\bx_k\|^2 + 2 \eta (\ell+ \mu) R^2  \right.\right. \\ \nonumber & \left. \left. \qquad - 2 \eta\bx_k^\top(\nabla \bar{f}(0) + \nabla f(\bx_k, \bz_k) - \nabla f(\bx_k, \hat \bz_k) ) + \eta^2 \|\nabla f(\bx_k, \bz_k)\|^2\right)^q\right] \\
 \nonumber
&\le \bbE\left[\left((1- 2 \mu \eta) \|\bx_k\|^2 + 2 \eta (\ell+ \mu) R^2  \right.\right. \\  & \left. \left. \qquad + 2 \eta \|\bx_k\|(\|\nabla \bar{f}(0)\| +  \ell\|\bz_k -  \hat \bz_k\| ) + \eta^2 \|\nabla f(\bx_k, \bz_k)\|^2\right)^q\right]. 
\label{eq:Bound2qmoment}
\end{align}
The second inequality uses Jensen's inequality, and the last inequality uses Cauchy-Schwartz inequality together with $\ell$-Lipschitzness of $\nabla f(x,z)$ in $z$. 

Now we examine the last term of (\ref{eq:Bound2qmoment}).

Firstly, we have
\begin{align*}
\|\nabla f(x,z)\| &= \|\nabla f(x,z) - \bbE_{\hat{\bz}}[\nabla f(x, \hat \bz)] + \bbE_{\hat \bz}[\nabla f(x, \hat \bz)]\| \\
&\le \|\bbE_{\hat{\bz}}[ \nabla f(x,z) - \nabla f(x, \hat \bz)]\| + \| \bar{f}(x)\| \\
&\le \ell \bbE_{\hat{\bz}}[ \|z - \hat \bz\|] + \|\nabla \bar{f}(0)\| + \ell \|x\|.
\end{align*}
So
\begin{align}
\label{eq:fsquareBound}
\|\nabla f(x,z)\|^2 \le 3 \left( \ell^2 \left(\bbE_{\hat{\bz}}[ \|z - \hat \bz\|] \right)^2 + \|\nabla \bar{f}(0)\|^2 + \ell^2 \|x\|^2\right).
\end{align}

Then, we can group the square terms in (\ref{eq:Bound2qmoment}) together and simplify it:
\begin{align*}
&(1-2\mu \eta) \|x\|^2 + \eta^2 3 \ell^2 \|x\|^2 \le (1-\eta \mu) \|x\|^2\\
\iff & 1-2\mu \eta + \eta^2 3 \ell^2 \le 1- \eta \mu \\
 \iff& \eta \le \frac{\mu}{3\ell^2}.
\end{align*}

So, if $\eta \le \frac{\mu}{3\ell^2}$,  plugging (\ref{eq:fsquareBound}) into (\ref{eq:Bound2qmoment}) gives 
\begin{align}
  \nonumber
  \MoveEqLeft
\bbE\left[ \|\bx_k - \eta \nabla f(\bx_k, \bz_k)\|^{2q} \right] \le \bbE\left[\left((1- \mu \eta) \|\bx_k\|^2 + 2 \eta (\ell+ \mu) R^2  \right.\right. \\   & \left. \left. + 2 \eta \|\bx_k\|(\|\nabla \bar{f}(0)\| +  \ell\| \bz_k -  \hat \bz_k \| ) + \eta^2 3 \left( \ell^2 \left(\bbE_{\hat{\bz}}[ \|\bz_k - \hat \bz_k\|] \right)^2 + \|\nabla \bar{f}(0)\|^2 \right) \right)^q\right].
\label{eq:Bound2qmoment2}
\end{align}

We want to further group the first and third terms above together.

 For all $\epsilon \ge 0$, $2ab = 2 (\epsilon a) (\frac{1}{\epsilon} b) \le (\epsilon a)^2 + (\frac{1}{\epsilon}b)^2$. Let $a= \|\bx_k\|$, $b = \|\nabla \bar{f}(0)\| +  \ell \|\bz_k -  \hat \bz_k\| $, then we can see the third term of the right  side of (\ref{eq:Bound2qmoment2}) can be upper bounded by a summation of two parts. The first part can be grouped with the first term of the right side of (\ref{eq:Bound2qmoment2}):
\begin{align*}
&(1- \mu \eta) \|\bx_k\|^2 + \eta \epsilon^2 \|\bx_k\|^2
\le (1- \frac{\mu \eta}{2}) \|\bx_k\|^2 \\
\iff & 1- \mu \eta +\eta \epsilon^2 \le 1- \frac{\mu \eta}{2} \\
\iff & \epsilon \le \sqrt{\frac{\mu}{2}}.
\end{align*}

So let $\epsilon = \sqrt{\frac{\mu}{2}}$, we have
\begin{align}
\nonumber
  \bbE\left[ \|\bx_k - \eta \nabla f(\bx_k, \bz_k)\|^{2q} \right] &\le \bbE\left[\left((1- \frac{\mu \eta}{2}) \|\bx_k\|^2 + 2 \eta (\ell+ \mu) R^2  \right.\right. \\
  \nonumber & \hspace{-40pt}                                                                                                                        \left. \left. + \frac{2\eta}{\mu}(\|\nabla \bar{f}(0)\| +  \ell \| \bz_k -  \hat \bz_k \| )^2 + \eta^2 3 \left( \ell^2 \left(\bbE_{\hat{\bz}}[ \|\bz_k - \hat \bz_k\|] \right)^2 + \|\nabla \bar{f}(0)\|^2 \right) \right)^q\right]  \\ \nonumber 
                                                                  &\le \bbE\left[\left((1- \frac{\mu \eta}{2}) \|\bx_k\|^2 + 2 \eta (\ell+ \mu) R^2  \right.\right. \\ \label{eq:second_inequality}
                                                                  &
                                                                    \hspace{-30pt}
                                                                    \left. \left. + \frac{2\eta}{\mu}(\|\nabla \bar{f}(0)\| +  \ell\| \bz_k -  \hat \bz_k \| )^2 + \eta^2 3 \left( \ell^2 \left( \|\bz_k - \hat \bz_k\| \right)^2 +\|\nabla \bar{f}(0)\|^2 \right) \right)^q\right] \\ \nonumber
& = (1-\frac{\mu \eta}{2})^q \bbE[\|\bx_k\|^{2q}] + \eta \bbE[p_2(\|\bx_k\|^2, \|\bz_k -\hat{\bz}_k\|)]\\ 
&\le (1-\frac{\mu \eta}{2}) \bbE[\|\bx_k\|^{2q}] + \eta \bbE[p_2(\|\bx_k\|^2, \|\bz_k -\hat{\bz}_k\|)].
\label{eq:y2q_upperbound}
 \end{align}

The inequality (\ref{eq:second_inequality}) uses Jensen's inequality twice. The polynomial $p_2(\|\bx_k\|^2, \|\bz_k -\hat{\bz}_k\|)$ is with order strictly lower than $q$ in $\|\bx_k\|^2$ and with the highest order of $2q$ in $\|\bz_k - \hat{\bz}_k\|$.

Similarly, we can obtain for all $i <q$,
\begin{align*}
  \MoveEqLeft
\bbE\left[ \|\bx_k - \eta \nabla f(\bx_k, \bz_k)\|^{2i} \right] \le 
\bbE\left[ \left((1- \frac{\mu \eta}{2}) \|\bx_k\|^2 + 2 \eta (\ell+ \mu) R^2  \right. \right. \\   & \left. \left. + \frac{2\eta}{\mu}(\|\nabla \bar{f}(0)\| +  \ell\| \bz_k -  \hat \bz_k \| )^2 + \eta^2 3 \left( \ell^2 \left( \|\bz_k - \hat \bz_k\| \right)^2 +\|\nabla \bar{f}(0)\|^2 \right)\right)^i \right].
\end{align*}

This implies that $ \bbE[p(\|\bx_k - \eta \nabla f(\bx_k, \bz_k ) \|^{2})]$ can be upper bounded by $\bbE[p_1(\|\bx_k\|^2, \|\bz_k - \hat{\bz}_k\|)]$ where $p_1(\|\bx_k\|^2, \|\bz_k - \hat{\bz}_k\|)$ is a polynomial with the order strictly lower than q in $\|\bx_k\|^2$ and the highest order of $2q-2$ in $\|\bz_k - \hat{\bz}_k \|$. 

So 
(\ref{eq:simplified_momentBound}) can be further upper bounded as below: 
\begin{align}
\nonumber
 \bbE[\|\bx_{k+1}\|^{2q}] &\le (1-\frac{\mu \eta}{2}) \bbE[\|\bx_k\|^{2q}] + \eta \bbE[p_2(\|\bx_k\|^2, \|\bz_k -\hat{\bz}_k\|)] + \eta \bbE[p_1(\|\bx_k\|^2, \|\bz_k -\hat{\bz}_k\|)] \\
 \nonumber
 &= (1-\frac{\mu \eta}{2}) \bbE[\|\bx_k\|^{2q}] + \eta \bbE[p_3(\|\bx_k\|^2, \|\bz_k -\hat{\bz}_k\|)] \\
 \nonumber
 & \le (1- \frac{\mu \eta}{4}) \bbE[\|\bx_k\|^{2q}] + \eta \bbE[-\frac{\mu}{4} \|\bx_k\|^{2q} + p_3(\|\bx_k\|^2, \|\bz_k -\hat{\bz}_k\|)] \\
 \label{eq:x_2q_momentBound}
  & \le (1- \frac{\mu \eta}{4}) \bbE[\|\bx_k\|^{2q}] + \eta \bbE[\frac{\mu}{4} \left( - \|\bx_k\|^{2q} +\tilde{p}(\|\bx_k\|^2, \|\bz_k -\hat{\bz}_k\|)  \right)].
\end{align}

To get the upper bound of the second term of (\ref{eq:x_2q_momentBound}), we examine the following polynomial with $x \ge 0$
\begin{align*}
- x^{q} + \sum_{i=0}^{q-1} a_{q,i}x^{i},
\end{align*}
where the $a_{q,i}$'s depend on the value of $q$, the statistics of the external random variables $\bz$ and some other parameters including $\ell$, $\mu$ and $\|\nabla \bar{f}(0)\|$ and $a_{q,i}$'s decrease monotonically with respect to $\beta$.

To find the upper bound of such a polynomial, we consider two cases
\begin{itemize}
\item Assume $0 \le  x \le 1$, then $- x^{q} + \sum_{i=0}^{q-1} a_{q,i}x^{i} \le \sum_{i=0}^{q-1} |a_{q,i}| $; 
\item Assume $x >1$, then $- x^{q} + \sum_{i=0}^{q-1} a_{q,i} x^{i} \le \left( \sum_{i=0}^{q-1} |a_{q,i}| \right) \left( \sum_{i=0}^{q-1} |a_{q,i}| + 1 \right)^{q-1} $.
\end{itemize}

Combining the two cases gives that for all $x \ge 0$,
\begin{equation}
\nonumber
- x^{q} + \sum_{i=0}^{q-1} a_{q,i} x^{i} \le \left( \sum_{i=0}^{q-1} |a_{q,i}| \right) \left( \sum_{i=0}^{q-1} |a_{q,i}| + 1 \right)^{q-1}.
\end{equation}
The first case is a direct result of dropping the negative term and using Cauchy-Schwartz inequality. The second case is obtained by firstly showing the sufficient condition of the polynomial being non-positive. The detail is shown below:
\begin{align}
- x^{q} + \sum_{i=0}^{q-1} a_{q,i}x^{i} \le 0 
&\iff -1 + \sum_{i=0}^{q-1} \frac{a_{q,i}}{x^{q-i}} \le 0 \nonumber \\
& \impliedby -1 + \sum_{i=0}^{q-1} \frac{|a_{q,i}|}{x} \le 0  \label{eq:poly_sufficient_1}\\ \nonumber
& \iff -1 + \frac{1}{x} \sum_{i=0}^{q-1} |a_{q,i}| \le 0 \\
& \iff x \ge \max \{ \sum_{i=0}^{q-1} |a_{q,i}|, 1 \} \label{eq:poly_sufficient_2} \\ \nonumber
&\impliedby x \ge  \sum_{i=0}^{q-1} |a_{q,i}| + 1.
\end{align}

Both (\ref{eq:poly_sufficient_1}) and (\ref{eq:poly_sufficient_2}) use the assumption that $x>1$.

Besides, for $1<x \le \sum_{i=0}^{q-1} |a_{q,i}| + 1 $,
\begin{align*}
- x^{q} + \sum_{i=0}^{q-1} a_{q,i} x^{i} &\le \sum_{i=0}^{q-1} |a_{q,i}| x^i \\
&\le \sum_{i=0}^{q-1} |a_{q,i}| x_{max}^{q-1}\\
&= \sum_{i=0}^{q-1} |a_{q,i}| \left( \sum_{i=0}^{q-1} |a_{q,i}|+1 \right)^{q-1}.
\end{align*}

Therefore, we can conclude that 
\begin{align*}
\bbE[-\frac{\mu}{4} \|\bx_k\|^{2q} + \tilde{p} (\|\bx_k\|^2, \|\bz_k -\hat{\bz}_k\|)] \le
\bbE \left[\frac{\mu}{4}  \sum_{i=0}^{q-1} |a_{q,i}| \left( \sum_{i=0}^{q-1} |a_{q,i}|+1 \right)^{q-1}  \right].
\end{align*}

The $L$-mixing property ensures that the right side of the inequality is bounded.  Then,  we achieve the upper bound of equation (\ref{eq:x_2q_momentBound}). 
\begin{align*}
\bbE[\|\bx_{k+1}\|^{2q}] &\le (1- \frac{\mu \eta}{4}) \bbE[\|\bx_k\|^{2q}] + \eta \bbE \left[\frac{\mu}{4}  \sum_{i=0}^{q-1} |a_{q,i}| \left( \sum_{i=0}^{q-1} |a_{q,i}|+1 \right)^{q-1} \right]
\end{align*}

Iterating the inequality above and letting 
$ \tilde{a}_q = \bbE \left[\frac{\mu}{4}  \sum_{i=0}^{q-1} |a_{q,i}| \left( \sum_{i=0}^{q-1} |a_{q,i}|+1 \right)^{q-1}  \right]$ give
\begin{align*}
\bbE[\|\bx_k\|^q] &\le \left( 1- \frac{\mu \eta}{4} \right)^k \bbE[\|\bx_0\|^{2q}] + \eta \tilde{a}_q \sum_{i=0}^{k-1}(1-\frac{\mu \eta}{4})^i \\
&\le \bbE[\|\bx_0\|^{2q}] + \eta \tilde{a}_q \frac{1- \left( 1- \frac{\mu \eta}{4}\right)^k}{1-\left( 1- \frac{\mu \eta}{4}\right) } \\
&\le \bbE[\|\bx_0\|^{2q}] + \frac{4}{\mu} \tilde{a}_q \left( 1-\left(1- \frac{\mu \eta}{4} \right)^k \right) \\
& \le \bbE[\|\bx_0\|^{2q}] + \frac{4}{\mu} \tilde{a}_q .
\end{align*}


Now as long as $\bbE[\|\bx_0\|^{2q}] < \infty$ and $\eta <1$, we have
\begin{align*}
\bbE[\|\bx_k\|^{2q}] \le \bbE[\|\bx_0\|^{2q}] + c_{\ref{2qmomentremainder2}},
\end{align*}
where $c_{\ref{2qmomentremainder2}} = \frac{4}{\mu} \tilde{a}_q$. More specifically, $c_{\ref{2qmomentremainder2}}$ depends on $q$, the statistics of $\bz$, the parameters $\mu$,  $\ell$ and $\nabla \bar{f}(0)$.

Plugging the above result into (\ref{eq:kantorovichSplit2}) gives 
  \begin{align*}
    \MoveEqLeft
    \bbE[\bar f(\bx_k)-\bar f(\bx)] \\
    &
      \le \left(\|\nabla \bar f(0)
\|
      + \ell \frac{2\left(\|\nabla \bar f(0)\|+\sqrt{\|\nabla \bar f(0)\|+\mu (m-\bar f(0))}\right)}{\mu} \right) W_1(\cL(\bx_k),\pi_{\beta \bar f}) \\
    &\qquad +  \left( \bbE[\|\bx_0\|^{2q}] + c_{\ref{2qmomentremainder2}} \right) \frac{\ell^q 2^{q-1}}{(q-1)m^{q-1}}.
  \end{align*}

The remaining work is to optimize the right side of the above inequality with respect to $m$ so that we can make a choice of the value of $m$ mentioned earlier in the proof.

Let 
\begin{align*}
g(m)&=\left(\|\nabla \bar f(0)
\|
      + \ell \frac{2\left(\|\nabla \bar f(0)\|+\sqrt{\|\nabla \bar f(0)\|} + \sqrt{\mu m} + \sqrt{\mu \bar f(0)}\right)}{\mu} \right) W_1(\cL(\bx_k),\pi_{\beta \bar f}) \\
    &\qquad +  \left( \bbE[\|\bx_0\|^{2q}] + c_{\ref{2qmomentremainder2}} \right) \frac{\ell^q 2^{q-1}}{(q-1)m^{q-1}}.
  \end{align*}

We can see that $g(m)$ is an upper bound of the right side of (\ref{eq:kantorovichSplit2}). 
  
Setting $g^\prime(m) = 0$ leads to $m^* = \left( \frac{\ell W_1}{\sqrt{\mu} (q-1)C}\right)^{\frac{2}{-2q+1}}$, where $C = \left(\bbE[\|\bx_0\|^{2q}] + c_{\ref{2qmomentremainder2}} \right) \frac{\ell^q 2^{q-1}}{(q-1)}$ for notation simplicity. 
So 
\begin{align*}
\max_{m \ge 0}g(m) &= g(m^*)\\
&\le \left(\|\nabla \bar f(0)
\|
      + \ell \frac{2\left(\|\nabla \bar f(0)\|+\sqrt{\|\nabla \bar f(0)\|} + \sqrt{\mu \bar f(0)}\right)}{\mu} \right) W_1(\cL(\bx_k),\pi_{\beta \bar f}) \\
      & + \frac{2 \ell }{\sqrt{\mu}} \left( \frac{\ell W_1(\cL(\bx_k),\pi_{\beta \bar f})}{\sqrt{\mu} (q-1)C}\right)^{\frac{2-2q}{-2q+1}}
       +  C \left( \frac{\ell W_1(\cL(\bx_k),\pi_{\beta \bar f})}{\sqrt{\mu} (q-1)C}\right)^{\frac{2-2q}{-2q+1}}\\
       & =  \left(\|\nabla \bar f(0)
\|
      + \ell \frac{2\left(\|\nabla \bar f(0)\|+\sqrt{\|\nabla \bar f(0)\|} + \sqrt{\mu \bar f(0)}\right)}{\mu} \right) W_1(\cL(\bx_k),\pi_{\beta \bar f}) \\
      & + \left( \frac{2 \ell }{\sqrt{\mu}} +C \right) \left( \frac{\ell }{\sqrt{\mu} (q-1)C}\right)^{\frac{2-2q}{-2q+1}}
       W_1(\cL(\bx_k),\pi_{\beta \bar f})^{\frac{2-2q}{-2q+1}}.
\end{align*}

Setting 
\begin{align*}
c_{\ref{optimization_const1}} &= \|\nabla \bar f(0)
\|
      + \ell \frac{2\left(\|\nabla \bar f(0)\|+\sqrt{\|\nabla \bar f(0)\|} + \sqrt{\mu \bar f(0)}\right)}{\mu} \\
c_{\ref{optimization_const2}} &=  \left( \frac{2 \ell }{\sqrt{\mu}} +\left( \bbE[\|\bx_0\|^{2q}] + c_{\ref{2qmomentremainder2}}\right) \frac{\ell^q 2^{q-1}}{(q-1)} \right) \left( \frac{\ell }{\sqrt{\mu} (q-1)\left( \bbE[\|\bx_0\|^{2q}] + c_{\ref{2qmomentremainder2}} \right) \frac{\ell^q 2^{q-1}}{(q-1)}}\right)^{\frac{2-2q}{-2q+1}}.
\end{align*}
And plugging this bound into (\ref{eq:optimizationBound}) give the suboptimality bound from \eqref{eq:noncompactGenSuboptimality}.

In particular, if $q=4$, $\beta \ge 1$ and $W_1(\cL(\bx_k),\pi_{\beta\bar f})\le 1$
we get a bound of the form:
$$
\bbE[\bar f(\bx_k)] \le \min_{x \in \cK} \bar f(x) + c W_1 (\cL(\bx_k), \pi_{\beta \bar f})^{\frac{2}{3}} +
\frac{n}{ \beta} \left(\max\{\log\varsigma,0\}+ c_{\ref{const_subopt}} \right)
$$
for some constant $c$ independent of $\beta$.

Indeed, $c_{\ref{2qmomentremainder2}}$ decreases monotonically with respect to $\beta$, and thus so does $c_{\ref{optimization_const2}}$. So, assuming $\beta\ge 1$, we can take $c\ge c_{\ref{optimization_const1}}+c_{\ref{optimization_const2}}$ to be a fixed value independent of $\beta$.

Setting $\beta$ as in (\ref{eq:betaOpt}) gives
$$
\bbE[\bar f(\bx_k)] \le \min_{x \in \cK} \bar f(x) + c W_1 (\cL(\bx_k), \pi_{\beta \bar f})^{\frac{2}{3}} +
\frac{\epsilon}{2}.
$$

Then, arguing as in the proof of Proposition~\ref{prop:suboptCompact}, for sufficiently large $\beta$ and $T\ge 4$, we have that
\begin{align*}
  c W_1 (\cL(\bx_k), \pi_{\beta \bar f})^{\frac{2}{3}}
  &
    \le c  \left( c_{\ref{contraction_const1}} + c_{\ref{contraction_const2}} \sqrt{\varsigma} + \frac{c_{\ref{error_polyhedron1}} + c_{\ref{error_polyhedron2}}\sqrt{\varsigma}}{(2a)^{1/2}} \right)^{2/3}  T^{-1/3} \log T \\
  &\le e^{\frac{2\beta\ell R^2}{3}} T^{-1/3}\log T.
\end{align*}

Then setting, $\alpha = 2n\left(\max\{\log \varsigma,0\}+c_{\ref{subOptIndep}}\right)\ell R^2$, $\beta$ from (\ref{eq:betaOpt}), and $T=e^{\gamma/\epsilon}$ gives
$$
c W_1 (\cL(\bx_k), \pi_{\beta \bar f})^{\frac{2}{3}}\le \exp\left(
  \frac{1}\epsilon\left(\frac{2\alpha}{3}-\frac{\gamma}{3} \right)
\right) \frac{\gamma}{\epsilon}.
$$

So, we seek a sufficient condition for
$$
\exp\left(
  \frac{1}\epsilon\left(\frac{2\alpha}{3}-\frac{\gamma}{3} \right)
\right) \frac{\gamma}{\epsilon}\le \frac{\epsilon}{2} \iff 
\exp\left(
  \frac{1}\epsilon\left(\frac{2\alpha}{3}-\frac{\gamma}{3} \right)
\right) \frac{2\gamma}{\epsilon^2}\le 1.
$$

Then, similar to the compact case, we have that when $\gamma > 2\alpha$,  the left side is maximized over $(0,\infty)$ at $\epsilon = \frac{\gamma - 2\alpha}{6}$.  Plugging in the maximizer gives the sufficient condition:
$$
\frac{72 e^{-2} \gamma}{(\gamma-2\alpha)^2}\le 1.
$$
This is satisfied in particular at
$$
c_{\ref{TExpGeneral}}=\gamma = 8\alpha + 72 e^{-2}. 
$$
\hfill $\blacksquare$

 
\chapter{Classical Spectrum Estimators with $L$-Mixing Data}

\section{Proof of Claim~\ref{claim:discrete_def2_continuous}} \label{app:proofofclaim}

For $t \ge \tau$, we can decompose the interval $[\tau, \infty)$ into alternating intervals, which can be summarized into two scenarios. One is $\floor{\tau} + k \le t < \tau+k$ for all integer $k \ge 1$ and the other one is $\tau+k \le t < \floor{\tau} + k +1$ for all integer $k \ge 0$.

Recall that $\cF_t^+ = \cF_{\floor{t}}^+ $ and the continuous-time embedding is $\by_t = \by_{\floor{t}}$.

Now, take suprema over $k$ and $t$ for the two scenarios of intervals above:
\begin{subequations}
\begin{align} 
&\sup_{k \ge 1} \sup_{ \floor{\tau} + k \le t < \tau + k} \|\by_t - \bbE[\by_t \vert \cF_{\floor{t-\tau}}^+]\|_{L_q}  \label{eq:supsup_one}\\
&\sup_{k \ge 0} \sup_{ \tau + k \le t < \floor{\tau} + k + 1} \|\by_t - \bbE[\by_t \vert \cF_{\floor{t-\tau}}^+]\|_{L_q}.\label{eq:supsup_two}
\end{align}
\end{subequations}

By definition, we have 
\begin{align*}
\gamma_q(\tau, \by) &= \sup_{t \ge \tau} \|\by_t - \bbE[\by_t \vert \cF^+_{t-\tau}]\|_{L_q} \\
& = \max\{ \eqref{eq:supsup_one}, \eqref{eq:supsup_two}\}.
\end{align*}

Therefore, in the following, we focus on calculating \eqref{eq:supsup_one} and \eqref{eq:supsup_two} respectively.

First, when $k \ge 1$ and $\floor{\tau} +k \le t < \tau+k $, we have $\floor{t-\tau} = k-1$ and $\floor{t} = \floor{\tau} + k$, then the following holds:  
\begin{align*}
\|\by_t - \bbE[\by_t \vert \cF_{\floor{t-\tau}}^+]\|_{L_q} &= \|\by_{\floor{\tau}+k} - \bbE[\by_{\floor{\tau} +k} \vert \cF_{k-1}^+]\|_{L_q} \\
&\le \sup_{t\ge \floor{\tau} +1} \|\by_t - \bbE[\by_t \vert \cF_{t- (\floor{\tau}+1)}^+]\|_{L_q},
\end{align*}
which implies that $\eqref{eq:supsup_one} = \gamma_q(\floor{\tau} +1, \by)$ and the second inequality uses the fact that $\floor{\tau} + k \in \{t \vert t \ge \floor{\tau} +1\}$ when $k \ge 1$.

Next, when $k \ge 0 $ and $\tau+k \le t < \floor{\tau} +k+1$, we have $\floor{t -\tau} = k $ and $\floor{t} =  \floor{\tau} +k$, then the following holds:
\begin{align*}
\|\by_t - \bbE[\by_t \vert \cF_{\floor{t-\tau}}^+]\|_{L_q} &= \|\by_{\floor{\tau}+k} - \bbE[\by_{\floor{\tau} +k} \vert \cF_k^+]\|_{L_q} \\ &\le \sup_{t\ge \floor{\tau} } \|\by_t - \bbE[\by_t \vert \cF_{t- \floor{\tau}}^+]\|_{L_q} 
\end{align*}
which implies that $\eqref{eq:supsup_two} = \gamma_q(\floor{\tau},\by)$.

Therefore, we have $\gamma_q(\tau, \by) = \max\{ \tau_q(\floor{\tau}, \by), \tau_q(\floor{\tau} +1, \by)\}$, which implies that $ \gamma_q(\tau, \by)  \le \tau_q(\floor{\tau}, \by) +  \tau_q(\floor{\tau} +1, \by)$ and $\gamma_q(\tau, \by) \ge\tau_q(\floor{\tau}, \by) $.

Therefore, we can further obtain:
\begin{align*}
\Gamma_{d,q}(\by) &= \sum_{k=0}^\infty \gamma_q(k, \by)  \\
&= \int_0^{\infty} \gamma_q(\floor{\tau}, \by) d \tau \\
& \le  \int_0^{\infty} \gamma_q(\tau, \by) d \tau = \Gamma_{q}(\by) 
\end{align*}
and
\begin{align*}
\Gamma_q( \by) &= \int_0^\infty \gamma_q(\tau, \by) d\tau\\
& \le \int_0^\infty  \tau_q(\floor{\tau}, \by) +  \tau_q(\floor{\tau} +1, \by) d\tau \\
& = \sum_{k=0}^{\infty} \tau_q(k, \by)
+ \sum_{k=0}^\infty \tau_q(k+1, \by)\\
&\le 2 \Gamma_{d,q}(\by).
\end{align*}

So far, we proved the claim. \QED

\section{Proof of Proposition~\ref{prop:comparison}}
\label{app:proof_comparison}
Let $\bzeta_i[k]=\bv$ be a $\sigma$-sub-Gaussian random variable. We first derive moment bounds on $\bzeta[k]$, and use them to derive moment bounds on $\by[k]$. 
We follow the basic steps of Proposition 2.5.2 in \cite{vershynin2018high}, but track the constants more specifically.
\begin{align*}
  \bbE[|\bv|^q]&=\int_0^{\infty}\bbP(|\bv|^q >\epsilon)d\epsilon \\
               &=\int_0^{\infty}\bbP(|\bv| > \epsilon^{1/q})d\epsilon\\
  &=\int_0^{\infty}(\bbP(\bv>\epsilon^{1/q})+\bbP(-\bv>\epsilon^{1/q}))d\epsilon.
\end{align*}

For all $\lambda >0$, we have:
\begin{align*}
  \bbP(\bv >\epsilon^{1/q})&=\bbP(e^{\lambda \bv} >e^{\lambda\epsilon^{1/q}}) \\
                           &\le e^{-\lambda \epsilon^{1/q}}\bbE[e^{\lambda \bv}] \\
  &\le \exp\left(-\lambda \epsilon^{1/q}+\frac{1}{2}\lambda^2\sigma^2\right).
\end{align*}

Minimizing the bound over $\lambda$ shows that
$$
\bbP(\bv>\epsilon^{1/q})\le \exp\left(-\frac{\epsilon^{2/q}}{2\sigma^2}\right).
$$

The same upper bound holds for $\bbP(-\bv>\epsilon^{1/q})$, so that
\begin{align*}
  \bbE[|\bv|^q]&\le 2\int_0^{\infty} \exp\left(-\frac{\epsilon^{2/q}}{2\sigma^2}\right)d\epsilon\\
               &\overset{t=\frac{\epsilon^{2/q}}{2\sigma^2}}{=}q2^{q/2} \sigma^q \int_{0}^{\infty}e^{-t}t^{\frac{q}{2}-1}dt\\
               &=q(\sqrt{2}\sigma)^q \Gamma(q/2)\\
               &\le 3 q (\sqrt{2}\sigma)^q (q/2)^{q/2} \\
               &= e q\sigma^q q^{q/2}
\end{align*}
where the second inequality uses the Stirling bound $\Gamma(x)\le e x^x$ for $x\ge 1/2$.

It follows that
\begin{align*}
  \|\bv\|_{L_q} &\le e^{\frac{1}{q}} q^{\frac{1}{q}} \sigma \sqrt{q}\\
  &\le e^2\sigma \sqrt{q}\le 8\sigma \sqrt{q}
\end{align*}
where the second inequality uses that $q^{\frac{1}{q}}\le e$ for $q\ge 1$.

Now, using the triangle inequality, it follows that $M_q(\bzeta)\le 8m\sigma \sqrt{q}$. 

Using the bound on $M_q(\bzeta)$, we can bound $M_q(\by)$. Indeed, $\|h[k-\ell]\bzeta[\ell]\|_2\le \|h[k-\ell]\|_2 \|\bzeta[\ell]\|_2$ implies that
$$
\|\by[k]\|_{L_q}\le M_q(\bzeta)\sum_{\ell=0}^{\infty}\|h[\ell]\|_2.
$$

The bound on $M_q(\by)$ now follows.

To bound $\Gamma_{d,q}(\by)$, let $\cF_k=\sigma\{\bzeta[\ell]|\ell\le k\}$ and $\cF_k^+=\sigma\{\bzeta[\ell]|\ell > k\}$. Then for $0\le \ell\le k$,
\begin{align*}
  \left\|\by[k]-\bbE[\by[k]|\cF_{k-\ell}^+]\right\|_{L_q}&=\left\|\sum_{p = -\infty}^{k-\ell}h[k-p]\bzeta[p]\right\|_{L_q} \\
  &\le M_{q}(\bzeta)\sum_{p=\ell}^{\infty}\|h[p]\|_2.
\end{align*}
It follows that
\begin{align*}
  \Gamma_{d,q}(\by)&\le M_q(\bzeta)\sum_{\ell=0}^{\infty}\sum_{p=\ell}^{\infty}\|h[p]\|_{2} \\
  &=M_q(\bzeta)\sum_{\ell=0}^{\infty}\|h[\ell]\|_2(\ell+1).
\end{align*}
\hfill\QED

\section{Proof of Theorem~\ref{thm:highProb}} \label{app:proof_highProb}

The upper bounds in Theorem \ref{theorem_main_batch}, Corollary~\ref{cor:known_mean}, and Theorem \ref{theorem_main_online} all have the unified form $f_k q^r$ with different choices of the function $f_k$ and $r >0$. In particular, we can find different sets of constants $a_1$, $a_2$ such that $f_k = (a_1 \frac{1}{\sqrt{k}}  + a_2 \frac{M}{k})$.

The rest of the proof remains the same for different choices of $f_k$.

For all $\epsilon >0$ and all $q\ge 1$, Markov's inequality, followed by upper bounds of the form $f_k q^r $ above implies:
\begin{align}
  \nonumber
  \bbP(\|\bx_k-\bar{z}\|>\epsilon)
  &=   \bbP(\|\bx_k-\bar{z}\|^q>\epsilon^q)\\
  \nonumber
  &\le \epsilon^{-q}\|\bx_k-\bar{z}\|_{L_q}^q\\
  \label{eq:markovBound}
  &\le \epsilon^{-q} f_k^q q^{rq}. 
\end{align}

The logarithm of the upper bound in (\ref{eq:markovBound}) is:
\begin{equation*}
  g(q)=q\ln(\epsilon^{-1}f_k)+rq\ln q,
\end{equation*}
which is convex in $q$. The global minimum is given by:
$$
\argmin_{q>0}g(q) \coloneqq q^\star=e^{-1}\left(\frac{\epsilon}{f_k}\right)^{\frac{1}{r}},
$$
with $q^\star \ge 1$ when $\epsilon \ge f_k e^r$.

Thus, as long as $\epsilon\ge f_k e^{r}$, we have
$$
\bbP(\|\bx_k-\bar{z}\| >\epsilon)\le (\epsilon^{-1}f_k (q^\star)^r)^{q^\star}=e^{-\frac{r}{e}\left(\frac{\epsilon}{f_k}\right)^{\frac{1}{r}}}.
$$

Fix $\nu \in (0,1)$. Then $e^{-\frac{r}{e}\left(\frac{\epsilon}{f_k}\right)^{\frac{1}{r}}}\le \nu$ if and only if
$$
\epsilon \ge f_k e^r \frac{\left(\ln \nu^{-1}\right)^r}{r^r}.
$$

Thus, if $\epsilon= f_k e^r\max\left\{1, \frac{\left(\ln \nu^{-1}\right)^r}{r^r}\right\}$, then $\bbP(\|\bx_k-\bar{z}\|>\epsilon)\le\nu$. 
\hfill\QED

\section{Proof of Proposition ~\ref{prop:bias}} \label{app:proof_prop:bias}

For notation simplicity, set $\uwave{\by}[k] = \by[k] - \mu$.

For $0\le i \le j$, we have
\begin{align} \label{eq:autocov}
\|R[j-i] \|_2&= \left\|\bbE[\uwave{\by}[j] \uwave{\by}[i]^\top ] \right\|_{2} \nonumber \\
&= \left\|\bbE\left[(\uwave{\by}[j] - \bbE[\uwave{\by}[j] \vert \cF_i^+])\uwave{\by}[i]^\top \right]  \right. \nonumber \\
\nonumber
& \left. \quad \quad + \bbE[\bbE[\uwave{\by}[j] \vert \cF_i^+]\uwave{\by}[i]^\top] \right\|_{2} \nonumber \\
&\le \left \|\bbE\left[(\uwave{\by}[j] - \bbE[\uwave{\by}[j] \vert \cF_i^+])\uwave{\by}[i]^\top \right] \right \|_{2}  \nonumber \\
& \quad \quad + \left\| \bbE\left[\bbE[\uwave{\by}[j] \vert \cF_i^+]\uwave{\by}[i]^\top \right] \right\|_{2}. 
\end{align}

Now, we focus on bounding the first term of \eqref{eq:autocov}, 
\begin{align*}
& \left\|\bbE\left[(\uwave{\by}[j] - \bbE[\uwave{\by}[j] \vert \cF_i^+])\uwave{\by}[i]^\top \right] \right\|_{2} \\
 &\le \bbE[\| (\uwave{\by}[j] - \bbE[\uwave{\by}[j] \vert \cF_i^+])\uwave{\by}[i]^\top\|_2] \\
 & \le  \bbE[ \|\uwave{\by}[j] - \bbE[\uwave{\by}[j] \vert \cF_i^+] \| \|\uwave{\by}[i]\|] \\
 & \le \sqrt{\bbE[ \|\uwave{\by}[j] - \bbE[\uwave{\by}[j] \vert \cF_i^+]\|]^2 } \sqrt{\bbE[\|\uwave{\by}[i]\|^2]} \\
 &\le M_2(\uwave{\by}) \gamma_2(j-i, \uwave{\by})
\end{align*}
where the first inequality uses Jensen's inequality and the second inequality uses some inequalities of norms: For vector $x,y$, $\|x y^*\|_2 \le \|x y^*\|_F = \|x\|_2\|y\|_2$. The third inequality uses Cauchy Schwarz inequality. Note that it is shown in the proof of Lemma~\ref{lem:L-mixing_constant_collection} that $M_2(\uwave{\by}) \le 2 M_2(\by)$ and $\gamma_2(j-i, \uwave{\by}) = \gamma_2(j-i\by)$.

For the second term of \eqref{eq:autocov}, we use the independence of $\bbE[\uwave{\by}[j] \vert \cF_i^+] $  and $\uwave{\by}[i]$, which is because $\uwave{\by}[i]$ is $\cF_i$-measurable and $\cF_i^+$ and $\cF_i$ are independent. Therefore, the following holds:
\begin{align*}
\bbE \left[\bbE[\uwave{\by}[j] \vert \cF_i^+]\uwave{\by}[i]^\top \right] =  \bbE\left[\bbE[\uwave{\by}[j] \vert \cF_i^+] \right] \bbE[\uwave{\by}[i]^\top]  = 0
\end{align*}
where the last inequality is from the fact that $\bbE[\uwave{\by}] = 0$.

The bounds when $0\ge i \ge j$ are derived similarly.

It follows that 
$$
\|R[k]\|_2 \le 2 M_2(\by)\gamma_2(|k|,\by)
$$
for all integers, $k$.

The rest of the proof follows the proofs of Theorem 3.3, and Theorem 4.3, in \cite{lamperski2023nonasymptotic}.

First, by choosing proper $b[k]$, we have $\bar{\Phi} = \sum_{k=-N+1}^{N+1} e^{- j 2 \pi sk}  b[k] R[k] $. In particular, for Bartlett estimator, we choose
\begin{align*}
b[k] = \begin{cases}\frac{L(M- |k|)}{LM} = 1 -\frac{|k|}{M} & |k|<M \\
  0 & |k| \ge M.
\end{cases}
\end{align*}  
Note that $LM = N$ here.

For Welch estimator, we choose
\begin{align*}
  b[k] = \begin{cases}
  \sum_{i = |k|}^{M-1}  \frac{v[i- |k|] v[i]}{\|v\|_2^2} & |k| < M \\
  0 & |k| \ge M.
  \end{cases}
\end{align*}

Furthermore, the bias can be expressed as:
\begin{align*}
\Phi(s) - \bar{\Phi} = \sum_{k=-\infty}^{\infty} e^{- j 2 \pi sk}  (1-b[k]) R[k].
\end{align*}

Therefore, for Bartlett estimator, we have
 \begin{align} \label{eq:diff_Bartlett}
\Phi(s) - \bar{\Phi} = \sum_{|k| \ge M} e^{- j 2 \pi sk}  R[k] + \sum_{|k| < M} e^{- j 2 \pi sk} \frac{|k|}{M} R[k].
\end{align}

For Welch estimator, we have 
\begin{align} \label{eq:diff_Welch}
  \Phi(s) - \bar{\Phi} = \sum_{|k| \ge M} e^{- j 2 \pi sk}  R[k] + \sum_{|k| < M} e^{- j 2 \pi sk} (1 -  \sum_{i = |k|}^{M-1}  \frac{v[i- |k|] v[i]}{\|v\|_2^2}) R[k].
\end{align}

Then, taking the norm of \eqref{eq:diff_Bartlett} and \eqref{eq:diff_Welch} and applying the triangle inequality, respectively, completes the proof. 
\hfill\QED


\end{document}